\documentclass[10pt]{amsart}

\usepackage[utf8]{inputenc}
\usepackage{amsmath,amssymb,amsthm,mathtools}
\usepackage{enumerate,enumitem}
\usepackage[hypertexnames=false]{hyperref}
\hypersetup{hidelinks}
\usepackage{cleveref}
\usepackage{bm}
\usepackage{tikz}
\usepackage{graphicx}
\usepackage[margin=1in]{geometry}
\usepackage{microtype}
\usepackage{mathrsfs}
\usepackage{longtable}
\usepackage{booktabs}
\usepackage{tabularx}
\usepackage{array}
\usepackage{float}
\usepackage{placeins}
\usetikzlibrary{arrows.meta,positioning,calc,decorations.pathreplacing}

\makeatletter
\def\LT@makecaption#1#2#3{%
  \LT@mcol\LT@cols c{\hbox to\z@{\hss\parbox[t]\LTcapwidth{%
    \reset@font
    \sbox\@tempboxa{#1{#2\quad}#3}%
    \ifdim\wd\@tempboxa>\hsize
      #1{#2\quad}#3%
    \else
      \hbox to\hsize{\hfil\box\@tempboxa\hfil}%
    \fi
    \endgraf\vskip\baselineskip}%
  \hss}}}
\makeatother

\newtheorem{theorem}{Theorem}[section]
\newtheorem{proposition}[theorem]{Proposition}
\newtheorem{lemma}[theorem]{Lemma}
\newtheorem{corollary}[theorem]{Corollary}
\theoremstyle{definition}
\newtheorem{definition}[theorem]{Definition}
\newtheorem{example}[theorem]{Example}

\theoremstyle{remark}
\newtheorem{remark}[theorem]{Remark}

\AddToHook{env/proposition/begin}{\crefalias{theorem}{proposition}}
\AddToHook{env/lemma/begin}{\crefalias{theorem}{lemma}}
\AddToHook{env/corollary/begin}{\crefalias{theorem}{corollary}}
\AddToHook{env/definition/begin}{\crefalias{theorem}{definition}}
\AddToHook{env/example/begin}{\crefalias{theorem}{example}}
\AddToHook{env/algorithm_def/begin}{\crefalias{theorem}{algorithm_def}}
\AddToHook{env/remark/begin}{\crefalias{theorem}{remark}}
\AddToHook{env/notation/begin}{\crefalias{theorem}{notation}}
\AddToHook{env/convention/begin}{\crefalias{theorem}{convention}}
\crefname{algorithm_def}{algorithm}{algorithms}
\Crefname{algorithm_def}{Algorithm}{Algorithms}
\crefname{notation}{notation}{notations}
\Crefname{notation}{Notation}{Notations}
\crefname{convention}{convention}{conventions}
\Crefname{convention}{Convention}{Conventions}

\newcommand{\uses}[1]{\ignorespaces}
\newcommand{\proves}[1]{\ignorespaces}
\newcommand{\lean}[1]{\ignorespaces}

\DeclareMathOperator{\Spec}{Spec}
\DeclareMathOperator{\diag}{diag}
\DeclareMathOperator{\tr}{tr}
\DeclareMathOperator{\rank}{rank}
\DeclareMathOperator{\Cond}{Cond}
\DeclareMathOperator{\In}{In}
\DeclareMathOperator{\Out}{Out}
\DeclareMathOperator{\SCC}{SCC}

\DeclareMathOperator{\Alg}{Alg}
\DeclareMathOperator{\Ann}{Ann}
\DeclareMathOperator{\ran}{ran}
\DeclareMathOperator{\Cl}{Cl}
\DeclareMathOperator{\wt}{wt}
\newcommand{\R}{\mathbb{R}}
\newcommand{\N}{\mathbb{N}}
\newcommand{\Z}{\mathbb{Z}}
\newcommand{\C}{\mathbb{C}}

\newcommand{\abs}[1]{\lvert #1 \rvert}

\newcommand{\op}{\mathrm{op}}
\newcommand{\supp}{\operatorname{supp}}
\newcommand{\sgn}{\operatorname{sgn}}

\title[Algebra and Geometry of VAR($p$) Epilepsy Networks]{
  A Unified Algebraic and Geometric Framework for Neural Fragility,
  Source-Sink Dynamics, and Propagation in VAR($p$) Epilepsy Networks
}

\author{Malik Amir}
\address{Neuro Connect Lab, CHUSJ, Montreal, Canada}
\email{malik.amir@umontreal.ca}

\author{Andreas Hatziiliou}
\address{Independent Researcher, Montreal, Canada}
\email{math@hatz.dev}

\author{Georges Matar}
\address{Neuro Connect Lab, CHUSJ, Montreal, Canada}
\email{georges.matar.hsj@ssss.gouv.qc.ca}

\author{Alexander G.\ Weil}
\address{Neuro Connect Lab, CHUSJ, Montreal, Canada}
\email{alexander.weil.med@ssss.gouv.qc.ca}

\begin{document}

\begin{abstract}
An important problem in the surgical treatment of focal epilepsy is to 
distinguish the regions involved in the generation of seizures from those 
recruited during their propagation. Neural fragility 
\cite{neuralFragilityMarker} and source-sink analysis 
\cite{sourceSinkConnectivity}, both developed from dynamical models of 
electroencephalographic (EEG) recordings, approach this problem from 
different perspectives. The former examines the susceptibility of a 
network to perturbations of the interactions associated with individual 
channels, while the latter describes the distribution of incoming and 
outgoing influences. The relationship between these quantities, and the 
extent to which they depend on the temporal history of neural activity, 
are among the questions addressed in this article.

We develop a mathematical framework for the study of EEG networks 
described by vector autoregressive processes of order $p$. The 
representation of these processes by companion operators on a 
channel-delay space allows us to study neural fragility, source-sink 
organization, spectral localization and propagation within a common 
setting. Particular attention is given to the distinction between the 
regions in which a dynamical mode is expressed, those through which it 
can be preferentially excited, and those whose interactions contribute 
to the stability of the network. We also study the dependence of these 
quantities on individual temporal delays and examine how the modeled 
dynamics respond to the removal or restoration of selected interactions.

The introduction of several temporal delays gives rise to a 
noncommutative algebra generated by the lag operators, through which 
we study the dependence of propagation on the order and composition of 
successive interactions. Exterior powers of the response operators 
allow us to distinguish the spatial extent of a response from the 
number of independent directions along which activity is transmitted. 
Clifford algebra provides a geometric representation of directed 
interactions that retains their signs, magnitudes and temporal delays. 
The decomposition of the companion graph into strongly connected 
components further allows us to distinguish recurrent dynamics within 
groups of channel-delay coordinates from the transmission of activity 
between them.

The resulting framework recovers the first-order formulations of 
neural fragility and source-sink analysis when $p=1$ and extends them 
to networks with arbitrary finite memory. From a clinical perspective, 
it provides a means of formulating more precise questions concerning 
the initiation, maintenance and propagation of epileptic activity, 
as well as the possible consequences of modifying particular network 
interactions. The quantities introduced in this article may also 
serve as features in machine learning models for seizure prediction, 
localization of the seizure onset zone and prediction of surgical 
outcomes. Their clinical relevance remains to be established through 
the analysis of patient EEG recordings.
\end{abstract}



\maketitle

\section*{Acknowledgments}

The authors gratefully acknowledge Open Math OS for its
contributions to the Lean formalization of the mathematical
results presented in this article.

\tableofcontents

\clearpage

\section{Notation}

The notation is grouped by mathematical role. Window superscripts are
suppressed when a single fitted window is fixed. Symbols reused in
different constructions are distinguished by their arguments and the
context stated below. The table records the principal definitions and
recurring quantities, while local auxiliary variables are defined where
they are introduced.

\begingroup
\small
\renewcommand{\arraystretch}{1.12}
\setlength{\LTpre}{0.6\baselineskip}
\setlength{\LTpost}{0.6\baselineskip}
\setlength{\LTcapwidth}{\textwidth}

\begin{longtable}{@{}
  >{\raggedright\arraybackslash}p{0.33\textwidth}
  @{\hspace{0.04\textwidth}}
  >{\raggedright\arraybackslash}p{0.63\textwidth}@{}}
\caption{Notation used throughout the finite-memory framework.}
\label{tab:notation_core}\\
\toprule
\textbf{Symbol} & \textbf{Meaning} \\
\midrule
\endfirsthead

\multicolumn{2}{@{}l@{}}{\small\itshape Table \thetable\ continued}\\
\toprule
\textbf{Symbol} & \textbf{Meaning} \\
\midrule
\endhead

\midrule
\multicolumn{2}{@{}r@{}}{\small\itshape Continued on the next page}\\
\endfoot

\bottomrule
\endlastfoot
\multicolumn{2}{@{}p{\textwidth}@{}}{\textbf{General sets, indices, and sampling}}\\*

\(\R\), \(\C\) & Real and complex scalar fields. \\

\(\N\), \(\Z\) & Natural numbers and integers. Model orders and propagation horizons satisfy the explicit bounds given in their definitions. \\

\(n\), \(p\), \(d\) & Number of EEG channels, retained VAR order, and generic state-space dimension. For the companion system, \(d=pn\). \\

\(i,j\), \(\ell\) & Channel indices and lag index. In \((A_\ell^{(k)})_{ij}\), \(j\) is the source and \(i\) the target, with \(1\le\ell\le p\). \\

\(k\), \(K\) & Window index and total number of fitted windows. \\

\(t\), \(t_0\) & Discrete sample index and initial sample index of a propagation horizon. \\

\(h\), \(\tau\), \(H\) & Propagation horizons in sample steps and maximum horizon \(H\). Elsewhere, \(h\) denotes a smoothing duration and \(\tau\) a threshold when explicitly declared. \\

\(m\), \(q\), \(r\) & Locally declared indices or dimensions. Common uses are window count \(m\), exterior grade \(q\), and spectral rank \(r\). Fragility instead uses \(r\in\C\) as a spectral target. \\

\(V\), \(\mathcal V\) & Channel set \(V=\{1,\ldots,n\}\) and companion node set \(\mathcal V=V\times\{1,\ldots,p\}\). \\

\((i,\ell)\), \(e_{i,\ell}\) & Channel-delay coordinate and its standard basis vector. At time \(t\), this coordinate stores \(x_{t+1-\ell}^{(i)}\). \\

\(\pi\), \(\pi^{-1}(i)\) & Channel projection \(\pi(i,\ell)=i\) and memory fiber \(\pi^{-1}(i)=\{i\}\times\{1,\ldots,p\}\). In the graph section, \(\pi\) also denotes a declared ordering of components. \\

\(f_s\), \(\Delta t\) & Sampling frequency and sampling interval, with \(\Delta t=1/f_s\). \\

\(W_k\) & Fitted time window \([\tau_k^{\mathrm{start}},\tau_k^{\mathrm{end}})\). The window family partitions the recording into disjoint half-open intervals. \\

\(\tau_k^{\mathrm{start}}\), \(\tau_k^{\mathrm{end}}\) & Physical start and end times of \(W_k\). \\

\(\mathcal I_k\), \(N_k\) & Sample indices whose physical times lie in \(W_k\), and their number \(N_k=|\mathcal I_k|\). \\

\(\mathcal J_k\), \(M_k\) & Eligible predictor-response indices and their number \(M_k=|\mathcal J_k|\). With contiguous samples and all predictors and responses inside the window, \(M_k=N_k-p\) for \(N_k\ge p\); in general \(M_k=\max\{N_k-p,0\}\). \\

\(\kappa(t)\) & Index of the window governing the transition from \(X_t\) to \(X_{t+1}\). \\

\(r_j(t_0,h)\) & Number of transitions assigned to \(W_j\) among the \(h\) updates starting at \(t_0\), with \(\sum_j r_j(t_0,h)=h\). \\

\midrule
\multicolumn{2}{@{}p{\textwidth}@{}}{\textbf{Analysis specification}}\\*

\(\vartheta\) & Admissible specification \((\mathcal W,p,\mathfrak E,\mathfrak R,\mathcal T,\Gamma,\mathfrak A,\mathfrak H,\mathfrak P)\), including declared selection and tie-breaking rules. \\

\(\mathcal W\) & Family of temporal windows used for fitting and analysis. \\

\(\mathfrak E\), \(\mathfrak R\) & Estimation procedure and its regularization or stabilization conventions. \\

\(\mathcal T\) & Rule for constructing a thresholded graph representation from fitted lag operators. \\

\(\Gamma\) & Declared spectral target or target set, together with any required spectral-cluster selection convention. \\

\(\mathfrak A\) & Rule for aggregating lag-resolved or coordinate-resolved quantities. \\

\(\mathfrak H\) & Finite horizons and their declared targets, initial perturbations, inputs, and model modifications. \\

\(\mathfrak P\) & Across-window propagation convention, including sample-level window assignment and the choice of exact propagation or coarse window-indexed comparison. \\

\midrule
\multicolumn{2}{@{}p{\textwidth}@{}}{\textbf{VAR dynamics and companion propagation}}\\*

\(x_t\), \(x_t^{(i)}\) & EEG state in \(\R^n\) and its channel-\(i\) component. \\

\(\varepsilon_{t+1}\) & Prediction residual in the VAR update. Additional stochastic assumptions are stated where required. \\

\(X_t\) & Delay state \((x_t^\top,x_{t-1}^\top,\ldots,x_{t-p+1}^\top)^\top\in\R^{pn}\). \\

\(E_{t+1}\) & Lifted residual \((\varepsilon_{t+1}^\top,0,\ldots,0)^\top\), supported in the current block. \\

\(A_\ell^{(k)}\) & Lag-\(\ell\) coefficient matrix in \(\R^{n\times n}\). Its entry \((i,j)\) multiplies \(x_{t+1-\ell}^{(j)}\) when predicting \(x_{t+1}^{(i)}\). \\

\(A^{(k)}\), \(A\) & First-order fitted state matrix, or generic matrix in a first-order formulation. \\

\(\widehat A\), \(E\) & Perturbed matrix \(\widehat A=A+E\) and model error \(E\). In the geometry section, \(E\) instead denotes the channel-delay vector space. \\

\(B^{(k)}\) & VAR update block \([A_1^{(k)}\ \cdots\ A_p^{(k)}]\in\R^{n\times pn}\). \\

\(\mathcal C(B)\) & Companion operator formed from update block \(B\), also written \(\mathcal C(A_1,\ldots,A_p)\). \\

\(\mathbf A^{(k)}\), \(\mathbf A_t\) & Windowwise companion operator and sample-level operator \(\mathbf A_t=\mathbf A^{(\kappa(t))}\). \\

\(\mathcal J_\ell\) & Injection of \(\C^n\) into delay block \(\ell\). This map is distinct from the regression-index set \(\mathcal J_k\). \\

\(\Pi_\ell\), \(P_\ell\) & Extraction of delay block \(\ell\), with \(\Pi_\ell=\mathcal J_\ell^*\). The fragility-profile subsection uses \(P_\ell\) for the same extraction. \\

\(\Phi_{\mathbf A}^{(k)}(h)\) & Fixed-window transition \((\mathbf A^{(k)})^h\). It is within-window propagation when all updates belong to \(W_k\), and a frozen-window continuation otherwise. \\

\(\Phi_{\mathbf A}(t_0,h)\) & Exact transition \(\mathbf A_{t_0+h-1}\cdots\mathbf A_{t_0}\), with \(\Phi_{\mathbf A}(t_0,0)=I_{pn}\). \\

\(\Phi_{\mathbf A}^{\mathrm{win}}\) & Exact grouped form \(\Phi_{\mathbf A}^{\mathrm{win}}(k,m;t_0,h)\), obtained by replacing consecutive equal factors with \((\mathbf A^{(j)})^{r_j(t_0,h)}\). \\

\(\Psi_{\mathbf A}(k,m)\) & Coarse comparison \(\mathbf A^{(k+m-1)}\cdots\mathbf A^{(k)}\), with one factor per window. It generally differs from sample-level propagation. \\

\midrule
\multicolumn{2}{@{}p{\textwidth}@{}}{\textbf{Linear algebra, spectra, and norms}}\\*

\(I_d\), \(e_i\) & Identity matrix of dimension \(d\) and standard basis vector of the indicated coordinate space. \\

\((\cdot)^\top\), \((\cdot)^*\) & Transpose and conjugate transpose. For an invertible matrix, \(M^{-*}=(M^{-1})^*\). \\

\((\cdot)^\dagger\) & Moore--Penrose pseudoinverse. \\

\(\|\cdot\|_2\), \(\|\cdot\|_{\mathrm{op}}\) & Euclidean vector norm and its induced matrix norm, unless another metric is explicitly specified. \\

\(\|\cdot\|_F\), \(\|\cdot\|_{\max}\) & Frobenius norm and maximum absolute entry of a matrix. \\

\(\|\cdot\|_1\) & Vector \(\ell^1\)-norm or, in the lasso objective, the sum of absolute values of all matrix entries. \\

\(\sigma_j(M)\) & Singular values in nonincreasing order. \(\sigma_{\min}\) and \(\sigma_{\max}\) denote the smallest and largest singular values. \\

\(\Spec(M)\), \(\rho(M)\) & Spectrum and spectral radius \(\max_{\lambda\in\Spec(M)}|\lambda|\). \\

\(\lambda\) & Eigenvalue or regularization parameter, as specified locally. \\

\(\mathbb D\), \(\partial\mathbb D\) & Open unit disk in \(\C\) and its boundary, the unit circle. \\

\(\rank\), \(\tr\), \(\det\) & Matrix rank, trace, and determinant. \\

\(\ker\), \(\operatorname{im}\), \(\ran\) & Kernel and image or range of a linear map. \\

\(\diag\), \(\operatorname{vec}\) & Diagonal-matrix or diagonal-extraction operation, and vectorization of a matrix. \\

\(\supp\), \(\sgn\), \([a]_+\) & Support, sign, and positive part \([a]_+=\max\{a,0\}\). \\

\(\preceq\), \(\succeq\), \(\succ\) & Order relations for Hermitian matrices. For example, \(M\succeq0\) means positive semidefinite and \(M\succ0\) positive definite. \\

\(\kappa(M)\) & Matrix condition number. This use is distinct from the window-assignment map \(\kappa(t)\). \\

\midrule
\multicolumn{2}{@{}p{\textwidth}@{}}{\textbf{Estimation, reconstruction, and stability constraints}}\\*

\(\mathbf X_k\), \(Y_k\) & Design and response matrices, with columns \(X_t\) and \(x_{t+1}\) at eligible regression indices. Their sizes are \(pn\times M_k\) and \(n\times M_k\). \\

\(M\) & Number of usable regression pairs when the window subscript on \(M_k\) is suppressed. \\

\(y_{i,k}\), \(\beta_i\) & Channelwise response row and coefficient vector in \(\R^{pn}\). The row of the update block is \(\beta_i^\top\). \\

\(\beta_{i,\ell}\), \(\widehat\beta_i\) & Lag-\(\ell\) block of the channelwise coefficient vector and its fitted estimate. \\

\(\mathbf G_k\) & Predictor Gram matrix \(\mathbf X_k\mathbf X_k^\top\). \\

\(\widehat B_{\mathrm{OLS}}^{(k)}\) & Ordinary least-squares estimate of the update block. \\

\(\widehat B_{\lambda,\mathrm{ridge}}^{(k)}\) & Ridge estimate \(Y_k\mathbf X_k^\top(\mathbf X_k\mathbf X_k^\top+\lambda I_{pn})^{-1}\), for \(\lambda>0\). \\

\(\widehat B_{\lambda,\mathrm{lasso}}^{(k)}\) & Update-block estimate under an entrywise \(\ell^1\) penalty. \\

\(\widehat B_{\lambda,\mathrm{group}}^{(k)}\) & Group-lasso estimate with the lag coefficients of each directed channel pair grouped together. \\

\(\mathcal R\), \(\Omega_{\mathrm{group}}\) & Generic coefficient penalty and group penalty \(\Omega_{\mathrm{group}}(B)=\sum_{i,j}\|b_{ij}\|_2\). \\

\(b_{ij}\) & Lag coefficient vector \(((A_1)_{ij},\ldots,(A_p)_{ij})^\top\) for the directed pair \(j\to i\). \\

\(J_\lambda\), \(L_\lambda\) & Ridge and lasso objective functions under the loss-normalization conventions in the estimation section. \\

\(L_{\lambda,\mathrm{group}}\) & Group-lasso objective under the same declared regression convention. \\

\(\widehat X_{t_0+h}\), \(\widehat x_{t_0+h}\) & Homogeneous reconstructed delay state and its current-channel block, propagated from the declared initial state. \\

\(e_h\), \(\operatorname{RMSE}_H\) & Reconstruction discrepancy \(e_h=x_{t_0+h}-\widehat x_{t_0+h}\) and \(\sqrt{(nH)^{-1}\sum_{h=1}^H\|e_h\|_2^2}\). \\

\(G_H(\mathbf A)\) & Finite-horizon current-block gain \(\max_{0\le h\le H}\|\Pi_1\mathbf A^h\|_2\). \\

\(\mathfrak S_\varepsilon\) & Update blocks satisfying \(\rho(\mathcal C(B))\le1-\varepsilon\), where \(0\le\varepsilon<1\). Strict Schur stability is enforced when \(\varepsilon>0\). \\

\(\widetilde B_\varepsilon^{(k)}\) & Selected nearest update block in \(\mathfrak S_\varepsilon\), measured in Frobenius norm and with the declared rule for nonunique minimizers. \\

\(d_{\mathrm{stab},\varepsilon}\) & Distance of a fitted update block to \(\mathfrak S_\varepsilon\). \\

\midrule
\multicolumn{2}{@{}p{\textwidth}@{}}{\textbf{Thresholding and graph extraction}}\\*

\(\mathcal T_k(\cdot\,;\eta_k)\) & Joint thresholding rule on the \(p\)-tuple of lag matrices of window \(k\), with declared selection side information \(\eta_k\). In the counterfactual section, \(\mathcal T_k\) instead denotes a finite set of eligible initial sample indices; the two uses are distinguished by their arguments. \\

\(\bar A_\ell^{(k)}\), \(\bar{\mathbf A}^{(k)}\) & Thresholded lag matrix and its companion operator. Deterministic delay-shift blocks are retained. \\

\(\tau\), \(\tau_\ell\), \(\tau^{(k)}\) & Generic, lag-specific, and window-adaptive threshold levels, obtained from the per-entry cutoffs \(\tau_{ij,\ell}^{(k)}\) of the hard-thresholding rule by specialization \(\tau_{ij,\ell}^{(k)}=\tau\), \(=\tau_\ell\), or \(=\tau^{(k)}\). \\

\(\tau_{i,\ell}^{(k,\mathrm{row})}\) & Threshold for entries in row \(i\) of lag \(\ell\) in window \(k\). \\

\(\tau_+\), \(\tau_-\) & Declared thresholds for positive and negative coefficient branches. \\

\(M_{ij}\) & Anatomical or clinical admissibility mask for the directed coefficient \(j\to i\). \\

\(\theta_{\mathrm{edge}}\) & Threshold used for edges in the set-valued source-sink selection rule. \\

\(j\to i\) & Directed edge from source channel \(j\) to target channel \(i\), consistent with source-column and target-row indexing. \\

\midrule
\multicolumn{2}{@{}p{\textwidth}@{}}{\textbf{Resolvents and first-order fragility}}\\*

\(r\), \(M(r)\), \(R\) & Prescribed spectral target, shifted matrix \(M(r)=rI-A\), and resolvent \(R=(rI-A)^{-1}\) when \(r\notin\Spec(A)\). \\

\(\widehat R\) & Perturbed resolvent \((rI-\widehat A)^{-1}\), when defined. \\

\(q=\|R\|_2\|E\|_2\) & Perturbation parameter in the resolvent bound. The condition \(q<1\) guarantees invertibility at the same target for \(\widehat A\). \\

\(\mathbb F\), \(\Delta\), \(g\) & Perturbation field \(\mathbb F\in\{\R,\C\}\), matrix perturbation, and its free generating vector. \\

\(\Delta\), \(\Delta_\star\) & Generic unstructured full-matrix perturbation and an optimal perturbation in the distance-to-spectrum problem. \\

\(u,v\) & Left and right singular vectors in the unstructured perturbation construction. Other uses as generic vectors are local. \\

\(\mathcal R_i\), \(\mathcal C_i\) & Complex row and column perturbation classes \(\{e_i g^*\}\) and \(\{g e_i^*\}\), respectively. This script \(\mathcal C\) is distinct from the companion notation \(\mathcal C(B)\) and from the candidate sets of the thresholding section. \\

\(d_i^{\mathrm{row}}(A;r)\) & Complex row fragility distance for coordinate \(i\), equal to \(1/\|Re_i\|_2\). \\

\(d_i^{\mathrm{col}}(A;r)\) & Complex column fragility distance for coordinate \(i\), equal to \(1/\|R^*e_i\|_2\). \\

\(h_i^{\mathrm{row}}\), \(h_i^{\mathrm{col}}\) & Directional resolvent vectors \(Re_i\) and \(R^*e_i\). \\

\(\Delta_{i,\mathrm{row}}^\star\) & Minimum-norm row perturbation generated by \(g_{i,\mathrm{row}}^\star\). \\

\(\Delta_{i,\mathrm{col}}^\star\) & Minimum-norm column perturbation generated by \(g_{i,\mathrm{col}}^\star\). \\

\(\mathcal B(h)\), \(b\) & Real feasibility matrix with rows \((\Re h)^\top\) and \((\Im h)^\top\), and right-hand side \(b=(1,0)^\top\). \\

\(B_i^\nu(r)\) & Matrix \(\mathcal B(h_i^\nu(r))\), where \(\nu\in\{\mathrm{row},\mathrm{col}\}\). \\

\(d_{i,\R}^\nu(A;r)\) & Real perturbation distance, obtained from \(B_i^\nu(r)g=b\). It is infinite when the constraint is infeasible. \\

\(g_{i,\nu,\R}^\star\) & Minimum-norm real solution \((B_i^\nu(r))^\dagger b\) when the real constraint is feasible. \\

\midrule
\multicolumn{2}{@{}p{\textwidth}@{}}{\textbf{Companion fragility, lag profiles, and score summaries}}\\*

\(D_{i,\mathrm{row},\mathbb F}^{(k)}(r)\) & Minimum norm of an admissible perturbation of row \(i\) across the fitted lag blocks that places \(r\) in the spectrum. Shift blocks remain fixed. \\

\(D_{i,\ell,\mathrm{col},\mathbb F}^{(k)}(r)\) & Minimum norm of a perturbation of column \(i\) of the single lag matrix \(A_\ell^{(k)}\) that places \(r\) in the spectrum. \\

\(H_{i,\mathrm{row}}^{(k)}(r)\) & Companion row resolvent vector \((rI_{pn}-\mathbf A^{(k)})^{-1}e_{i,1}\). \\

\(H_{i,\ell,\mathrm{col}}^{(k)}(r)\) & Restricted column resolvent vector \(\mathcal J_1^*(rI_{pn}-\mathbf A^{(k)})^{-*}e_{i,\ell}\). \\

\(g_{i,\mathrm{row}}^{(k),\star}(r)\) & Complex minimum-norm row vector \(H_{i,\mathrm{row}}^{(k)}(r)/\|H_{i,\mathrm{row}}^{(k)}(r)\|_2^2\). \\

\(\Delta_{i,\ell,\mathrm{col}}^\star(r)\) & Optimal companion perturbation supported in column \(i\) of lag block \(\ell\), when feasible. \\

\(C_{i,\mathrm{row}}^{(k)}(r)\) & Real constraint matrix \(\mathcal B(H_{i,\mathrm{row}}^{(k)}(r))\). \\

\(C_{i,\ell,\mathrm{col}}^{(k)}(r)\) & Real constraint matrix \(\mathcal B(H_{i,\ell,\mathrm{col}}^{(k)}(r))\). \\

\(P^{(k)}(r)\) & VAR matrix polynomial \(r^pI_n-\sum_{\ell=1}^p r^{p-\ell}A_\ell^{(k)}\), also denoted \(\mathcal P_A(r)\) with a fixed window suppressed. \\

\(D_{i,\mathrm{row},\mathbb F}^{(k)}\) & Row distance optimized over the declared target set \(\Gamma\). Omitting the field subscript in the complex formulas means \(\mathbb F=\C\). \\

\(D_{i,\ell,\mathrm{col},\mathbb F}^{(k)}\) & Column distance for fixed lag \(\ell\), optimized over \(\Gamma\). \\

\(D_{i,\mathrm{col},\mathbb F}^{(k)}\) & Minimum over the single-lag column distances. Each admissible perturbation still modifies only one lag block. \\

\(D_{i,\mathrm{col},w,\mathbb F}^{(k)}\) & Weighted summary of single-lag column distances over positive lag weights. It is not the distance for a simultaneous multi-lag column perturbation. \\

\(\Lambda_{i,\ell,\mathrm{row}}^{(k)}(r)\) &
Fraction of squared norm of the optimal complex row perturbation
in lag block \(\ell\), equal to
\(\|P_\ell H\|_2^2/\|H\|_2^2\).
For \(|r|=1\) with
\(r\notin\operatorname{Spec}(\mathbf A^{(k)})\),
it equals \(1/p\). \\

\(\Lambda_{i,\ell,\mathrm{row},\R}^{(k)}(r)\) & Corresponding lag profile of the minimum-norm real perturbation, defined when the real constraint is feasible. \\

\(\mathcal I\), \(q_a^{(k)}\) & Declared comparison index set and distance or lag summary associated with index \(a\). \\

\(\mathcal I_{\mathrm{fin}}^{(k)}\), \(m_k\) & Indices with finite distance and their maximum distance. The maximum is set to zero when the set is empty. \\

\(\eta\), \(\phi_a^{(k)}\) & Positive normalization offset and fragility score \(1-q_a^{(k)}/(m_k+\eta)\) for finite distances, with zero assigned to infinite distances. \\

\(\gamma\), \(\Phi_a\) & Score threshold and fraction of windows in which \(\phi_a^{(k)}>\gamma\). \\

\midrule
\multicolumn{2}{@{}p{\textwidth}@{}}{\textbf{Source-sink influence weights and scores}}\\*

\(\mathsf B^{(k)}\) & Unsigned first-order influence matrix \(|A^{(k)}|\), with entrywise absolute value. It is distinct from the VAR update block \(B^{(k)}\). \\

\(R_i^{(k)}\), \(C_i^{(k)}\) & Row and column totals of \(\mathsf B^{(k)}\), measuring received and sent coefficient magnitude under the declared diagonal convention. \\

\(rr_i^{(k)}\), \(cr_i^{(k)}\) & Ascending ranks of the row and column totals, divided by \(n\). Ties receive their average rank. \\

\(\operatorname{sink}_i^{(k)}\), \(\operatorname{source}_i^{(k)}\) & First-order rank-plane indices, equal to \(\sqrt2\) minus the distance from \((rr_i^{(k)},cr_i^{(k)})\) to \((1,1/n)\) and \((1/n,1)\), respectively. \\

\(\operatorname{infl}_i^{(k)}\), \(\operatorname{conn}_i^{(k)}\) & Incoming sums weighted by neighboring source and sink indices, respectively. \\

\(\overline{\operatorname{sink}}_i^{(k)}\) & Sink index divided by its maximum across channels. Bars on \(\operatorname{infl}\) and \(\operatorname{conn}\) denote the same normalization, with zero assigned when the maximum is zero. \\

\(\operatorname{SSI}_i^{(k)}\) & Product of the maximum-normalized sink index, source influence, and sink connectivity. \\

\(w_\ell\) & Nonnegative lag weights with \(\sum_{\ell=1}^p w_\ell=1\), held fixed across the windows compared. \\

\(\delta_{\mathrm{self}}\), \(m_{ij}\) & Self-coupling convention and mask. \(m_{ij}=1\) for \(i\ne j\), and \(m_{ii}=\delta_{\mathrm{self}}\in\{0,1\}\). \\

\(s\), \(f_s\) & Influence branch \(s\in\{0,+,-\}\), with \(f_0(a)=|a|\), \(f_+(a)=[a]_+\), and \(f_-(a)=[-a]_+\). \\

\(W_{ij,\ell}^{s,(k)}\) & Lag-specific weight \(m_{ij}f_s((A_\ell^{(k)})_{ij})\). The sign branches concern fitted coefficients, not directly biological excitation or inhibition. \\

\(W_{ij}^{s,(k)}\), \(W^{s,(k)}\) & Aggregated entry \(\sum_\ell w_\ell W_{ij,\ell}^{s,(k)}\) and the resulting nonnegative influence matrix. \\

\(R_i^{s,(k)}\), \(C_i^{s,(k)}\) & Incoming and outgoing totals \(\sum_j W_{ij}^{s,(k)}\) and \(\sum_j W_{ji}^{s,(k)}\), using the declared self-coupling convention. \\

\(\In_i^{s,(k)}\), \(\Out_i^{s,(k)}\) & Incoming and outgoing totals over distinct channels only, with the sums restricted to \(j\ne i\). \\

\(rr_i^{s,(k)}\), \(cr_i^{s,(k)}\) & Normalized ascending ranks of the finite-memory row and column totals, using average ranks for ties. \\

\(\operatorname{sink}_i^{s,(k)}\), \(\operatorname{source}_i^{s,(k)}\) & Rank-plane sink and source indices computed from \(W^{s,(k)}\). \\

\(\operatorname{infl}_i^{s,(k)}\), \(\operatorname{conn}_i^{s,(k)}\) & Source-weighted and sink-weighted incoming sums computed from \(W^{s,(k)}\). \\

\(\operatorname{SSI}_i^{s,(k)}\) & Finite-memory product of the three maximum-normalized components. Normalization is within each window and sign branch. \\

\(T_i^{s,(k)}\) & Total between-channel influence \(\In_i^{s,(k)}+\Out_i^{s,(k)}\). \\

\(\operatorname{Sink}_i^{s,(k)}\), \(\operatorname{Source}_i^{s,(k)}\) & Ratio scores \(\In_i^{s,(k)}/T_i^{s,(k)}\) and \(\Out_i^{s,(k)}/T_i^{s,(k)}\), both set to zero when \(T_i^{s,(k)}=0\). \\

\(\operatorname{SS}_i^{s,(k)}\) & Ratio-based source-supported sink score \(\sum_{j\ne i}W_{ij}^{s,(k)}\operatorname{Source}_j^{s,(k)}/T_i^{s,(k)}\), with zero assigned at zero denominator. \\

\(\Xi_{i,\ell}^{s,(k)}\) & Fraction of weighted between-channel inflow assigned to lag \(\ell\), equal to \(w_\ell\sum_{j\ne i}W_{ij,\ell}^{s,(k)}/\In_i^{s,(k)}\). Undefined when inflow is zero. \\

\(A_{\mathrm{avg}}^{(k)}\) & Coefficient average \(\sum_\ell w_\ell A_\ell^{(k)}\), which is distinct from a thresholded operator and generally does not define an equivalent VAR(1) model. \\

\(\widetilde W_{ij}^{s,(k)}\) & Weight \(m_{ij}f_s((A_{\mathrm{avg}}^{(k)})_{ij})\), obtained by aggregating coefficients before magnitude extraction or sign splitting. \\

\midrule
\multicolumn{2}{@{}p{\textwidth}@{}}{\textbf{EZ contrasts and temporal summaries}}\\*

\(\mathcal E\), \(\mathcal E^c\) & Declared clinical or candidate channel set and its complement \(V\setminus\mathcal E\). Group contrasts require both sets to be nonempty. \\

\(q_i^{s,(k)}\), \(\langle q_i^s\rangle_K\) & Generic windowwise source-sink quantity and its mean over the \(K\) selected windows. \\

\(Q_i^s\) & Generic temporally averaged channel quantity. \\

\(M_{\mathcal E}(Q^s)\), \(M_{\mathcal E^c}(Q^s)\) & Mean of \(Q_i^s\) inside and outside \(\mathcal E\). \\

\(\Delta_{\mathcal E}(Q^s)\) & Difference \(M_{\mathcal E}(Q^s)-M_{\mathcal E^c}(Q^s)\). \\

\(\operatorname{SINK}_i^s\), \(\operatorname{SOURCE}_i^s\) & Temporal means of the lowercase rank-plane indices \(\operatorname{sink}_i^{s,(k)}\) and \(\operatorname{source}_i^{s,(k)}\). \\

\(\operatorname{INFL}_i^s\), \(\operatorname{CONN}_i^s\) & Temporal means of the unnormalized source influence and sink connectivity factors. \\

\(\operatorname{SSI}_i^s\) & Temporal mean of the windowwise normalized product \(\operatorname{SSI}_i^{s,(k)}\). \\

\(\Delta_{\mathcal E}^{\operatorname{sink},s}\), \(\Delta_{\mathcal E}^{\operatorname{source},s}\) & Group contrasts of temporally averaged rank-plane sink and source indices. \\

\(\Delta_{\mathcal E}^{\operatorname{infl},s}\), \(\Delta_{\mathcal E}^{\operatorname{conn},s}\), \(\Delta_{\mathcal E}^{\operatorname{SSI},s}\) & Group contrasts of source influence, sink connectivity, and the full source-sink index. \\

\(\mathbf\Delta_{\mathcal E}^{\operatorname{SS},s}\) & Vector collecting the sink, influence, connectivity, and SSI contrasts. \\

\(a_{\mathcal E}(Q^s)\), \(b_{\mathcal E}(Q^s)\) & Abbreviations for the group means on \(\mathcal E\) and \(\mathcal E^c\). \\

\(\mathcal R_{\mathcal E}(Q^s)\) & Normalized contrast of a nonnegative quantity, using the declared convention when both group means vanish. \\

\(W_{ij}^{s,\ell,(k)}\) & Alternative notation for \(W_{ij,\ell}^{s,(k)}\) when computing a separate source-sink construction at lag \(\ell\). \\

\(\operatorname{SSI}_i^{s,\ell,(k)}\), \(\operatorname{SSI}_i^{s,\ell}\) & Lag-specific SSI and its temporal mean. The component scores use the same additional lag index. \\

\(\Delta_{\mathcal E}^{\operatorname{SSI},s,\ell}\) & Lag-specific SSI contrast. Analogous superscripts define the separate sink, source, influence, and connectivity contrasts. \\

\midrule
\multicolumn{2}{@{}p{\textwidth}@{}}{\textbf{Set-valued source-sink rules and temporal modulation}}\\*

\(q_{\mathrm{src}}\), \(q_{\mathrm{sink}}\) & Fractions used to select the top source and sink sets. \\

\(\mathcal S_{\mathrm{top}}^{s,(k)}\), \(\mathcal K_{\mathrm{top}}^{s,(k)}\) & Top-source and top-sink channel sets under the declared ranking and tie-breaking rules. \\

\(\mathcal E_{\mathrm{SS}}^{s,(k)}\) & Candidate channel set selected by the windowwise source-sink rule. \\

\(\operatorname{FreqSS}_i^s\) & Fraction of windows in which channel \(i\) belongs to \(\mathcal E_{\mathrm{SS}}^{s,(k)}\). \\

\(\tau_{\mathrm{SS}}\), \(\mathcal E_{\mathrm{SS}}^s(\tau_{\mathrm{SS}})\) & Persistence threshold and corresponding persistent candidate set. \\

\(\mathcal E_{\mathrm{CA}}\), \(\mathcal E_{\mathrm{SS}}\) & Clinically annotated set and source-sink selected set. A superscript \(c\) denotes their complements in \(V\). \\

\(G\subseteq V\) & Generic channel group in temporal summaries. In geometry, \(G\) instead denotes a positive-definite metric matrix. \\

\(M_G^{\operatorname{SSI},s}(k)\), \(\widetilde M_G^{\operatorname{SSI},s}(k)\) & Windowwise group mean of SSI and its smoothed curve. \\

\(c_k\), \(\mathcal J(k)\) & Physical midpoint of \(W_k\) and window indices in the same continuous recording segment. \\

\(\mathcal B_h(k)\) & Smoothing block of window centers in \([c_k-h/2,c_k+h/2)\), with \(h\) a physical duration. \\

\(\mathcal K_{\mathrm{rest}}\), \(\mathcal K_{\mathrm{pre}}\) & Window indices in the declared interictal rest and preictal epochs. \\

\(\mathcal K_{\mathrm{ictal}}\), \(\mathcal K_{\mathrm{post}}\) & Window indices in the declared ictal and postictal epochs. \\

\(\overline M_G^{\operatorname{SSI},s}(\alpha)\) & Epoch-average group SSI for epoch \(\alpha\). \\

\(\operatorname{Drop}_G^{\operatorname{SSI},s}\) & Decrease in group SSI from rest to the ictal epoch. \\

\(\operatorname{Shift}_G^{\operatorname{source},s}\), \(\operatorname{Shift}_G^{\operatorname{sink},s}\) & Increase in source-likeness and decrease in sink-likeness from rest to the ictal epoch. \\

\(\operatorname{Inv}_G^s\) & Declared source-sink inversion statistic for group \(G\). \\

\(\Delta_{\mathrm{trans}}^{\operatorname{SSI},s}\), \(\Delta_{\mathrm{trans}}^{\operatorname{source},s}\) & Differences between the clinically annotated set and its complement in SSI drop and source shift. \\

\midrule
\multicolumn{2}{@{}p{\textwidth}@{}}{\textbf{Spectral state localization and receptivity}}\\*

\(\Sigma\), \(\Sigma^{(k)}\) & Nonempty isolated spectral cluster. Conjugation-invariant clusters represent complete real modes of a real fitted operator. \\

\(\Gamma_\Sigma\) & Admissible positively oriented contour or union of contours isolating \(\Sigma\) in the resolvent set. \\

\(P_\Sigma(B)\), \(P_\Sigma^{(k)}\) & Riesz projector \((2\pi\mathrm i)^{-1}\int_{\Gamma_\Sigma}(zI-B)^{-1}\,dz\), and its value for the fitted companion operator. \\

\(\lambda_1\), \(v\), \(w\) & Selected simple eigenvalue and corresponding right and left eigenvectors, where used. Their delay blocks are denoted \(v^{[\ell]}\) and \(w^{[\ell]}\). \\

\(E_{i,\ell}\) & Orthogonal coordinate projector \(e_{i,\ell}e_{i,\ell}^*\). \\

\(s_{i,\ell}^{(k)}(\Sigma)\) & Normalized state mass \(\|E_{i,\ell}P_\Sigma^{(k)}\|_F^2/\|P_\Sigma^{(k)}\|_F^2\). \\

\(r_{i,\ell}^{(k)}(\Sigma)\) & Normalized receptivity mass \(\|P_\Sigma^{(k)}E_{i,\ell}\|_F^2/\|P_\Sigma^{(k)}\|_F^2\). \\

\(\operatorname{StateEVC}_i^{(k)}(\Sigma)\) & Channel state score \(\sqrt{\sum_{\ell=1}^p s_{i,\ell}^{(k)}(\Sigma)}\). \\

\(\operatorname{RecEVC}_i^{(k)}(\Sigma)\) & Channel receptivity score \(\sqrt{\sum_{\ell=1}^p r_{i,\ell}^{(k)}(\Sigma)}\). \\

\(\Lambda_{i,\ell}^{\mathrm{state},(k)}\), \(\Lambda_{i,\ell}^{\mathrm{rec},(k)}\) & Conditional lag profiles obtained by dividing coordinate masses by the corresponding channel's total mass. Defined only when that total is positive. \\

\(\Upsilon_{i,\ell}^{\mathrm{right}}\) & Right-mode weighted lag profile, equal to \(a_\ell|v_i^{[\ell]}|/\sum_{m=1}^p a_m|v_i^{[m]}|\) for weights \(a_\ell\ge0\). For the choice \(a_\ell=|\lambda|^{-(\ell-1)}\), it coincides with the conditional state profile \(\Lambda_{i,\ell}^{\mathrm{state}}\). \\

\(\mathcal K_\Sigma\) & Windows for which the declared spectral-cluster construction is valid. \\

\(\overline{\operatorname{StateEVC}}_i\), \(\overline{\operatorname{RecEVC}}_i\) & Means of the channel spectral scores over the selected valid windows. \\

\(\bar s_{i,\ell}\), \(\bar r_{i,\ell}\) & Window-averaged coordinate state and receptivity masses. \\

\(\mathcal K_{\Sigma,i}^{\mathrm{rec}}\) & Selected windows with positive total receptivity mass on channel \(i\). \\

\(\overline\Lambda_{i,\ell}^{\mathrm{rec}}\) & Mean conditional receptivity profile over \(\mathcal K_{\Sigma,i}^{\mathrm{rec}}\). \\

\(\Theta_{\mathcal E}^{B}\) & Group contrast of averaged channel scores, with \(B\) denoting \(\operatorname{StateEVC}\) or \(\operatorname{RecEVC}\) in this notation. \\

\(\Xi_{\mathcal E,\ell}^{\mathrm{state}}\), \(\Xi_{\mathcal E,\ell}^{\mathrm{rec}}\) & Group contrasts of averaged state and receptivity masses at lag \(\ell\). \\

\(\Psi_{\mathcal E,\ell}^{\mathrm{rec}}\) & Group contrast of averaged conditional receptivity profiles at lag \(\ell\). \\

\midrule
\multicolumn{2}{@{}p{\textwidth}@{}}{\textbf{Target projections and counterfactual effects}}\\*

\(V_e\), \(Q\) & Target channel set and nonempty selected subset of delay coordinates \(\{1,\ldots,p\}\). \\

\(P_{e,Q}\), \(Q_{e,Q}\) & Extraction onto \(V_e\times Q\) and full-space orthogonal projector \(Q_{e,Q}=P_{e,Q}^*P_{e,Q}\). \\

\(\mathcal E_{e,Q}(Y)\) & Target coordinate energy \(\|P_{e,Q}Y\|_2^2\) under the declared channel scaling. \\

\(\mathcal S\), \(z\) & Channel set whose declared coefficients are modified, and response statistic \(z\colon\R^{pn}\to\R\). \\

\(\widetilde A_{\ell,\mathcal S\to V_e}^{(k)}\) & Lag matrix with the declared coefficients from \(\mathcal S\) to \(V_e\) removed. \\

\(\widetilde{\mathbf A}_{\mathcal S\to V_e}^{(k)}\) & Companion operator built from the modified lag matrices, retaining the deterministic memory shifts. \\

\(X_{t+\tau}^{\mathrm{with}}\), \(X_{t+\tau}^{\mathrm{without}}\) & Homogeneous trajectories of the fitted and modified systems, starting from the same initial delay state. \\

\(\Delta_{\tau,z}^{\mathrm{sup},(k)}\) & Fitted-minus-modified response statistic at horizon \(\tau\). A negative value means that the modification increases the statistic. \\

\(\Delta_{\tau,e,Q}^{\mathrm{sup},(k)}\) & The same comparison with response statistic \(\mathcal E_{e,Q}\). \\

\(H_{\tau,e,Q}^{(k)}\) & Hermitian matrix representing the target-energy difference as \(X_t^*H_{\tau,e,Q}^{(k)}X_t\). \\

\(F_\tau\), \(\widetilde F_\tau\) & Full delay-state powers in the quadratic counterfactual formula. Here \(F_\tau\) differs from the channel response \(F_h\) used in the lag-algebra section. \\

\(\mathcal T_k\), \(\overline\Delta_{\tau,z}^{\mathrm{sup},(k)}\) & Eligible initial sample indices and the mean counterfactual effect over those indices. \\

\(\ell_0\) & Selected lag in a lag-restricted modification. The argument \(\ell_0\) on the modified operators and effects records this restriction. \\

\(\mu(M)\) & Spectral-radius gap \(1-\rho(M)\). It is not a distance to instability in a specified perturbation norm. \\

\(\mathbf A_{\mathcal S\to V_e}^{(k)}(\alpha)\) & Affine restoration path from the modified operator at \(\alpha=0\) to the fitted operator at \(\alpha=1\). \\

\(f_{\mathcal S\to V_e}^{(k)}(\alpha)\) & Spectral radius along the restoration path. \\

\(\mathscr S_{\mathrm{stab}}^{(k)}\), \(\alpha_{\mathrm{stab}}^{*,(k)}\) & Stable restoration amplitudes and their infimum when the set is nonempty. The infimum does not imply stability for every larger amplitude. \\

\(\widetilde\Phi_{\mathcal S\to V_e}\), \(\widetilde\Phi_{\mathcal S\to V_e}^{\mathrm{win}}\) & Exact sample-level counterfactual transition and its equal window-compressed representation. \\

\(\widetilde\Psi_{\mathcal S\to V_e}(k,m)\) & Coarse counterfactual comparison with one modified operator per window. \\

\(\Delta_{\mathrm{exact},t_0,h,z}^{\mathrm{sup}}\) & Fitted-minus-modified comparison under the exact sample-level transitions. \\

\(\Delta_{\mathrm{coarse},k,m,z}^{\mathrm{sup}}\) & Corresponding comparison under the coarse window-indexed products. \\

\midrule
\multicolumn{2}{@{}p{\textwidth}@{}}{\textbf{Ordered lag algebra and temporal composition}}\\*

\(\mathbb W_p\), \(\varnothing\) & Free monoid of words on \(\{1,\ldots,p\}\) and its empty word. \\

\(w\), \(|w|\), \(\wt(w)\) & Lag word \(w=(\ell_1,\ldots,\ell_q)\), its length \(q\), and temporal weight \(\ell_1+\cdots+\ell_q\). \\

\(z_\ell\), \(z_w\), \(A_w\) & Formal generator, monomial \(z_{\ell_1}\cdots z_{\ell_q}\), and evaluated product \(A_{\ell_1}\cdots A_{\ell_q}\). The rightmost factor acts first and \(A_\varnothing=I_n\). \\

\(\mathbb F_p\) & Free unital associative algebra \(\R\langle z_1,\ldots,z_p\rangle\). \\

\(\rho_A\) & Evaluation homomorphism with \(\rho_A(z_\ell)=A_\ell\). \\

\(\mathfrak A_A\), \(\mathfrak J_A\) & Realized lag algebra \(\operatorname{im}\rho_A=\Alg\langle A_1,\ldots,A_p\rangle\) and relation ideal \(\ker\rho_A\). \\

\(\mathbb F_{p,\le H}^{\mathrm{wt}}\) & Span of formal lag words with temporal weight at most \(H\). \\

\(\mathfrak A_{A,\le H}^{\mathrm{wt}}\) & Image of the truncated word space under \(\rho_A\). \\

\(\mathfrak J_{A,\le H}^{\mathrm{wt}}\) & Kernel of evaluation restricted to the truncated word space. \\

\(d_A(H)\) & Dimension of the realized truncated lag space \(\mathfrak A_{A,\le H}^{\mathrm{wt}}\). \\

\(\nu_p(h)\), \(N_{p,H}\) & Number of lag words of exact weight \(h\), and number of words of weight at most \(H\). \\

\(F_h\) & Current-channel response \(\Pi_1\mathbf A^h\mathcal J_1\) to a current-block initial perturbation. \(F_0=I_n\), and negative-index terms in the recurrence are zero. \\

\(K_{h,r}\) & Channel response \(\Pi_1\mathbf A^h\mathcal J_r\) to an initial perturbation of delay block \(r\). \\

\([B,C]\), \(\mathfrak C_A\) & Commutator \(BC-CB\) and the two-sided commutator ideal of \(\mathfrak A_A\). \\

\(\mathfrak A_A/\mathfrak C_A\) & Abelianization of the realized lag algebra, which can be the zero quotient. \\

\(w^\uparrow\), \(F_h^\uparrow\) & Sorted lag word and response formed by replacing each word by its sorted product while retaining its multiplicity. \\

\(\chi_A\), \(\chi_{\ell m}^{\mathrm{rel}}\) & Maximum lag-commutator norm and relative commutator magnitude \(\|[A_\ell,A_m]\|_2/(2\|A_\ell\|_2\|A_m\|_2)\), set to zero when its denominator is zero. \\

\(M_+\) & Declared coefficient-norm bound, at least one, used in ordered-product and perturbation estimates. \\

\(\R[\mathbf A]\), \(m_{\mathbf A}\) & Polynomial algebra generated by the companion operator and its minimal polynomial. \\

\(\mathcal P_A(\lambda)\) & VAR matrix polynomial \(\lambda^pI_n-\sum_{\ell=1}^p\lambda^{p-\ell}A_\ell\). \\

\midrule
\multicolumn{2}{@{}p{\textwidth}@{}}{\textbf{Generated channel spaces, reachability, and lag relations}}\\*

\(S\), \(E_S\) & Channel subset and its coordinate subspace \(E_S=\operatorname{span}\{e_i\mid i\in S\}\subseteq\R^n\). \\

\(P_S\), \(P_{S^c}\) & Orthogonal channel-space projectors onto \(E_S\) and its complement. \\

\(\mathfrak A_A E_S\) & Smallest subspace containing \(E_S\) that is invariant under the realized lag algebra. \\

\(\mathcal R_{S,H}\) & Span of vectors \(A_wv\) with \(v\in E_S\) and \(\wt(w)\le H\). This word-generated space is distinct from the reachable space of a specified input system. \\

\(\Ann_{\mathfrak A_A}(M)\) & Lag-algebra operators annihilating every vector in the declared channel subspace \(M\). \\

\(\delta_{S,H}(A)\) & Truncated quotient defect, with square \(\sum_{\wt(w)\le H}\|P_{S^c}A_wP_S\|_F^2\). It measures wordwise leakage rather than the net summed response. \\

\(B_S\), \(B_{\mathrm{in}}\) & Channel input map and delay-state input map. Current-block forcing uses \(B_{\mathrm{in}}=\mathcal J_1B_S\). \\

\(C_T\) & Declared target or output map on the channel or delay-state space used in the corresponding construction. \\

\(\mathscr R_{T,H}\) & Endpoint reachability matrix \([C_T\mathbf A^{H-1}B_{\mathrm{in}}\ \cdots\ C_TB_{\mathrm{in}}]\). \\

\(W_{T,H}\) & Target reachability Gramian \(\mathscr R_{T,H}\mathscr R_{T,H}^*\). \\

\(\rho_k\), \(\mathfrak J_k\) & Evaluation homomorphism for window \(k\) and its relation ideal. \\

\(\rho_{\mathcal K}\), \(\mathfrak J_{\mathcal K}\) & Simultaneous evaluation over windows \(\mathcal K\) and common relation ideal \(\bigcap_{k\in\mathcal K}\mathfrak J_k\). \\

\(J_\phi^H\), \(J_\psi^H\) & Truncated relation spaces for the declared windows or phases \(\phi\) and \(\psi\), using the same lag alphabet and cutoff. \\

\(\operatorname{RelLoss}_{\phi\to\psi}(H)\) & Dimension of \(J_\phi^H\) minus the dimension of \(J_\phi^H\cap J_\psi^H\). \\

\(\operatorname{RelGain}_{\phi\to\psi}(H)\) & Dimension of \(J_\psi^H\) minus the dimension of the same intersection. \\

\(\mathsf V_H(A)\) & Matrix whose columns are \(\operatorname{vec}(A_w)\) for the ordered list of words with \(\wt(w)\le H\). Its rank is \(d_A(H)\). \\

\midrule
\multicolumn{2}{@{}p{\textwidth}@{}}{\textbf{Exterior and Clifford spaces}}\\*

\(E\), \(G\), \(g\) & Channel-delay space \(E=\R^{pn}\), declared positive-definite metric matrix \(G\), and inner product \(g(u,v)=u^\top Gv\). \\

\(T(E)\) & Tensor algebra \(\bigoplus_{q\ge0}E^{\otimes q}\). \\

\(\bigwedge^q E\), \(\wedge\) & Grade-\(q\) exterior space and exterior product. \\

\(\Cl(E,G)\) & Clifford algebra defined by the metric \(G\). Its geometric product satisfies \(uv=g(u,v)+u\wedge v\) for vectors. \\

\(\langle U,V\rangle_G\) & Inner product induced on exterior powers by the Gram determinant. The associated norm depends on the declared metric. \\

\(\bigwedge^q L\), \(\Lambda^q L\) & Equivalent notation for the grade-\(q\) exterior action of a linear map \(L\). \\

\(G_{\mathrm{in}}\), \(G_{\mathrm{out}}\) & Input and output metric matrices. Metric-adjusted singular values are those of \(G_{\mathrm{out}}^{1/2}LG_{\mathrm{in}}^{-1/2}\). \\

\(\mathfrak f_i\), \(\mathfrak f_S\) & Memory-fiber blade \(e_{i,1}\wedge\cdots\wedge e_{i,p}\) and the ordered blade for a channel set \(S\). \\

\(\Gamma_q(h,U)\) & Gain \(\|(\bigwedge^q\mathbf A^h)U\|/\|U\|\) of a nonzero grade-\(q\) input under the specified exterior norm. \\

\(L=US\) & Polar decomposition of a real square map, with \(S=(L^\top L)^{1/2}\) and a declared orthogonal factor \(U\) where used. \\

\(\widetilde{\mathfrak b}\), \(\langle M\rangle_q\) & Clifford reversal of a blade and projection of a multivector onto grade \(q\). Reversal is distinct from counterfactual tildes elsewhere. \\

\midrule
\multicolumn{2}{@{}p{\textwidth}@{}}{\textbf{Directed interaction bivectors and lag-energy scores}}\\*

\(\mathcal D\) & Doubled interaction space \(E_{\mathrm{tar}}\oplus E_{\mathrm{src}}\), with separate target and source copies. \\

\(E_{\mathrm{tar}}\), \(E_{\mathrm{src}}\) & Target space \(\R^n\) and source-delay space \(\R^{pn}\) in the directed bivector construction. \\

\(\tau_i\), \(\sigma_{j,\ell}\) & Target and source-delay basis vectors in \(\mathcal D\). \\

\(\mathcal B(B)\) & Faithful interaction bivector \(\sum_{\ell,i,j}(A_\ell)_{ij}\tau_i\wedge\sigma_{j,\ell}\). This is distinct from the real fragility constraint matrix \(\mathcal B(h)\). \\

\(\lrcorner\) & Left contraction, with \(u\lrcorner(v\wedge w)=\langle u,v\rangle w-\langle u,w\rangle v\). \\

\(\beta_\ell\), \(\mathcal B_\beta(B)\) & Nonnegative lag amplitude weights and the interaction bivector with coefficients \(\beta_\ell(A_\ell)_{ij}\). To implement energy weights \(w_\ell\), take \(\beta_\ell=\sqrt{w_\ell}\). \\

\(\mathcal I_i^\beta\) & Target contraction \(\tau_i\lrcorner\mathcal B_\beta(B)\), collecting weighted incoming coefficients. \\

\(\mathcal O_{j,\ell}^\beta\) & Source contraction \(-\sigma_{j,\ell}\lrcorner\mathcal B_\beta(B)\), collecting weighted outgoing coefficients at lag \(\ell\). \\

\(\operatorname{CIn}_i^\beta\) & Lag-energy inflow magnitude \(\|\mathcal I_i^\beta\|\). \\

\(\operatorname{COut}_i^\beta\) & Lag-energy outflow magnitude \((\sum_\ell\|\mathcal O_{i,\ell}^\beta\|^2)^{1/2}\). \\

\(\operatorname{CSSI}_i^\beta\) & Balance \((\operatorname{CIn}_i^\beta-\operatorname{COut}_i^\beta)/(\operatorname{CIn}_i^\beta+\operatorname{COut}_i^\beta+\eta)\), with \(\eta\ge0\) and the declared zero-denominator convention. \\

\(\mathfrak f_i^{\mathrm{src}}\) & Source memory-fiber blade \(\sigma_{i,1}\wedge\cdots\wedge\sigma_{i,p}\). \\

\midrule
\multicolumn{2}{@{}p{\textwidth}@{}}{\textbf{Frequency response}}\\*

\(\omega\) & Angular frequency in radians per sample. The corresponding physical frequency is \(\omega/(2\pi\Delta t)\). \\

\(L_A(\omega)\) & Frequency-domain interaction symbol \(\sum_{\ell=1}^p e^{-\mathrm i\omega\ell}A_\ell\). \\

\(\varsigma_j\) & Basis of the common source-channel copy used in the frequency-domain bivector. \\

\(\mathcal B_A(\omega)\) & Frequency-dependent bivector \(\sum_{i,j}(L_A(\omega))_{ij}\tau_i\wedge\varsigma_j\). \\

\(H_A(\omega)\) & Transfer matrix \((I_n-L_A(\omega))^{-1}\), when the inverse exists. \\

\(\Sigma_\varepsilon\) & Covariance of temporally white residual input in the stationary spectral-density construction. \\

\(S_x(\omega)\) & Model spectral density \(H_A(\omega)\Sigma_\varepsilon H_A(\omega)^*\), under the stated stability, input, and Fourier-normalization conventions. \\

\midrule
\multicolumn{2}{@{}p{\textwidth}@{}}{\textbf{Exterior responses, propagation minors, and target dimension}}\\*

\(\Theta_q(w)\) & Wordwise exterior action \(\bigwedge^q A_w\). \\

\(R\), \(R[I,J]\) & Generic response map and its submatrix on ordered row and column sets \(I,J\). This \(R\) is distinct from the resolvent notation used in fragility. \\

\(\det R[I,J]\) & Propagation minor, equal to the corresponding matrix entry of \(\bigwedge^q R\) for \(|I|=|J|=q\). \\

\(\mathcal F\), \(\pi_{\mathcal F}\) & Family of vertex-disjoint paths in the time-expanded companion graph and its endpoint permutation in the signed expansion of a propagation minor. \\

\(\wt(\gamma)\) & Product of edge weights along a path \(\gamma\). For a lag word, \(\wt(w)\) instead denotes the sum of its lag indices. \\

\(\mathcal E_{e,Q}^{(q)}(Y)\) & Exterior target quantity \(\|(\bigwedge^q P_{e,Q})Y\|_2^2\). For a decomposable \(q\)-vector, it is the squared projected \(q\)-dimensional volume. \\

\(\mathcal A(y_1,\ldots,y_q)\) & Normalized volume \(\|y_1\wedge\cdots\wedge y_q\|/\prod_a\|y_a\|\), defined when every response vector is nonzero. \\

\(T_R\) & Total squared response magnitude \(\|R\|_F^2\). \\

\(r_{\mathrm{eff}}(R)\) & Effective response dimension \(\|R\|_F^4/\tr((R^*R)^2)\), defined for \(R\ne0\). \\

\(\eta_2(R)\) & Normalized area statistic \(2\|\bigwedge^2R\|_F^2/\|R\|_F^4=1-1/r_{\mathrm{eff}}(R)\), for \(R\ne0\). \\

\(D\), \(M(\alpha)\) & Companion difference \(D=\mathbf A-\widetilde{\mathbf A}\) and interpolation \(M(\alpha)=\widetilde{\mathbf A}+\alpha D\) in counterfactual sensitivity formulas. \\

\(R_h(\alpha)\) & Response map \(C_T M(\alpha)^h B_{\mathrm{in}}\) for the declared initial perturbation and target maps. \\

\(U\), \(Z(\alpha)\) & Input frame with \(q\) columns and its response frame \(Z(\alpha)=R_h(\alpha)U\). Elsewhere, \(U\) may denote a blade or polar factor. \\

\(\gamma_q(t_0,h)\) & Finite-time exterior growth \((h\Delta t)^{-1}\log\|\bigwedge^q\Phi_{\mathbf A}(t_0,h)\|\). It is \(-\infty\) if the exterior map vanishes. \\

\midrule
\multicolumn{2}{@{}p{\textwidth}@{}}{\textbf{Spectral blades and subspace geometry}}\\*

\(P\), \(r\) & Selected Riesz projector and positive rank \(r=\rank P\) in the spectral-geometry construction. \\

\(\mathcal U_R\), \(\mathcal U_L\) & Right and left spectral subspaces \(\ran P\) and \(\ran P^*\). \\

\(\mathfrak b_R\), \(\mathfrak b_L\) & Oriented blades representing the right and left spectral subspaces, normalized where specified. \\

\(m_\lambda\) & Algebraic multiplicity of a selected eigenvalue in the spectral cluster. \\

\(Z_R\), \(Z_L\) & Matrices whose columns are orthonormal bases of \(\mathcal U_R\) and \(\mathcal U_L\). \\

\(Q_R\), \(Q_L\) & Orthogonal subspace projectors \(Z_RZ_R^*\) and \(Z_LZ_L^*\). They differ in general from the oblique Riesz projector \(P\). \\

\(p_I^R\), \(p_I^L\) & Pl\"ucker coordinates \(\det Z_R[I,:]\) and \(\det Z_L[I,:]\) for ordered \(r\)-element coordinate sets \(I\). \\

\(q_a^R\), \(q_a^L\) & Normalized coordinate marginals \((Q_R)_{aa}/r\) and \((Q_L)_{aa}/r\). \\

\(\theta_1,\ldots,\theta_r\) & Principal angles between \(\mathcal U_R\) and \(\mathcal U_L\), determined by the singular values of \(Z_L^*Z_R\). \\

\(\theta_{\max}\) & Largest principal angle between the selected left and right spectral subspaces. \\

\(\operatorname{Obl}(P)\) & Projector obliqueness \(\|P\|_F^2/r-1\). \\

\(D_R\), \(D_L\) & Positive semidefinite excess-mass matrices \(PP^*-Q_R\) and \(P^*P-Q_L\). \\

\(s_a\), \(r_a\) & Normalized state and receptivity masses with a single index \(a\) for channel-delay coordinates. \\

\midrule
\multicolumn{2}{@{}p{\textwidth}@{}}{\textbf{Graph structure and recurrent delay modules}}\\*

\(H=(\mathcal U,\mathcal F)\) & Generic finite directed graph with vertex set \(\mathcal U\) and edge set \(\mathcal F\). This use of \(H\) is distinct from a maximum horizon. \\

\(\mathcal A_H\) & Binary adjacency matrix with target-row and source-column indexing. \\

\(S_M\), \(\mathcal F_M\) & Support graph of a matrix \(M\) and its directed edge set. \\

\(g_h^M(b\to a)\) & Magnitude \(|e_a^*M^h e_b|\) of a point-to-point response after \(h\) steps. \\

\(\mathcal G_\ell^{(k)}\), \(\bar{\mathcal G}_\ell^{(k)}\) & Raw and thresholded lag-\(\ell\) channel support graphs. \\

\(E_\ell^{(k)}\), \(a_\ell^{(k)}(j,i)\) & Lag-\(\ell\) channel edge set and edge weight \((A_\ell^{(k)})_{ij}\). \\

\(\mathcal G^{(k)}\), \(\bar{\mathcal G}^{(k)}\) & Raw and thresholded companion support graphs \(S_{\mathbf A^{(k)}}\) and \(S_{\bar{\mathbf A}^{(k)}}\). \\

\(\mathcal E_{\mathrm{lag}}^{(k)}\) & Companion edges from \((j,\ell)\) to \((i,1)\) supplied by fitted lag coefficients. \\

\(\mathcal E_{\mathrm{shift}}\) & Deterministic shift edges from \((i,\ell)\) to \((i,\ell+1)\), for \(\ell<p\). \\

\(\mathcal G_{\mathrm{lag}}^{(k)}\) & Subgraph of the companion graph containing fitted lag edges only. \\

\(\SCC\), \(C_1,\ldots,C_m\) & Strongly connected components. A component is a recurrent module only if it contains a directed cycle, including a self-loop when it is a singleton. \\

\(\Cond(\mathcal G)\) & Condensation directed acyclic graph obtained by contracting the strongly connected components of \(\mathcal G\). \\

\(\pi\), \(P\) & Declared ordering of components and its associated coordinate permutation matrix in the block-triangular representation. \\

\(M_{\alpha\beta}\) & Matrix block from component \(\beta\) to component \(\alpha\) after the declared component ordering. \\

\(\Pi_\alpha\), \(d_\alpha\) & Extraction onto component \(C_{\pi(\alpha)}\) and its dimension \(d_\alpha=|C_{\pi(\alpha)}|\). \\

\midrule
\multicolumn{2}{@{}p{\textwidth}@{}}{\textbf{Module gains and target-directed disturbance}}\\*

\(K_{\alpha\leftarrow\beta}^{(k)}(h)\), \(\bar K_{\alpha\leftarrow\beta}^{(k)}(h)\) & Raw and thresholded module kernels. The raw kernel is \(\Pi_\alpha(\mathbf A^{(k)})^h\Pi_\beta^\top\), with the same module partition used for both systems. \\

\(\Gamma_{\alpha\leftarrow\beta}^{(k)}(h)\), \(\bar\Gamma_{\alpha\leftarrow\beta}^{(k)}(h)\) & Operator norms of the raw and thresholded module kernels. \\

\(\mathcal D_{\alpha\leftarrow\beta}^{(k)}(H)\) & Sum \(\sum_{h=1}^H\Gamma_{\alpha\leftarrow\beta}^{(k)}(h)\), an envelope of pointwise gains rather than generally an induced input-output gain. \\

\(\mathscr K_{\alpha\leftarrow\beta,H}^{(k)}\) & Stacked operator mapping one initial module perturbation to the responses at horizons \(1,\ldots,H\). \\

\(\Gamma_{\alpha\leftarrow\beta,\mathrm{stack}}^{(k)}(H)\) & Induced norm of the stacked initial-state response operator. \\

\(\mathscr T_{\alpha\leftarrow\beta,H}^{(k)}\) & Block-Toeplitz operator mapping a sequence of module inputs to the corresponding output sequence. \\

\(J_{\mathrm{cur}}\) & Current-block injection, equal to \(\mathcal J_1\). \\

\(B_{\beta,\mathrm{cur}}\) & Input map \(\Pi_\beta^\top\Pi_\beta J_{\mathrm{cur}}\), supported on current coordinates belonging to module \(\beta\). \\

\(E_{\mathrm{thr}}^{(k)}\), \(M_k\) & Thresholding discrepancy \(\mathbf A^{(k)}-\bar{\mathbf A}^{(k)}\) and a common positive bound on the two operator norms. Here \(M_k\) differs from the regression sample count. \\

\(\Pi_e\) & Extraction of the current-block coordinates belonging to target channel set \(V_e\). \\

\(\Gamma_{e\leftarrow\alpha}^{(k)}(h)\) & Target gain \(\|\Pi_e(\mathbf A^{(k)})^h\Pi_\alpha^\top\|_{\mathrm{op}}\). \\

\(\mathcal D_{e\leftarrow\alpha}^{(k)}(H)\) & Sum of target-directed pointwise gains over horizons \(1,\ldots,H\). \\

\(L_{\alpha,\mathrm{out}}^{(k)}(H)\), \(L_{\alpha,\mathrm{in}}^{(k)}(H)\) & Summed gains sent to, or received from, the other modules over the declared horizons. \\

\(\Sigma_\alpha^{(k)}(H)\) & Module balance \(L_{\alpha,\mathrm{out}}^{(k)}(H)-L_{\alpha,\mathrm{in}}^{(k)}(H)\). It compares response magnitudes, not coefficient signs. \\

\end{longtable}
\endgroup

\clearpage

\section{Introduction}
\label{sec:intro}

A central problem in the surgical treatment of drug-resistant focal 
epilepsy is to identify the regions of the brain whose resection or 
disconnection would prevent the recurrence of seizures while preserving 
neurological function. The difficulty lies in part in distinguishing the 
regions involved in the generation and maintenance of epileptic activity 
from those recruited during its propagation. These regions need not 
coincide, and the magnitude of the activity recorded in a given region 
does not, in itself, determine its contribution to the dynamics of a 
seizure.

Intracranial electroencephalography (iEEG) provides a means of studying 
these questions through the simultaneous recording of electrical activity 
in several regions of the brain. Scalp electroencephalography (EEG), 
although of coarser spatial resolution, offers a complementary and 
noninvasive perspective on the same phenomena. Of particular interest 
are the interactions among the recorded regions, the mechanisms through 
which activity is sustained locally or transmitted to distant regions, 
and the changes in these interactions that accompany the transition 
from interictal to ictal activity. Dynamical models of EEG recordings 
provide a mathematical setting in which some of these questions can be 
formulated quantitatively
\cite{quantitativeEpilepsySurgery,geier2015,hassan2016,sanei,sporns}.

Multivariate autoregressive models have played an important role in 
the development of this approach, owing to their ability to describe 
directed predictive dependencies among simultaneously recorded signals
\cite{baccala,blinowska,granger,kaminski,sanei}. Several quantities of 
potential clinical interest have been derived from the operators 
associated with these models. Neural fragility 
\cite{networkFragilitySimulated,neuralFragilityMarker} is concerned with 
the susceptibility of the fitted dynamics to perturbations of the 
interactions associated with individual channels. Source-sink analysis 
\cite{sourceSinkConnectivity} examines the organization of the network 
in terms of the relative importance of incoming and outgoing 
interactions, while eigenvector-based biomarkers 
\cite{eigenvectorBiomarker} relate the localization of dynamical modes 
to the underlying network structure. Related perspectives arise from 
interictal virtual stimulation \cite{virtualStimulation}, the study of 
network excitability and resonance
\cite{networkExcitabilityStimulation,patientSpecificStimulation,neuralResonance},
and, more recently, the extraction of network-derived features from 
routine scalp EEG \cite{myersNormalEEG2025}.

Although these approaches draw on closely related mathematical models, 
the quantities they introduce describe rather different properties 
of the dynamics. A channel whose activity is largely determined by 
that of the surrounding network need not be particularly fragile. 
Similarly, a channel on which a dynamical mode is strongly expressed 
need not be one through which this mode can be most readily excited. 
These distinctions are of particular interest in the context of epilepsy, 
where the regions exhibiting prominent ictal activity need not be 
those whose interactions are essential to the initiation or maintenance 
of a seizure. One of the aims of this article is to clarify the 
mathematical relationships among these quantities and to examine what 
can be learned from their joint study.

Let $x_t\in\R^n$ denote the vector of EEG amplitudes recorded at time 
$t$ from a collection of $n$ channels, and let $\Delta t$ denote the 
sampling interval. A formulation underlying several of the approaches 
mentioned above consists in partitioning the recording into temporal 
windows $W_k$ and associating to each window a matrix
$A^{(k)}\in\R^{n\times n}$ through the recurrence
\[
  x_{t+1}=A^{(k)}x_t+\varepsilon_{t+1},
\]
where $\varepsilon_{t+1}$ denotes the one-step prediction residual. 
The entry $(A^{(k)})_{ij}$ describes the contribution of channel $j$ 
to the fitted prediction of channel $i$. The powers of $A^{(k)}$ 
describe the homogeneous evolution of the system within the window, 
while its spectrum and its behaviour under structured perturbations 
give rise to the notions of stability and fragility employed in
\cite{quantitativeEpilepsySurgery,sourceSinkConnectivity,liHuynh2022,
neuralFragilityMarker,eigenvectorBiomarker}.

An important feature of this formulation is that the entire dependence 
of the fitted prediction on the past is mediated by the most recent 
observation $x_t$. The influence of an earlier state on a later one, 
in the absence of subsequent residual inputs, is therefore described 
by successive applications of the same operator. While this accounts 
for propagation over several time steps, it does not distinguish 
predictive dependencies associated with different temporal delays.

It is worth distinguishing two notions of time that arise in the 
study of EEG networks. The first concerns the evolution of the 
interactions over the course of a recording, as described by the 
sequence of matrices $A^{(k)}$ associated with successive windows. 
The second concerns the temporal delays at which these interactions 
take place within a given window. The former allows one to examine, 
for instance, whether a region that behaves predominantly as a sink 
during the interictal period acquires a more pronounced source-like 
character during a seizure. The latter concerns the possibility that 
a region exhibits different patterns of incoming and outgoing 
interactions at different delays, even when the dynamics are described 
by a single fitted window. These two forms of temporal dependence 
are distinct, and it is the second that motivates the introduction 
of the finite-memory models studied in this article.

More precisely, we associate to each window $W_k$ a collection of 
$p$ lag operators
\[
  A_1^{(k)},\ldots,A_p^{(k)}\in\R^{n\times n},
\]
and consider the vector autoregressive recurrence of order $p\geq1$,
with intercept fixed to zero,
\begin{equation}
\label{eq:intro_varp}
  x_{t+1}
  =
  \sum_{\ell=1}^{p}A_\ell^{(k)}x_{t+1-\ell}
  +\varepsilon_{t+1}.
\end{equation}
The coefficient $(A_\ell^{(k)})_{ij}$ describes the contribution of 
channel $j$ at time $t+1-\ell$ to the fitted prediction of channel $i$ 
at time $t+1$, conditional on the other predictors included in the 
model. The lag operators thus distinguish predictive dependencies 
associated with the physical delays
\[
  \Delta t,2\Delta t,\ldots,p\Delta t.
\]
The recurrence \eqref{eq:intro_varp} recovers the preceding first-order 
formulation when $p=1$ and belongs to the classical theory of 
multivariate autoregressive processes
\cite{lutkepohl,whittle1953}.

The introduction of several lag operators has implications that go 
beyond an increase in the number of parameters available for fitting 
the recorded signals. Two regions may interact predominantly at 
different temporal delays, and a region receiving strong predictive 
influences at one lag may exert strong predictive influences on the 
network at another. Aggregating the lag operators into a single 
matrix may obscure such distinctions, particularly when coefficients 
associated with different delays differ in sign or magnitude. The 
order $p$ therefore determines not only the length of the retained 
history but also the temporal structure of the interactions that 
the model is capable of representing.

Our approach to the study of these dynamics rests on the observation 
that the recurrence \eqref{eq:intro_varp} admits a first-order 
representation on a larger vector space. Consider the delay-state 
vector
\[
  X_t
  =
  \bigl(
    x_t^\top,
    x_{t-1}^\top,
    \ldots,
    x_{t-p+1}^\top
  \bigr)^\top
  \in\R^{pn},
\]
which records the current observation together with the $p-1$ 
preceding observations. The recurrence \eqref{eq:intro_varp} is 
equivalent to
\[
  X_{t+1}=\mathbf A^{(k)}X_t+E_{t+1},
\]
where, for $p\geq2$, the operator
\[
  \mathbf A^{(k)}
  =
  \begin{pmatrix}
    A_1^{(k)} & A_2^{(k)} & \cdots & A_{p-1}^{(k)} & A_p^{(k)}\\
    I_n & 0 & \cdots & 0 & 0\\
    0 & I_n & \cdots & 0 & 0\\
    \vdots & \ddots & \ddots & \vdots & \vdots\\
    0 & \cdots & 0 & I_n & 0
  \end{pmatrix}
  \in\R^{pn\times pn},
\]
is the companion operator attached to the lag matrices, and
\[
  E_{t+1}
  =
  \bigl(
    \varepsilon_{t+1}^\top,
    0,\ldots,0
  \bigr)^\top
  \in\R^{pn}.
\]
For $p=1$, we simply have $\mathbf A^{(k)}=A_1^{(k)}$. The first 
block row of the companion operator contains the fitted interactions, 
while the remaining block rows describe the deterministic displacement 
of the observations through the delay coordinates. For prescribed 
initial history and residual inputs, this representation reproduces 
the trajectory of \eqref{eq:intro_varp} exactly, the EEG state $x_t$ 
being recovered from the first block of $X_t$.

The interest of the companion representation for our purposes is 
twofold. On the one hand, it allows the mathematical constructions 
developed in the first-order setting to be extended to systems with 
arbitrary finite memory. On the other hand, the additional structure 
of the companion operator gives rise to distinctions that do not 
arise naturally in the first-order setting. In particular, a 
perturbation of the fitted interactions should affect the lag 
operators without altering the deterministic displacement of the 
observations through the delay coordinates. Likewise, the localization 
of a dynamical mode can now be examined not only with respect to 
the recorded channels but also with respect to the temporal history 
associated with each channel.

The companion operator is the common mathematical object underlying 
the constructions developed in the first part of this article. 
Its powers determine homogeneous propagation within a fitted window, 
and ordered products of successive companion operators describe 
propagation across windows. Its spectrum determines the asymptotic 
stability of the dynamics associated with a fixed window, while 
perturbations restricted to the fitted lag blocks give rise to 
finite-memory notions of neural fragility. The separate lag matrices 
allow source-sink indices to be refined according to the temporal 
delays of the interactions, thereby distinguishing the evolution 
of source-sink organization over the course of a recording from its 
dependence on the retained history.

A further distinction arises from the study of the left and right 
spectral subspaces of the companion operator. While the right spectral 
subspace associated with a collection of eigenvalues describes the 
directions in which the corresponding dynamical modes are expressed, 
the left spectral subspace provides information on the perturbations 
through which these modes can be excited. Since the fitted operators 
need not be normal, these two subspaces do not in general coincide. 
The geometry of the associated spectral projectors provides a means 
of studying this discrepancy. In the context of epilepsy, this 
suggests a distinction between the regions in which a particular 
dynamical mode is observed and those through which its amplitude 
may be influenced. The extent to which this distinction can inform 
the localization of epileptogenic tissue or the selection of 
stimulation targets remains a question for empirical investigation.

These considerations also lend themselves to the study of 
counterfactual dynamics. Given a fitted network, one may ask how 
its evolution would change if certain interactions were attenuated, 
removed or restored, all other fitted coefficients being held fixed. 
Of particular interest is the possibility that interactions originating 
from regions outside a putative epileptogenic zone contribute to 
limiting the activity of the latter. A region that exerts a strong 
influence on the network need not promote the propagation of epileptic 
activity and may, on the contrary, contribute to its suppression. 
Comparisons between the responses of the fitted and modified operators 
provide a mathematical means of examining such possibilities. These 
comparisons concern interventions on the fitted model and should 
not, without further physiological or clinical evidence, be identified 
with the effects of actual surgical or electrical interventions.

The second part of the article develops the algebraic and geometric 
structure underlying finite-memory propagation. To motivate this 
approach, consider a fixed window and suppress the superscript $k$. 
In the simplest case of a second-order recurrence, the propagation 
of an initial perturbation in the current EEG state over three time 
steps is described by the operator
\[
  A_1^3+A_1A_2+A_2A_1,
\]
when the perturbation of the preceding state is set to zero and 
no subsequent residual input is introduced. The three terms 
correspond to different ordered histories of interactions having 
the same total temporal length. The terms $A_1A_2$ and $A_2A_1$, 
although involving the same lag operators, need not coincide. 
Their difference
\[
  [A_1,A_2]=A_1A_2-A_2A_1,
\]
measures the extent to which the order of these two interactions 
affects the resulting response.

More generally, the propagation of activity in a VAR($p$) network 
can be expressed in terms of ordered products of the lag operators, 
with each product assigned a temporal weight given by the sum of 
its lag indices. This gives rise to a natural representation of 
the free associative algebra
\[
  \R\langle z_1,\ldots,z_p\rangle
  \longrightarrow
  \operatorname{End}(\R^n),
  \qquad
  z_\ell\longmapsto A_\ell.
\]
The image of this representation is the algebra generated by the 
lag operators, while its kernel describes the relations satisfied 
by their ordered products. The resulting algebraic structure 
provides a setting in which to study the dependence of propagation 
on the order of successive interactions, the channel subspaces 
generated by these interactions, and the relations among different 
histories of propagation. These questions are not made explicit 
by a representation of the network based solely on aggregated 
pairwise connectivity.

A different perspective on propagation is afforded by the exterior 
algebra of the channel-delay space. Whereas the evolution of an 
individual perturbation is described by the action of the companion 
operator on a vector, the simultaneous evolution of several 
independent perturbations is naturally described by its action on 
an exterior power. Given a response operator $R$ and a collection 
of vectors $u_1,\ldots,u_q$, the identity
\[
  \left(\bigwedge\nolimits^q R\right)
  (u_1\wedge\cdots\wedge u_q)
  =
  Ru_1\wedge\cdots\wedge Ru_q,
\]
relates the propagation of the individual perturbations to the 
geometry of their joint response. In particular, the vanishing of 
the right-hand side expresses a loss of linear independence that 
need not be apparent from the magnitudes of the individual 
responses.

This distinction is of potential interest in the study of seizure 
propagation. Activity extending over a large number of recorded 
regions may reflect the transmission of a single dominant dynamical 
pattern, rather than the propagation of several independent 
patterns. Conversely, a spatially restricted collection of regions 
may sustain responses along several independent directions. The 
exterior powers of the response operators provide quantities that 
distinguish the magnitude and spatial extent of modeled propagation 
from its effective dimension. Their matrix coefficients, expressed 
as minors of the response operators, also admit a combinatorial 
interpretation in terms of families of paths in the time-expanded 
companion graph.

The exterior-algebraic constructions are complemented by a 
description of directed interactions in terms of Clifford algebra
\cite{clifford1878,hestenesSobczyk1984,lounesto2001}. By distinguishing 
the space of target channels from that of source channels and their 
delay coordinates, the fitted coefficients can be assembled into 
a bivector without losing their direction, sign or temporal delay. 
The resulting geometric representation allows incoming and outgoing 
interactions to be recovered through contractions and gives rise to 
alternative measures of source-sink organization. It also provides 
a setting in which the geometry of spectral subspaces and that of 
finite-horizon responses can be examined using exterior and Clifford 
constructions.

Finally, the companion representation lends itself to a graph-theoretic 
description of the organization of the network. The support of the 
companion operator defines a directed graph whose vertices correspond 
to channel-delay coordinates and whose edges describe either fitted 
interactions or deterministic memory shifts. The decomposition of 
this graph into strongly connected components distinguishes groups 
of coordinates that communicate in both directions, in the sense of 
directed reachability, from those connected only through successive 
stages of propagation. Components containing directed cycles are of 
particular interest, since their internal organization permits 
recurrent interactions.

Such a decomposition suggests a distinction, relevant to the study 
of epilepsy, between the regions in which activity may circulate 
through recurrent pathways and those to which it is subsequently 
transmitted. The existence of recurrent pathways does not, of course, 
imply that the associated activity is sustained, nor does the existence 
of a directed path determine the magnitude of the response transmitted 
along it. The graph-theoretic constructions are therefore supplemented 
by finite-horizon response operators that quantify the transmission 
of perturbations within and between components. Particular care is 
taken to distinguish the graph of the raw fitted operator from the 
graph obtained by thresholding its lag coefficients, since the two 
graphs describe different operators and need not give rise to the 
same propagation properties.

The primary aim of this article is thus to develop a common 
mathematical framework for the study of stability, fragility, 
predictive connectivity, spectral localization and propagation in 
EEG networks with finite memory. The value of such a framework lies 
not only in extending existing biomarkers to VAR($p$) models, but 
also in clarifying the distinctions among the dynamical properties 
these biomarkers describe. Of particular interest are the quantities 
that arise from the algebraic structure of the lag operators, the 
geometry of the response and spectral subspaces, and the recurrent 
organization of the companion graph.

From a clinical perspective, these constructions suggest several 
directions for further investigation, notably the distinction between 
regions involved in the initiation, maintenance and propagation of 
seizures, the identification of interactions that may contribute to 
their suppression, and the characterization of changes in network 
organization that precede seizure onset. The quantities developed 
here may also provide features for machine learning models concerned 
with seizure prediction, localization of the seizure onset zone and 
prediction of surgical outcomes.

The present article is primarily mathematical in nature. Its results 
concern properties of fitted dynamical operators and do not presume 
that predictive dependencies coincide with physiological causal 
interactions, nor that the temporal delays of the model coincide 
with anatomical conduction times. The identification of the clinical 
conditions under which these mathematical quantities provide reliable 
information about epileptogenic networks is a natural continuation 
of the work undertaken here.

\subsection{Structure of the article}

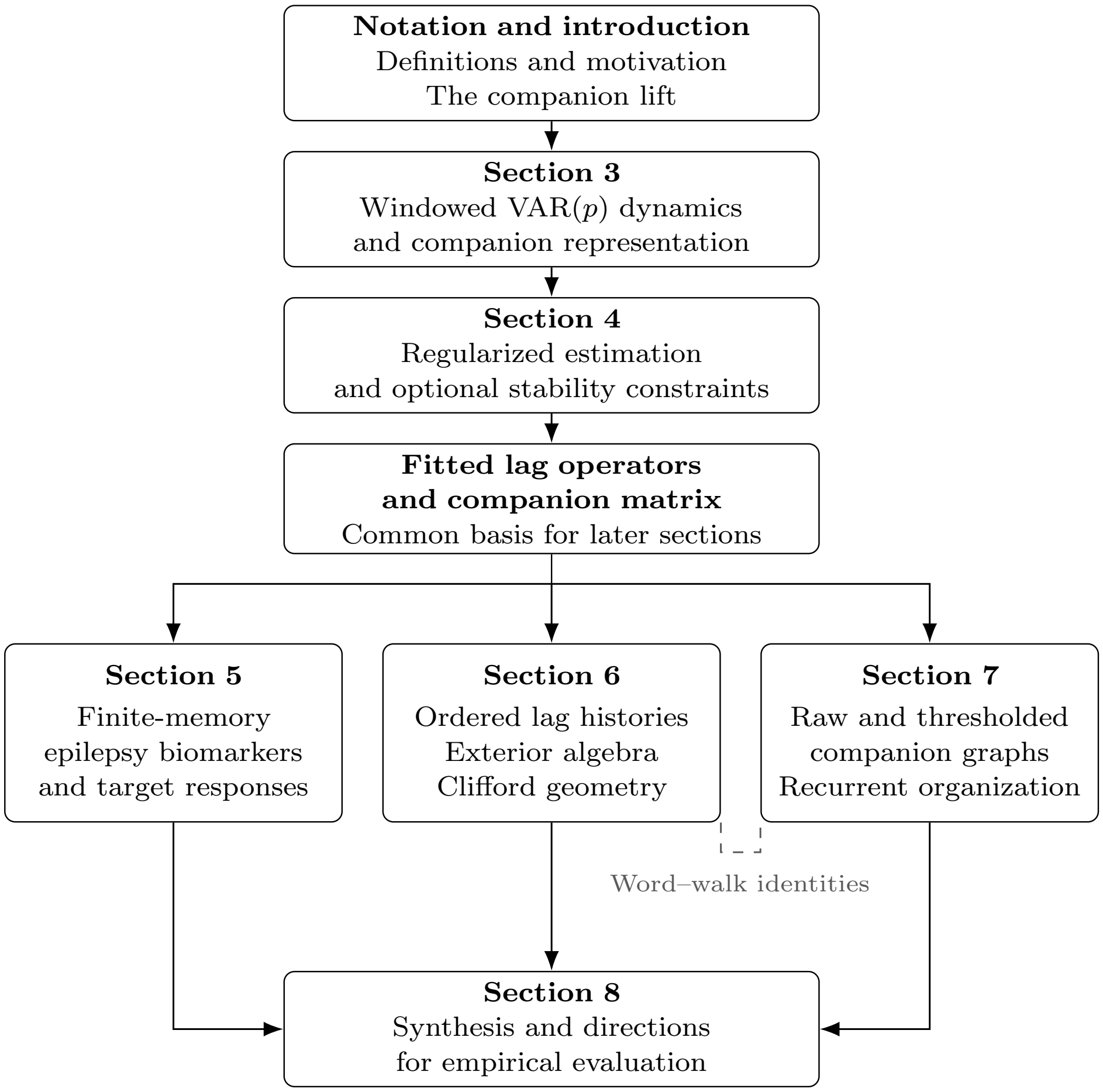
\begin{figure}[htbp]
\centering
\resizebox{0.75\textwidth}{!}{%
\begin{tikzpicture}[
  font=\footnotesize,
  node distance=3mm,
  mainbox/.style={
    draw,
    rounded corners=3pt,
    align=center,
    inner sep=3pt,
    text width=5.2cm,
    minimum height=0.8cm
  },
  branchbox/.style={
    draw,
    rounded corners=3pt,
    align=center,
    inner sep=3pt,
    text width=3.2cm,
    minimum height=1.8cm
  },
  arrow/.style={
    -{Latex[length=2mm]},
    line width=0.5pt
  },
  bridge/.style={
    dashed,
    line width=0.5pt,
    draw=gray!70!black
  }
]

\node[mainbox] (preliminaries)
{\textbf{Notation and introduction}\\
Definitions and motivation\\
The companion lift};

\node[mainbox, below=of preliminaries] (state)
{\textbf{\Cref{sec:state}}\\
Windowed VAR\((p)\) dynamics\\
and companion representation};

\node[mainbox, below=of state] (estimation)
{\textbf{\Cref{sec:stable_regularized_estimation}}\\
Regularized estimation\\
and optional stability constraints};

\node[mainbox, below=of estimation] (companion)
{\textbf{Fitted lag operators}\\
\textbf{and companion matrix}\\
Common basis for later sections};

\node[branchbox, below=9mm of companion] (algebra)
{\textbf{\Cref{sec:lag_algebra_clifford}}\\[2pt]
Ordered lag histories\\
Exterior algebra\\
Clifford geometry};

\node[branchbox, left=4mm of algebra] (biomarkers)
{\textbf{\Cref{sec:sarma_bridge}}\\[2pt]
Finite-memory\\
epilepsy biomarkers\\
and target responses};

\node[branchbox, right=4mm of algebra] (graphs)
{\textbf{\Cref{sec:graphs}}\\[2pt]
Raw and thresholded\\
companion graphs\\
Recurrent organization};

\node[mainbox, below=15mm of algebra] (conclusion)
{\textbf{\Cref{secconclusion}}\\
Synthesis and directions\\
for empirical evaluation};

\draw[arrow] (preliminaries.south) -- (state.north);
\draw[arrow] (state.south) -- (estimation.north);
\draw[arrow] (estimation.south) -- (companion.north);

\coordinate (split) at ($(companion.south)+(0,-3mm)$);

\draw (companion.south) -- (split);
\draw[arrow] (split) -| (biomarkers.north);
\draw[arrow] (split) -- (algebra.north);
\draw[arrow] (split) -| (graphs.north);

\coordinate (bridgeleft)
  at ($(algebra.south east)+(0,-3mm)$);

\coordinate (bridgeright)
  at ($(graphs.south west)+(0,-3mm)$);

\draw[bridge]
  (algebra.south east) -- (bridgeleft)
  -- (bridgeright) -- (graphs.south west);

\node[
  below=1mm,
  align=center,
  font=\scriptsize,
  text=gray!70!black,
  text width=3.0cm
]
at ($(bridgeleft)!0.5!(bridgeright)$)
{Word--walk identities};

\draw[arrow] (biomarkers.south) |- (conclusion.west);
\draw[arrow] (algebra.south) -- (conclusion.north);
\draw[arrow] (graphs.south) |- (conclusion.east);

\end{tikzpicture}%
}
\caption{The organization of the article around the lag operators
and their companion representation. The biomarker, algebraic and
geometric, and graph-theoretic constructions describe complementary
properties of the fitted dynamics. The dashed link indicates the
correspondence between ordered lag histories and weighted walks
on the companion graph of the same operator. Throughout the article,
raw and thresholded operators are distinguished and paired with
their respective graphs.}
\label{fig:article_dependency_map}
\end{figure}

The organization of the article reflects the role of the companion 
operator as the common object from which the subsequent constructions 
are derived, as illustrated in \Cref{fig:article_dependency_map}.

\Cref{sec:state} introduces the windowed VAR($p$) model and develops 
its companion representation, with particular attention to the 
distinction between propagation within a fixed window and propagation 
across successive windows. The problem of estimating the associated 
lag operators from finite recordings is addressed in 
\Cref{sec:stable_regularized_estimation}, where we examine the role 
of regularization, stability constraints and numerical diagnostics.

\Cref{sec:sarma_bridge} is devoted to the extension of existing 
epilepsy-network biomarkers to the finite-memory setting. We study 
structured neural fragility, lag-resolved source-sink organization, 
and the localization and receptivity of dynamical modes. These 
constructions are complemented by the study of counterfactual 
responses associated with the removal or restoration of selected 
network interactions.

The algebraic and geometric properties of finite-memory propagation 
are developed in \Cref{sec:lag_algebra_clifford}. The algebra generated 
by the lag operators provides a setting for studying ordered histories 
of propagation and the relations among them. Exterior and Clifford 
algebras are then brought to bear on the study of independent response 
directions, directed interactions and the geometry of spectral 
subspaces.

\Cref{sec:graphs} develops the corresponding graph-theoretic 
perspective. The interpretation of the companion operator in terms 
of weighted walks leads to a decomposition of the network into 
strongly connected components and to the study of finite-horizon 
transmission within and between these components.

Finally, \Cref{secconclusion} brings together the principal 
mathematical conclusions of the article and discusses the questions 
they raise for the analysis of patient EEG recordings and the 
development of clinically informative network biomarkers.

\clearpage

\section{Windowed VAR(\(p\)) Dynamics and the Companion Operator}
\label{sec:state}

The purpose of this section is to describe the dynamical model from
which the quantities studied in the remainder of the article are
derived. We begin with EEG observations $x_t\in\R^n$ sampled at
intervals $\Delta t>0$ and approximate their dynamics locally by
vector autoregressive processes of order $p$. The companion
representation of these processes allows us to distinguish the
propagation of activity within a fitted window from its evolution
across successive windows. It also provides the common setting for
the spectral, perturbative and graph-theoretic constructions below.

\subsection{Local approximation and windowed VAR(\(p\)) operators}
\label{ssec:local}
The interactions estimated from EEG recordings may change over the
course of a seizure. Rather than fitting a single operator to the
entire recording, we estimate the dynamics on successive intervals
on which the coefficients are treated as constant. This is a local
modeling assumption and does not require the observed EEG process
to be stationary on each interval.
\begin{definition}[Temporal windows and local approximation]
\label{def:window}
\uses{}
Let the recording interval be partitioned into pairwise disjoint
half-open windows
\[
  W_k
  =
  [\tau_k^{\mathrm{start}},\tau_k^{\mathrm{end}}),
  \qquad
  k=1,\ldots,K.
\]
Within each window, autoregressive coefficients
are treated as approximately constant. A separate collection of
lag operators
\[
  A_1^{(k)},\ldots,A_p^{(k)}
  \in\R^{n\times n},
\]
is estimated on each window, using the intercept-free fitting convention.

For sampling frequency \(f_s\) and sampling interval
\(\Delta t=1/f_s\), the associated sample-index set is
\[
  \mathcal I_k
  =
  \left\{
    t\in\Z
    \,\middle|\,
    \tau_k^{\mathrm{start}}
    \le t\Delta t
    <\tau_k^{\mathrm{end}}
  \right\}.
\]
The half-open partition assigns each recorded sample to exactly
one window.
\end{definition}

The coefficients are held fixed within $W_k$, although the state
$x_t$ and the residuals may vary at every sample. At this stage we
impose no distributional assumption on the residual sequence.

The choice of window length involves a compromise. Short windows
allow changes in the fitted dynamics near seizure onset to be
examined at a finer temporal resolution, but supply fewer
observations from which to estimate the interactions. Longer windows
provide more observations at the expense of pooling potentially
different dynamical regimes. The reliability of the estimation must
therefore be assessed in relation to the chosen window length and
lag order.

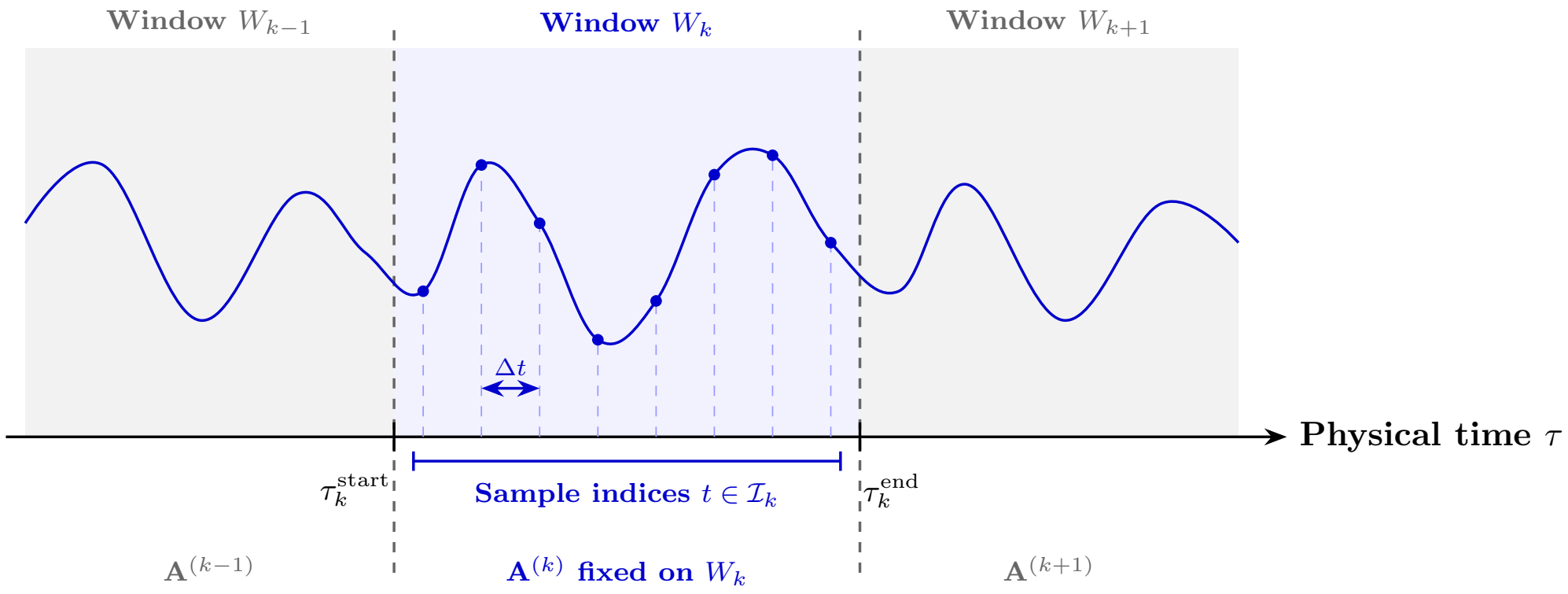
\begin{figure}
\centering
\resizebox{0.8\textwidth}{!}{%
\begin{tikzpicture}[
    >=Stealth,
    font=\small,
    window_past/.style={fill=gray!10},
    window_pres/.style={fill=blue!5},
    window_fut/.style={fill=gray!10},
    divider/.style={thick, dashed, gray!80!black},
    signal/.style={thick, blue!80!black},
    stem/.style={dashed, blue!40, thin},
    sample/.style={
        circle,
        fill=blue!80!black,
        inner sep=1.2pt
    }
]

\fill[window_past] (0,0) rectangle (3.8,4);
\fill[window_pres] (3.8,0) rectangle (8.6,4);
\fill[window_fut] (8.6,0) rectangle (12.5,4);

\draw[divider] (3.8,-1.4) -- (3.8,4.2);
\draw[divider] (8.6,-1.4) -- (8.6,4.2);

\draw[->, thick] (-0.2,0) -- (13,0)
node[right, font=\bfseries]
{Physical time \(\tau\)};

\draw[signal] plot [smooth, tension=0.65] coordinates {
    (0,2.2) (0.8,2.8) (1.8,1.2) (2.8,2.5)
    (3.5,1.9)
    (4.1,1.5) (4.7,2.8) (5.3,2.2) (5.9,1.0)
    (6.5,1.4) (7.1,2.7) (7.7,2.9) (8.3,2.0)
    (9.0,1.5)
    (9.7,2.6) (10.7,1.2) (11.7,2.4) (12.5,2.0)
};

\foreach \x/\y in {
    4.1/1.5,
    4.7/2.8,
    5.3/2.2,
    5.9/1.0,
    6.5/1.4,
    7.1/2.7,
    7.7/2.9,
    8.3/2.0
} {
    \draw[stem] (\x,0) -- (\x,\y);
    \node[sample] at (\x,\y) {};
}

\node[
    above,
    font=\footnotesize\bfseries,
    text=gray!80!black
] at (1.9,4)
{Window \(W_{k-1}\)};

\node[
    above,
    font=\footnotesize\bfseries,
    text=blue!80!black
] at (6.2,4)
{Window \(W_k\)};

\node[
    above,
    font=\footnotesize\bfseries,
    text=gray!80!black
] at (10.55,4)
{Window \(W_{k+1}\)};

\draw[thick] (3.8,0.15) -- (3.8,-0.15)
node[
    below left=0.1cm and -0.1cm,
    font=\small\bfseries
]
{\(\tau_k^{\mathrm{start}}\)};

\draw[thick] (8.6,0.15) -- (8.6,-0.15)
node[
    below right=0.1cm and -0.1cm,
    font=\small\bfseries
]
{\(\tau_k^{\mathrm{end}}\)};

\draw[<->, thick, blue!80!black]
    (4.7,0.5) -- (5.3,0.5)
    node[
        midway,
        above,
        font=\scriptsize\bfseries
    ]
    {\(\Delta t\)};

\draw[thick, blue!80!black]
    (4.0,-0.25) -- (8.4,-0.25);

\draw[thick, blue!80!black]
    (4.0,-0.15) -- (4.0,-0.35);

\draw[thick, blue!80!black]
    (8.4,-0.15) -- (8.4,-0.35);

\node[
    below,
    font=\footnotesize\bfseries,
    text=blue!80!black
] at (6.2,-0.35)
{Sample indices \(t\in\mathcal I_k\)};

\node[
    below,
    font=\footnotesize\bfseries,
    text=gray!80!black
] at (1.9,-1.1)
{\(\mathbf A^{(k-1)}\)};

\node[
    below,
    font=\footnotesize\bfseries,
    text=blue!80!black
] at (6.2,-1.1)
{\(\mathbf A^{(k)}\) fixed on \(W_k\)};

\node[
    below,
    font=\footnotesize\bfseries,
    text=gray!80!black
] at (10.55,-1.1)
{\(\mathbf A^{(k+1)}\)};

\end{tikzpicture}%
}
\caption{Schematic EEG sampling and windowwise approximation.
Physical sampling times are \(\tau=t\Delta t\), with
\(\Delta t=1/f_s\). The samples assigned to \(W_k\) have indices
in \(\mathcal I_k\). A separate collection of lag operators is
estimated for each window, and the resulting companion operator
is held fixed within that window.}
\label{fig:locally_stationary_window}
\end{figure}

To understand the constraints imposed by this choice, it is useful
to count the coefficients to be estimated. For output channel
\(i\), the local recurrence is
\[
  x_{t+1}^{(i)}
  =
  \sum_{\ell=1}^{p}
  \sum_{j=1}^{n}
  \big(A_\ell^{(k)}\big)_{ij}
  x_{t+1-\ell}^{(j)}
  +
  \varepsilon_{t+1}^{(i)}.
\]
There are \(pn\) predictors in each channel equation and hence
\(pn^2\) fitted coefficients in an unrestricted VAR\((p)\) model.
The deterministic shifts in the companion representation introduce
no additional parameters.

\begin{example}[Parameter count]
If \(n=20\) and \(p=5\), the model estimates
\[
  A_1^{(k)},A_2^{(k)},A_3^{(k)},A_4^{(k)},A_5^{(k)}
  \in\R^{20\times20}.
\]
Each matrix contains \(400\) coefficients, giving
\(5\cdot400=2000\) fitted lag coefficients in total.
Each output-channel equation has \(pn=100\) predictors.
\end{example}

Let \(N_k=|\mathcal I_k|\). To fit the model without borrowing
observations from adjacent windows, we require \(N_k\ge p+1\)
and retain only those regression pairs for which the response
and all \(p\) predictor samples belong to \(W_k\). The eligible
indices are thus given by
\[
  \mathcal J_k
  =
  \left\{
    t\in\Z
    \,\middle|\,
    t+1,t,t-1,\ldots,t+1-p\in\mathcal I_k
  \right\}.
\]
The number of usable predictor-response pairs is
\[
  M_k=|\mathcal J_k|.
\]
For a contiguous window containing \(N_k\) samples, with no
predictor or response borrowed from an adjacent window,
\[
  M_k=N_k-p.
\]
This convention concerns estimation alone. For the purpose of
propagation, we assign the transition from \(t\) to \(t+1\) to
the window containing \(t\Delta t\), as explained in
\Cref{ssec:across_window_transition_operators}.

Fix a window \(W_k\). For \(t\in\mathcal J_k\), the predictor
is the delay state
\[
  X_t
  =
  \begin{pmatrix}
    x_t\\
    x_{t-1}\\
    \vdots\\
    x_{t+1-p}
  \end{pmatrix}
  \in\R^{pn}.
\]
Writing \(\beta_i\in\R^{pn}\) for the coefficient
vector of output channel \(i\), with its dependence on
\(k\) suppressed, gives
\[
  x_{t+1}^{(i)}
  =
  \beta_i^\top X_t+\varepsilon_{t+1}^{(i)},
  \qquad
  t\in\mathcal J_k.
\]

The coefficient vector is partitioned into \(p\) consecutive
blocks of length \(n\),
\[
  \beta_i
  =
  \begin{pmatrix}
    \beta_{i,1}\\
    \vdots\\
    \beta_{i,p}
  \end{pmatrix},
  \qquad
  \beta_{i,\ell}\in\R^n.
\]
The block \(\beta_{i,\ell}\) multiplies
\(x_{t+1-\ell}\), so \(\beta_{i,\ell}^\top\) is the
\(i\)-th row of \(A_\ell^{(k)}\). Equivalently,
\[
  \big(A_\ell^{(k)}\big)_{ij}
  =
  (\beta_i)_{(\ell-1)n+j},
  \qquad
  \ell=1,\ldots,p,
  \quad
  j=1,\ldots,n.
\]

Order the eligible indices as
\(t_1<\cdots<t_{M_k}\). Following the update-block convention
used in the estimation section, stack the delay states as
columns,
\[
  \mathbf X_k
  =
  \begin{pmatrix}
    X_{t_1} & \cdots & X_{t_{M_k}}
  \end{pmatrix}
  \in\R^{pn\times M_k}.
\]
For channel \(i\), collect the responses in the row vector
\[
  y_{i,k}
  =
  \begin{pmatrix}
    x_{t_1+1}^{(i)} & \cdots & x_{t_{M_k}+1}^{(i)}
  \end{pmatrix}
  \in\R^{1\times M_k}.
\]
The predictor Gram matrix is
\[
  \mathbf G_k
  =
  \mathbf X_k\mathbf X_k^\top
  \in\R^{pn\times pn}.
\]

The ordinary least-squares baseline estimates each channel
equation by choosing
\[
  \widehat\beta_i
  \in
  \operatorname*{arg\,min}_{\beta\in\R^{pn}}
  \left\|
    y_{i,k}-\beta^\top\mathbf X_k
  \right\|_2^2.
\]
If \(\mathbf X_k\) has full row rank, then \(\mathbf G_k\)
is positive definite and the minimizer is unique,
\[
  \widehat\beta_i
  =
  \mathbf G_k^{-1}\mathbf X_k y_{i,k}^\top.
\]
If the design is rank deficient, least-squares minimizers exist
but the data do not determine the coefficient vector uniquely.
One possible convention is to select the minimizer of smallest
Euclidean norm. The choice is part of the analysis specification.
In numerical computations, one should work with a suitable QR or
singular value decomposition of \(\mathbf X_k^\top\), rather
than explicitly invert the Gram matrix, and handle rank deficiency
accordingly.

After estimating \(\widehat\beta_1,\ldots,\widehat\beta_n\),
form the fitted update block as
\[
  \widehat B^{(k)}
  =
  \begin{pmatrix}
    \widehat\beta_1^\top\\
    \vdots\\
    \widehat\beta_n^\top
  \end{pmatrix}
  =
  \begin{pmatrix}
    \widehat A_1^{(k)} &
    \widehat A_2^{(k)} &
    \cdots &
    \widehat A_p^{(k)}
  \end{pmatrix}
  \in\R^{n\times pn}.
\]
The consecutive blocks of \(n\) columns of \(\widehat B^{(k)}\)
are the estimated lag operators. We henceforth suppress the hats
when referring to the fitted dynamics.

The existence of a unique unrestricted least-squares estimate
requires \(\mathbf X_k\) to have full row rank, and hence
\(M_k\ge pn\). Under our sampling convention, this implies
\(N_k\ge p(n+1)\). The latter inequality is a necessary counting
condition, not a sufficient condition for identifiability.
Dependencies among the lagged observations may render the design
rank deficient or poorly conditioned even when the number of
observations is large.

\begin{definition}[Condition number of the predictor Gram matrix]
\label{def:condition_number_design}
\uses{}
If \(\mathbf G_k=\mathbf X_k\mathbf X_k^\top\) is positive
definite, its Euclidean condition number is
\[
  \kappa(\mathbf G_k)
  =
  \frac{\lambda_{\max}(\mathbf G_k)}
       {\lambda_{\min}(\mathbf G_k)}.
\]
Equivalently, if \(\sigma_{\max}(\mathbf X_k)\) and
\(\sigma_{\min}(\mathbf X_k)\) are the largest and smallest
singular values of the full-row-rank design, then
\[
  \kappa(\mathbf G_k)
  =
  \left(
    \frac{\sigma_{\max}(\mathbf X_k)}
         {\sigma_{\min}(\mathbf X_k)}
  \right)^2.
\]
If \(\mathbf G_k\) is singular, we set
\(\kappa(\mathbf G_k)=\infty\).
\end{definition}

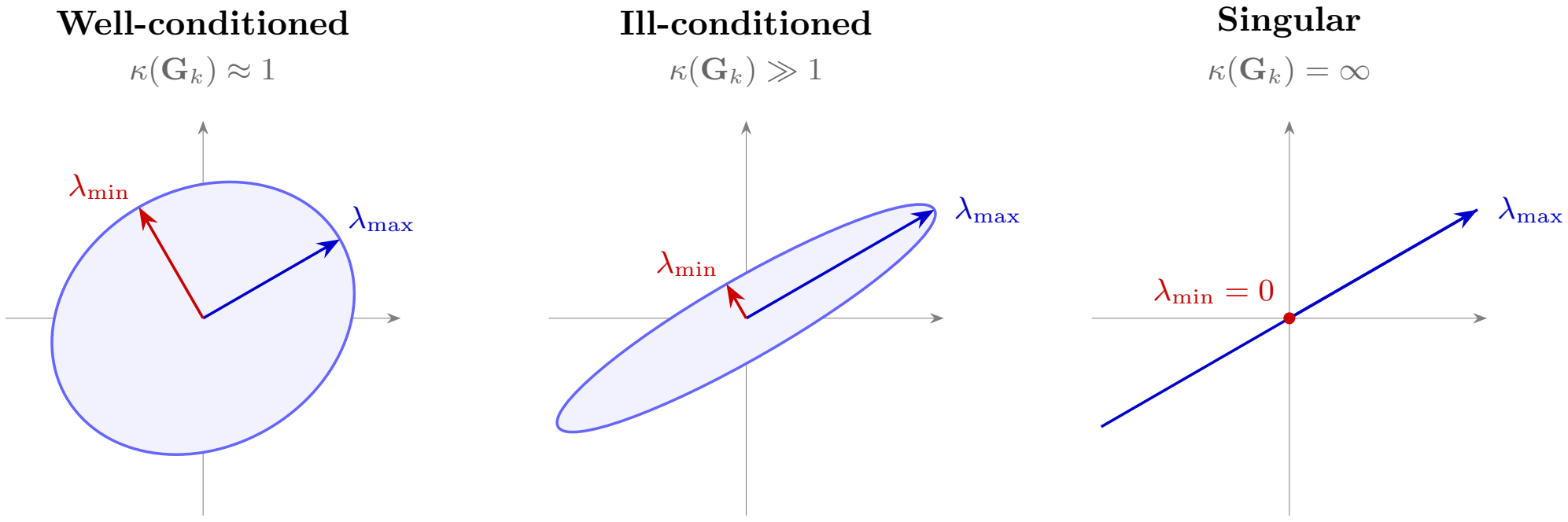
\begin{figure}
\centering
\resizebox{0.8\textwidth}{!}{%
\begin{tikzpicture}[
    >=Stealth,
    font=\small,
    axis/.style={->, gray, very thin},
    vec_max/.style={->, thick, blue!80!black},
    vec_min/.style={->, thick, red!80!black},
    ellipse_shape/.style={
        thick,
        draw=blue!60,
        fill=blue!5
    }
]

\begin{scope}[shift={(0,0)}]
    \node[font=\bfseries] at (0,3)
    {Well-conditioned};

    \node[
        font=\small\itshape,
        text=gray!80!black
    ] at (0,2.5)
    {\(\kappa(\mathbf G_k)\approx1\)};

    \draw[axis] (-2.0,0) -- (2.0,0);
    \draw[axis] (0,-2.0) -- (0,2.0);

    \draw[ellipse_shape, rotate=30]
        (0,0) ellipse (1.6cm and 1.3cm);

    \draw[vec_max]
        (0,0) -- (30:1.6cm)
        node[
            above right=-2pt,
            font=\small\bfseries
        ]
        {\(\lambda_{\max}\)};

    \draw[vec_min]
        (0,0) -- (120:1.3cm)
        node[
            above left=-2pt,
            font=\small\bfseries
        ]
        {\(\lambda_{\min}\)};
\end{scope}

\begin{scope}[shift={(5.5,0)}]
    \node[font=\bfseries] at (0,3)
    {Ill-conditioned};

    \node[
        font=\small\itshape,
        text=gray!80!black
    ] at (0,2.5)
    {\(\kappa(\mathbf G_k)\gg1\)};

    \draw[axis] (-2.0,0) -- (2.0,0);
    \draw[axis] (0,-2.0) -- (0,2.0);

    \draw[ellipse_shape, rotate=30]
        (0,0) ellipse (2.2cm and 0.4cm);

    \draw[vec_max]
        (0,0) -- (30:2.2cm)
        node[
            right=2pt,
            font=\small\bfseries
        ]
        {\(\lambda_{\max}\)};

    \draw[vec_min]
        (0,0) -- (120:0.4cm)
        node[
            above left=-2pt,
            font=\small\bfseries
        ]
        {\(\lambda_{\min}\)};
\end{scope}

\begin{scope}[shift={(11,0)}]
    \node[font=\bfseries] at (0,3)
    {Singular};

    \node[
        font=\small\itshape,
        text=gray!80!black
    ] at (0,2.5)
    {\(\kappa(\mathbf G_k)=\infty\)};

    \draw[axis] (-2.0,0) -- (2.0,0);
    \draw[axis] (0,-2.0) -- (0,2.0);

    \draw[thick, blue!80!black]
        (30:-2.2cm) -- (30:2.2cm);

    \draw[vec_max]
        (0,0) -- (30:2.2cm)
        node[
            right=2pt,
            font=\small\bfseries
        ]
        {\(\lambda_{\max}\)};

    \filldraw[red!80!black]
        (0,0) circle (1.5pt)
        node[
            above left=1pt,
            font=\small\bfseries
        ]
        {\(\lambda_{\min}=0\)};
\end{scope}

\end{tikzpicture}%
}
\caption{Two-dimensional schematics of the image of a Euclidean
unit ball under the predictor Gram matrix \(\mathbf G_k\).
The semiaxis lengths are the eigenvalues of \(\mathbf G_k\).
Comparable eigenvalues give a nearly circular image, while a
large eigenvalue ratio produces an elongated image and indicates
poor conditioning. In the singular case, a zero eigenvalue
collapses the image onto a lower-dimensional subspace.
Least-squares solutions still exist, but the unrestricted
coefficient estimate is not unique.}
\label{fig:condition_number}
\end{figure}

The meaning of this condition number is illustrated in
\Cref{fig:condition_number}. Since \(\mathbf G_k\) is symmetric
and positive semidefinite, the image of a Euclidean unit ball
under its action has semiaxis lengths given by its eigenvalues.
Directions associated with small eigenvalues are weakly represented
in the observations. Indeed, a vector \(v\) in the kernel of
\(\mathbf G_k\) satisfies \(v^\top\mathbf X_k=0\), so that
adding \(v\) to a coefficient vector leaves every fitted response
unchanged.

A large condition number indicates potential sensitivity of the
unregularized coefficient estimates to perturbations of the data.
This is particularly relevant when several EEG channels exhibit
similar activity, or when successive samples are strongly correlated.
A model may reproduce the recorded signals reasonably well while
leaving the individual lag coefficients poorly determined. Since
the biomarkers considered below depend on these coefficients,
prediction accuracy alone does not establish their reliability.
The condition number depends on the scaling of the predictors and
is not in itself a measure of statistical uncertainty. In particular,
\(M_k\) counts regression pairs, not independent observations.

It is worth distinguishing the conditioning of the regression from
the stability of the fitted dynamics. The former concerns the
sensitivity of coefficient estimation, while the latter concerns
the evolution generated by a fixed fitted operator. The spectral
quantities derived from this operator have, in turn, their own
sensitivity to perturbations. A reliable spectral analysis therefore
requires attention to both sources of sensitivity.

These difficulties motivate the use of regularization. Ridge
penalties shrink coefficients, lasso penalties promote sparsity,
and elastic-net penalties combine these effects. Group penalties
allow specified coefficients to be treated jointly, while low-rank
constraints impose a different form of shared structure. The need
for regularization becomes particularly apparent as \(p\) increases,
since each additional lag introduces \(n^2\) coefficients while
reducing the number of usable regression pairs by one.

A regularized VAR\((p)\) fit may be defined by
\[
\begin{aligned}
  \min_{A_1^{(k)},\ldots,A_p^{(k)}}
  \quad&
  \sum_{t\in\mathcal J_k}
  \left\|
    x_{t+1}
    -
    \sum_{\ell=1}^{p}
    A_\ell^{(k)}x_{t+1-\ell}
  \right\|_2^2
  \\
  &+
  \lambda
  \mathcal R
  \big(
    A_1^{(k)},\ldots,A_p^{(k)}
  \big),
\end{aligned}
\]
Here \(\mathcal R\) is a specified penalty and \(\lambda\ge0\)
controls its strength. The penalty acts on the fitted lag blocks,
not on the deterministic memory shifts. Regularization may improve
the conditioning of the estimation problem but does not, in itself,
ensure Schur stability. Both questions are treated in
\Cref{sec:stable_regularized_estimation}.

The selection of \(p\) and \(\lambda\) depends on the purpose of
the analysis. A model intended for prediction may be selected using
out-of-sample prediction error, whereas a study of network biomarkers
may also consider a prespecified measure of their reproducibility.
The validation procedure must account for temporal dependence and
observations shared through lagged predictors. Data reserved for
final evaluation are kept separate from model selection. Neither
good prediction nor reproducibility of a biomarker implies
asymptotic stability of the fitted dynamics.

\subsection{Discrete-time VAR(\(p\)) model}

We now state the recurrence underlying the constructions of this
article. Throughout, the intercept is fixed to zero and the lag
coefficients are constant within each fitted window.

\begin{definition}[Windowed VAR(\(p\)) model]
\label{def:varp}
\uses{def:window}
For transitions assigned to window \(W_k\), the EEG state is
modeled by
\begin{equation}
\label{eq:varp2}
  x_{t+1}
  =
  \sum_{\ell=1}^{p}
  A_\ell^{(k)}x_{t+1-\ell}
  +
  \varepsilon_{t+1},
  \qquad
  t\Delta t\in W_k,
\end{equation}
where \(p\ge1\),
\(A_\ell^{(k)}\in\R^{n\times n}\), and
\(\varepsilon_{t+1}\in\R^n\) denotes the residual of the fitted
one-step predictor.
\end{definition}

As above, \(t\Delta t\in W_k\) determines which operator governs
the transition, whereas \(\mathcal J_k\) determines which
observations are used in its estimation.

Our convention is that the second index of
\(\bigl(A_\ell^{(k)}\bigr)_{ij}\) denotes the source channel
and the first denotes the target channel. Thus row \(i\) collects
the coefficients entering the equation for channel \(i\), while
column \(j\) collects those associated with predictor channel
\(j\). This distinction will be important in defining the row
and column perturbations and the source-sink measures of
\Cref{sec:sarma_bridge}. The coefficient describes the contribution of the source
channel at lag \(\ell\) to the prediction of the target
channel, conditional on the other predictors.

\subsection{Companion delay-state representation}
\label{ssec:companion}

The advantage of retaining the recent history as part of the state
is that the VAR\((p)\) recurrence can be treated as a first-order
system without discarding any of its lag dependence
\cite{lutkepohl}.

\begin{definition}[Delay state and companion operator]
\label{def:companion}
\uses{def:varp}
The \emph{delay-state vector} is
\begin{equation}
\label{eq:delaystate}
  X_t
  =
  \begin{pmatrix}
    x_t\\
    x_{t-1}\\
    \vdots\\
    x_{t-p+1}
  \end{pmatrix}
  \in\R^{pn}.
\end{equation}
For \(p\ge2\), the \emph{companion operator} is
\begin{equation}
\label{eq:companion}
  \mathbf A^{(k)}
  =
  \begin{pmatrix}
    A_1^{(k)} & A_2^{(k)} & \cdots & A_{p-1}^{(k)} & A_p^{(k)}\\
    I_n       & 0         & \cdots & 0             & 0\\
    0         & I_n       & \cdots & 0             & 0\\
    \vdots    &           & \ddots &               & \vdots\\
    0         & 0         & \cdots & I_n           & 0
  \end{pmatrix}
  \in\R^{pn\times pn},
\end{equation}
and the \emph{lifted residual} is
\[
  E_{t+1}
  =
  \begin{pmatrix}
    \varepsilon_{t+1}\\
    0_{n(p-1)}
  \end{pmatrix}
  \in\R^{pn},
\]
where \(0_{n(p-1)}\) is the zero vector in
\(\R^{n(p-1)}\).
For \(p=1\), these definitions reduce to
\(X_t=x_t\), \(\mathbf A^{(k)}=A_1^{(k)}\), and
\(E_{t+1}=\varepsilon_{t+1}\).
\end{definition}

\begin{proposition}[Companion form of the VAR(\(p\)) recurrence]
\label{prop:equiv}
\uses{def:varp, def:companion}
For a prescribed initial history and residual sequence, the
VAR\((p)\) recurrence \eqref{eq:varp2} is equivalent to the
first-order delay-state system
\begin{equation}
\label{eq:firstorder}
  X_{t+1}
  =
  \mathbf A^{(k)}X_t+E_{t+1},
\end{equation}
initialized by the delay state formed from the same history.
\end{proposition}

\begin{proof}
Suppose first that \(x_t\) satisfies \eqref{eq:varp2} and form
\(X_t\) according to \eqref{eq:delaystate}. The first block of
\(\mathbf A^{(k)}X_t+E_{t+1}\) is
\[
  \sum_{\ell=1}^{p}
  A_\ell^{(k)}x_{t+1-\ell}
  +
  \varepsilon_{t+1}
  =
  x_{t+1}.
\]
For \(2\le\ell\le p\), its \(\ell\)-th block is
\(x_{t+2-\ell}\), which is precisely the \(\ell\)-th block of
\(X_{t+1}\). Hence \eqref{eq:firstorder} holds.

Conversely, suppose that \(X_t\) satisfies
\eqref{eq:firstorder} with the prescribed initial delay state.
Write \(X_t^{[\ell]}\) for its \(\ell\)-th block and set
\(x_t=X_t^{[1]}\). The lower block equations give
\[
  X_{t+1}^{[\ell]}
  =
  X_t^{[\ell-1]},
  \qquad
  2\le\ell\le p.
\]
Induction from the initial history yields
\(X_t^{[\ell]}=x_{t-\ell+1}\). Substituting these identities into
the first block equation recovers \eqref{eq:varp2}.
For \(p=1\), the equivalence follows directly from the first
block equation.
\uses{def:varp, def:companion}
\end{proof}

The equivalence holds for every prescribed residual sequence and
requires no probabilistic assumptions. In particular, the enlarged
state space introduces no additional recorded channels. Its
coordinates are the observations of the original channels at the
retained delays.

At sampling interval \(\Delta t\), the lag order \(p\) determines
the largest predictive delay, namely \(p\Delta t\). The retained
predictor history itself spans \((p-1)\Delta t\). These physical
times, rather than the integer \(p\) alone, are relevant when
comparing recordings acquired at different sampling frequencies.
The lag order can be selected using an appropriate information
criterion, such as AIC or BIC where applicable, or a validation
procedure that accounts for temporal dependence. The admissible
range of \(p\) depends on the sampling interval, window length
and temporal scales of interest.

\subsection{From VAR(1) to VAR\((p)\)}

For \(p=1\), the delay state and companion operator reduce to
\(X_t=x_t\) and \(\mathbf A^{(k)}=A_1^{(k)}\). More generally,
setting \(A_2^{(k)}=\cdots=A_p^{(k)}=0\) embeds a VAR(1)
recurrence into the order-\(p\) companion system, whose additional
coordinates store past samples through deterministic shifts and
contribute \(n(p-1)\) zero eigenvalues, counted with algebraic
multiplicity.

First-order models already admit feedback and oscillatory responses
through repeated applications of their transition matrix. The
novelty of retaining additional lags is not that activity can
propagate over several sampling intervals, but that the one-step
prediction can distinguish contributions from different past
observations. In particular, coefficients associated with the same
pair of channels may have different magnitudes or signs at different
lags. This distinction is lost when the effects of the different
lags are replaced by a single aggregated coefficient.

For the study of source-sink organization, this makes it possible
to examine whether a channel receives or transmits predominantly
at different predictive delays within the same fitted window,
independently of how its role evolves from one window to the next.

Explicit memory also changes the graph associated with the first-order
state representation. For a VAR(1) model, its nodes are the recorded
EEG channels \(V=\{1,\ldots,n\}\). For the VAR\((p)\) companion model,
each channel appears at each retained delay coordinate, giving the
node set
\[
  \mathcal V=V\times\{1,\ldots,p\}.
\]
At time \(t\), the node \((i,\ell)\) represents the coordinate
\((x_{t+1-\ell})_i\), so that \(\ell=1\) corresponds to the current
sample. The projection
\[
  \pi\colon\mathcal V\to V,
  \qquad
  \pi(i,\ell)=i,
\]
maps each channel-delay node to its recorded channel. The collection
\[
  \pi^{-1}(i)=\{i\}\times\{1,\ldots,p\},
\]
is the memory fiber associated with channel \(i\).

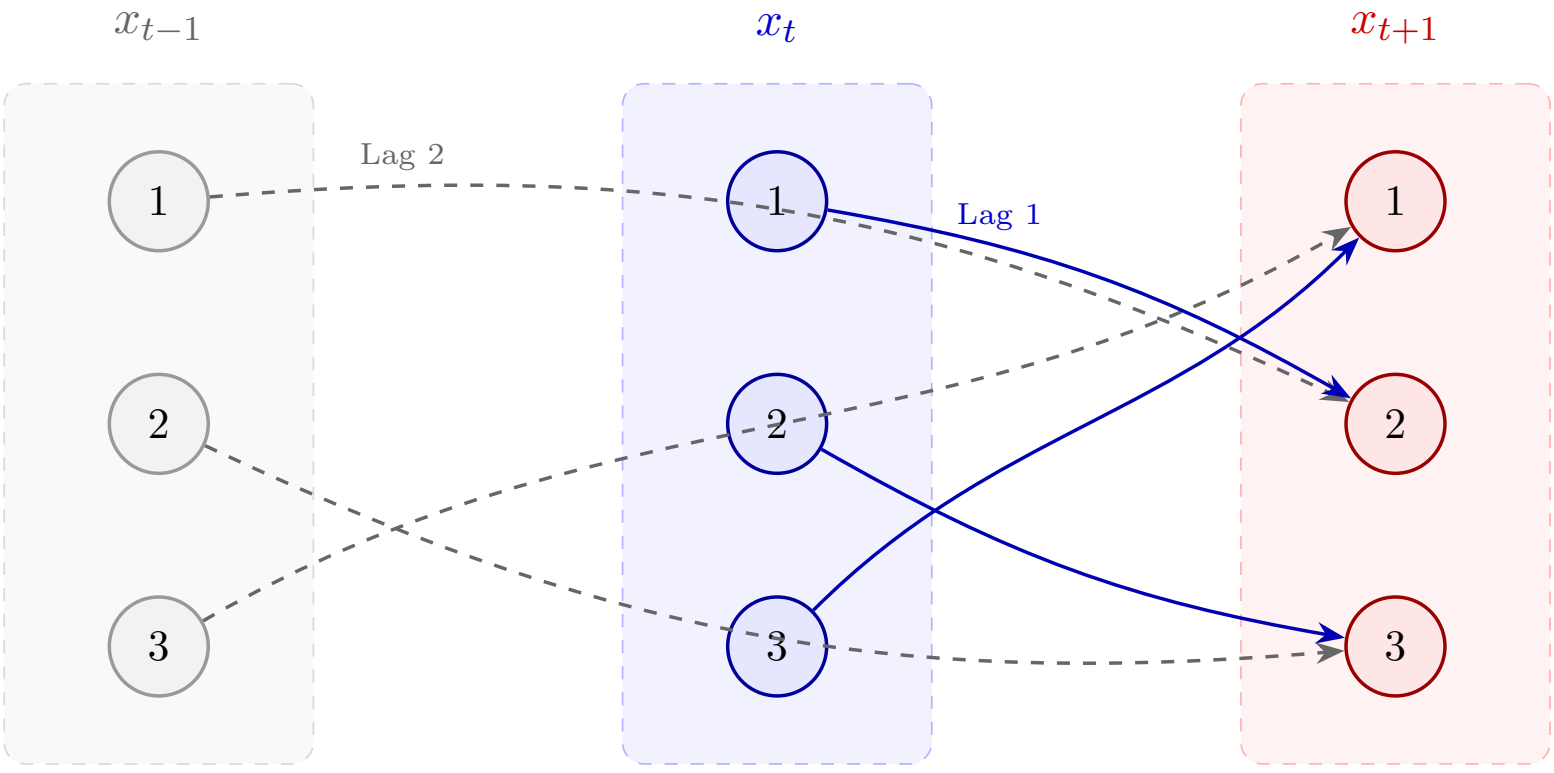
\begin{figure}
\centering
\resizebox{0.62\textwidth}{!}{%
\begin{tikzpicture}[
    >=Stealth,
    vtx_past/.style={circle, draw=gray!80, fill=gray!10, thick, minimum size=8mm, inner sep=0pt, font=\bfseries},
    vtx_pres/.style={circle, draw=blue!60!black, fill=blue!10, thick, minimum size=8mm, inner sep=0pt, font=\bfseries},
    vtx_fut/.style={circle, draw=red!60!black, fill=red!10, thick, minimum size=8mm, inner sep=0pt, font=\bfseries},
    lag2_edge/.style={->, thick, dashed, draw=gray!80!black},
    lag1_edge/.style={->, thick, draw=blue!70!black},
    layer_box/.style={rectangle, rounded corners=5pt, dashed, minimum width=2.5cm, minimum height=5.5cm}
]

\node[layer_box, fill=gray!5, draw=gray!30] (box_a) at (0, 0) {};
\node[layer_box, fill=blue!5, draw=blue!30] (box_b) at (5, 0) {};
\node[layer_box, fill=red!5, draw=red!30] (box_c) at (10, 0) {};

\node[font=\large\bfseries, text=gray!80!black] at (0, 3.2) {\(x_{t-1}\)};
\node[font=\large\bfseries, text=blue!80!black] at (5, 3.2) {\(x_t\)};
\node[font=\large\bfseries, text=red!80!black] at (10, 3.2) {\(x_{t+1}\)};

\node[vtx_past] (a1) at (0, 1.8) {\(1\)};
\node[vtx_past] (a2) at (0, 0) {\(2\)};
\node[vtx_past] (a3) at (0, -1.8) {\(3\)};

\node[vtx_pres] (b1) at (5, 1.8) {\(1\)};
\node[vtx_pres] (b2) at (5, 0) {\(2\)};
\node[vtx_pres] (b3) at (5, -1.8) {\(3\)};

\node[vtx_fut] (c1) at (10, 1.8) {\(1\)};
\node[vtx_fut] (c2) at (10, 0) {\(2\)};
\node[vtx_fut] (c3) at (10, -1.8) {\(3\)};

\draw[lag2_edge] (a1) to[bend left=15]
node[pos=0.15, above, font=\scriptsize, text=gray!80!black] {Lag 2} (c2);
\draw[lag2_edge] (a2) to[bend right=15] (c3);
\draw[lag2_edge] (a3) to[out=30, in=210] (c1);

\draw[lag1_edge] (b1) to[bend left=10]
node[pos=0.3, above, font=\scriptsize, text=blue!80!black] {Lag 1} (c2);
\draw[lag1_edge] (b2) to[bend right=10] (c3);
\draw[lag1_edge] (b3) to[out=45, in=225] (c1);

\end{tikzpicture}%
}
\caption{Lag-resolved predictive connections in a three-channel VAR(2)
model. The columns represent \(x_{t-1}\), \(x_t\), and \(x_{t+1}\).
Solid and dashed arrows indicate selected coefficients from
\(A_1^{(k)}\) and \(A_2^{(k)}\), respectively. The additive residual
term is omitted. The full companion graph additionally contains
deterministic memory-shift edges and is defined in
\Cref{sec:graphs}.}
\label{fig:var2_graph}
\end{figure}

The companion graph contains two types of edges. Those arising
from the lag operators describe fitted predictive interactions,
while the deterministic shifts merely retain the channel history.
A directed cycle in this graph describes a possible feedback
route returning to a channel-delay coordinate. Whether the
associated response decays or persists depends on the fitted
coefficients.
\Cref{fig:var2_graph} illustrates the lag-dependent contributions
in a VAR(2) update. The full graph is constructed in \Cref{sec:graphs}.

\subsection{Multi-step evolution and spectral stability}
\label{ssec:multistep_stability}

We now turn to the evolution generated by a fitted operator. It
is useful to distinguish activity propagated from an initial state
from activity attributable to subsequent residual inputs. The
companion representation gives an exact formula for both
contributions.

\begin{definition}[Single-window propagation operator]
\label{def:single_window_propagation_operator}
\uses{def:companion}
For a fixed window \(W_k\), define
\[
  \Phi_{\mathbf A}^{(k)}(h)
  =
  \big(\mathbf A^{(k)}\big)^h,
  \qquad
  h\in\Z_{\ge0},
\]
with \(\Phi_{\mathbf A}^{(k)}(0)=I_{pn}\).

Whenever all \(h\) one-step transitions are assigned to \(W_k\),
this operator describes homogeneous propagation under the fitted
dynamics over those transitions. If the horizon extends into
transitions assigned to another window, the same power instead
describes a frozen-window continuation, in which
\(\mathbf A^{(k)}\) is held fixed beyond its fitted window.
Propagation under changing fitted operators is treated in
\Cref{ssec:across_window_transition_operators}.
\end{definition}

\begin{proposition}[Multi-step evolution]
\label{prop:multistep}
\uses{def:companion, def:single_window_propagation_operator}
Let \(h\ge1\) be an integer and suppose that
\[
  X_{t+r+1}
  =
  \mathbf A^{(k)}X_{t+r}+E_{t+r+1},
  \qquad
  r=0,\ldots,h-1.
\]
Then
\[
  X_{t+h}
  =
  \Phi_{\mathbf A}^{(k)}(h)X_t
  +
  \sum_{r=1}^{h}
  \Phi_{\mathbf A}^{(k)}(h-r)E_{t+r}.
\]
The first term is the propagated initial state, while each term
in the sum is a residual propagated through the remaining updates.
If the residuals vanish over these updates, then
\[
  X_{t+h}
  =
  \Phi_{\mathbf A}^{(k)}(h)X_t.
\]
\end{proposition}

\begin{proof}
The formula for \(h=1\) is the companion recurrence.
Suppose that it holds for \(h\) and that the next update uses
the same operator. Substituting into that update gives
\[
\begin{aligned}
  X_{t+h+1}
  &=
  \mathbf A^{(k)}
  \left(
    \Phi_{\mathbf A}^{(k)}(h)X_t
    +
    \sum_{r=1}^{h}
    \Phi_{\mathbf A}^{(k)}(h-r)E_{t+r}
  \right)
  +
  E_{t+h+1},
  \\
  &=
  \Phi_{\mathbf A}^{(k)}(h+1)X_t
  +
  \sum_{r=1}^{h+1}
  \Phi_{\mathbf A}^{(k)}(h+1-r)E_{t+r}.
\end{aligned}
\]
The result follows by induction.
\uses{def:companion, def:single_window_propagation_operator}
\end{proof}

\begin{figure}
\centering
\resizebox{0.62\textwidth}{!}{%
\begin{tikzpicture}[
    font=\small,
    >=Stealth,
    state/.style={
        rectangle,
        rounded corners=3pt,
        draw,
        minimum height=8mm,
        minimum width=12mm,
        fill=blue!5,
        font=\bfseries
    },
    noise/.style={
        circle,
        draw=gray,
        dashed,
        fill=gray!5,
        inner sep=1pt,
        minimum size=7mm
    },
    trans/.style={->, thick},
    noise_trans/.style={->, dashed, thick, gray!80!black}
]

\filldraw[
    fill=blue!2,
    draw=blue!40,
    dashed,
    thick,
    rounded corners
] (-1.5,-2.8) rectangle (10.5,2.6);

\node[
    anchor=north west,
    font=\bfseries,
    text=blue!80!black
] at (-1.5,2.6)
{Window \(W_k\) with fixed coefficients};

\node[state] (X0) at (0,0) {\(X_t\)};
\node[state] (X1) at (2.5,0) {\(X_{t+1}\)};
\node[state] (X2) at (5.0,0) {\(X_{t+2}\)};
\node (dots) at (7.0,0) {\(\cdots\,\)};
\node[state] (Xh) at (9.0,0) {\(X_{t+h}\)};

\node[noise] (E1) at (2.5,1.6) {\(E_{t+1}\)};
\node[noise] (E2) at (5.0,1.6) {\(E_{t+2}\)};
\node[noise] (Eh) at (9.0,1.6) {\(E_{t+h}\)};

\draw[trans, blue!70!black]
    (X0) -- node[above] {\(\mathbf A^{(k)}\)} (X1);

\draw[trans, blue!70!black]
    (X1) -- node[above] {\(\mathbf A^{(k)}\)} (X2);

\draw[trans, blue!70!black]
    (X2) -- node[above] {\(\mathbf A^{(k)}\)} (dots);

\draw[trans, blue!70!black]
    (dots) -- node[above] {\(\mathbf A^{(k)}\)} (Xh);

\draw[noise_trans] (E1) -- (X1);
\draw[noise_trans] (E2) -- (X2);
\draw[noise_trans] (Eh) -- (Xh);

\draw[->, thick, blue!80!black]
    (X0.south)
    to[bend right=20]
    node[
        below,
        align=center,
        font=\small\bfseries
    ]
    {Initial-state contribution\\
     \(\Phi_{\mathbf A}^{(k)}(h)X_t
     =
     (\mathbf A^{(k)})^hX_t\)}
    (Xh.south);

\end{tikzpicture}%
}
\caption{Multi-step evolution under the fixed companion operator
\(\mathbf A^{(k)}\). The lower arrow represents the propagated
initial state. Residuals enter at successive updates and contribute
to the final state through the remaining operator powers.}
\label{fig:multistep_evolution_single}
\end{figure}
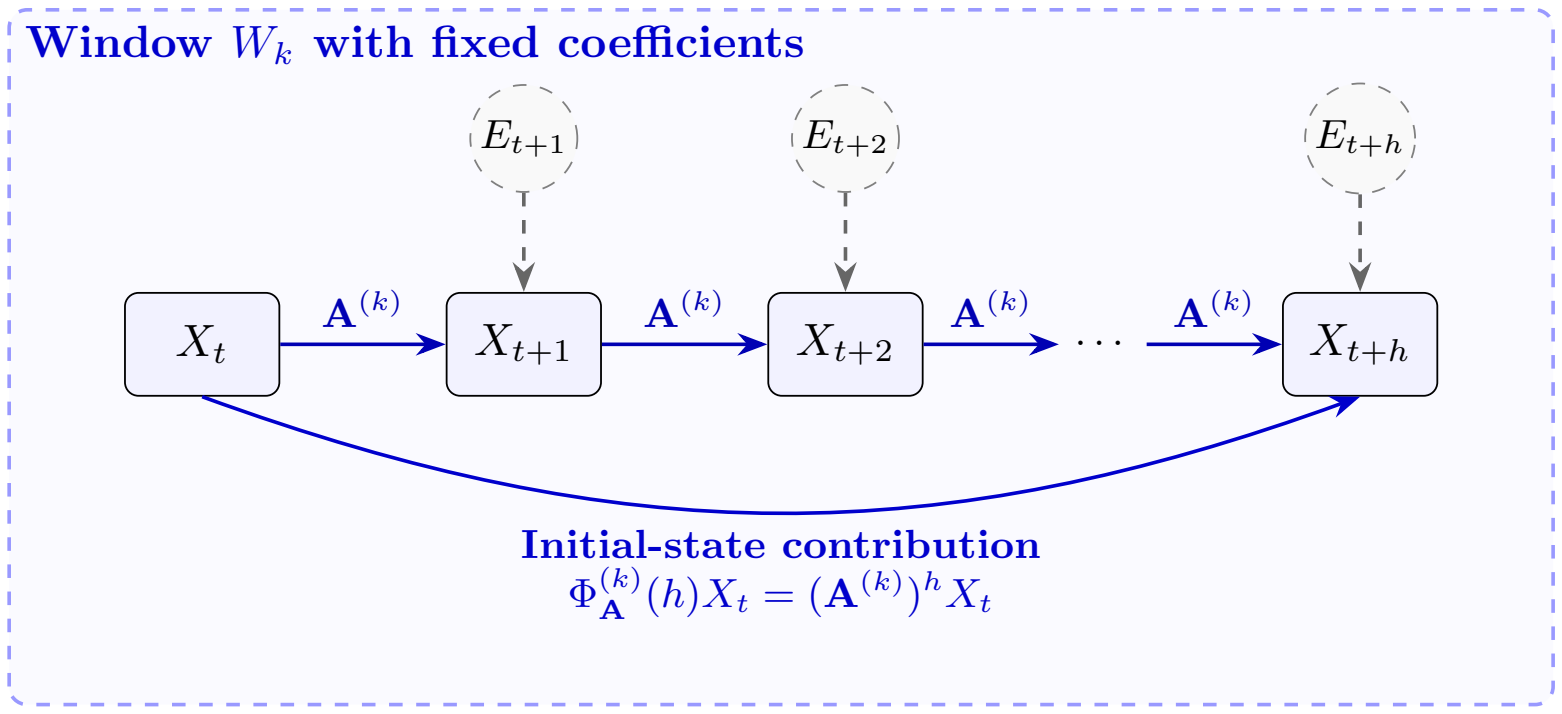

The homogeneous term isolates the propagation of a prescribed
initial state in the absence of further residual input. In later
sections, its restriction to specified source and target coordinates
will be used to study transmission between recurrent modules and
responses to prescribed perturbations.

\begin{definition}[Spectral radius of the companion operator]
\label{def:spectral_radius}
\uses{def:companion}
The spectral radius of \(\mathbf A^{(k)}\) is
\[
  \rho\big(\mathbf A^{(k)}\big)
  =
  \max_{\lambda\in\Spec(\mathbf A^{(k)})}
  |\lambda|.
\]
\end{definition}

The spectral radius governs the asymptotic behaviour of the
homogeneous system obtained by holding \(\mathbf A^{(k)}\) fixed
indefinitely. This is a property of the frozen-window model, rather
than a claim about the asymptotic evolution of the actual EEG
recording.

\begin{proposition}[Schur stability criterion]
\label{prop:schur_stability}
\uses{def:companion, def:spectral_radius}
The origin of the homogeneous frozen-window system
\[
  X_{t+1}
  =
  \mathbf A^{(k)}X_t,
\]
is asymptotically stable if and only if
\[
  \rho\big(\mathbf A^{(k)}\big)<1.
\]
Equivalently, every eigenvalue of \(\mathbf A^{(k)}\)
lies strictly inside the complex unit disk.
\end{proposition}

\begin{proof}
For a finite-dimensional linear system, asymptotic stability
of the origin is equivalent to
\[
  \big(\mathbf A^{(k)}\big)^h\longrightarrow0
  \qquad\text{as }h\to\infty.
\]
If these powers converge to zero, then for every complex
eigenvector \(v\) with eigenvalue \(\lambda\),
\[
  \big(\mathbf A^{(k)}\big)^h v
  =
  \lambda^h v
  \longrightarrow0.
\]
Hence every eigenvalue satisfies \(|\lambda|<1\).

Conversely, suppose that every eigenvalue has modulus less
than one and consider the complex Jordan form of
\(\mathbf A^{(k)}\). Powers of a Jordan block with nonzero
eigenvalue \(\lambda\) have entries given by polynomials in
\(h\) multiplied by \(\lambda^h\). These entries tend to zero.
Blocks with eigenvalue zero are nilpotent and therefore also
have powers tending to zero. It follows that
\(\big(\mathbf A^{(k)}\big)^h\to0\).
\uses{def:spectral_radius}
\end{proof}

When \(\rho(\mathbf A^{(k)})=1\), the homogeneous system is
not asymptotically stable. All its trajectories remain bounded
if and only if every eigenvalue on the unit circle is
semisimple, meaning that its Jordan blocks have size one.
Otherwise, some trajectories exhibit polynomial growth.
Thus the spectral radius characterizes asymptotic stability,
while the Jordan structure determines boundedness at the
stability boundary. 

\begin{figure}
\centering
\resizebox{0.62\textwidth}{!}{%
\begin{tikzpicture}[
    >=Stealth,
    eig_unstable/.style={
        circle,
        fill=red!80!black,
        inner sep=2pt
    },
    eig_stable/.style={
        circle,
        fill=blue!60!black,
        inner sep=1.8pt
    }
]

\filldraw[
    fill=blue!5,
    draw=blue!60,
    thick,
    dashed
] (0,0) circle (3cm);

\draw[->, thick, gray!80]
    (-4.5,0) -- (4.5,0)
    node[right, text=black] {\(\operatorname{Re}(\lambda)\)};

\draw[->, thick, gray!80]
    (0,-4.5) -- (0,4.5)
    node[above, text=black] {\(\operatorname{Im}(\lambda)\)};

\node[
    blue!80!black,
    fill=white,
    inner sep=1pt,
    font=\small\bfseries
] at (2.12,2.12)
{\(|\lambda|=1\)};

\node[
    font=\small\bfseries,
    text=blue!70!black,
    align=center
] at (-1.3,-1.3)
{Stable region\\\(|\lambda|<1\)};

\node[
    font=\small\bfseries,
    text=red!70!black,
    align=center
] at (3.5,-3.5)
{Instability region\\\(|\lambda|>1\)};

\node[eig_stable] at (1.5,1.8) {};
\node[eig_stable] at (1.5,-1.8) {};
\node[eig_stable] at (-2.0,0.5) {};
\node[eig_stable] at (-2.0,-0.5) {};
\node[eig_stable] at (0.8,0) {};
\node[eig_stable] at (-0.5,2.4) {};
\node[eig_stable] at (-0.5,-2.4) {};

\node[eig_unstable] (u1) at (3.4,1.2) {};
\node[eig_unstable] at (3.4,-1.2) {};

\draw[->, thick, red!80!black]
    (0,0) -- (u1)
    node[
        midway,
        above left=-2pt,
        font=\small\bfseries,
        fill=white,
        inner sep=1pt
    ]
    {\(\rho(\mathbf A^{(k)})>1\)};

\end{tikzpicture}%
}
\caption{Schur stability in the complex plane. Asymptotic stability
requires every eigenvalue of the companion operator to lie strictly
inside the dashed unit circle. The red conjugate pair lies outside
this circle, so the illustrated operator satisfies
\(\rho(\mathbf A^{(k)})>1\).}
\label{fig:schur_criterion}
\end{figure}
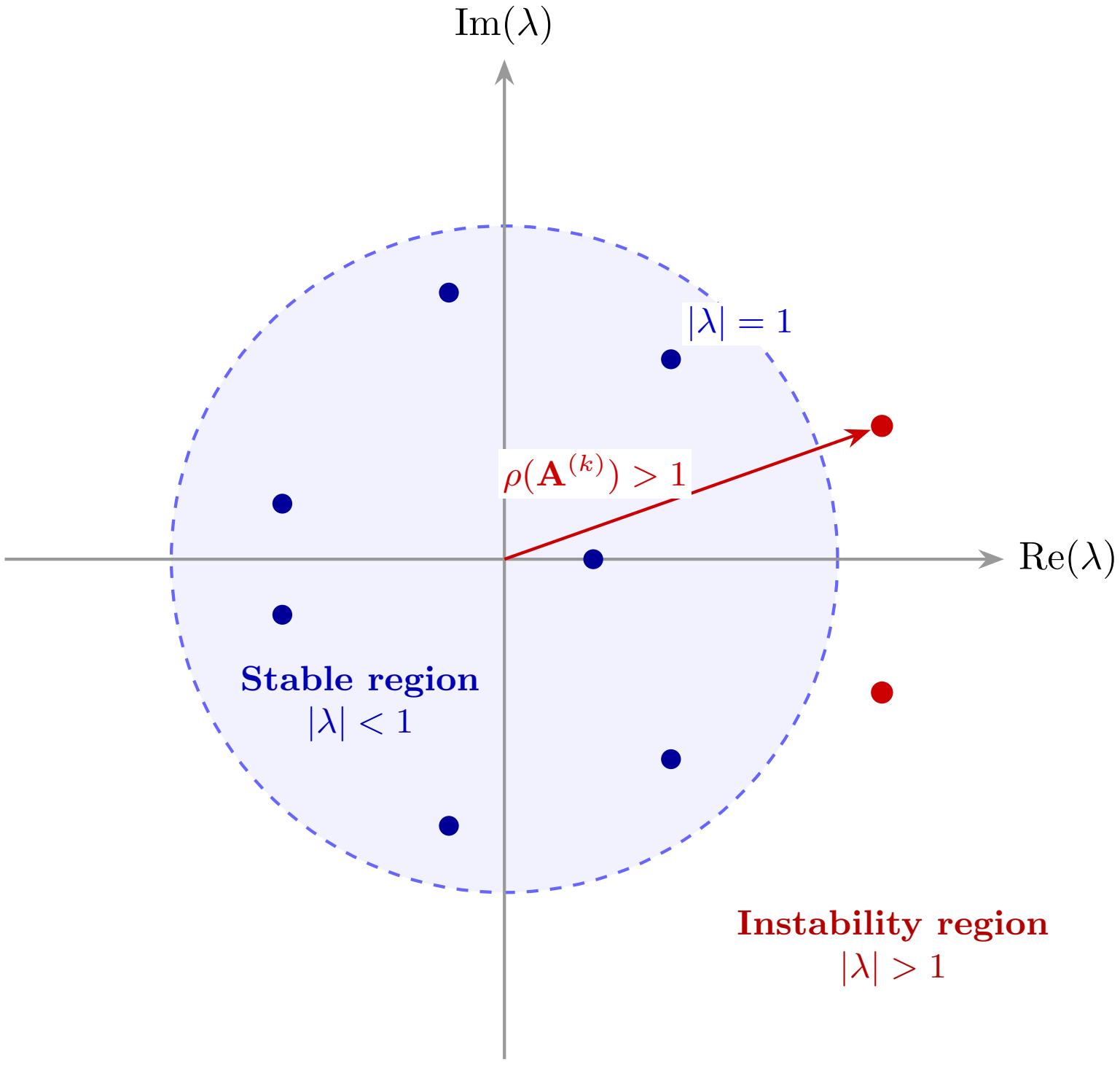

A stable homogeneous system need not produce a small observed
response when it is subject to persistent residual input. The next
result makes this distinction precise. We use the Euclidean norm
on the delay-state space and its induced operator norm.

\begin{corollary}[Homogeneous stability and bounded residual input]
\label{cor:intrinsic_forced_stability}
\uses{def:companion, def:spectral_radius}
Consider the frozen-window recurrence with
\(\mathbf A^{(k)}\) held fixed for all future updates.

If \(E\equiv0\) and \(\rho(\mathbf A^{(k)})<1\), then
\(X_{t+h}\to0\) for every initial state. If \(E\equiv0\)
and \(\rho(\mathbf A^{(k)})>1\), there exists a real
initial state for which
\[
  \|X_{t+h}\|\longrightarrow\infty.
\]

Suppose that \(\rho(\mathbf A^{(k)})<1\). For every
\(\alpha\) satisfying
\[
  \rho(\mathbf A^{(k)})<\alpha<1,
\]
there exists \(C_\alpha\ge1\), depending on
\(\mathbf A^{(k)}\) and \(\alpha\), such that
\[
  \left\|\big(\mathbf A^{(k)}\big)^h\right\|_{\mathrm{op}}
  \le
  C_\alpha\alpha^h
  \qquad
  \text{for every }h\in\Z_{\ge0}.
\]
Consequently, for any residual sequence and every integer
\(h\ge1\),
\[
  \|X_{t+h}\|
  \le
  C_\alpha\alpha^h\|X_t\|
  +
  C_\alpha
  \sum_{r=1}^{h}
  \alpha^{h-r}\|E_{t+r}\|.
\]
If \(\|E_{t+r}\|\le B\) for every \(r\ge1\), then
\[
  \|X_{t+h}\|
  \le
  C_\alpha\alpha^h\|X_t\|
  +
  \frac{C_\alpha B(1-\alpha^h)}{1-\alpha},
\]
and therefore
\[
  \limsup_{h\to\infty}\|X_{t+h}\|
  \le
  \frac{C_\alpha B}{1-\alpha}.
\]
\end{corollary}

\begin{proof}
The homogeneous decay statement follows from
\Cref{prop:schur_stability}.
If an eigenvalue of modulus greater than one is real,
a corresponding nonzero real eigenvector gives a diverging
homogeneous trajectory. If it is nonreal, the real and
imaginary parts of an eigenvector span a real invariant
plane. On this plane, the operator is similar to a rotation
combined with multiplication by the eigenvalue modulus.
A nonzero initial state in this plane therefore gives
a trajectory whose norm tends to infinity.

For the power estimate, Gelfand's formula gives
\[
  \lim_{h\to\infty}
  \left\|\big(\mathbf A^{(k)}\big)^h
  \right\|_{\mathrm{op}}^{1/h}
  =
  \rho(\mathbf A^{(k)}).
\]
For any \(\alpha\) strictly between this spectral radius
and one, there exists \(N\ge1\) such that
\[
  \left\|\big(\mathbf A^{(k)}\big)^h
  \right\|_{\mathrm{op}}
  \le
  \alpha^h
  \qquad
  \text{for }h\ge N.
\]
Define
\[
  C_\alpha
  =
  \max\left\{
    1,
    \max_{0\le j<N}
    \frac{
      \left\|\big(\mathbf A^{(k)}\big)^j
      \right\|_{\mathrm{op}}
    }{\alpha^j}
  \right\}.
\]
The claimed power estimate then holds for every
nonnegative integer \(h\).

Applying this estimate to the multi-step formula in
\Cref{prop:multistep} gives the residual-input
bound. If every residual has norm at most \(B\), the identity
\[
  \sum_{r=1}^{h}\alpha^{h-r}
  =
  \frac{1-\alpha^h}{1-\alpha},
\]
gives the stated finite-horizon estimate.
Taking the limit superior proves the final assertion.
\uses{prop:schur_stability, prop:multistep, def:spectral_radius}
\end{proof}

Schur stability does not imply that the state norm decreases at
every update. A nonnormal companion operator may amplify some
initial perturbations before their responses eventually decay.
The constant \(C_\alpha\) accommodates this behaviour and need
not be close to one. Thus a fitted network may permit substantial
finite-time amplification even when all its eigenvalues lie
strictly inside the unit disk. Conversely, persistent residual
input may sustain activity in a stable fitted network. This distinction motivates the separate study of asymptotic
stability, transient amplification and residual-driven activity
during the course of a seizure.

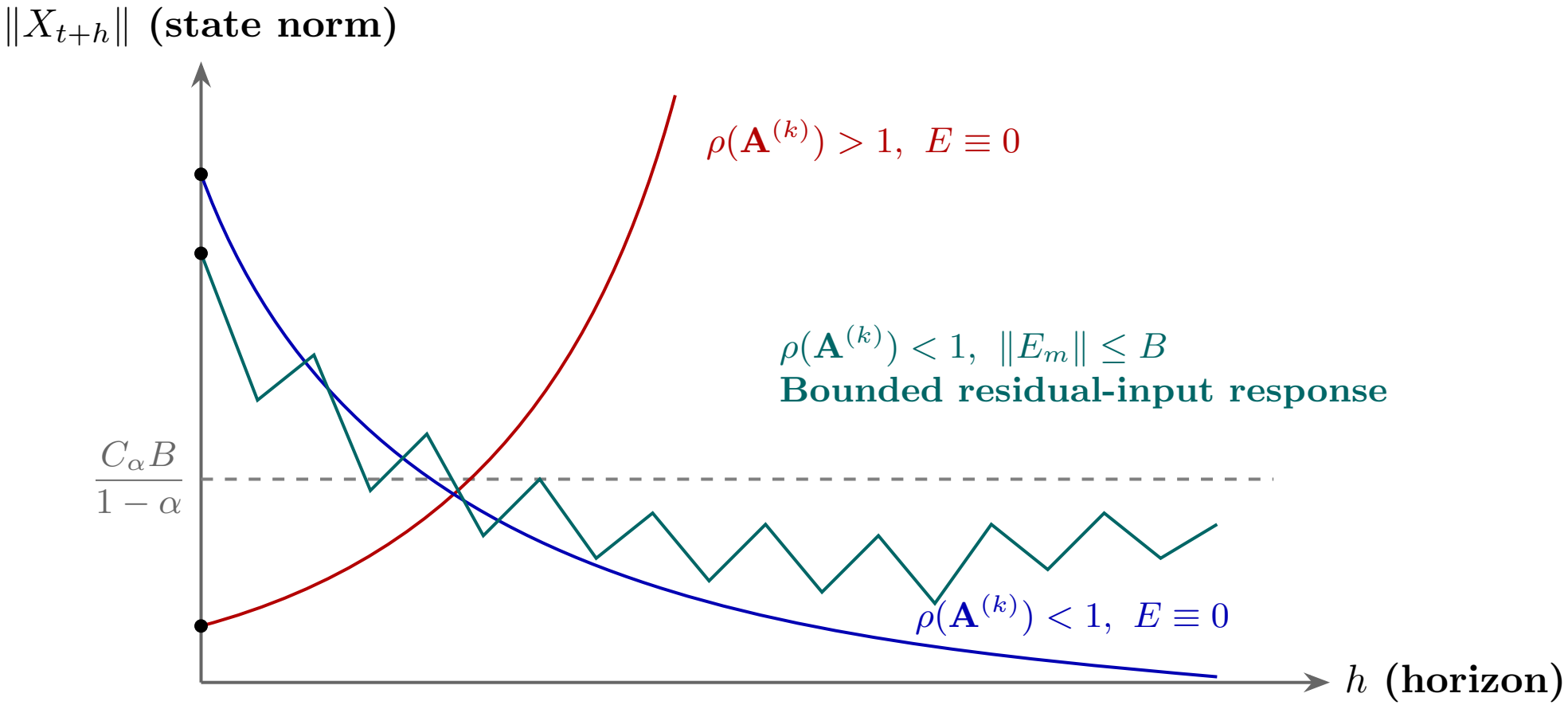
\begin{figure}
\centering
\resizebox{0.8\textwidth}{!}{%
\begin{tikzpicture}[
    >=Stealth,
    font=\small
]

\draw[->, thick, gray!80!black]
    (0,0) -- (10,0)
    node[right, font=\bfseries, text=black]
    {\(h\) (horizon)};

\draw[->, thick, gray!80!black]
    (0,0) -- (0,5.5)
    node[above, font=\bfseries, text=black]
    {\(\|X_{t+h}\|\) (state norm)};

\draw[dashed, thick, gray]
    (0,1.8) -- (9.5,1.8);

\node[
    left,
    font=\small\bfseries,
    text=gray!80!black
] at (0,1.8)
{\(\displaystyle\frac{C_\alpha B}{1-\alpha}\)};

\draw[thick, red!70!black]
    (0,0.5)
    to[out=15,in=255]
    (4.2,5.2);

\node[
    anchor=west,
    font=\small\bfseries,
    text=red!70!black
] at (4.35,4.8)
{\(\rho(\mathbf A^{(k)})>1,\ E\equiv0\)};

\draw[thick, blue!70!black]
    (0,4.5)
    to[out=-70,in=175]
    (9,0.05);

\node[
    anchor=west,
    font=\small\bfseries,
    text=blue!70!black
] at (6.2,0.6)
{\(\rho(\mathbf A^{(k)})<1,\ E\equiv0\)};

\draw[thick, teal!80!black]
    (0,3.8) --
    (0.5,2.5) --
    (1.0,2.9) --
    (1.5,1.7) --
    (2.0,2.2) --
    (2.5,1.3) --
    (3.0,1.8) --
    (3.5,1.1) --
    (4.0,1.5) --
    (4.5,0.9) --
    (5.0,1.4) --
    (5.5,0.8) --
    (6.0,1.3) --
    (6.5,0.7) --
    (7.0,1.4) --
    (7.5,1.0) --
    (8.0,1.5) --
    (8.5,1.1) --
    (9.0,1.4);

\node[
    anchor=west,
    font=\small\bfseries,
    text=teal!80!black,
    align=left
] at (5.0,2.8)
{\(\rho(\mathbf A^{(k)})<1,\ \|E_m\|\le B\)\\
Bounded residual-input response};

\filldraw[black] (0,0.5) circle (1.5pt);
\filldraw[black] (0,4.5) circle (1.5pt);
\filldraw[black] (0,3.8) circle (1.5pt);

\end{tikzpicture}%
}
\caption{Schematic homogeneous and residual-driven responses
under fixed companion operators. The red curve illustrates
possible homogeneous divergence when
\(\rho(\mathbf A^{(k)})>1\). The blue curve illustrates
homogeneous decay when \(\rho(\mathbf A^{(k)})<1\),
although such decay need not be monotone. The green curve
illustrates a bounded response under Schur-stable dynamics
and uniformly bounded residual input. The dashed line marks
the upper bound on the limit superior for the bounded-input
response from \Cref{cor:intrinsic_forced_stability}.
The finite-horizon estimate also includes the contribution
of the initial state.}
\label{fig:intrinsic_vs_residual}
\end{figure}

For any fixed finite horizon covered by the available data,
the realized residual sequence has a finite bound
\[
  B_h
  =
  \max_{1\le r\le h}\|E_{t+r}\|.
\]
When \(\rho(\mathbf A^{(k)})<1\), substituting \(B_h\)
for \(B\) gives the corresponding finite-horizon estimate.
The infinite-horizon conclusion instead requires a single
bound valid for all future residuals in the frozen-window
continuation. Boundedness over a finite recording alone
does not establish such a bound.

\subsection{Across-window transition operators}
\label{ssec:across_window_transition_operators}

The preceding constructions concern the dynamics associated with
a single fitted window. To describe the evolution through several
windows, we keep the channel dimension \(n\), lag order \(p\),
channel ordering and coordinate convention fixed. All companion
operators then act on the same space \(\R^{pn}\). The delay state
is carried across window boundaries without resetting its history.

The windows \(W_1,\ldots,W_K\) are indexed in chronological
order. An eligible transition index \(t\) is one for which
the samples defining \(X_t\) and \(X_{t+1}\) are available.
These indices include transitions across window boundaries.
The sets \(\mathcal J_k\) defined in \Cref{ssec:local}
restrict the observations used for local estimation, while
the propagation model also specifies how the fitted operators
are applied at boundaries.

For each eligible \(t\), let \(\kappa(t)\) be the unique
window index satisfying
\[
  t\Delta t\in W_{\kappa(t)}.
\]
The transition from \(X_t\) to \(X_{t+1}\) is assigned to
this window, and we define
\[
  \mathbf A_t
  =
  \mathbf A^{(\kappa(t))}.
\]
The half-open partition makes this assignment unique, and
the chronological ordering of the windows makes \(\kappa(t)\)
nondecreasing. The resulting fitted switching model is
\[
  X_{t+1}
  =
  \mathbf A_tX_t+E_{t+1},
\]
where the residual at each transition is defined using its
assigned operator.

An important point is that each fitted operator acts at the sampling
scale, not at the window scale. Propagation over several windows
therefore depends both on their chronological order and on the
number of sample-to-sample updates assigned to each window.

\begin{definition}[Exact sample-level transition operator]
\label{def:exact_transition_operator}
\uses{def:companion, def:single_window_propagation_operator, def:window}
Let \(X_{t_0}\) be an available initial delay state and let
\(h\in\Z_{\ge0}\), with every required transition
\(t_0,\ldots,t_0+h-1\) eligible. Define
\[
  \Phi_{\mathbf A}(t_0,0)
  =
  I_{pn},
\]
and, for \(h\ge1\),
\[
  \Phi_{\mathbf A}(t_0,h)
  =
  \mathbf A_{t_0+h-1}
  \mathbf A_{t_0+h-2}
  \cdots
  \mathbf A_{t_0}.
\]
This is the exact homogeneous transition operator of the
specified fitted switching model over \(h\) sampling
intervals. If every update is assigned to the same window
\(W_k\), then
\[
  \Phi_{\mathbf A}(t_0,h)
  =
  \big(\mathbf A^{(k)}\big)^h
  =
  \Phi_{\mathbf A}^{(k)}(h).
\]
\end{definition}

\begin{proposition}[Across-window evolution and composition]
\label{prop:across_window_evolution}
\uses{def:exact_transition_operator, def:companion}
For every admissible horizon \(h\), the delay state satisfies
\[
  X_{t_0+h}
  =
  \Phi_{\mathbf A}(t_0,h)X_{t_0}
  +
  \sum_{r=1}^{h}
  \Phi_{\mathbf A}(t_0+r,h-r)E_{t_0+r},
\]
where the sum is empty when \(h=0\).

For nonnegative integers \(h_1,h_2\) for which the combined
horizon is admissible, the transition operators satisfy
\[
  \Phi_{\mathbf A}(t_0,h_1+h_2)
  =
  \Phi_{\mathbf A}(t_0+h_1,h_2)
  \Phi_{\mathbf A}(t_0,h_1).
\]
\end{proposition}

\begin{proof}
The evolution formula holds at \(h=0\). Substitution into
the next update proves the induction step using
\[
  \Phi_{\mathbf A}(s,q+1)
  =
  \mathbf A_{s+q}\Phi_{\mathbf A}(s,q).
\]
Each residual is therefore multiplied by the operators
governing the updates after its insertion.

The composition identity follows by splitting the ordered
product after its first \(h_1\) updates. The factors for
the subsequent \(h_2\) updates multiply the earlier product
from the left.
\uses{def:exact_transition_operator}
\end{proof}

The exact transition operator can also be written by grouping
consecutive updates assigned to the same window. For an
admissible horizon with \(h\ge1\), define
\[
  r_j(t_0,h)
  =
  \left|
    \left\{
      s\in\{t_0,\ldots,t_0+h-1\}
      \,\middle|\,
      \kappa(s)=j
    \right\}
  \right|,
  \qquad
  j=1,\ldots,K.
\]
Thus \(r_j(t_0,h)\) counts transitions assigned to \(W_j\),
and
\[
  \sum_{j=1}^{K}r_j(t_0,h)=h.
\]
The counts include only the updates within the specified
horizon, so the definition also covers horizons that begin
or end partway through a window.

\begin{proposition}[Window-compressed form of the exact transition operator]
\label{prop:window_compressed_transition}
\uses{def:exact_transition_operator, def:window}
Let \(h\ge1\), and define
\[
  k=\kappa(t_0),
  \qquad
  m=\kappa(t_0+h-1)-k+1.
\]
Then
\[
  \Phi_{\mathbf A}(t_0,h)
  =
  \big(\mathbf A^{(k+m-1)}\big)^{r_{k+m-1}(t_0,h)}
  \cdots
  \big(\mathbf A^{(k)}\big)^{r_k(t_0,h)}.
\]
We denote the right-hand side by
\[
  \Phi_{\mathbf A}^{\mathrm{win}}(k,m;t_0,h),
\]
when this exact grouping by windows is used explicitly.
A factor with exponent zero is interpreted as \(I_{pn}\).
\end{proposition}

\begin{proof}
Since \(\kappa\) is nondecreasing, all updates assigned to
a given window occur consecutively in the ordered product.
The \(r_j(t_0,h)\) factors associated with \(W_j\) are
all equal to \(\mathbf A^{(j)}\), so they combine into
\[
  \big(\mathbf A^{(j)}\big)^{r_j(t_0,h)}.
\]
Grouping these consecutive factors preserves their order.
The earliest window contributes the rightmost block and
the latest window contributes the leftmost block.
Any window with zero assigned updates contributes the
identity.
\uses{def:exact_transition_operator}
\end{proof}

The preceding expression is an exact regrouping of the sample-level
product. It should not be confused with the product obtained by
applying each fitted operator once, independently of the duration
of its window. We retain the latter construction only for
comparisons explicitly indexed by windows.

\begin{definition}[Coarse window-indexed comparison operator]
\label{def:coarse_transition_operator}
\uses{def:companion, def:window}
For integers \(k,m\) satisfying
\[
  1\le k\le K,
  \qquad
  1\le m\le K-k+1,
\]
define
\[
  \Psi_{\mathbf A}(k,m)
  =
  \mathbf A^{(k+m-1)}
  \mathbf A^{(k+m-2)}
  \cdots
  \mathbf A^{(k)}.
\]
The product contains one factor for each of the \(m\)
consecutive windows, with
\(\Psi_{\mathbf A}(k,1)=\mathbf A^{(k)}\).
\end{definition}

For a horizon spanning the corresponding block of windows,
the condition
\[
  r_j(t_0,h)=1,
  \qquad
  j=k,\ldots,k+m-1,
\]
implies \(h=m\) and
\[
  \Psi_{\mathbf A}(k,m)
  =
  \Phi_{\mathbf A}^{\mathrm{win}}(k,m;t_0,h)
  =
  \Phi_{\mathbf A}(t_0,h).
\]
This condition is sufficient but is not necessary for equality
for a particular collection of fitted operators.

For example, take \(p=2\) and
\[
  A_1^{(k)}=I_n,
  \qquad
  A_2^{(k)}=0.
\]
The associated companion operator is
\[
  \mathbf A^{(k)}
  =
  \begin{pmatrix}
    I_n & 0\\
    I_n & 0
  \end{pmatrix},
  \qquad
  \big(\mathbf A^{(k)}\big)^2
  =
  \mathbf A^{(k)}.
\]
If two consecutive updates are assigned to \(W_k\), then
\[
  \Phi_{\mathbf A}(t_0,2)
  =
  \big(\mathbf A^{(k)}\big)^2
  =
  \mathbf A^{(k)}
  =
  \Psi_{\mathbf A}(k,1),
\]
although \(r_k(t_0,2)=2\). More generally, idempotence or
other algebraic relations can produce equality between
the two products for particular operators and horizons.

In general, \(\Psi_{\mathbf A}(k,m)\) does not describe propagation
over the sampled duration of the windows. For a specified sample-level
horizon we use \(\Phi_{\mathbf A}(t_0,h)\) or its exact grouped form.
The propagation convention \(\mathfrak P\) in
\Cref{def:admissible_analysis_specification} records which
construction is used. For exact propagation, the initial sample
and the horizon determine the transition counts, so that
\(\Phi_{\mathbf A}^{\mathrm{win}}(k,m;t_0,h)\) is an alternative
expression for the same transition, not a different propagation
rule.

In all these products the earliest operator acts first and hence
appears on the right. The order of the factors matters in general.
Moreover, Schur stability of every individual fitted operator does
not guarantee asymptotic stability of an indefinitely continued
switching model. The stability of a collection of frozen-window
systems and that of their successive composition are distinct
questions.

\begin{figure}
\centering
\resizebox{0.8\textwidth}{!}{%
\begin{tikzpicture}[
    >=Stealth,
    opblock/.style={
        rectangle,
        rounded corners=4pt,
        draw,
        thick,
        minimum width=2.4cm,
        minimum height=1.6cm,
        align=center,
        font=\Large\bfseries
    },
    wk/.style={
        opblock,
        fill=blue!5,
        draw=blue!60!black,
        text=blue!80!black
    },
    wk1/.style={
        opblock,
        fill=teal!5,
        draw=teal!60!black,
        text=teal!80!black
    },
    wkm/.style={
        opblock,
        fill=red!5,
        draw=red!60!black,
        text=red!80!black
    },
    arr/.style={
        ->,
        thick,
        gray!80!black
    },
    state/.style={
        font=\large\bfseries
    }
]

\node[wk] (A1) at (0,0)
{\(\mathbf A^{(k)}\)};

\node[wk1] (A2) at (4.5,0)
{\(\mathbf A^{(k+1)}\)};

\node[font=\Huge, text=gray!60] (dots) at (8,0)
{\(\cdots\,\)};

\node[wkm] (Am) at (11.5,0)
{\(\mathbf A^{(k+m-1)}\)};

\node[
    above=0.2cm of A1,
    font=\bfseries
]
{Window \(W_k\)};

\node[
    above=0.2cm of A2,
    font=\bfseries
]
{Window \(W_{k+1}\)};

\node[
    above=0.2cm of Am,
    font=\bfseries
]
{Window \(W_{k+m-1}\)};

\node[state] (in) at (-3.5,0)
{\(X\)};

\node[state] (out) at (15.5,0)
{\(\Psi_{\mathbf A}(k,m)X\)};

\draw[arr] (in) -- (A1);
\draw[arr] (A1) -- (A2);
\draw[arr] (A2) -- (dots);
\draw[arr] (dots) -- (Am);
\draw[arr] (Am) -- (out);

\coordinate (BL) at (-1.5,-1.4);
\coordinate (BR) at (13.0,-1.4);

\draw[thick, purple!80!black]
    (BL)
    -- ++(0,-0.3)
    -- ([yshift=-0.3cm]BR)
    -- (BR);

\node[
    below,
    font=\large\bfseries,
    text=purple!80!black
] at (5.75,-1.7)
{
\(\Psi_{\mathbf A}(k,m)
=
\mathbf A^{(k+m-1)}
\mathbf A^{(k+m-2)}
\cdots
\mathbf A^{(k+1)}
\mathbf A^{(k)}\)
};

\draw[->, thick, gray, dashed]
    (-1.5,2.0) -- (13.0,2.0)
    node[
        pos=0.5,
        above,
        font=\small\bfseries,
        text=gray!80!black
    ]
    {Window order in the block diagram};

\draw[<-, thick, purple!60, dashed]
    (-1.5,-2.5) -- (13.0,-2.5)
    node[
        pos=0.5,
        below,
        font=\small\bfseries,
        text=purple!80!black
    ]
    {Factors in the displayed product act from right to left};

\end{tikzpicture}%
}
\caption{The coarse window-indexed comparison operator
\(\Psi_{\mathbf A}(k,m)\) applies each fitted operator once.
The block diagram follows the chronological order of the
windows from left to right. In the displayed algebraic
product, the earliest operator appears on the right and
acts first. This comparison does not account for window
durations. Exact sample-level propagation uses
\(\Phi_{\mathbf A}(t_0,h)\), whose window-compressed form
contains the factors
\(\big(\mathbf A^{(j)}\big)^{r_j(t_0,h)}\), with each
exponent counting the updates assigned to that window.}
\label{fig:across_window_transition}
\end{figure}
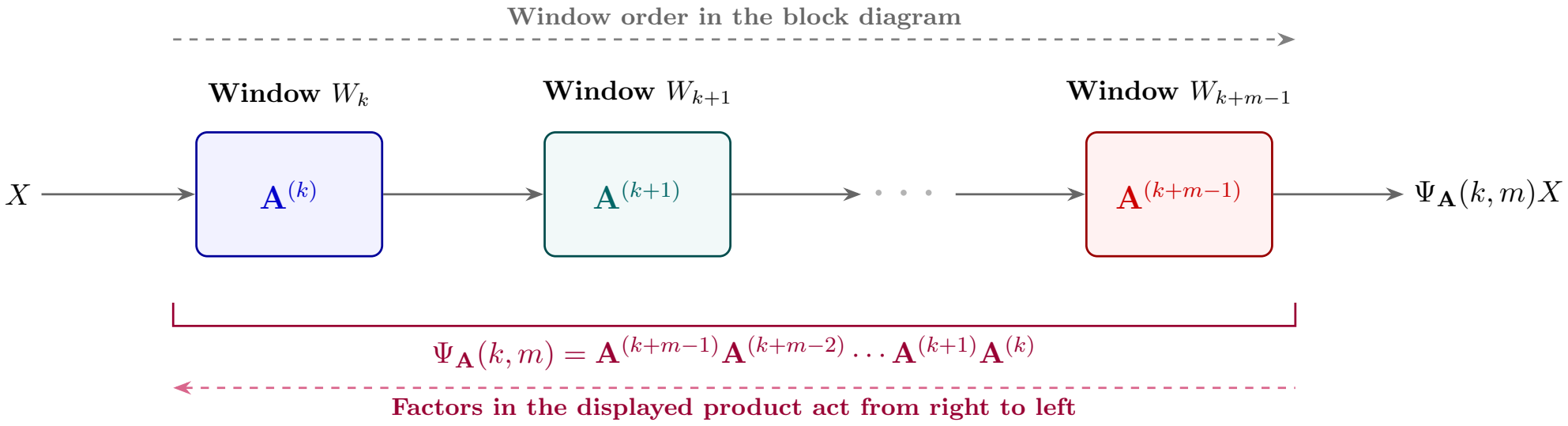

\subsection{Thresholded lag operators}
\label{ssec:threshold}

The fitted lag matrices of an EEG network may be dense, in which
case the associated support graph provides little resolution of
its internal organization. This motivates the construction of a
second operator obtained by retaining a specified subset of the
fitted coefficients. We refer to the operators before graph
thresholding as raw, even if regularization or stabilization has
been used in their estimation.

There are several reasons why a fitted lag matrix may be dense.
Apart from distributed predictive dependencies, estimation error,
model misspecification, volume conduction and common referencing
may all contribute to the fitted interactions. The purpose of thresholding here is to select a graph
representation at a declared scale, leaving the original fitted
model available for dynamical and spectral analysis.

Of particular interest is the organization of the selected graph
into strongly connected components. These distinguish groups of
coordinates admitting mutual reachability from the directed
relationships between such groups. The presence of a cycle
indicates a possible feedback route, whose dynamical significance
will depend on the weights. Since removing even a single edge
can change the component decomposition, the graph and its
interpretation are necessarily relative to the chosen selection
rule. The powers, spectra and stability properties of the two
operators need not coincide.

\begin{definition}[Thresholding rule]
\label{def:thresholding-rule}
\uses{def:varp, def:companion, def:window}
For each window \(W_k\), let \(\eta_k\) denote the declared
auxiliary information used for graph selection, such as
threshold parameters, estimated uncertainties, or admissibility
masks. A \emph{thresholding rule} is a joint map
\[
  \mathcal T_k(\,\cdot\,;\eta_k)
  \colon
  \big(\R^{n\times n}\big)^p
  \longrightarrow
  \big(\R^{n\times n}\big)^p,
\]
that produces
\[
  \big(
    \bar A_1^{(k)},\ldots,\bar A_p^{(k)}
  \big)
  =
  \mathcal T_k
  \big(
    A_1^{(k)},\ldots,A_p^{(k)};\eta_k
  \big).
\]
Its output has the form
\[
  \bar A_\ell^{(k)}
  =
  S_\ell^{(k)}\odot A_\ell^{(k)},
  \qquad
  S_\ell^{(k)}\in\{0,1\}^{n\times n},
\]
where \(\odot\) denotes entrywise multiplication. The
selection masks may depend jointly on all lag blocks and
on \(\eta_k\). Thus thresholding removes coefficients
while preserving the values and signs of those retained.

The thresholded companion operator
\(\bar{\mathbf A}^{(k)}\) is obtained by replacing the
fitted lag blocks in Equation~\eqref{eq:companion} with
\(\bar A_1^{(k)},\ldots,\bar A_p^{(k)}\).
Every deterministic delay-shift block \(I_n\) remains fixed,
irrespective of the threshold values.
\end{definition}

The selection domain is specified by a candidate set
\[
  \mathcal C_k
  \subseteq
  \{1,\ldots,n\}
  \times
  \{1,\ldots,n\}
  \times
  \{1,\ldots,p\}.
\]
A triple \((i,j,\ell)\) identifies the coefficient
\(\big(A_\ell^{(k)}\big)_{ij}\). Coefficients outside
\(\mathcal C_k\) are set to zero in the surrogate.
Unless otherwise stated, the candidate set contains all
\(pn^2\) lag coefficients, including the within-channel
coefficients with \(i=j\). Any exclusion of these coefficients
must therefore be specified explicitly.

The following examples illustrate several ways of selecting the
support. They address different questions and need not produce
the same graph. For instance, a global cutoff preserves a common
numerical selection scale, while a fixed-density rule compares
networks with a controlled number of retained coefficients. The
rules may be combined, provided their order of application is
specified, since applying a mask before ranking need not produce
the same support as applying it afterwards.

\begin{example}[Hard thresholding]
\label{ex:hard-threshold}
\uses{def:thresholding-rule}
For declared cutoffs
\(\tau_{ij,\ell}^{(k)}\ge0\), hard thresholding retains
an eligible coefficient only when its magnitude strictly
exceeds its cutoff,
\begin{equation}
\label{eq:threshold}
  \big(\bar A_\ell^{(k)}\big)_{ij}
  =
  \begin{cases}
    \big(A_\ell^{(k)}\big)_{ij},
    &
    \text{if }
    \left|\big(A_\ell^{(k)}\big)_{ij}\right|
    >
    \tau_{ij,\ell}^{(k)},
    \\[2pt]
    0,
    &
    \text{otherwise},
  \end{cases}
  \qquad
  (i,j,\ell)\in\mathcal C_k.
\end{equation}
Coefficients exactly equal in magnitude to the cutoff
are removed.
\end{example}

\begin{example}[Global magnitude threshold]
A global magnitude rule uses a common cutoff
\(\tau_{ij,\ell}^{(k)}=\tau\ge0\) across the candidate
coefficients in all windows. It applies the same numerical
selection scale throughout the analysis. Comparisons across
recordings require consistent coordinate and scaling
conventions.
\end{example}

\begin{example}[Lag-specific threshold]
A lag-specific rule uses
\[
  \tau_{ij,\ell}^{(k)}
  =
  \tau_\ell,
  \qquad
  \tau_\ell\ge0.
\]
This allows different cutoffs for different lags when their
coefficient magnitudes have different empirical scales.
The thresholds and their selection procedure are part of
the analysis specification.
\end{example}

\begin{example}[Window-adaptive threshold]
A window-adaptive rule lets the cutoff depend on the fitted
coefficients in \(W_k\). For a nonempty candidate set,
one example is
\[
  \tau^{(k)}
  =
  c\,
  \operatorname{median}_{(i,j,\ell)\in\mathcal C_k}
  \left|\big(A_\ell^{(k)}\big)_{ij}\right|,
  \qquad
  c\ge0,
\]
with \(\tau_{ij,\ell}^{(k)}=\tau^{(k)}\).

This rule adapts to the empirical scale of the coefficients.
Interpreting that scale as a noise estimate requires
additional justification. If the median is zero, the
cutoff is zero and all eligible nonzero coefficients are
retained. Any positive floor or alternative convention
must be specified.
\end{example}

\begin{example}[Statistical threshold]
Suppose that a positive estimated standard error
\(\hat\sigma_{ij,\ell}^{(k)}\) is available and that the
standardized coefficient has a justified standard normal
null approximation. At nominal level \(\alpha\in(0,1)\),
an eligible coefficient may be retained when
\[
  \frac{
    \left|\big(A_\ell^{(k)}\big)_{ij}\right|
  }{
    \hat\sigma_{ij,\ell}^{(k)}
  }
  >
  z_{1-\alpha/2},
\]
where \(z_{1-\alpha/2}\) is the corresponding standard
normal quantile.

The validity of this rule depends on the estimator and
the assumptions used to calibrate its uncertainty.
Penalized or selected estimates require inference justified
for the fitting procedure used. The tested family and any
multiplicity adjustment across channels, lags, or windows
must also be declared. Statistical evidence here concerns
a predictive coefficient in the specified model.
\end{example}

\begin{example}[Fixed-density threshold]
For a desired percentage \(q\in[0,100]\), define the
target number of retained coefficients by
\[
  L_k
  =
  \left\lfloor
    \frac{q}{100}|\mathcal C_k|
  \right\rfloor.
\]
Rank the eligible nonzero coefficients by decreasing
absolute magnitude and retain the first \(L_k\), resolving
ties by a declared deterministic ordering. If fewer than
\(L_k\) eligible coefficients are nonzero, retain all of
them and report the achieved density.

When the full candidate set is used, the target count is
\[
  L_k
  =
  \left\lfloor
    \frac{qpn^2}{100}
  \right\rfloor.
\]
The density refers to fitted lag coefficients and excludes
the deterministic delay-shift edges. A single strict
magnitude cutoff need not reproduce the selected count
when coefficients have tied magnitudes.
\end{example}

\begin{example}[Nodewise threshold]
A nodewise rule uses cutoffs defined for individual target
or source channels. For example, a rowwise rule within
each lag block is
\[
  \big(\bar A_\ell^{(k)}\big)_{ij}
  =
  \big(A_\ell^{(k)}\big)_{ij}
  \mathbf 1
  \left\{
    \left|\big(A_\ell^{(k)}\big)_{ij}\right|
    >
    \tau_{i,\ell}^{(k,\mathrm{row})}
  \right\},
  \qquad
  (i,j,\ell)\in\mathcal C_k,
\]
with nonnegative cutoffs. Rows collect fitted inputs to
target channels, while columns collect fitted outputs
from source channels.

A nodewise ranking rule may instead retain a fixed number
of the largest incoming or outgoing nonzero coefficients.
The ranking domain must specify whether lags are considered
separately or jointly, together with the treatment of ties.
\end{example}

\begin{example}[Signed threshold]
For \(\tau_+,\tau_-\ge0\), positive and negative coefficients
can be selected separately,
\[
  \big(\bar A_{\ell,+}^{(k)}\big)_{ij}
  =
  \big(A_\ell^{(k)}\big)_{ij}
  \mathbf 1
  \left\{
    \big(A_\ell^{(k)}\big)_{ij}>\tau_+
  \right\},
\]
and
\[
  \big(\bar A_{\ell,-}^{(k)}\big)_{ij}
  =
  \big(A_\ell^{(k)}\big)_{ij}
  \mathbf 1
  \left\{
    \big(A_\ell^{(k)}\big)_{ij}<-\tau_-
  \right\},
  \qquad
  (i,j,\ell)\in\mathcal C_k.
\]
Both matrices preserve the original signs. The combined
thresholded lag operator is
\[
  \bar A_\ell^{(k)}
  =
  \bar A_{\ell,+}^{(k)}
  +
  \bar A_{\ell,-}^{(k)}.
\]
The two branches distinguish positive and negative predictive
contributions in the declared channel coordinates.
\end{example}

\begin{example}[Group threshold across lags]
For each directed channel pair \(j\to i\), define its
eligible lag-vector magnitude by
\[
  g_{ij}^{(k)}
  =
  \left(
    \sum_{\substack{
      1\le\ell\le p\\
      (i,j,\ell)\in\mathcal C_k
    }}
    \left|\big(A_\ell^{(k)}\big)_{ij}\right|^2
  \right)^{1/2}.
\]
For a cutoff \(\tau\ge0\), retain the eligible coefficients
of that pair according to
\[
  \big(\bar A_\ell^{(k)}\big)_{ij}
  =
  \big(A_\ell^{(k)}\big)_{ij}
  \mathbf 1
  \left\{
    g_{ij}^{(k)}>\tau
  \right\},
  \qquad
  (i,j,\ell)\in\mathcal C_k.
\]
This selects channel pairs using their combined magnitude
across lags. A large group norm may be produced by a single
lag, so the rule does not establish persistence across
several lags.
\end{example}

\begin{example}[Anatomically or clinically constrained threshold]
Let \(M\in\{0,1\}^{n\times n}\) specify a declared mask
of admissible channel pairs. A masked magnitude rule is
\[
  \big(\bar A_\ell^{(k)}\big)_{ij}
  =
  M_{ij}
  \big(A_\ell^{(k)}\big)_{ij}
  \mathbf 1
  \left\{
    \left|\big(A_\ell^{(k)}\big)_{ij}\right|>\tau
  \right\},
  \qquad
  (i,j,\ell)\in\mathcal C_k.
\]
The resulting support reflects both the fitted coefficients
and the imposed prior restrictions. The source of the mask
and any clinical information used to construct it must be
reported. Information used to define the mask must also
be accounted for in subsequent empirical validation.
\end{example}

\begin{example}[No thresholding]
With the full candidate set, the identity rule is
\[
  \mathcal T_k
  \big(
    A_1^{(k)},\ldots,A_p^{(k)};\eta_k
  \big)
  =
  \big(
    A_1^{(k)},\ldots,A_p^{(k)}
  \big).
\]
It gives
\[
  \bar A_\ell^{(k)}=A_\ell^{(k)}
  \qquad\text{and}\qquad
  \bar{\mathbf A}^{(k)}=\mathbf A^{(k)}.
\]
\end{example}

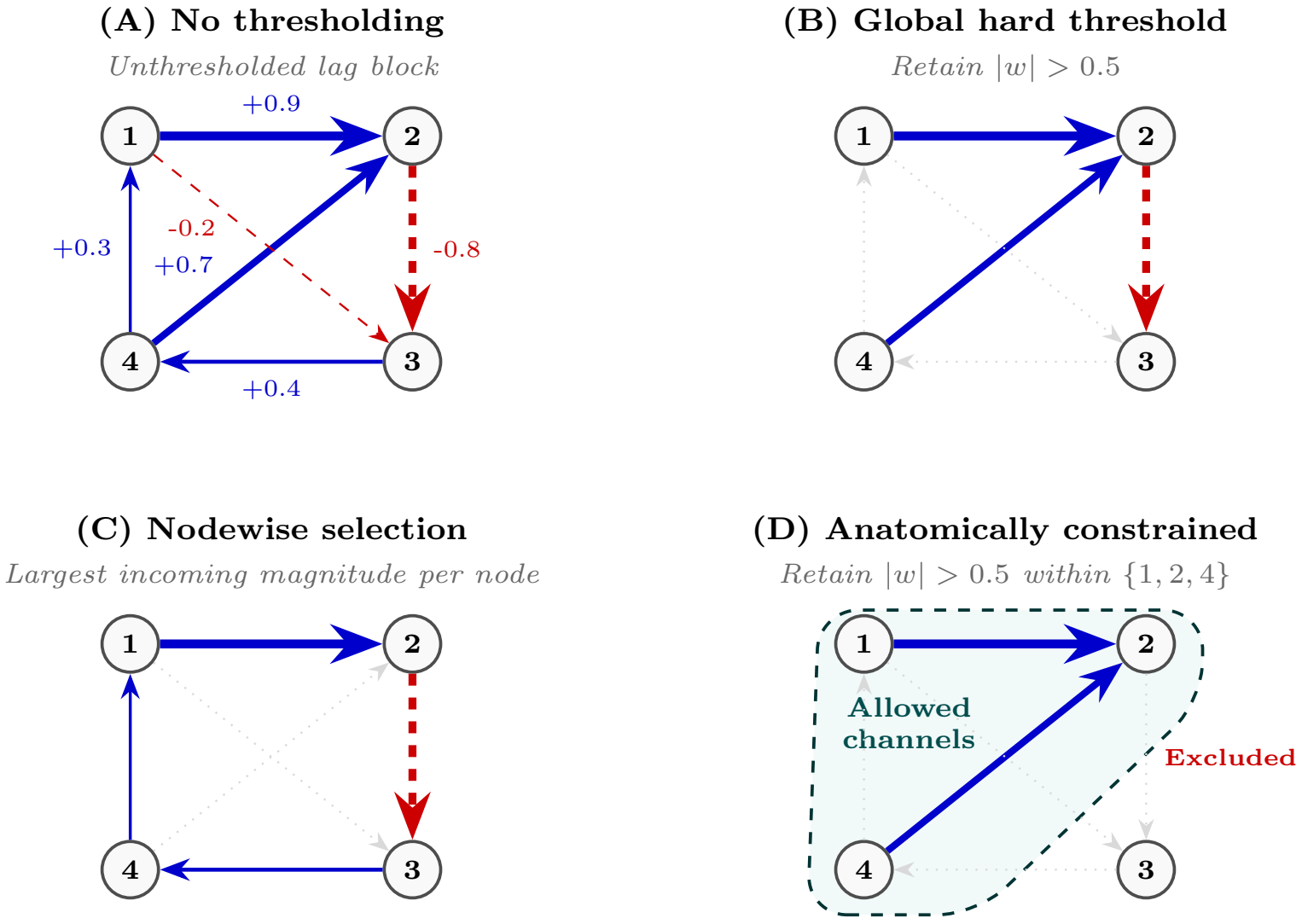
\begin{figure}
\centering
\resizebox{0.62\textwidth}{!}{%
\begin{tikzpicture}[
    >=Stealth,
    vtx/.style={
        circle,
        draw=black!70,
        fill=gray!5,
        thick,
        minimum size=5mm,
        inner sep=0pt,
        font=\scriptsize\bfseries
    },
    pos_heavy/.style={
        ->,
        blue!80!black,
        line width=2.25pt
    },
    pos_med/.style={
        ->,
        blue!80!black,
        line width=1.75pt
    },
    pos_light/.style={
        ->,
        blue!80!black,
        line width=1.0pt
    },
    pos_thin/.style={
        ->,
        blue!80!black,
        line width=0.75pt
    },
    neg_heavy/.style={
        ->,
        red!80!black,
        line width=2.0pt,
        dashed
    },
    neg_light/.style={
        ->,
        red!80!black,
        line width=0.5pt,
        dashed
    },
    omitted/.style={
        ->,
        gray!30,
        line width=0.5pt,
        dotted
    }
]

\def\drawnodes{
    \node[vtx] (n1) at (0,2) {1};
    \node[vtx] (n2) at (2.5,2) {2};
    \node[vtx] (n3) at (2.5,0) {3};
    \node[vtx] (n4) at (0,0) {4};
}

\begin{scope}[shift={(0,0)}]
    \node[
        font=\footnotesize\bfseries
    ] at (1.25,3.0)
    {(A) No thresholding};

    \node[
        font=\scriptsize\itshape,
        text=gray!80!black
    ] at (1.25,2.6)
    {Unthresholded lag block};

    \drawnodes

    \draw[pos_heavy]
        (n1) -- (n2)
        node[
            midway,
            above=1pt,
            font=\tiny
        ]
        {+0.9};

    \draw[neg_heavy]
        (n2) -- (n3)
        node[
            midway,
            right=1pt,
            font=\tiny
        ]
        {-0.8};

    \draw[pos_med]
        (n4) -- (n2)
        node[
            pos=0.3,
            above left=-2pt,
            font=\tiny
        ]
        {+0.7};

    \draw[pos_light]
        (n3) -- (n4)
        node[
            midway,
            below=1pt,
            font=\tiny
        ]
        {+0.4};

    \draw[pos_thin]
        (n4) -- (n1)
        node[
            midway,
            left=1pt,
            font=\tiny
        ]
        {+0.3};

    \draw[neg_light]
        (n1) -- (n3)
        node[
            pos=0.3,
            below left=-2pt,
            font=\tiny
        ]
        {-0.2};
\end{scope}

\begin{scope}[shift={(6.5,0)}]
    \node[
        font=\footnotesize\bfseries
    ] at (1.25,3.0)
    {(B) Global hard threshold};

    \node[
        font=\scriptsize\itshape,
        text=gray!80!black
    ] at (1.25,2.6)
    {Retain \(|w|>0.5\)};

    \drawnodes

    \draw[pos_heavy] (n1) -- (n2);
    \draw[neg_heavy] (n2) -- (n3);
    \draw[pos_med] (n4) -- (n2);

    \draw[omitted] (n3) -- (n4);
    \draw[omitted] (n4) -- (n1);
    \draw[omitted] (n1) -- (n3);
\end{scope}

\begin{scope}[shift={(0,-4.5)}]
    \node[
        font=\footnotesize\bfseries
    ] at (1.25,3.0)
    {(C) Nodewise selection};

    \node[
        font=\scriptsize\itshape,
        text=gray!80!black
    ] at (1.25,2.6)
    {Largest incoming magnitude per node};

    \drawnodes

    \draw[pos_thin] (n4) -- (n1);
    \draw[pos_heavy] (n1) -- (n2);
    \draw[neg_heavy] (n2) -- (n3);
    \draw[pos_light] (n3) -- (n4);

    \draw[omitted] (n4) -- (n2);
    \draw[omitted] (n1) -- (n3);
\end{scope}

\begin{scope}[shift={(6.5,-4.5)}]
    \node[
        font=\footnotesize\bfseries
    ] at (1.25,3.0)
    {(D) Anatomically constrained};

    \node[
        font=\scriptsize\itshape,
        text=gray!80!black
    ] at (1.25,2.6)
    {Retain \(|w|>0.5\) within \(\{1,2,4\}\)};

    \filldraw[
        fill=teal!5,
        draw=teal!40!black,
        thick,
        dashed,
        rounded corners=10pt
    ]
        (-0.5,-0.4)
        -- (1.0,-0.4)
        -- (3.0,1.5)
        -- (3.0,2.3)
        -- (-0.4,2.3)
        -- cycle;

    \node[
        font=\scriptsize\bfseries,
        text=teal!60!black,
        align=center
    ] at (0.40,1.3)
    {Allowed\\channels};

    \drawnodes

    \draw[pos_heavy] (n1) -- (n2);
    \draw[pos_med] (n4) -- (n2);

    \draw[omitted]
        (n2) -- (n3)
        node[
            midway,
            right=1pt,
            font=\tiny\bfseries,
            text=red!80!black
        ]
        {Excluded};

    \draw[omitted] (n3) -- (n4);
    \draw[omitted] (n4) -- (n1);
    \draw[omitted] (n1) -- (n3);
\end{scope}

\end{tikzpicture}%
}
\caption{Selection rules applied to one fitted lag block at a
fixed window. The displayed coefficients are the nonzero entries
of the illustrated block. Blue solid and red dashed arrows
denote positive and negative coefficients, with line widths
proportional to their magnitudes. Panel \textbf{A} retains
all coefficients. Panel \textbf{B} applies a common magnitude
cutoff. Panel \textbf{C} retains the coefficient of largest
incoming magnitude at each node. Panel \textbf{D} combines
the magnitude cutoff with a mask allowing interactions only
between channels in \(\{1,2,4\}\). Gray dotted arrows indicate
removed coefficients and are not edges of the thresholded
graph. The figure shows channel-level lagged edges, not the
full companion graph with its deterministic delay shifts.}
\label{fig:thresholding_archetypes}
\end{figure}

\begin{table}
\centering
\footnotesize
\renewcommand{\arraystretch}{1.08}
\begin{tabularx}{0.98\textwidth}{
>{\raggedright\arraybackslash}p{0.23\textwidth}
>{\raggedright\arraybackslash}X
>{\raggedright\arraybackslash}X}
\toprule
\textbf{Thresholding rule}
&
\textbf{Main advantage}
&
\textbf{Main limitation}
\\
\midrule

Hard thresholding
&
Provides an explicit magnitude-based selection rule.
&
Coefficients near the cutoff can change graph topology
under small perturbations.
\\

Global magnitude threshold
&
Applies a common numerical cutoff across the declared
coefficient pool.
&
Comparisons depend on consistent coordinate and scaling
conventions.
\\

Lag-specific threshold
&
Accommodates different coefficient scales across lags.
&
Requires several thresholds and a declared procedure
for choosing them.
\\

Window-adaptive threshold
&
Adapts selection to the empirical coefficient scale
within each window.
&
Does not directly estimate noise and can conceal changes
in absolute coefficient magnitude.
\\

Statistical threshold
&
Relates selection to calibrated coefficient uncertainty.
&
Requires valid inference for the estimator and a declared
treatment of multiple comparisons.
\\

Fixed-density threshold
&
Controls the selected coefficient count when enough
eligible nonzero coefficients are available.
&
Can retain weak coefficients or discard strong ones.
The candidate pool and tie handling affect the result.
\\

Nodewise threshold
&
Selects prominent fitted inputs or outputs within
specified channel groups.
&
Can retain weak coefficients and impose degree patterns
through the selection rule.
\\

Signed threshold
&
Allows separate selection criteria for positive and
negative coefficients.
&
The selection of positive and negative coefficients depends
on the chosen channel coordinates.
\\

Group threshold across lags
&
Selects channel pairs using their combined coefficient
magnitude across lags.
&
A large group norm can be driven by one lag and does
not establish persistence across lags.
\\

Anatomically or clinically constrained threshold
&
Incorporates declared prior restrictions on candidate
interactions.
&
An incomplete mask can remove informative coefficients.
Outcome-informed masks require corresponding
validation safeguards.
\\

No thresholding
&
Preserves every fitted coefficient and the associated
operator dynamics.
&
A dense support graph may provide limited resolution
of paths and components.
\\

\bottomrule
\end{tabularx}
\caption{Selection rules for constructing graph representations
from fitted VAR\((p)\) lag operators. The rules differ in
their selection scale, dependence on auxiliary information,
and constraints on the retained support.}
\label{tab:thresholding_rules_summary}
\end{table}

Unless a construction explicitly refers to the raw support,
graph extraction uses the thresholded lag operators
\[
  \bar A_1^{(k)},\ldots,\bar A_p^{(k)}
\]
and the companion operator \(\bar{\mathbf A}^{(k)}\)
obtained from the declared rule. The identity rule includes
the unthresholded graph as a special case. All conclusions
about paths, strongly connected components, and condensation
graphs are relative to the operator whose support is used.

The overline notation distinguishes this graph surrogate
from the raw fitted companion operator \(\mathbf A^{(k)}\).
Spectral and perturbative constructions use the raw operator
unless otherwise specified. Where finite-horizon responses
under both operators are compared, the raw and thresholded
responses are identified explicitly.

Exact weighted-walk identities and SCC block decompositions
must use the graph of the same operator that appears in
the corresponding algebraic expression. Thus powers of
\(\mathbf A^{(k)}\) correspond to walks on its unthresholded
weighted graph, while powers of \(\bar{\mathbf A}^{(k)}\)
correspond to walks on the thresholded weighted graph.
Modules selected from the thresholded graph may also define
coordinate projections for studying raw propagation, but
the resulting responses remain those of the raw operator.

\subsection{Biomarkers as functionals of the companion operator}

Having established the representation of the dynamics, we return
to the biomarkers that motivated it. The lag matrices and their
companion operator provide a common mathematical setting for
three classes of quantities that describe different properties of
the fitted network.

Neural fragility concerns the susceptibility of the fitted dynamics
to changes in the interactions associated with a channel. Its
first-order formulation was introduced by Li et al. as an EEG
marker of the seizure onset zone \cite{neuralFragilityMarker}, and
the associated rank-one perturbation problem was subsequently
studied by Li and Huynh \cite{liHuynh2022}. In the finite-memory
setting, we seek the smallest perturbation of the prescribed lag
coefficients that places an eigenvalue in a chosen target set,
leaving the memory shifts unchanged. For a Schur-stable fitted
operator and the unit circle as target, this gives a structured
distance to loss of asymptotic stability. A small distance means
that a small admissible change suffices to reach the stability
boundary. This is not a measure of the amplitude of the activity
recorded at the channel.

Source-sink connectivity addresses a different question, namely
how predictive interactions are distributed among the channels.
The coefficients \(\bigl(A_\ell^{(k)}\bigr)_{ij}\) describe
this dependence from channel \(j\) to channel \(i\) at each
retained lag. A channel may have strong incoming coefficients
at one lag and strong outgoing coefficients at another, a
distinction that an aggregated source-sink index need not reveal.
When an overall index is desired, we first combine the lag-specific
interaction weights using a specified weighted sum. Both the
transformation of coefficients into weights and the weights
assigned to the lags are declared explicitly.

Spectral biomarkers distinguish the coordinates in which selected
dynamical modes are expressed from the directions through which
these modes may be excited. The former are related to right
spectral subspaces and the latter to left spectral subspaces.
These subspaces need not coincide. To study an isolated spectral
cluster, we use its Riesz projector, which is independent of a
choice of eigenvector basis and is well defined even in the
presence of repeated or defective eigenvalues. Since the
companion operator is real, we select conjugation-invariant
clusters so that the corresponding projectors are real.

In the chosen channel-delay coordinates, the normalized squared
row norms of the projector define state-localization masses,
while the normalized squared column norms define receptivity
masses. The former describe where the projected states are
represented, and the latter quantify the magnitude of the
projection of individual coordinate perturbations onto the
selected spectral component. Summing the masses over each
memory fiber and taking square roots yields the channel-level
scores. In clinical terms, this distinction raises the question
of whether regions in which a mode is prominently expressed
coincide with those through which it may be influenced.

The study of finite-horizon responses complements these three
constructions by addressing the actual transmission of prescribed
perturbations in the fitted model. Within a fixed window the
response to an initial perturbation is determined by powers of
\(\mathbf A^{(k)}\), and that to a sequence of inputs by a sum
of propagated input contributions. The response is evaluated on
a specified set of target coordinates. When the horizon crosses
window boundaries, the same constructions use the transition
operators of \Cref{ssec:across_window_transition_operators}.

\subsection{Parameterized theory and empirical scope}
\label{ssec:parameterized_theory_scope}

The constructions above involve choices that cannot be determined
from the mathematical theory alone. In particular, changing the
window length, lag order or graph selection rule may change the
network properties that are made apparent by the analysis. To
separate the mathematical constructions from the choices required
in their empirical application, we collect the latter into a
single specification, keeping the channel coordinates,
preprocessing map and sampling interval fixed.

\begin{definition}[Admissible analysis specification]
\label{def:admissible_analysis_specification}
\uses{}

An \emph{analysis specification} is the collection
\[
  \vartheta
  =
  \big(
    \mathcal W,
    p,
    \mathfrak E,
    \mathfrak R,
    \mathcal T,
    \Gamma,
    \mathfrak A,
    \mathfrak H,
    \mathfrak P
  \big).
\]
Here \(\mathcal W\) specifies the temporal windows and \(p\ge1\)
is the finite lag order. The estimation procedure \(\mathfrak E\)
includes the sample-inclusion rules and fitting conventions, while
\(\mathfrak R\) specifies any regularization or stabilization and
its parameters.

The thresholding rule \(\mathcal T\) determines the graph surrogate
constructed from the fitted lag operators. The spectral specification
\(\Gamma\) records the target points or sets used in fragility
calculations and the isolated spectral clusters selected for spectral
projectors. The aggregation specification \(\mathfrak A\) records how
lag-resolved or coordinate-resolved quantities are combined.

The finite-horizon specification \(\mathfrak H\) includes the horizons,
target projections, and any prescribed initial perturbations, input
sequences, or model modifications required by the selected analyses.
The propagation convention \(\mathfrak P\) specifies how fitted
operators are assigned to successive sample transitions and used
across window boundaries. The corresponding transition operators
are defined in
\Cref{ssec:across_window_transition_operators}.
Any coarse window-indexed comparison is distinguished explicitly
from exact sample-level propagation.

For a given dataset and collection of requested analyses,
\(\vartheta\) is \emph{admissible} when its procedures have specified,
single-valued outputs and the requested quantities satisfy the domain
conditions stated in their definitions.

Components may be selected from the data, provided that their
selection rules and admissible domains are declared. Whenever a
fitting or selection problem admits several solutions, a fixed rule
determines the reported output. Numerical implementations also specify
their initialization, stopping criteria, and any random state used.
\end{definition}

For fixed data, fixed construction-specific conventions, and an
admissible specification \(\vartheta\), the fitted operators and
requested derived quantities are uniquely determined by the specified
procedures. This includes the companion operators, graph
representations, spectral projectors, and biomarkers for which the
required conditions hold. Uniqueness of the reported output follows
from the complete specification of the procedure, even when an
underlying optimization problem has multiple solutions.

Different specifications can yield different fitted models and
derived quantities. Windowing controls the temporal scale of local
estimation, while the lag order determines the maximum retained
predictive delay \(p\Delta t\). Regularization and stabilization affect
the fitted operators, and thresholding determines the graph surrogate.
The remaining choices specify the spectral components, aggregation
rules, and finite-horizon responses being evaluated.

An empirical study must therefore report these choices and assess
the sensitivity of its conclusions to them. In particular, a
candidate region identified by a biomarker only for a narrow
range of lag orders or graph thresholds calls for a different
interpretation from one identified consistently across several
reasonable specifications. Comparisons across specifications thus provide a means of
assessing the robustness of the spatial and temporal patterns
revealed by the biomarkers. In studies concerned with seizure
localization, propagation or surgical outcome, the specification
can be selected on training data and evaluated on held-out data
using prespecified clinical endpoints.

\clearpage

\section{Stable and Regularized Estimation of Companion Operators}
\label{sec:stable_regularized_estimation}

The quantities studied in the subsequent sections depend on the lag
operators estimated from the EEG recordings. Their usefulness therefore
depends in part on the quality of these estimates. Two questions are of
particular interest here. How does one estimate the interactions when the
number of lag coefficients is large relative to the available observations,
and how does one impose stability while retaining as much of the fitted
structure as possible? We address these questions through regularization
and a constrained approximation problem in the space of update blocks.
The distinction between asymptotic stability and finite-horizon behaviour
plays a central role in both. Throughout, the deterministic memory shifts
of the companion operator are left unchanged.

\subsection{Windowwise estimation and regularization of the update block}

Fix a window \(W_k\). With the delay state
\(X_t\in\R^{pn}\), the VAR\((p)\) recurrence takes the
update-block form
\[
x_{t+1}
=
B^{(k)}X_t+\varepsilon_{t+1},
\qquad
B^{(k)}
=
\begin{pmatrix}
A_1^{(k)} & A_2^{(k)} & \cdots & A_p^{(k)}
\end{pmatrix}
\in\R^{n\times pn}.
\]
As in \Cref{def:companion}, the companion operator $\mathbf A^{(k)}$
is obtained by adjoining the deterministic delay-shift rows to $B^{(k)}$.
For $p=1$, the two matrices coincide. For general $p$, the estimation
problem concerns the $pn^2$ entries of the update block rather than the
entries of an arbitrary $pn\times pn$ matrix.

Let \(t_1<\cdots<t_M\) enumerate the fitting index set
\(\mathcal J_k\) of \Cref{ssec:local}, with \(M=|\mathcal J_k|\).
Recall that the response and its entire retained history lie in \(W_k\)
for each such index. This convention concerns the estimation of the
lag operators, whereas the assignment of transitions to windows governs
their subsequent use in propagation.

Stack the predictors and responses as
\[
\mathbf X_k
=
\begin{pmatrix}
X_{t_1} & X_{t_2} & \cdots & X_{t_M}
\end{pmatrix}
\in\R^{pn\times M},
\]
and
\[
Y_k
=
\begin{pmatrix}
x_{t_1+1} & x_{t_2+1} & \cdots & x_{t_M+1}
\end{pmatrix}
\in\R^{n\times M}.
\]

Ordinary least squares provides the unregularized baseline,
\[
\widehat B_{\mathrm{OLS}}^{(k)}
\in
\arg\min_{B\in\R^{n\times pn}}
\|Y_k-B\mathbf X_k\|_F^2.
\]
The identity
\[
\|Y_k-B\mathbf X_k\|_F^2
=
\sum_{m=1}^{M}
\|x_{t_m+1}-BX_{t_m}\|_2^2,
\]
shows that the objective is the total squared one-step prediction error
across the recorded channels and fitting samples.

If \(\mathbf X_k\) has full row rank, the minimizer is unique and
satisfies
\[
\widehat B_{\mathrm{OLS}}^{(k)}
=
Y_k\mathbf X_k^\top
\big(\mathbf X_k\mathbf X_k^\top\big)^{-1}.
\]
If \(\mathbf X_k\) is rank deficient, least-squares minimizers still
exist but are nonunique. The minimum-Frobenius-norm solution is
\(Y_k\mathbf X_k^\dagger\), where \(\dagger\) denotes the
Moore--Penrose pseudoinverse.

Whenever an estimator is specified by membership in a set of
minimizers, we select a global minimizer according to the rule declared
in \Cref{def:admissible_analysis_specification}. For a nonempty closed
convex set of minimizers, one such rule is to select its unique element
of smallest Frobenius norm.

\begin{definition}[Companion-admissible estimator]
\label{def:companion_admissible_estimator}
\uses{def:varp, def:companion}
An estimator is \emph{companion-admissible} if it estimates or modifies
only the update block
\[
B^{(k)}
=
\begin{pmatrix}
A_1^{(k)} & A_2^{(k)} & \cdots & A_p^{(k)}
\end{pmatrix}.
\]
The deterministic delay-shift rows remain fixed and are neither
estimated nor modified.
\end{definition}

The choice of penalty reflects the structure one wishes to favour in
the fitted network. Ridge regularization controls the overall magnitude
of the lag coefficients, while the lasso and group lasso favour sparsity
at two different levels, namely individual delays and directed channel
pairs. This distinction is useful in studying networks whose interactions
are distributed over several temporal delays.

\begin{definition}[Ridge VAR\((p)\) estimator]
\label{def:ridge_varp_estimator}
\uses{def:companion_admissible_estimator}
For \(\lambda\ge0\), a \emph{ridge VAR\((p)\) estimator} is
\[
\widehat B_{\lambda,\mathrm{ridge}}^{(k)}
\in
\arg\min_{B\in\R^{n\times pn}}
\left\{
\|Y_k-B\mathbf X_k\|_F^2
+
\lambda\|B\|_F^2
\right\}.
\]
\end{definition}

The ridge penalty is particularly useful when the lagged observations
are strongly correlated and the unregularized problem is poorly
conditioned. It acts on the fitted coefficients alone, and the following
proposition shows how it restores uniqueness to the estimation problem.

\begin{proposition}[Ridge estimator]
\label{prop:ridge_estimator_varp}
\uses{def:ridge_varp_estimator}
For \(\lambda>0\), the ridge objective
\[
J_\lambda(B)
=
\|Y_k-B\mathbf X_k\|_F^2+\lambda\|B\|_F^2,
\]
has the unique minimizer
\[
\widehat B_{\lambda,\mathrm{ridge}}^{(k)}
=
Y_k\mathbf X_k^\top
\left(
\mathbf X_k\mathbf X_k^\top+\lambda I_{pn}
\right)^{-1}.
\]
\end{proposition}

\begin{proof}
Differentiating the objective gives
\[
\nabla_B J_\lambda(B)
=
2B\mathbf X_k\mathbf X_k^\top
-
2Y_k\mathbf X_k^\top
+
2\lambda B.
\]
Hence a critical point satisfies
\[
B\big(
\mathbf X_k\mathbf X_k^\top+\lambda I_{pn}
\big)
=
Y_k\mathbf X_k^\top.
\]
The matrix
\(\mathbf X_k\mathbf X_k^\top+\lambda I_{pn}\)
is positive definite for \(\lambda>0\), so this equation has the stated
solution.

For every nonzero perturbation \(H\in\R^{n\times pn}\),
the second directional derivative is
\[
D^2J_\lambda(B)[H,H]
=
2\|H\mathbf X_k\|_F^2
+
2\lambda\|H\|_F^2
>
0.
\]
The objective is therefore strictly convex, and its critical point is
the unique global minimizer.
\uses{}
\end{proof}

The proposition shows that a positive ridge penalty gives a unique
estimate even when the data do not determine the unrestricted
coefficients uniquely. In the eigenbasis of the predictor Gram matrix,
the addition of \(\lambda I_{pn}\) replaces each eigenvalue by that
eigenvalue plus \(\lambda\), thereby moderating the contribution of
poorly represented directions. The shrinkage concerns the overall
coefficient norm. In the original channel coordinates, individual
coefficients may increase in magnitude relative to their least-squares
values, and the fitted matrix is generally not sparse.

The fitted companion operator is obtained by inserting
\(\widehat B_{\lambda,\mathrm{ridge}}^{(k)}\) into the first block
row and retaining the deterministic delay-shift rows.

\begin{definition}[Lasso VAR\((p)\) estimator]
\label{def:lasso_varp_estimator}
\uses{def:companion_admissible_estimator}
For \(\lambda\ge0\), a \emph{lasso VAR\((p)\) estimator} is
\[
\widehat B_{\lambda,\mathrm{lasso}}^{(k)}
\in
\arg\min_{B\in\R^{n\times pn}}
\left\{
\frac12\|Y_k-B\mathbf X_k\|_F^2
+
\lambda\|B\|_1
\right\},
\]
where
\[
\|B\|_1
=
\sum_{i=1}^{n}\sum_{a=1}^{pn}|B_{ia}|,
\]
is the entrywise \(\ell^1\)-norm.
\end{definition}

In contrast to ridge regularization, the lasso favours the vanishing
of individual coefficients. A predictive contribution from one channel
to another may thus be retained at one delay and removed at another.
The remaining coefficients are estimated jointly, a feature that
distinguishes this procedure from thresholding an already fitted matrix.

For \(\lambda>0\), the objective is coercive and has at least one
minimizer. Uniqueness is not assumed unless established for the
particular design.

Define the maximum-entry norm by
\[
\|M\|_{\max}
=
\max_{a,b}|M_{ab}|.
\]
This is distinct from the induced matrix \(\infty\)-norm, which is the
maximum absolute row sum.

\begin{proposition}[Lasso zero-estimate threshold]
\label{prop:lasso_zero_threshold}
\uses{def:lasso_varp_estimator}
For \(\lambda\ge0\), the zero matrix is a global minimizer of
\[
L_\lambda(B)
=
\frac12\|Y_k-B\mathbf X_k\|_F^2+\lambda\|B\|_1,
\]
if and only if
\[
\|Y_k\mathbf X_k^\top\|_{\max}\le\lambda.
\]
If \(\lambda>0\) and this condition holds, the zero matrix is the
unique minimizer.
\end{proposition}

\begin{proof}
Set \(C=Y_k\mathbf X_k^\top\). The gradient of the squared-error
term at \(B=0\) is \(-C\), and the subdifferential of the entrywise
\(\ell^1\)-norm at zero is
\[
\partial\|\cdot\|_1(0)
=
\left\{
S\in\R^{n\times pn}
\ \middle|\
|S_{ia}|\le1
\text{ for every }i,a
\right\}.
\]
Since the objective is convex, zero is a global minimizer if and only if
\[
0\in-C+\lambda\partial\|\cdot\|_1(0).
\]
This is equivalent to \(\|C\|_{\max}\le\lambda\), including when
\(\lambda=0\).

To prove uniqueness for \(\lambda>0\), use the Frobenius inner product
\(\langle U,V\rangle_F=\tr(UV^\top)\) to write
\[
\begin{aligned}
L_\lambda(B)-L_\lambda(0)
&=
\frac12\|B\mathbf X_k\|_F^2
-
\langle C,B\rangle_F
+
\lambda\|B\|_1,\\
&\ge
\frac12\|B\mathbf X_k\|_F^2,
\end{aligned}
\]
where the inequality follows from
\(\langle C,B\rangle_F\le\|C\|_{\max}\|B\|_1\).

Any other minimizer would therefore satisfy \(B\mathbf X_k=0\).
Its objective difference would then equal \(\lambda\|B\|_1\),
which vanishes only when \(B=0\).
\uses{}
\end{proof}

For every positive penalty satisfying this threshold,
\(\widehat B_{\lambda,\mathrm{lasso}}^{(k)}=0\).
The corresponding companion operator has a zero update block and
retains only the deterministic memory shifts. Denoting this operator
by \(\mathbf S_p\), we have
\[
\mathbf S_p^p=0.
\]
It is therefore nilpotent and Schur stable. For \(p=1\), it is the
zero matrix. For \(p>1\), it is a nonzero shift operator, and every
homogeneous delay-state trajectory vanishes after at most \(p\)
updates.

The example of the zero update block is instructive. It gives a stable
companion operator whose current-channel output vanishes after a single
homogeneous update, regardless of the initial history. Stability alone
is therefore of little use as a criterion for choosing the penalty.

\begin{definition}[Group-lasso VAR\((p)\) estimator]
\label{def:group_lasso_varp_estimator}
\uses{def:companion_admissible_estimator}
For a candidate update block
\[
B
=
\begin{pmatrix}
B_1 & B_2 & \cdots & B_p
\end{pmatrix},
\qquad
B_\ell\in\R^{n\times n},
\]
define the lag vector associated with the directed channel pair
\(j\to i\) by
\[
b_{ij}
=
\begin{pmatrix}
(B_1)_{ij}\\
(B_2)_{ij}\\
\vdots\\
(B_p)_{ij}
\end{pmatrix}
\in\R^p.
\]
The group-lasso penalty is
\[
\Omega_{\mathrm{group}}(B)
=
\sum_{i=1}^{n}\sum_{j=1}^{n}\|b_{ij}\|_2.
\]
For \(\lambda\ge0\), a \emph{group-lasso VAR\((p)\) estimator} is
\[
\widehat B_{\lambda,\mathrm{group}}^{(k)}
\in
\arg\min_{B\in\R^{n\times pn}}
\left\{
\frac12\|Y_k-B\mathbf X_k\|_F^2
+
\lambda\Omega_{\mathrm{group}}(B)
\right\}.
\]
\end{definition}

The group penalty addresses a different question from the entrywise
lasso. Rather than selecting individual delays, it favours the selection
of directed channel pairs through their entire lag vectors. A pair is
retained whenever \(\|b_{ij}\|_2>0\), although some of its coefficients
may vanish. This provides a natural means of studying the organization
of the network at the channel level while retaining the temporal
structure of the selected interactions.

The displayed penalty includes within-channel groups with \(i=j\).
For \(p=1\), it reduces to the entrywise lasso penalty.

For each pair \(j\to i\), define the corresponding vector of
predictor-response cross-products by
\[
g_{ij}
=
\begin{pmatrix}
(Y_k\mathbf X_k^\top)_{i,j}\\
(Y_k\mathbf X_k^\top)_{i,n+j}\\
\vdots\\
(Y_k\mathbf X_k^\top)_{i,(p-1)n+j}
\end{pmatrix}
\in\R^p.
\]
The column indices follow the lag-block ordering of \(\mathbf X_k\).

\begin{proposition}[Group-lasso zero-estimate threshold]
\label{prop:group_lasso_zero_threshold}
\uses{def:group_lasso_varp_estimator}
For \(\lambda\ge0\), the zero matrix is a global minimizer of
\[
L_{\lambda,\mathrm{group}}(B)
=
\frac12\|Y_k-B\mathbf X_k\|_F^2
+
\lambda\Omega_{\mathrm{group}}(B),
\]
if and only if
\[
\max_{i,j}\|g_{ij}\|_2\le\lambda.
\]
If \(\lambda>0\) and this condition holds, the zero matrix is the
unique minimizer.
\end{proposition}

\begin{proof}
For every candidate update block \(B\),
\[
\begin{aligned}
L_{\lambda,\mathrm{group}}(B)
-
L_{\lambda,\mathrm{group}}(0)
&=
\frac12\|B\mathbf X_k\|_F^2
-
\sum_{i,j}\langle g_{ij},b_{ij}\rangle\\
&\qquad+
\lambda\sum_{i,j}\|b_{ij}\|_2.
\end{aligned}
\]
If \(\max_{i,j}\|g_{ij}\|_2\le\lambda\), the Cauchy--Schwarz
inequality gives
\[
\sum_{i,j}\langle g_{ij},b_{ij}\rangle
\le
\sum_{i,j}\|g_{ij}\|_2\|b_{ij}\|_2
\le
\lambda\sum_{i,j}\|b_{ij}\|_2.
\]
Consequently,
\[
L_{\lambda,\mathrm{group}}(B)
-
L_{\lambda,\mathrm{group}}(0)
\ge
\frac12\|B\mathbf X_k\|_F^2
\ge0,
\]
so zero is a global minimizer.

Conversely, suppose that \(\|g_{ij}\|_2>\lambda\) for some pair.
Let \(D\in\R^{n\times pn}\) have all groups equal to zero
except this pair, whose lag vector is \(g_{ij}/\|g_{ij}\|_2\).
Then \(\Omega_{\mathrm{group}}(D)=1\), and for \(a>0\),
\[
L_{\lambda,\mathrm{group}}(aD)
-
L_{\lambda,\mathrm{group}}(0)
=
a\big(\lambda-\|g_{ij}\|_2\big)
+
\frac{a^2}{2}\|D\mathbf X_k\|_F^2.
\]
This expression is negative for sufficiently small \(a>0\), so zero
cannot be a minimizer.

Finally, assume \(\lambda>0\) and the threshold condition holds.
The lower bound above implies that any minimizer satisfies
\(B\mathbf X_k=0\). Its objective difference from zero then equals
\(\lambda\Omega_{\mathrm{group}}(B)\), which vanishes only for
\(B=0\).
\uses{}
\end{proof}

The two threshold results express the same principle at different
levels of organization. In the entrywise case, the relevant quantity
is the largest individual predictor-response cross-product, while in
the group case it is the largest Euclidean norm of a channel-pair lag
vector. Above or at their respective positive thresholds, both penalties
yield the nilpotent companion operator \(\mathbf S_p\).

In comparing estimates across windows, it is useful to recall that the
numerical value of \(\lambda\) depends on the normalization of the loss
and on channel scaling. The formulas above use sums over fitting
samples. Dividing the lasso or group-lasso squared-error term by \(M\)
also divides the corresponding zero-estimate threshold by \(M\).
The scaling, normalization and penalty selection rule are accordingly
included in the estimation specification.

\begin{figure}
\centering
\resizebox{0.95\textwidth}{!}{%
\begin{tikzpicture}[
    >=Stealth,
    font=\small
]

\def\sz{0.5}
\def\gap{0.4}
\def\xgap{7.6}
\def\ygap{-5.5}


\begin{scope}[shift={(0,0)}]

    \node[
        font=\footnotesize\bfseries,
        align=center
    ] at (2.65,1.4)
    {(A) Ordinary least squares};

    \node[
        font=\scriptsize\itshape,
        text=gray!80!black,
        align=center,
        text width=6.5cm
    ] at (2.65,0.9)
    {Unregularized baseline with no sparsity penalty};

    \begin{scope}[shift={(0,-0.2)}]

        \node[above] at (1.5*\sz,0)
        {\(\widehat A_1^{(k)}\)};

        \foreach \r/\c/\col in {
            1/1/blue!80, 1/2/red!60,  1/3/blue!40,
            2/1/red!40,  2/2/blue!90, 2/3/red!70,
            3/1/blue!50, 3/2/blue!30, 3/3/red!80
        } {
            \filldraw[fill=\col,draw=white,thick]
            (\c*\sz-\sz,-\r*\sz)
            rectangle
            (\c*\sz,-\r*\sz+\sz);
        }

        \begin{scope}[shift={(3*\sz+\gap,0)}]

            \node[above] at (1.5*\sz,0)
            {\(\widehat A_2^{(k)}\)};

            \foreach \r/\c/\col in {
                1/1/red!50,  1/2/blue!40, 1/3/red!30,
                2/1/blue!70, 2/2/red!20,  2/3/blue!60,
                3/1/red!40,  3/2/blue!50, 3/3/blue!20
            } {
                \filldraw[fill=\col,draw=white,thick]
                (\c*\sz-\sz,-\r*\sz)
                rectangle
                (\c*\sz,-\r*\sz+\sz);
            }

        \end{scope}

        \begin{scope}[shift={(6*\sz+2*\gap,0)}]

            \node[above] at (1.5*\sz,0)
            {\(\widehat A_3^{(k)}\)};

            \foreach \r/\c/\col in {
                1/1/blue!30, 1/2/red!50,  1/3/blue!70,
                2/1/red!60,  2/2/blue!80, 2/3/red!40,
                3/1/blue!20, 3/2/red!30,  3/3/blue!50
            } {
                \filldraw[fill=\col,draw=white,thick]
                (\c*\sz-\sz,-\r*\sz)
                rectangle
                (\c*\sz,-\r*\sz+\sz);
            }

        \end{scope}

        \draw[thick,gray!80!black]
        (0,-3*\sz-0.15) --
        (0,-3*\sz-0.35) --
        (9*\sz+2*\gap,-3*\sz-0.35) --
        (9*\sz+2*\gap,-3*\sz-0.15);

        \node[below,font=\footnotesize]
        at (4.5*\sz+\gap,-3*\sz-0.35)
        {\(\widehat B_{\mathrm{OLS}}^{(k)}\)};

    \end{scope}
\end{scope}


\begin{scope}[shift={(\xgap,0)}]

    \node[
        font=\footnotesize\bfseries,
        align=center
    ] at (2.65,1.4)
    {(B) Ridge};

    \node[
        font=\scriptsize\itshape,
        text=gray!80!black,
        align=center,
        text width=6.5cm
    ] at (2.65,0.9)
    {Penalizes the total squared coefficient norm};

    \begin{scope}[shift={(0,-0.2)}]

        \node[above] at (1.5*\sz,0)
        {\(\widehat A_1^{(k)}\)};

        \foreach \r/\c/\col in {
            1/1/blue!30, 1/2/red!25,  1/3/blue!15,
            2/1/red!15,  2/2/blue!35, 2/3/red!30,
            3/1/blue!20, 3/2/blue!10, 3/3/red!30
        } {
            \filldraw[fill=\col,draw=white,thick]
            (\c*\sz-\sz,-\r*\sz)
            rectangle
            (\c*\sz,-\r*\sz+\sz);
        }

        \begin{scope}[shift={(3*\sz+\gap,0)}]

            \node[above] at (1.5*\sz,0)
            {\(\widehat A_2^{(k)}\)};

            \foreach \r/\c/\col in {
                1/1/red!20,  1/2/blue!15, 1/3/red!10,
                2/1/blue!30, 2/2/red!10,  2/3/blue!25,
                3/1/red!15,  3/2/blue!20, 3/3/blue!10
            } {
                \filldraw[fill=\col,draw=white,thick]
                (\c*\sz-\sz,-\r*\sz)
                rectangle
                (\c*\sz,-\r*\sz+\sz);
            }

        \end{scope}

        \begin{scope}[shift={(6*\sz+2*\gap,0)}]

            \node[above] at (1.5*\sz,0)
            {\(\widehat A_3^{(k)}\)};

            \foreach \r/\c/\col in {
                1/1/blue!10, 1/2/red!20,  1/3/blue!30,
                2/1/red!25,  2/2/blue!35, 2/3/red!15,
                3/1/blue!10, 3/2/red!10,  3/3/blue!20
            } {
                \filldraw[fill=\col,draw=white,thick]
                (\c*\sz-\sz,-\r*\sz)
                rectangle
                (\c*\sz,-\r*\sz+\sz);
            }

        \end{scope}

        \draw[thick,gray!80!black]
        (0,-3*\sz-0.15) --
        (0,-3*\sz-0.35) --
        (9*\sz+2*\gap,-3*\sz-0.35) --
        (9*\sz+2*\gap,-3*\sz-0.15);

        \node[below,font=\footnotesize]
        at (4.5*\sz+\gap,-3*\sz-0.35)
        {\(\widehat B_{\lambda,\mathrm{ridge}}^{(k)}\)};

    \end{scope}
\end{scope}


\begin{scope}[shift={(0,\ygap)}]

    \node[
        font=\footnotesize\bfseries,
        align=center
    ] at (2.65,1.4)
    {(C) Lasso};

    \node[
        font=\scriptsize\itshape,
        text=gray!80!black,
        align=center,
        text width=6.5cm
    ] at (2.65,0.9)
    {Promotes zeros among individual lag coefficients};

    \begin{scope}[shift={(0,-0.2)}]

        \node[above] at (1.5*\sz,0)
        {\(\widehat A_1^{(k)}\)};

        \foreach \r/\c/\col in {
            1/1/blue!60, 1/2/gray!10, 1/3/gray!10,
            2/1/gray!10, 2/2/blue!70, 2/3/red!45,
            3/1/blue!25, 3/2/gray!10, 3/3/red!60
        } {
            \filldraw[fill=\col,draw=white,thick]
            (\c*\sz-\sz,-\r*\sz)
            rectangle
            (\c*\sz,-\r*\sz+\sz);
        }

        \begin{scope}[shift={(3*\sz+\gap,0)}]

            \node[above] at (1.5*\sz,0)
            {\(\widehat A_2^{(k)}\)};

            \foreach \r/\c/\col in {
                1/1/gray!10, 1/2/blue!20, 1/3/red!10,
                2/1/blue!50, 2/2/gray!10, 3/1/gray!10,
                2/3/gray!10, 3/2/blue!30, 3/3/gray!10
            } {
                \filldraw[fill=\col,draw=white,thick]
                (\c*\sz-\sz,-\r*\sz)
                rectangle
                (\c*\sz,-\r*\sz+\sz);
            }

        \end{scope}

        \begin{scope}[shift={(6*\sz+2*\gap,0)}]

            \node[above] at (1.5*\sz,0)
            {\(\widehat A_3^{(k)}\)};

            \foreach \r/\c/\col in {
                1/1/blue!15, 1/2/red!30,  1/3/gray!10,
                2/1/gray!10, 2/2/blue!60, 2/3/gray!10,
                3/1/blue!10, 3/2/gray!10, 3/3/blue!30
            } {
                \filldraw[fill=\col,draw=white,thick]
                (\c*\sz-\sz,-\r*\sz)
                rectangle
                (\c*\sz,-\r*\sz+\sz);
            }

        \end{scope}

        \draw[thick,gray!80!black]
        (0,-3*\sz-0.15) --
        (0,-3*\sz-0.35) --
        (9*\sz+2*\gap,-3*\sz-0.35) --
        (9*\sz+2*\gap,-3*\sz-0.15);

        \node[below,font=\footnotesize]
        at (4.5*\sz+\gap,-3*\sz-0.35)
        {\(\widehat B_{\lambda,\mathrm{lasso}}^{(k)}\)};

    \end{scope}
\end{scope}


\begin{scope}[shift={(\xgap,\ygap)}]

    \node[
        font=\footnotesize\bfseries,
        align=center
    ] at (2.65,1.4)
    {(D) Group lasso};

    \node[
        font=\scriptsize\itshape,
        text=gray!80!black,
        align=center,
        text width=6.5cm
    ] at (2.65,0.9)
    {Promotes removal of channel pairs across all lags};

    \begin{scope}[shift={(0,-0.2)}]

        \node[above] at (1.5*\sz,0)
        {\(\widehat A_1^{(k)}\)};

        \foreach \r/\c/\col in {
            1/1/blue!50, 1/2/gray!10, 1/3/blue!25,
            2/1/gray!10, 2/2/blue!65, 2/3/gray!10,
            3/1/blue!25, 3/2/gray!10, 3/3/red!55
        } {
            \filldraw[fill=\col,draw=white,thick]
            (\c*\sz-\sz,-\r*\sz)
            rectangle
            (\c*\sz,-\r*\sz+\sz);
        }

        \begin{scope}[shift={(3*\sz+\gap,0)}]

            \node[above] at (1.5*\sz,0)
            {\(\widehat A_2^{(k)}\)};

            \foreach \r/\c/\col in {
                1/1/red!30,  1/2/gray!10, 1/3/red!15,
                2/1/gray!10, 2/2/red!10,  2/3/gray!10,
                3/1/red!20,  3/2/gray!10, 3/3/blue!10
            } {
                \filldraw[fill=\col,draw=white,thick]
                (\c*\sz-\sz,-\r*\sz)
                rectangle
                (\c*\sz,-\r*\sz+\sz);
            }

        \end{scope}

        \begin{scope}[shift={(6*\sz+2*\gap,0)}]

            \node[above] at (1.5*\sz,0)
            {\(\widehat A_3^{(k)}\)};

            \foreach \r/\c/\col in {
                1/1/blue!15, 1/2/gray!10, 1/3/blue!40,
                2/1/gray!10, 2/2/blue!55, 2/3/gray!10,
                3/1/gray!10, 3/2/gray!10, 3/3/blue!30
            } {
                \filldraw[fill=\col,draw=white,thick]
                (\c*\sz-\sz,-\r*\sz)
                rectangle
                (\c*\sz,-\r*\sz+\sz);
            }

        \end{scope}

        \draw[thick,gray!80!black]
        (0,-3*\sz-0.15) --
        (0,-3*\sz-0.35) --
        (9*\sz+2*\gap,-3*\sz-0.35) --
        (9*\sz+2*\gap,-3*\sz-0.15);

        \node[below,font=\footnotesize]
        at (4.5*\sz+\gap,-3*\sz-0.35)
        {\(\widehat B_{\lambda,\mathrm{group}}^{(k)}\)};

    \end{scope}
\end{scope}


\begin{scope}[shift={(0.7,-8.5)}]

    \filldraw[fill=blue!80,draw=white,thick]
    (0,-0.15) rectangle (0.3,0.15);

    \node[right,font=\scriptsize] at (0.4,0)
    {Positive};

    \filldraw[fill=red!80,draw=white,thick]
    (3,-0.15) rectangle (3.3,0.15);

    \node[right,font=\scriptsize] at (3.4,0)
    {Negative};

    \filldraw[fill=blue!20,draw=white,thick]
    (6,-0.15) rectangle (6.3,0.15);

    \node[right,font=\scriptsize] at (6.4,0)
    {Smaller magnitude};

    \filldraw[fill=gray!10,draw=gray!30,thick]
    (10,-0.15) rectangle (10.3,0.15);

    \node[right,font=\scriptsize] at (10.4,0)
    {Zero};

\end{scope}

\end{tikzpicture}%
}
\caption{Schematic coefficient patterns for update-block estimation
with \(n=3\) channels and \(p=3\) lags. Within each lag matrix, rows
denote target channels and columns denote source channels. Panel
\textbf{A} illustrates an unregularized fit, panel \textbf{B} illustrates
ridge regularization, panel \textbf{C} illustrates entrywise lasso
sparsity, and panel \textbf{D} illustrates channel-pair group sparsity.
Colors indicate sign and illustrative magnitude, with gray denoting
zero. Ridge penalizes the total squared coefficient norm without
requiring every individual coefficient to decrease in magnitude.
Group lasso can remove a channel pair across all lags, while a retained
pair may still have a zero coefficient at an individual lag, as shown
for \(1\to3\) in panel \textbf{D}. All coefficient values are schematic.
The deterministic companion shift rows are omitted and remain
unchanged under every estimator.}
\label{fig:regularization_methods}
\end{figure}
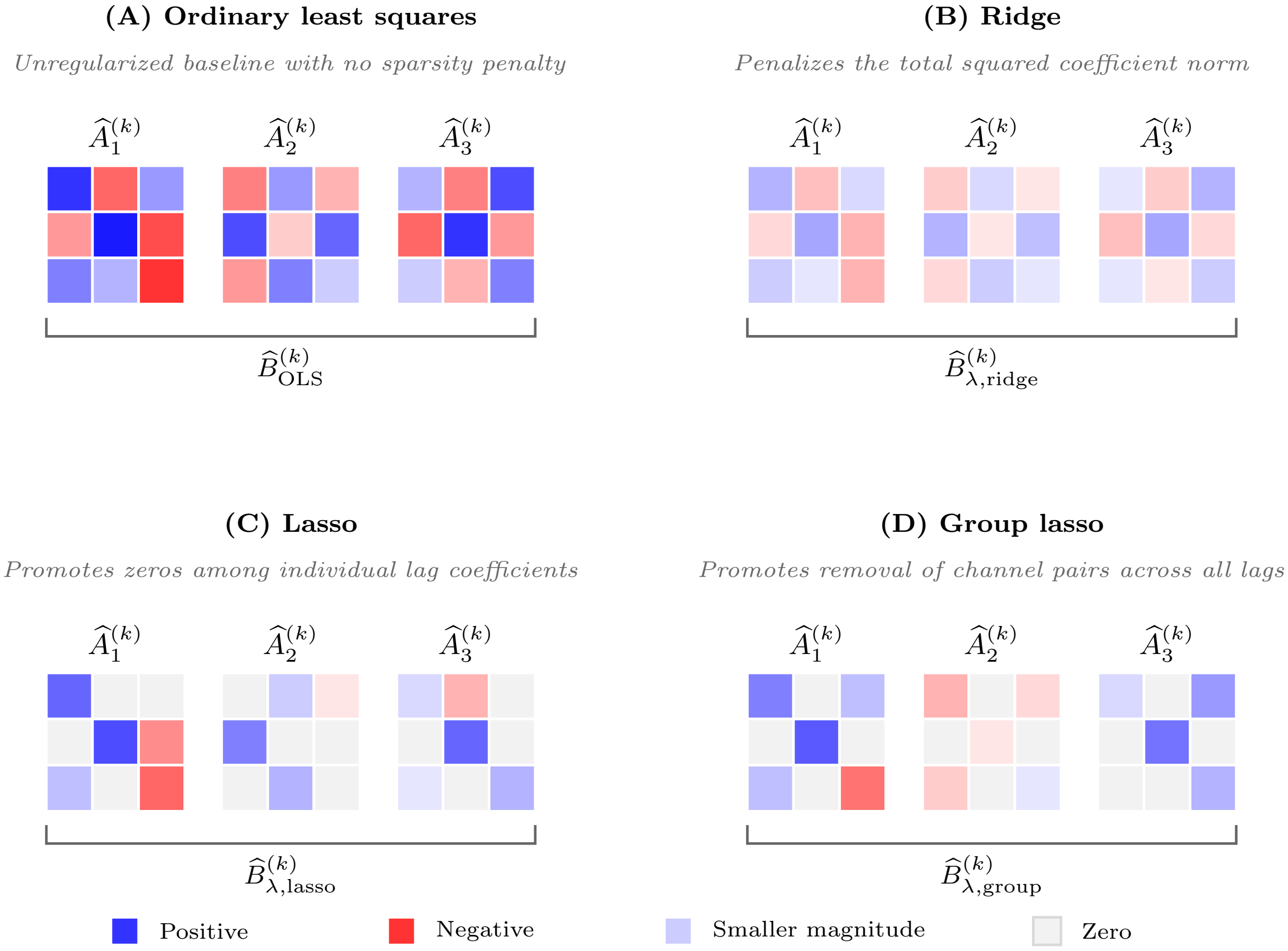

The structures favoured by the three penalties are illustrated in
\Cref{fig:regularization_methods}. The distinction between entrywise
and channel-pair sparsity will be particularly useful in the graph
constructions of \Cref{sec:graphs}. A further question, to which we
now turn, concerns the stability of the companion operators obtained
through these procedures.

\subsection{Schur stability for VAR\((p)\)}

We now consider the stability of the homogeneous dynamics associated
with a fitted window. The spectral radius determines their asymptotic
behaviour away from the unit circle, while the Jordan structure
becomes relevant for boundedness at the stability boundary.

\begin{definition}[Semisimple eigenvalue]
\label{def:semisimple_eigenvalue}
\uses{}
Let \(T\in\C^{d\times d}\), and let \(\zeta\) be an
eigenvalue of \(T\). The eigenvalue \(\zeta\) is
\emph{semisimple} if its algebraic multiplicity equals its geometric
multiplicity. Equivalently, every Jordan block associated with
\(\zeta\) has size one.
\end{definition}

By \Cref{prop:schur_stability}, the homogeneous companion
recurrence is asymptotically stable exactly when
$\rho(\mathbf A^{(k)})<1$. More generally, all homogeneous
trajectories are bounded exactly when
$\rho(\mathbf A^{(k)})\le1$ and every unit-modulus eigenvalue
is semisimple. Indeed, the Jordan power formula shows that blocks
strictly inside the unit disk decay, blocks outside it grow, and
unit-modulus blocks have bounded powers precisely when their sizes
are one.

\begin{remark}[Nonsemisimple eigenvalues on the unit circle]
\label{rem:nonsemisimple_unit_eigenvalues}
A nonsemisimple eigenvalue on the unit circle produces an unbounded
homogeneous trajectory. For example, when \(|\zeta|=1\),
\[
\begin{pmatrix}
\zeta & 1\\
0 & \zeta
\end{pmatrix}^{h}
=
\begin{pmatrix}
\zeta^h & h\zeta^{h-1}\\
0 & \zeta^h
\end{pmatrix}.
\]
The off-diagonal entry grows linearly in magnitude. Larger Jordan
blocks can produce higher-order polynomial growth even when every
eigenvalue lies in the closed unit disk.
\end{remark}

The distinction is especially useful when studying activity over
short intervals of an EEG recording. Even a Schur-stable operator may
amplify an initial perturbation substantially before its eventual decay.
We return to this phenomenon in the next subsection.

It is useful for estimation purposes to have a stability criterion
expressed directly in terms of the lag coefficients. Write
\(\mathcal C(A_1,\ldots,A_p)\) for the companion construction of
\Cref{def:companion}, with \(\mathcal C(A_1)=A_1\) when \(p=1\).
We denote the induced Euclidean operator norm by \(\|\cdot\|_2\).

\begin{theorem}[Lag-norm stability certificate]
\label{thm:lag_norm_stability_certificate}
\uses{def:companion, def:spectral_radius}
If
\[
\sum_{\ell=1}^{p}\|A_\ell^{(k)}\|_2<1,
\]
then the associated companion operator is Schur stable,
\[
\rho\!\left(
\mathcal C(A_1^{(k)},\ldots,A_p^{(k)})
\right)<1.
\]
\end{theorem}

\begin{proof}
Suppose, for contradiction, that the companion operator has an
eigenvalue \(\zeta\) with \(|\zeta|\ge1\). Let
\[
v=
\begin{pmatrix}
v_1\\
\vdots\\
v_p
\end{pmatrix}
\in\C^{pn},
\]
be a corresponding nonzero eigenvector.

Since \(\zeta\ne0\), the lower block rows of the eigenvalue equation
give
\[
v_\ell=\zeta^{-(\ell-1)}v_1,
\qquad \ell=1,\ldots,p.
\]
In particular, \(v_1\ne0\). The first block row therefore yields
\[
\zeta v_1
=
\sum_{\ell=1}^{p}
A_\ell^{(k)}\zeta^{-(\ell-1)}v_1.
\]
Taking norms and dividing by \(\|v_1\|_2>0\) gives
\[
|\zeta|
\le
\sum_{\ell=1}^{p}
\|A_\ell^{(k)}\|_2|\zeta|^{-(\ell-1)}
\le
\sum_{\ell=1}^{p}\|A_\ell^{(k)}\|_2
<
1.
\]
This contradicts \(|\zeta|\ge1\). Every eigenvalue therefore lies
strictly inside the unit disk.
\uses{def:companion}
\end{proof}

The certificate is sufficient but not necessary. The
scalar VAR\((2)\) recurrence
\[
x_{t+1}=x_t-\frac12x_{t-1},
\]
has companion eigenvalues \((1+i)/2\) and \((1-i)/2\), both of
modulus \(1/\sqrt{2}\), although the sum of its lag-coefficient norms
is \(3/2\). The example is Schur stable despite violating the norm bound.

The norm criterion has the advantage of relating stability directly
to the quantities controlled by regularization. In particular, it
allows us to give an explicit sufficient bound on the ridge penalty,
as the following theorem shows.

\begin{theorem}[Eventual Schur stability under ridge shrinkage]
\label{thm:ridge_eventual_stability}
\uses{def:ridge_varp_estimator, def:companion, def:spectral_radius}
Fix the windowed data matrices \(Y_k\) and \(\mathbf X_k\).
For \(\lambda>0\), let
\[
\widehat B_{\lambda,\mathrm{ridge}}^{(k)}
=
Y_k\mathbf X_k^\top
\left(
\mathbf X_k\mathbf X_k^\top+\lambda I_{pn}
\right)^{-1}
=
\begin{pmatrix}
\widehat A_{1,\lambda}^{(k)}
&
\cdots
&
\widehat A_{p,\lambda}^{(k)}
\end{pmatrix}.
\]
Then
\[
\left\|
\widehat B_{\lambda,\mathrm{ridge}}^{(k)}
\right\|_2
\le
\frac{\|Y_k\mathbf X_k^\top\|_2}{\lambda},
\]
and consequently
\[
\widehat B_{\lambda,\mathrm{ridge}}^{(k)}
\longrightarrow0
\qquad\text{as }\lambda\to\infty.
\]

Moreover, the associated companion operator is Schur stable whenever
\[
\lambda
>
p\|Y_k\mathbf X_k^\top\|_2.
\]
In particular, any
\(\lambda_0>p\|Y_k\mathbf X_k^\top\|_2\) satisfies
\[
\rho\!\left(
\mathcal C(
\widehat A_{1,\lambda}^{(k)},
\ldots,
\widehat A_{p,\lambda}^{(k)}
)
\right)<1
\qquad
\text{for every }\lambda\ge\lambda_0.
\]
\end{theorem}

\begin{proof}
The Gram matrix
\(\mathbf X_k\mathbf X_k^\top\) is positive semidefinite.
Hence, for \(\lambda>0\),
\[
\left\|
\left(
\mathbf X_k\mathbf X_k^\top+\lambda I_{pn}
\right)^{-1}
\right\|_2
=
\frac{1}{
\lambda+
\lambda_{\min}(\mathbf X_k\mathbf X_k^\top)
}
\le
\frac1\lambda.
\]
Submultiplicativity gives
\[
\left\|
\widehat B_{\lambda,\mathrm{ridge}}^{(k)}
\right\|_2
\le
\frac{\|Y_k\mathbf X_k^\top\|_2}{\lambda},
\]
which proves convergence of the update block to zero.

Each lag block is a restriction of
\(\widehat B_{\lambda,\mathrm{ridge}}^{(k)}\) to an
\(n\)-dimensional coordinate subspace, so
\[
\|\widehat A_{\ell,\lambda}^{(k)}\|_2
\le
\left\|
\widehat B_{\lambda,\mathrm{ridge}}^{(k)}
\right\|_2.
\]
Consequently,
\[
\sum_{\ell=1}^{p}
\|\widehat A_{\ell,\lambda}^{(k)}\|_2
\le
p\left\|
\widehat B_{\lambda,\mathrm{ridge}}^{(k)}
\right\|_2
\le
\frac{p\|Y_k\mathbf X_k^\top\|_2}{\lambda}.
\]
The right-hand side is strictly smaller than one under the stated
penalty condition. Schur stability then follows from
\Cref{thm:lag_norm_stability_certificate}.
\uses{thm:lag_norm_stability_certificate}
\end{proof}

The bound in the theorem is readily evaluated from the data matrices,
although stability may be attained at considerably smaller penalties.
Its numerical value is tied to the normalization of the ridge objective.

As \(\lambda\to\infty\), the fitted update block vanishes while
the deterministic delay-shift rows remain unchanged. Thus
\[
\mathcal C(
\widehat A_{1,\lambda}^{(k)},
\ldots,
\widehat A_{p,\lambda}^{(k)}
)
\longrightarrow
\mathcal C(0,\ldots,0)
=
\mathbf S_p,
\qquad
\mathbf S_p^p=0.
\]
For \(p=1\), this limit is the zero matrix. For \(p>1\), it is the
nonzero nilpotent memory-shift operator. In either case, it is Schur
stable and contains no fitted lag dependence.

The limiting operator is of interest because it illustrates the price
of imposing stability through increasingly strong coefficient shrinkage.
As the ridge penalty increases without bound, the fitted interactions
vanish and only the memory shifts remain. For the study of epilepsy
networks, where the interactions themselves enter the biomarkers, the
choice of penalty is thus informed by reconstruction quality and the
changes it induces in the lag coefficients, as well as by the spectrum.

\subsection{Finite-horizon reconstruction and asymptotic stability}

The time scales of interest in the study of seizures are often much
shorter than those implicit in an asymptotic statement. An unstable
operator with spectral radius close to one may produce little growth
over a short horizon, whereas a Schur-stable nonnormal operator may
produce substantial amplification before decay. The agreement of a
homogeneous trajectory with the observed EEG is a further question,
whose answer depends also on the initial history and the omitted
residuals. We introduce separate quantities for these properties.

Throughout this subsection, \(H\ge1\) is an integer, the initial
history and comparison samples are available, and all \(H\) transitions
starting at \(t_0,\ldots,t_0+H-1\) are assigned to the same fitted
window \(W_k\). To compare the evolution in companion space with the
recorded EEG, we first introduce the natural projection onto the
current-channel coordinates.

\begin{definition}[Current-channel projection]
\label{def:current_channel_projection}
\uses{def:companion}
Let
\[
\Pi_1
=
\begin{pmatrix}
I_n & 0 & \cdots & 0
\end{pmatrix}
\in\R^{n\times pn},
\]
denote the coordinate projection onto the current-channel block.
For
\[
X_t
=
\begin{pmatrix}
x_t\\
x_{t-1}\\
\vdots\\
x_{t-p+1}
\end{pmatrix},
\]
we have \(\Pi_1X_t=x_t\). Its transpose
\(\Pi_1^\top\) injects a channel vector into the current block,
with all remaining delay blocks set to zero.
\end{definition}

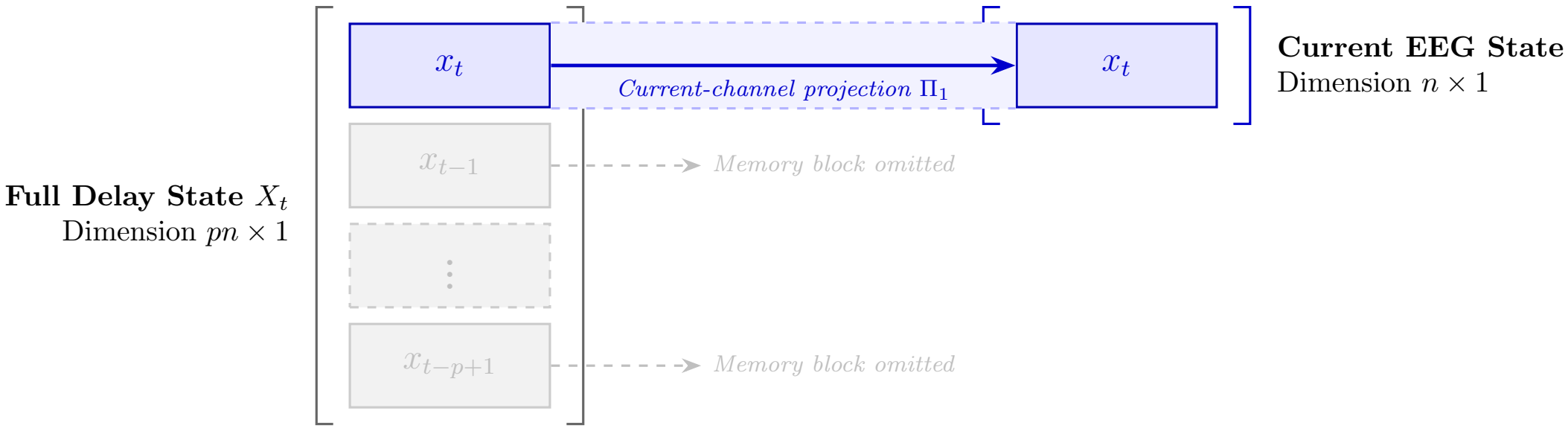
\begin{figure}
\centering
\resizebox{0.85\textwidth}{!}{%
\begin{tikzpicture}[
    >=Stealth,
    block/.style={
        rectangle,
        draw,
        thick,
        minimum width=2.4cm,
        minimum height=1.0cm,
        align=center,
        font=\Large\bfseries
    },
    high/.style={
        block,
        fill=blue!10,
        draw=blue!70!black,
        text=blue!80!black
    },
    mute/.style={
        block,
        fill=gray!10,
        draw=gray!40,
        text=gray!50
    },
    arr/.style={->, line width=1.2pt, blue!80!black}
]

\node[high] (xt) at (0,3) {\(x_t\)};
\node[mute] (xt1) at (0,1.8) {\(x_{t-1}\)};
\node[mute, dashed] (xdots) at (0,0.6) {\(\vdots\)};
\node[mute] (xtp) at (0,-0.6) {\(x_{t-p+1}\)};

\draw[thick, gray!80!black]
(-1.4,3.7) -- (-1.6,3.7) -- (-1.6,-1.3) -- (-1.4,-1.3);

\draw[thick, gray!80!black]
(1.4,3.7) -- (1.6,3.7) -- (1.6,-1.3) -- (1.4,-1.3);

\node[left, align=right] at (-1.8,1.2)
{\textbf{Full Delay State \(X_t\)}\\Dimension \(pn\times1\)};

\node[high] (out) at (8,3) {\(x_t\)};

\draw[thick, blue!80!black]
(6.6,3.7) -- (6.4,3.7) -- (6.4,2.3) -- (6.6,2.3);

\draw[thick, blue!80!black]
(9.4,3.7) -- (9.6,3.7) -- (9.6,2.3) -- (9.4,2.3);

\node[right, align=left] at (9.8,3)
{\textbf{Current EEG State}\\Dimension \(n\times1\)};

\fill[blue!5]
(xt.north east) -- (out.north west) --
(out.south west) -- (xt.south east) -- cycle;

\draw[blue!30, dashed, thick]
(xt.north east) -- (out.north west);

\draw[blue!30, dashed, thick]
(xt.south east) -- (out.south west);

\draw[arr] (xt.east) -- (out.west);

\node[
    font=\footnotesize\itshape,
    text=blue!80!black
] at (4,2.7)
{Current-channel projection \(\Pi_1\)};

\draw[->, gray!50, thick, dashed]
(xt1.east) -- ++(1.8,0)
node[right, font=\footnotesize\itshape]
{Memory block omitted};

\draw[->, gray!50, thick, dashed]
(xtp.east) -- ++(1.8,0)
node[right, font=\footnotesize\itshape]
{Memory block omitted};

\end{tikzpicture}%
}
\caption{The current-channel projection \(\Pi_1\) extracts the present
EEG state \(x_t\) from the augmented delay state \(X_t\). It maps
quantities propagated in companion space to the observed channel
coordinates. The memory blocks are omitted only from this readout.
They remain part of the dynamical state and contribute to subsequent
updates.}
\label{fig:current_channel_projection}
\end{figure}

\begin{definition}[Free-run reconstruction]
\label{def:free_run_reconstruction}
\uses{def:companion, def:current_channel_projection}
Fix the observed initial delay state
\(X_{t_0}\in\R^{pn}\). The free-run reconstruction generated
by \(\mathbf A^{(k)}\) is
\[
\widehat X_{t_0+h}
=
(\mathbf A^{(k)})^hX_{t_0},
\qquad
0\le h\le H.
\]
Its current-channel component is
\[
\widehat x_{t_0+h}
=
\Pi_1(\mathbf A^{(k)})^hX_{t_0}.
\]
Once the fitted operator and initial history are fixed, this
trajectory is generated without inserting subsequent observations
or residual corrections.
\end{definition}

A free-run reconstruction is generated from a single initial history.
It examines the evolution sustained by the fitted interactions without
successive corrections from the recorded signals. When the comparison
samples also enter the estimation, the reconstruction is an in-sample
diagnostic. For prospective forecasting, the fit and tuning are instead
based on information available at the forecast origin.

\begin{figure}
\centering
\resizebox{0.8\textwidth}{!}{%
\begin{tikzpicture}[
    >=Stealth,
    font=\small,
    true_sig/.style={thick, gray!70!black},
    free_sig/.style={line width=1.5pt, blue!80!black},
    error_line/.style={dashed, thick, red!80!black},
    sample_true/.style={
        circle,
        fill=gray!80!black,
        inner sep=1.2pt
    },
    sample_free/.style={
        circle,
        fill=blue!80!black,
        inner sep=1.5pt
    },
    bg_past/.style={fill=gray!10},
    bg_fut/.style={fill=blue!5}
]


\fill[bg_past] (0,-1.5) rectangle (4.5,4.5);

\node[
    font=\footnotesize\bfseries,
    text=gray!70!black
] at (2.25,4.2)
{Initialization (History)};

\fill[bg_fut] (4.5,-1.5) rectangle (12.5,4.5);

\node[
    font=\footnotesize\bfseries,
    text=blue!80!black
] at (8.5,4.2)
{Free-Run Horizon \(H\) (No Residuals)};


\draw[thick, dashed, black]
(4.5,-1.0) -- (4.5,4.5);

\node[above left, font=\small\bfseries] at (4.8,4.5)
{\(t_0\)};


\draw[->, thick]
(-0.2,-1.0) -- (13,-1.0)
node[right, font=\bfseries]
{Time \(t\)};


\draw[true_sig]
plot[smooth, tension=0.6] coordinates {
    (0.5,1.0) (1.5,2.5) (2.5,1.2)
    (3.5,2.8) (4.5,2.0)
    (5.5,1.2) (6.5,3.2) (7.5,2.5)
    (8.5,1.0) (9.5,2.0) (10.5,3.5)
    (11.5,2.2) (12.5,1.5)
};

\foreach \x/\y in {
    0.5/1.0, 1.5/2.5, 2.5/1.2,
    3.5/2.8, 4.5/2.0,
    5.5/1.2, 6.5/3.2, 7.5/2.5,
    8.5/1.0, 9.5/2.0, 10.5/3.5,
    11.5/2.2, 12.5/1.5
} {
    \node[sample_true] at (\x,\y) {};
}

\node[
    below,
    font=\footnotesize\bfseries
] at (2.25,-1.0)
{Initial Delay State \(X_{t_0}\)};


\draw[free_sig]
plot[smooth, tension=0.6] coordinates {
    (4.5,2.0)
    (5.5,1.8) (6.5,2.3) (7.5,1.5)
    (8.5,0.5) (9.5,1.0) (10.5,2.0)
    (11.5,1.0) (12.5,0.2)
};

\foreach \x/\y in {
    4.5/2.0,
    5.5/1.8, 6.5/2.3, 7.5/1.5,
    8.5/0.5, 9.5/1.0, 10.5/2.0,
    11.5/1.0, 12.5/0.2
} {
    \node[sample_free] at (\x,\y) {};
}


\draw[error_line] (5.5,1.2) -- (5.5,1.8);
\draw[error_line] (6.5,3.2) -- (6.5,2.3);
\draw[error_line] (7.5,2.5) -- (7.5,1.5);
\draw[error_line] (8.5,1.0) -- (8.5,0.5);
\draw[error_line] (9.5,2.0) -- (9.5,1.0);

\draw[error_line] (10.5,3.5) -- (10.5,2.0)
node[
    midway,
    right=1pt,
    font=\scriptsize\bfseries,
    text=red!80!black
]
{Error};

\draw[error_line] (11.5,2.2) -- (11.5,1.0);
\draw[error_line] (12.5,1.5) -- (12.5,0.2);


\node[
    font=\footnotesize\bfseries,
    text=gray!80!black,
    right
] at (0.75,3.5)
{True EEG};

\draw[thick, gray!70!black]
(3.1,3.5) -- (3.5,3.5);

\node[sample_true] at (3.3,3.5) {};

\node[
    font=\footnotesize\bfseries,
    text=blue!80!black,
    right
] at (5.0,-0.5)
{Free-Run Reconstruction \(\widehat{x}_{t_0+h}\)};

\node[
    rectangle,
    draw=blue!40,
    fill=white,
    thick,
    rounded corners=3pt,
    align=left,
    font=\scriptsize
] at (8.5,3.3)
{
    \(\widehat{X}_{t_0+h}
     =(\mathbf{A}^{(k)})^hX_{t_0}\)\\
    \(\widehat{x}_{t_0+h}
     =\Pi_1\widehat{X}_{t_0+h}\)
};

\end{tikzpicture}%
}
\caption{Schematic free-run reconstruction from the observed history
at \(t_0\). The gray curve represents the recorded EEG, while the
blue reconstruction evolves through \((\mathbf A^{(k)})^h\) with
residual input set to zero. Dashed red segments show the
observed-channel reconstruction discrepancies. Beyond the first
update, these generally combine several propagated one-step
residuals. The curves are schematic guides between discrete samples.}
\label{fig:free_run_reconstruction}
\end{figure}
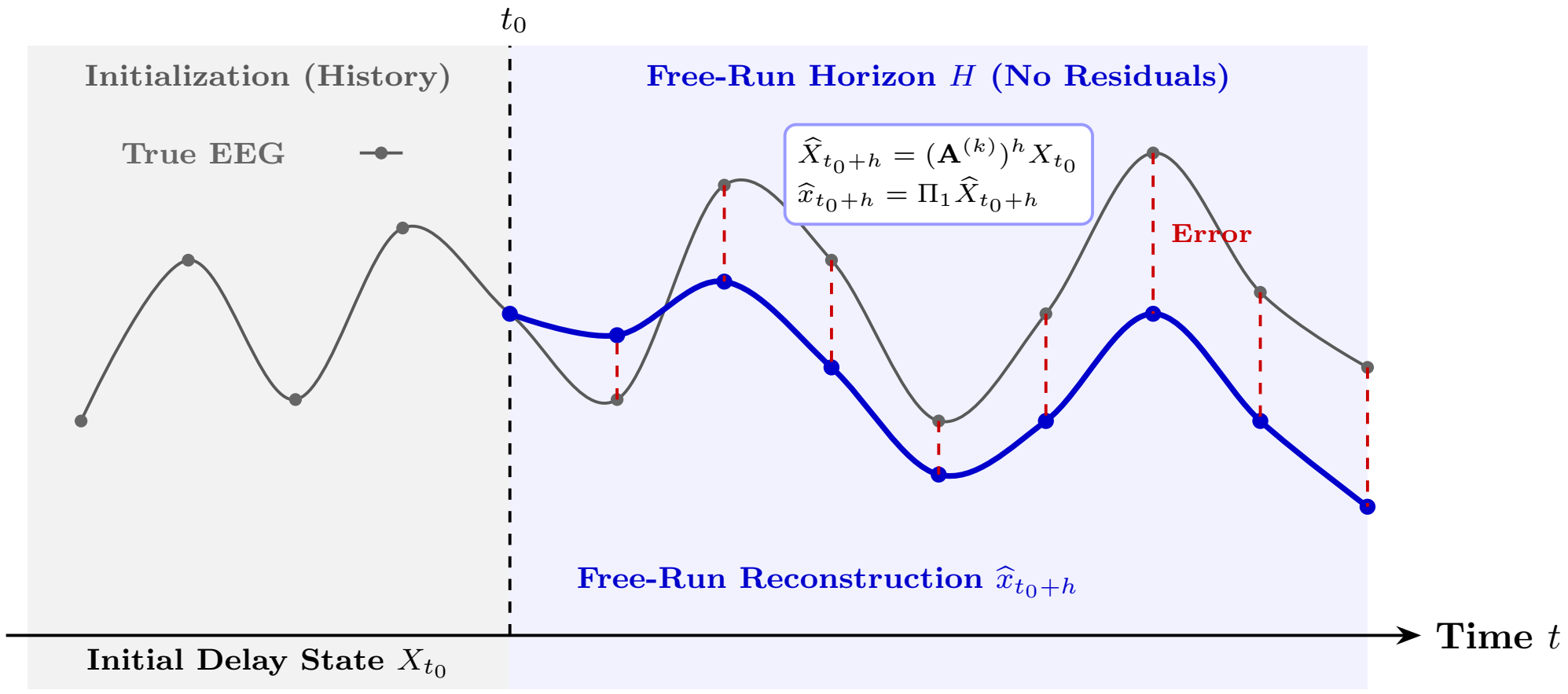

\begin{definition}[Finite-horizon reconstruction error]
\label{def:finite_horizon_reconstruction_error}
\uses{def:companion,
  def:current_channel_projection,
  def:free_run_reconstruction}
The observed-channel root-mean-square reconstruction error is
\[
\operatorname{RMSE}_H
=
\left(
\frac{1}{nH}
\sum_{h=1}^{H}
\left\|
x_{t_0+h}
-
\Pi_1(\mathbf A^{(k)})^hX_{t_0}
\right\|_2^2
\right)^{1/2}.
\]
It measures the root-mean-square discrepancy across the \(n\)
channels and \(H\) comparison samples, using the declared channel
coordinates and scaling.
\end{definition}

\begin{definition}[Observed-channel finite-horizon gain]
\label{def:observed_channel_finite_horizon_gain}
\uses{def:companion, def:current_channel_projection}
Define
\[
G_H(\mathbf A^{(k)})
=
\max_{0\le h\le H}
\left\|
\Pi_1(\mathbf A^{(k)})^h
\right\|_2.
\]
Equivalently,
\[
G_H(\mathbf A^{(k)})
=
\sup_{\|Z\|_2=1}
\max_{0\le h\le H}
\left\|
\Pi_1(\mathbf A^{(k)})^hZ
\right\|_2.
\]
This is the largest observed-channel amplitude over the horizon
generated by a unit-norm perturbation of the full initial delay
state.
\end{definition}

Since \(\|\Pi_1\|_2=1\), the inclusion of \(h=0\) gives
\(G_H(\mathbf A^{(k)})\ge1\). Unlike the reconstruction, which starts
from a particular observed history, the gain examines the direction
of initial perturbation giving the largest current-channel response.
It is consequently a property of the operator and the chosen horizon.

The relation between one-step prediction error and free-run error is
made precise by the following proposition. With the initial history
fixed, the discrepancy is the superposition of the responses to the
intervening residuals.

\begin{proposition}[Finite-horizon residual formula]
\label{prop:finite_horizon_residual_formula}
\uses{def:companion,
  def:current_channel_projection,
  def:free_run_reconstruction}
Suppose that
\[
X_{t+1}
=
\mathbf A^{(k)}X_t+E_{t+1},
\]
holds for every
\(t=t_0,\ldots,t_0+H-1\), with
\(E_{t+1}=\Pi_1^\top\varepsilon_{t+1}\).
For \(1\le h\le H\), let
\[
e_h=x_{t_0+h}-\widehat x_{t_0+h}.
\]
Then
\[
e_h
=
\Pi_1
\sum_{q=0}^{h-1}
(\mathbf A^{(k)})^{h-1-q}
E_{t_0+q+1}
=
\sum_{q=0}^{h-1}
\Pi_1(\mathbf A^{(k)})^{h-1-q}\Pi_1^\top
\varepsilon_{t_0+q+1}.
\]
Consequently,
\[
\|e_h\|_2
\le
\sum_{q=0}^{h-1}
\left\|
\Pi_1(\mathbf A^{(k)})^{h-1-q}\Pi_1^\top
\right\|_2
\|\varepsilon_{t_0+q+1}\|_2.
\]
The coarser bound
\[
\|e_h\|_2
\le
\sum_{q=0}^{h-1}
\left\|
\Pi_1(\mathbf A^{(k)})^{h-1-q}
\right\|_2
\|E_{t_0+q+1}\|_2,
\]
also holds.
\end{proposition}

\begin{proof}
Iteration of the recurrence gives
\[
X_{t_0+h}
=
(\mathbf A^{(k)})^hX_{t_0}
+
\sum_{q=0}^{h-1}
(\mathbf A^{(k)})^{h-1-q}E_{t_0+q+1}.
\]
Apply \(\Pi_1\), subtract the free-run reconstruction, and substitute
\(E_{t_0+q+1}=\Pi_1^\top\varepsilon_{t_0+q+1}\).
The inequalities follow from the triangle inequality and
submultiplicativity of the induced Euclidean norm.
\uses{prop:multistep, def:free_run_reconstruction}
\end{proof}

The identity holds for arbitrary residual sequences. In particular,
\(e_1=\varepsilon_{t_0+1}\), while later discrepancies generally
combine several propagated residuals. The factors in the sum describe
how an error introduced at one step may be attenuated or amplified
by the subsequent dynamics.

For horizons that cross window boundaries, the corresponding formulas
use the exact transition operators of
\Cref{ssec:across_window_transition_operators}, both for the
initial-state response and for propagation after each residual input.

The following result illustrates the distinction among stability,
amplification and reconstruction even in the first-order setting.
The examples have the advantage of allowing these three quantities
to be compared explicitly.

\begin{theorem}[Spectral stability and finite-horizon behavior for \(p=1\)]
\label{thm:stability_finite_window_distinct}
\uses{def:observed_channel_finite_horizon_gain,
  def:finite_horizon_reconstruction_error,
  def:spectral_radius}
For every integer \(H\ge1\), the following statements hold.

\begin{enumerate}[label=(\roman*)]

\item
For every \(\delta>0\), there is an unstable scalar system with
\[
1<G_H<1+\delta.
\]

\item
For every \(L>0\), there is a Schur-stable two-dimensional system
with
\[
G_H>L.
\]
Its spectral radius can be held fixed while \(L\) increases.

\item
For any nonzero constant comparison segment
\(x_{t_0+h}=c\), \(0\le h\le H\), there are Schur-stable scalar
models initialized at \(c\) whose spectral radii tend to zero while
\[
\operatorname{RMSE}_H\longrightarrow |c|.
\]

\end{enumerate}
\end{theorem}

\begin{proof}
For (i), consider
\[
y_{t+1}=(1+\varepsilon)y_t,
\qquad \varepsilon>0.
\]
Its spectral radius is \(1+\varepsilon>1\), and
\[
G_H=(1+\varepsilon)^H.
\]
Choosing
\[
0<\varepsilon<(1+\delta)^{1/H}-1,
\]
gives the required bounds.

For (ii), fix \(r\in(0,1)\) and take
\[
A_M
=
\begin{pmatrix}
r&M\\
0&r
\end{pmatrix},
\qquad M>L.
\]
The spectral radius is \(r\), independently of \(M\). Since \(p=1\),
the current-channel projection is the identity, and
\[
G_H(A_M)
\ge
\|A_M\|_2
\ge
\|A_Me_2\|_2
=
\sqrt{M^2+r^2}
>
L.
\]
The system remains Schur stable despite its arbitrarily large
finite-horizon gain.

For (iii), take
\[
y_{t+1}=ry_t,
\qquad 0<r<1,
\]
and initialize the reconstruction at \(y_{t_0}=c\).
Then
\[
\widehat y_{t_0+h}=r^hc,
\]
so the discrepancy from the constant comparison segment is
\[
|x_{t_0+h}-\widehat y_{t_0+h}|
=
|c|(1-r^h).
\]
Therefore
\[
\operatorname{RMSE}_H
=
|c|
\left(
\frac1H\sum_{h=1}^{H}(1-r^h)^2
\right)^{1/2}
\longrightarrow |c|
\qquad\text{as }r\to0.
\]
\uses{def:observed_channel_finite_horizon_gain,
  def:finite_horizon_reconstruction_error,
  def:spectral_radius,
  def:current_channel_projection}
\end{proof}

\begin{corollary}[Persistence of the distinction for \(p>1\)]
\label{cor:genuine_varp_finite_window}
\uses{thm:stability_finite_window_distinct, def:varp}
For every fixed \(p\ge2\) and \(H\ge1\), the three phenomena in
\Cref{thm:stability_finite_window_distinct} also occur for
VAR\((p)\) models with \(A_p\ne0\).
\end{corollary}

\begin{proof}
For (i), consider the scalar recurrence
\[
y_{t+1}
=
(1+\varepsilon)y_t
+
\eta y_{t-p+1},
\qquad
\varepsilon>0,
\quad
\eta>0.
\]
Its last-lag coefficient is nonzero, and its companion characteristic
polynomial is
\[
f_{\varepsilon,\eta}(\zeta)
=
\zeta^p-(1+\varepsilon)\zeta^{p-1}-\eta.
\]
Since
\(f_{\varepsilon,\eta}(1+\varepsilon)=-\eta<0\)
and \(f_{\varepsilon,\eta}(\zeta)\to+\infty\) as
\(\zeta\to+\infty\), the companion operator has a real eigenvalue
greater than \(1+\varepsilon\).

For fixed \(H\), the gain \(G_H\) is continuous in
\(\varepsilon\) and \(\eta\), because it is a finite maximum of
norms of matrix powers. At \(\varepsilon=\eta=0\), the limiting
companion operator \(C_0\) satisfies
\[
\Pi_1C_0^h=\Pi_1
\qquad\text{for every }h\ge0,
\]
and hence \(G_H(C_0)=1\). Moreover, for positive
\(\varepsilon,\eta\), the one-step observed-channel gain is at least
\(1+\varepsilon>1\). Sufficiently small positive parameters
therefore give \(1<G_H<1+\delta\) while preserving instability and
a nonzero last-lag coefficient.

For (ii), fix
\[
0<r<1,
\qquad
0<\eta<1-r,
\]
and let
\[
A_1=A_M=
\begin{pmatrix}
r&M\\
0&r
\end{pmatrix},
\qquad
A_p=\eta I_2,
\]
with all intervening lag matrices equal to zero.

Ordering the companion coordinates by channel gives a block
upper-triangular matrix whose two diagonal blocks are both
\[
C_{r,\eta}
=
\mathcal C(r,0,\ldots,0,\eta).
\]
The off-diagonal block contains the coupling coefficient \(M\).
Since \(r+\eta<1\),
\Cref{thm:lag_norm_stability_certificate} makes
\(C_{r,\eta}\) Schur stable. The full companion operator is
therefore Schur stable for every \(M\), with a spectrum independent
of \(M\).

Its one-step observed-channel gain satisfies
\[
G_H(\mathbf A)
\ge
\|\Pi_1\mathbf A\|_2
=
\left\|
\begin{pmatrix}
A_M&0&\cdots&0&\eta I_2
\end{pmatrix}
\right\|_2
\ge
\|A_M\|_2
\ge M.
\]
Taking \(M>L\) proves the claim with a fixed nonzero last-lag
coefficient.

For (iii), choose \(0<\alpha<1\) and consider
\[
y_{t+1}
=
\frac{\alpha}{2}y_t
+
\frac{\alpha^p}{2}y_{t-p+1}.
\]
Its characteristic polynomial is
\[
f_\alpha(\zeta)
=
\zeta^p
-
\frac{\alpha}{2}\zeta^{p-1}
-
\frac{\alpha^p}{2}.
\]
The number \(\alpha\) is a root. If another root satisfied
\(|\zeta|>\alpha\), the characteristic equation would give
\[
1
\le
\frac{\alpha}{2|\zeta|}
+
\frac12\left(\frac{\alpha}{|\zeta|}\right)^p
<
1,
\]
a contradiction. Thus the companion spectral radius is exactly
\(\alpha\), and the last-lag coefficient is nonzero.

Initialize all \(p\) history samples at \(c\ne0\). The positive
coefficients preserve the sign of \(c\), and their sum satisfies
\[
\frac{\alpha+\alpha^p}{2}\le\alpha<1.
\]
Induction therefore gives
\[
|\widehat y_{t_0+h}|\le\alpha|c|
\qquad\text{for every }h\ge1.
\]
For the constant comparison segment \(x_{t_0+h}=c\),
\[
(1-\alpha)|c|
\le
|x_{t_0+h}-\widehat y_{t_0+h}|
\le
|c|.
\]
Consequently,
\[
(1-\alpha)|c|
\le
\operatorname{RMSE}_H
\le
|c|,
\]
so \(\operatorname{RMSE}_H\to|c|\) as
\(\alpha\to0\), while the spectral radius also tends to zero.
\uses{thm:lag_norm_stability_certificate,
  def:companion,
  def:spectral_radius,
  def:observed_channel_finite_horizon_gain,
  def:finite_horizon_reconstruction_error}
\end{proof}

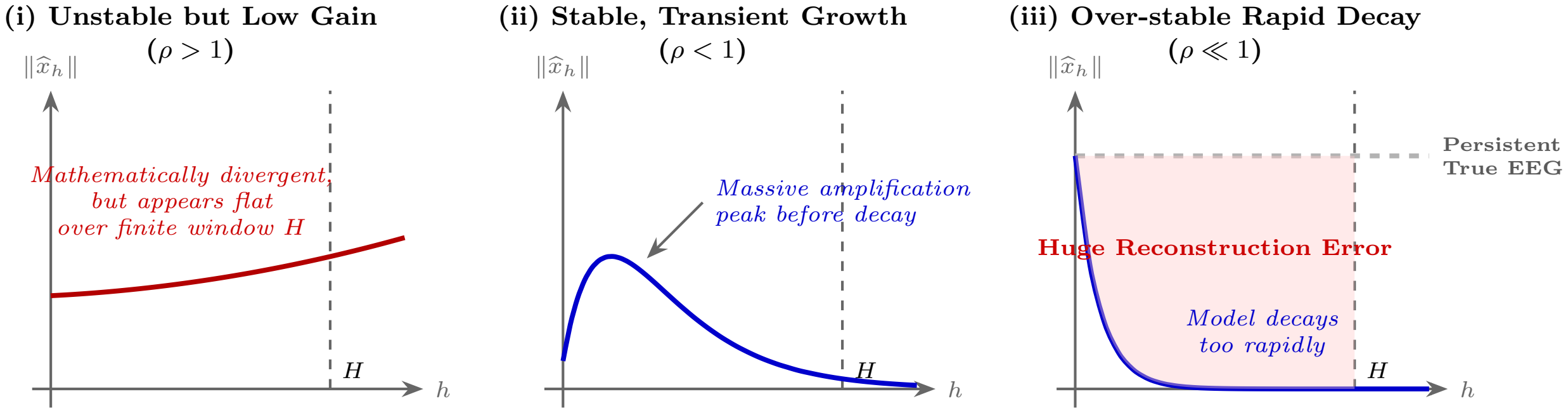
\begin{figure}
\centering
\resizebox{\textwidth}{!}{%
\begin{tikzpicture}[
    >=Stealth,
    axis/.style={->, thick, gray!80!black},
    curve/.style={line width=1.5pt, blue!80!black},
    curve_unstable/.style={line width=1.5pt, red!70!black},
    true_sig/.style={line width=1.5pt, dashed, gray!60},
    horizon/.style={dashed, thick, black!60},
    err_shade/.style={fill=red!20, opacity=0.4}
]


\begin{scope}[shift={(0,0)}]

    \node[
        font=\footnotesize\bfseries,
        align=center
    ] at (1.5,3.8)
    {(i) Unstable but Low Gain\\(\(\rho > 1\))};

    \draw[axis] (-0.2,0) -- (4.0,0)
    node[right, font=\scriptsize] {\(h\)};

    \draw[axis] (0,-0.2) -- (0,3.2)
    node[above, font=\scriptsize]
    {\(\|\widehat{x}_h\|\)};

    \draw[horizon] (3.0,0) -- (3.0,3.2);

    \node[
        right,
        font=\scriptsize\bfseries
    ] at (3.0,0.2)
    {\(H\)};

    \draw[curve_unstable]
    plot[smooth, domain=0:3.8]
    (\x,{1 + 0.05*\x + 0.03*\x^2});

    \node[
        font=\scriptsize\itshape,
        text=red!80!black,
        align=center
    ] at (1.4,2.0)
    {Mathematically divergent,\\
     but appears flat\\
     over finite window \(H\)};

\end{scope}


\begin{scope}[shift={(5.5,0)}]

    \node[
        font=\footnotesize\bfseries,
        align=center
    ] at (1.5,3.8)
    {(ii) Stable, Transient Growth\\(\(\rho < 1\))};

    \draw[axis] (-0.2,0) -- (4.0,0)
    node[right, font=\scriptsize] {\(h\)};

    \draw[axis] (0,-0.2) -- (0,3.2)
    node[above, font=\scriptsize]
    {\(\|\widehat{x}_h\|\)};

    \draw[horizon] (3.0,0) -- (3.0,3.2);

    \node[
        right,
        font=\scriptsize\bfseries
    ] at (3.0,0.2)
    {\(H\)};

    \draw[curve]
    plot[smooth, domain=0:3.8, samples=50]
    (\x,{0.3*exp(-0.8*\x) + 6*\x*exp(-1.8*\x)});

    \draw[<-, thick, gray!80!black]
    (0.9,1.4) -- (1.5,2.0)
    node[
        right,
        font=\scriptsize\itshape,
        text=blue!80!black,
        align=left
    ]
    {Massive amplification\\peak before decay};

\end{scope}


\begin{scope}[shift={(11.0,0)}]

    \node[
        font=\footnotesize\bfseries,
        align=center
    ] at (1.5,3.8)
    {(iii) Over-stable Rapid Decay\\(\(\rho \ll 1\))};

    \draw[axis] (-0.2,0) -- (4.0,0)
    node[right, font=\scriptsize] {\(h\)};

    \draw[axis] (0,-0.2) -- (0,3.2)
    node[above, font=\scriptsize]
    {\(\|\widehat{x}_h\|\)};

    \draw[horizon] (3.0,0) -- (3.0,3.2);

    \node[
        right,
        font=\scriptsize\bfseries
    ] at (3.0,0.2)
    {\(H\)};

    \draw[true_sig] (0,2.5) -- (3.8,2.5)
    node[
        right,
        font=\tiny\bfseries,
        text=gray!70!black,
        align=left
    ]
    {Persistent\\True EEG};

    \draw[curve]
    plot[smooth, domain=0:3.8]
    (\x,{2.5*exp(-4*\x)});

    \fill[err_shade]
    (0,0) --
    plot[smooth, domain=0:3.0]
    (\x,{2.5*exp(-4*\x)}) --
    (3.0,2.5) -- (0,2.5) -- cycle;

    \node[
        font=\scriptsize\bfseries,
        text=red!80!black
    ] at (1.5,1.5)
    {Huge Reconstruction Error};

    \node[
        font=\scriptsize\itshape,
        text=blue!80!black,
        align=center
    ] at (2.0,0.6)
    {Model decays\\too rapidly};

\end{scope}

\end{tikzpicture}%
}
\caption{Schematic comparison of asymptotic stability and
finite-horizon behavior. Panel \textbf{i} illustrates mild
finite-horizon growth in an unstable system. Panel \textbf{ii}
illustrates transient amplification followed by decay in a
Schur-stable system. Panel \textbf{iii} compares a rapidly decaying
stable reconstruction with a persistent observation segment.
The curves illustrate qualitative behavior rather than numerical
solutions of the examples in the proof. The shaded discrepancy is
illustrative, while \(\operatorname{RMSE}_H\) is computed from the
discrete comparison samples.}
\label{fig:asymptotic_vs_finite}
\end{figure}

These examples exhibit three different aspects of a fitted network.
A slightly unstable mode may grow slowly over the interval of interest,
a stable network may amplify perturbations strongly through its
nonnormal structure, and rapid homogeneous decay may yield a poor
reconstruction of a persistent signal. The preceding corollary shows
that all three phenomena persist when the last retained lag is nonzero.

For EEG recordings, the last example suggests examining the free-run
error together with the one-step residuals. Persistent fluctuations in
a stable stochastic model may be sustained by residual input even as
its homogeneous response decays. The residual formula above describes
the respective contributions of these inputs and their propagation
through the fitted network.

When comparing a fitted operator with a stabilized one, we therefore
use the same initial histories, channel coordinates and horizons.
The spectral radius, observed-channel gain and reconstruction error
then describe respectively the changes in asymptotic behaviour,
possible finite-time amplification and agreement with the recording.

\subsection{Companion-preserving stable projection and stabilization distance}

The preceding results suggest a different approach to imposing
stability. Rather than increasing a regularization penalty until the
spectral constraint is satisfied, one may begin with a fitted model
and seek the smallest change of its lag coefficients that brings its
spectrum into a prescribed disk. The resulting approximation problem
is posed in the space of update blocks, so that the memory shifts are
preserved. It also gives rise to a distance measuring the extent of
the modification required.

\begin{definition}[Companion spectral constraint set]
\label{def:companion_stable_set}
\uses{def:companion_admissible_estimator, def:companion, def:spectral_radius}
For \(\varepsilon\in[0,1)\), define
\[
\mathfrak S_\varepsilon
=
\left\{
B\in\R^{n\times pn}
\;\middle|\;
\rho\big(\mathcal C(B)\big)\le1-\varepsilon
\right\},
\]
where \(\mathcal C(B)\) denotes the companion operator obtained by inserting
the update block \(B\) into its first block row and retaining the
deterministic delay-shift rows.
\end{definition}

For \(\varepsilon>0\), the parameter \(\varepsilon\) prescribes a
positive margin from the unit circle and all the corresponding
operators are Schur stable. It is convenient to include the limiting
case \(\varepsilon=0\), for which the spectrum lies in the closed
unit disk. As noted above, boundedness at the boundary requires
semisimplicity of its unit-modulus eigenvalues, and \(\mathfrak S_0\)
can therefore contain operators exhibiting polynomial growth.

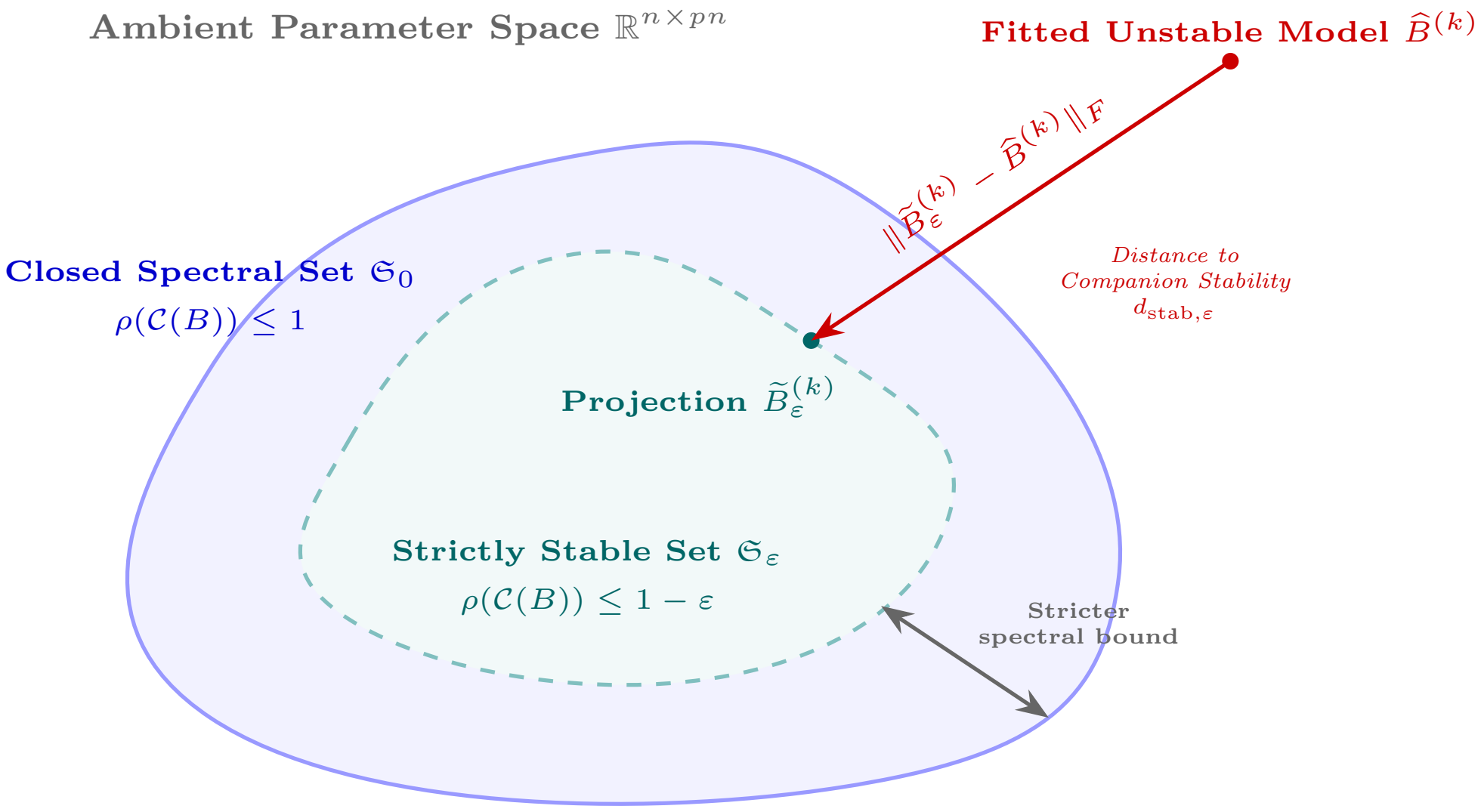
\begin{figure}
\centering
\resizebox{0.8\textwidth}{!}{%
\begin{tikzpicture}[
>=Stealth,
stable_region/.style={fill=blue!5, draw=blue!40, thick},
epsilon_region/.style={fill=teal!5, draw=teal!50, thick, dashed},
proj_arrow/.style={->, thick, red!80!black},
node_point/.style={circle, fill=black, inner sep=1.2pt}
]

\node[
font=\scriptsize\bfseries,
text=gray!80!black,
anchor=north west
] at (-3.5, 3.71)
{Ambient Parameter Space \(\R^{n \times pn}\)};

\draw[stable_region] plot [smooth cycle, tension=0.8] coordinates {
(0, 2.5) (-2.5, 1.0) (-2.5, -1.5)
(2.0, -2.0) (4.0, -0.5) (2.5, 2.0)
};

\node[
font=\tiny\bfseries,
text=blue!80!black,
align=center
] at (-2.5, 1.5)
{Closed Spectral Set \(\mathfrak{S}_0\) \\[1mm]
\(\rho(\mathcal{C}(B)) \le 1\)};

\draw[epsilon_region] plot [smooth cycle, tension=0.8] coordinates {
(0, 1.8) (-1.5, 0.5) (-1.5, -0.8)
(1.2, -1.2) (2.8, 0.0) (1.8, 1.2)
};

\node[
font=\tiny\bfseries,
text=teal!80!black,
align=center
] at (0.2, -0.5)
{Strictly Stable Set \(\mathfrak{S}_\varepsilon\) \\[1mm]
\(\rho(\mathcal{C}(B)) \le 1 - \varepsilon\)};

\draw[<->, thick, gray!80!black]
(2.3, -0.7) -- (3.5, -1.5)
node[
midway,
above right,
font=\tiny\bfseries,
scale=0.75,
align=center
]
{Stricter\\spectral bound};

\coordinate (B_proj) at (1.8, 1.2);

\node[node_point, fill=teal!80!black] at (B_proj) {};

\node[
font=\tiny\bfseries,
text=teal!80!black,
align=center
] at (1.0, 0.8)
{Projection \(\widetilde{B}_\varepsilon^{(k)}\)};

\coordinate (B_fit) at (4.8, 3.2);

\node[node_point, fill=red!80!black] at (B_fit) {};

\node[
font=\tiny\bfseries,
text=red!80!black,
align=center
] at (4.8, 3.45)
{Fitted Unstable Model \(\widehat{B}^{(k)}\)};

\draw[proj_arrow] (B_fit) -- (B_proj);

\node[
font=\tiny\bfseries,
text=red!80!black,
align=center,
rotate=33.7
] at (3.1, 2.45)
{\(\|\widetilde B_\varepsilon^{(k)}
-\widehat B^{(k)}\|_F\)};

\node[
font=\tiny\itshape,
text=red!80!black,
align=center,
scale=0.75
] at (4.4, 1.6)
{Distance to\\Companion Stability\\
\(d_{\mathrm{stab},\varepsilon}\)};

\end{tikzpicture}%
}
\caption{Schematic companion-preserving stable projection in the space of
update blocks for \(0<\varepsilon<1\). The fitted block
\(\widehat B^{(k)}\) is projected in Frobenius norm onto
\(\mathfrak S_\varepsilon\), and the minimal distance is
\(d_{\mathrm{stab},\varepsilon}(\widehat B^{(k)})\).
The nested outlines illustrate the tightening of the spectral constraint.
The parameter \(\varepsilon\) specifies a spectral-radius margin, not a
Euclidean separation between the sets. The feasible sets can be nonconvex
and unbounded, and the minimizing block need not be unique.}
\label{fig:companion_stable_projection}
\end{figure}

\begin{definition}[Companion-preserving stable projection]
\label{def:companion_preserving_stable_projection}
\uses{def:companion_admissible_estimator, def:companion_stable_set}
Let
\[
\widehat B^{(k)}
=
(\widehat A_1^{(k)}\,\cdots\,\widehat A_p^{(k)})
\in\R^{n\times pn},
\]
be the fitted VAR\((p)\) update block. For
\(\varepsilon\in[0,1)\), a
\emph{companion-preserving stable projection} is any minimizer
\[
\widetilde B_\varepsilon^{(k)}
\in
\operatorname*{arg\,min}_{B\in\mathfrak S_\varepsilon}
\|B-\widehat B^{(k)}\|_F^2.
\]
Equivalently, writing \(B=(A_1\,\cdots\,A_p)\), the objective is
\[
\sum_{\ell=1}^{p}
\|A_\ell-\widehat A_\ell^{(k)}\|_F^2,
\]
subject to
\[
\rho\big(\mathcal C(A_1,\ldots,A_p)\big)
\le1-\varepsilon.
\]
Only the update block is modified. At \(\varepsilon=0\), this projection
enforces the closed unit-disk constraint without imposing semisimplicity
on boundary eigenvalues.
\end{definition}

Because the deterministic delay-shift rows are unchanged,
\[
\|\mathcal C(B)-\mathcal C(\widehat B^{(k)})\|_F
=
\|B-\widehat B^{(k)}\|_F.
\]
The objective therefore also measures the Frobenius change of the full
companion operator under the prescribed structural restriction.

\begin{theorem}[Existence of the companion-preserving stable projection]
\label{thm:stable_projection_exists}
\uses{def:companion_stable_set, def:companion_preserving_stable_projection}
For every fitted block
\(\widehat B^{(k)}\in\R^{n\times pn}\) and every
\(\varepsilon\in[0,1)\), the problem
\[
\min_{B\in\mathfrak S_\varepsilon}
\|B-\widehat B^{(k)}\|_F^2,
\]
has at least one solution.
\end{theorem}

\begin{proof}
The set \(\mathfrak S_\varepsilon\) is nonempty because \(B=0\) is
feasible. Its companion operator is the nilpotent pure-delay shift and
therefore has spectral radius zero. The map
\(B\mapsto\mathcal C(B)\) is affine and continuous. Since the spectral
radius is continuous in finite dimensions,
\(\mathfrak S_\varepsilon\) is closed.

The feasible point \(B=0\) has objective value
\(\|\widehat B^{(k)}\|_F^2\). It is therefore sufficient to minimize over
the nonempty set
\[
K
=
\left\{
B\in\mathfrak S_\varepsilon
\;\middle|\;
\|B-\widehat B^{(k)}\|_F^2
\le
\|\widehat B^{(k)}\|_F^2
\right\}.
\]
Every feasible point outside \(K\) has larger objective value than
\(B=0\). Moreover, \(K\) is closed, and every \(B\in K\) satisfies
\[
\|B\|_F
\le
\|B-\widehat B^{(k)}\|_F
+
\|\widehat B^{(k)}\|_F
\le
2\|\widehat B^{(k)}\|_F.
\]
Thus \(K\) is compact. The continuous objective attains its minimum on
\(K\) by the Weierstrass theorem, and this minimum is also the minimum
over \(\mathfrak S_\varepsilon\).
\uses{def:companion_stable_set, def:spectral_radius}
\end{proof}

The existence of a closest block is useful even though the geometry
of the constraint set is generally nonconvex and the minimizer may
not be unique. In that case we use the selection rule of
\Cref{def:admissible_analysis_specification}. If the fitted block is
already feasible, its unique projection is the block itself.

\begin{definition}[Stabilization distance]
\label{def:distance_to_companion_stability}
\uses{def:companion_stable_set,
  def:companion_preserving_stable_projection,
  thm:stable_projection_exists}
The \(\varepsilon\)-stabilization distance of the fitted block
\(\widehat B^{(k)}\) is
\[
d_{\mathrm{stab},\varepsilon}(\widehat B^{(k)})
=
\inf_{B\in\mathfrak S_\varepsilon}
\|B-\widehat B^{(k)}\|_F.
\]
By \Cref{thm:stable_projection_exists}, this infimum is attained.
For every companion-preserving stable projection,
\[
d_{\mathrm{stab},\varepsilon}(\widehat B^{(k)})
=
\|\widetilde B_\varepsilon^{(k)}
-\widehat B^{(k)}\|_F.
\]
The distance is uniquely determined even when the minimizing block is
not.
\end{definition}

\begin{proposition}[Zero stabilization distance and feasibility]
\label{prop:stabilization_distance_detects_instability}
\uses{def:distance_to_companion_stability, def:companion, def:spectral_radius}
For \(\varepsilon\in[0,1)\),
\[
d_{\mathrm{stab},\varepsilon}(\widehat B^{(k)})=0,
\]
if and only if
\[
\rho\big(\mathcal C(\widehat B^{(k)})\big)
\le1-\varepsilon.
\]
\end{proposition}

\begin{proof}
If
\(\rho(\mathcal C(\widehat B^{(k)}))\le1-\varepsilon\), then
\(\widehat B^{(k)}\in\mathfrak S_\varepsilon\), so the distance is zero.

Conversely, suppose the distance is zero. Since the infimum is attained,
there exists
\(\widetilde B_\varepsilon^{(k)}\in\mathfrak S_\varepsilon\) with
\[
\|\widetilde B_\varepsilon^{(k)}
-\widehat B^{(k)}\|_F=0.
\]
Hence
\(\widetilde B_\varepsilon^{(k)}=\widehat B^{(k)}\), which proves
that the fitted block satisfies the spectral constraint.
\uses{def:companion_stable_set,
  def:distance_to_companion_stability,
  thm:stable_projection_exists}
\end{proof}

A positive distance records failure of the prescribed spectral bound.
For \(\varepsilon>0\), this can occur even when the fitted model is
Schur stable. In particular, a fitted operator satisfying
\[
1-\varepsilon
<
\rho\big(\mathcal C(\widehat B^{(k)})\big)
<
1,
\]
is Schur stable but has positive
\(\varepsilon\)-stabilization distance.

\begin{proposition}[Monotonicity of stabilization distance]
\label{prop:stab_distance_monotonicity}
\uses{def:distance_to_companion_stability}
If \(0\le\varepsilon_1\le\varepsilon_2<1\), then
\[
d_{\mathrm{stab},\varepsilon_1}(\widehat B^{(k)})
\le
d_{\mathrm{stab},\varepsilon_2}(\widehat B^{(k)}).
\]
\end{proposition}

\begin{proof}
Since \(1-\varepsilon_2\le1-\varepsilon_1\),
\[
\mathfrak S_{\varepsilon_2}
\subseteq
\mathfrak S_{\varepsilon_1}.
\]
The infimum of the same objective over the larger feasible set cannot
exceed its infimum over the smaller one.
\uses{def:companion_stable_set, def:distance_to_companion_stability}
\end{proof}

Thus the distances associated with increasing values of the spectral
margin describe a nondecreasing profile of the coefficient changes
required to bring the spectrum progressively farther inside the unit
disk.

The existence theorem concerns a global minimizer. A numerical method
may instead return a local solution or another feasible stabilization.
For any verified feasible block
\(B_{\mathrm{num}}^{(k)}\in\mathfrak S_\varepsilon\),
\[
d_{\mathrm{stab},\varepsilon}(\widehat B^{(k)})
\le
\|B_{\mathrm{num}}^{(k)}-\widehat B^{(k)}\|_F.
\]
Unless global optimality is established, this computed modification
provides an upper bound on the stabilization distance. The numerical
method, its initialization, and its stopping and feasibility tolerances
are therefore included in the analysis specification.

The stabilization distance is related to the notion of neural fragility
studied in \Cref{sec:sarma_bridge}. Both constructions ask how far the
fitted interactions must be modified to attain a prescribed spectral
condition, but they approach the boundary from different perspectives.
Starting from a Schur-stable operator, neural fragility seeks a
perturbation in a prescribed class that brings an eigenvalue to the
instability boundary. Stabilization instead seeks the nearest update
block satisfying the prescribed spectral constraint. The former can
be resolved by channel or lag, according to the perturbation class,
while the latter measures the change required of the update block as
a whole. Their joint study suggests examining both the susceptibility
of particular interactions to destabilization and the changes needed
to restore a prescribed degree of stability.

Like the coefficient penalties introduced earlier, the stabilization
distance depends on the geometry of the channel coordinates. Relative
rescaling of channels may change the Frobenius distance while preserving
the companion spectrum. Comparisons across windows or models are thus
made with a common channel representation, scaling convention, lag
order and spectral margin.

In a recording spanning the transition to a seizure, the distances
associated with successive fitted windows provide a way of tracking
the coefficient modifications required to maintain a common spectral
margin. Together with the finite-horizon quantities of the preceding
subsection, they provide a natural starting point for examining the
evolution of the fitted network near seizure onset.

\clearpage

\section{First-order epilepsy-network biomarkers and their VAR(\(p\)) lifts}
\label{sec:sarma_bridge}

The biomarkers introduced in \cite{quantitativeEpilepsySurgery,
sourceSinkConnectivity,liHuynh2022,neuralFragilityMarker,eigenvectorBiomarker}
bring out different aspects of the same fitted dynamics. A region may receive
strong influences from the surrounding network, yet require a substantial
change of its coefficients to destabilize the system. Likewise, the regions
in which a dynamical mode is most strongly expressed need not be those
through which it is most readily excited. The purpose of this section is
to develop finite-memory versions of these biomarkers and to clarify the
relations and distinctions among them. We will see in particular that the
companion structure places rather stringent restrictions on the lag profiles
of certain biomarkers, while others retain information specific to the
individual channels and delays.

We write \(A\) for a first-order state matrix and \(\mathbf A^{(k)}\) for
the companion operator in window \(W_k\). Throughout the spectral and
perturbative constructions we work with the unthresholded operators.
Graph constructions follow the previously specified thresholding convention.
Admissible perturbations modify the fitted lag blocks, leaving the
deterministic delay shifts unchanged.

\subsection{First-order neural fragility as structured distance to instability}

The notion of neural fragility arises from asking how much the interactions
associated with a particular channel must change in order to destabilize
the fitted dynamics. It is convenient to begin with a slightly more general
problem. Let \(A\in\C^{d\times d}\) and prescribe a spectral target
\(r\in\C\setminus\Spec(A)\). We seek a perturbation of least norm for
which the perturbed operator has eigenvalue \(r\). We first work over
\(\C\), writing \(^*\) for conjugate transpose, and then consider the
additional constraints imposed by real coefficients.

When \(A\) is Schur stable, placing an eigenvalue at a target satisfying
\(|r|\ge1\) destroys Schur stability. A target on the unit circle imposes
a boundary eigenvalue, although it does not constrain the remaining
eigenvalues to lie inside the closed unit disk. The distance to loss of
Schur stability is obtained by minimizing the fixed-target distance over
the entire unit circle.

For a coordinate \(i\in\{1,\ldots,d\}\), let \(e_i\) be the \(i\)th
standard basis vector. Two natural perturbation classes are
\[
\mathcal R_i
=
\left\{
e_i g^*
\;\middle|\;
g\in\C^d
\right\},
\qquad
\mathcal C_i
=
\left\{
g e_i^*
\;\middle|\;
g\in\C^d
\right\}.
\]
The distinction between these two classes is particularly natural in a
network. A row perturbation changes the coefficients governing the response
of channel \(i\) to its surroundings, while a column perturbation changes
the coefficients through which that channel influences the other update
equations. Both classes include the self-interaction coefficient \(A_{ii}\).

We measure perturbations using the operator \(2\)-norm,
\[
\|\Delta\|_2
=
\sup_{\|x\|_2=1}\|\Delta x\|_2
=
\sigma_{\max}(\Delta).
\]
For either of the rank-one structures above,
\[
\|e_i g^*\|_2
=
\|g e_i^*\|_2
=
\|g\|_2.
\]
Their Frobenius norms have the same value.

Without a row or column restriction, the fixed-target distance is
\[
\inf\left\{
\|\Delta\|_2
\;\middle|\;
\Delta\in\C^{d\times d},
\quad
r\in\Spec(A+\Delta)
\right\}
=
\sigma_{\min}(rI-A).
\]
This is the spectral-norm distance to singularity
\cite{trefethen2005}. To verify the identity, write \(M=rI-A\).
If \(M-\Delta\) is singular, there is a unit vector \(v\) such that
\(Mv=\Delta v\), and hence
\[
\|\Delta\|_2
\ge
\|\Delta v\|_2
=
\|Mv\|_2
\ge
\sigma_{\min}(M).
\]
Conversely, choose unit singular vectors \(u,v\) satisfying
\[
Mv=\sigma_{\min}(M)u.
\]
Then
\[
\Delta_\star
=
\sigma_{\min}(M)uv^*,
\]
satisfies
\[
(M-\Delta_\star)v=0,
\qquad
\|\Delta_\star\|_2=\sigma_{\min}(M),
\]
which attains the lower bound.

The minimizing perturbation \(\Delta_\star\) may involve coefficients
throughout the network. To examine the contribution of a particular channel
to its stability, we restrict the perturbation to a row or a column.

\begin{definition}[First-order row and column fragility]
\label{def:first_order_row_column_fragility}
\uses{}
Let \(A\in\C^{d\times d}\), let \(r\notin\Spec(A)\), and fix
\(i\in\{1,\ldots,d\}\).

The \emph{row fragility distance} at target \(r\) is
\begin{equation}
d_i^{\mathrm{row}}(A;r)
=
\inf\left\{
\|e_i g^*\|_2
\;\middle|\;
g\in\C^d,
\quad
r\in\Spec(A+e_i g^*)
\right\}.
\end{equation}
The \emph{column fragility distance} at target \(r\) is
\begin{equation}
d_i^{\mathrm{col}}(A;r)
=
\inf\left\{
\|g e_i^*\|_2
\;\middle|\;
g\in\C^d,
\quad
r\in\Spec(A+g e_i^*)
\right\}.
\end{equation}
Both quantities allow complex perturbations.
\end{definition}

For a fixed target and perturbation class, smaller distances indicate
greater fragility, with any subsequent inversion or normalization specified
separately.

Because the admissible row and column perturbations are subsets of
the unrestricted perturbation class,
\[
\sigma_{\min}(rI-A)
\le
\min\left\{
d_i^{\mathrm{row}}(A;r),
d_i^{\mathrm{col}}(A;r)
\right\}.
\]
The structured distances can therefore exceed the global distance
to placing \(r\) in the spectrum.

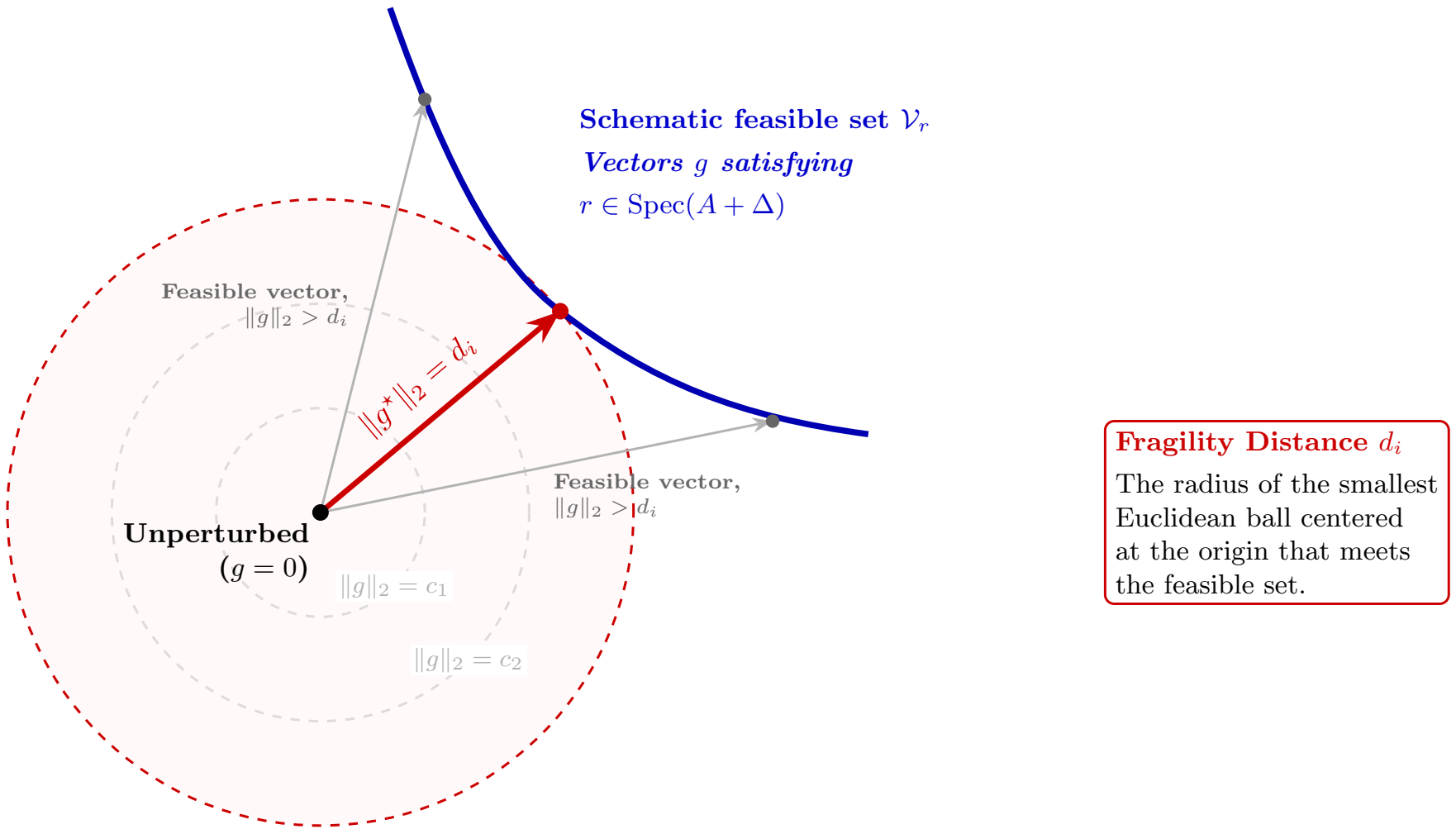
\begin{figure}
\centering
\resizebox{0.7\textwidth}{!}{%
\begin{tikzpicture}[
    >=Stealth,
    font=\small,
    level_set/.style={
        circle,
        draw=gray!40,
        thick,
        dashed,
        fill=none
    },
    manifold/.style={
        line width=2pt,
        blue!70!black
    },
    vec_sub/.style={
        ->,
        thick,
        gray!60
    },
    vec_opt/.style={
        ->,
        line width=1.8pt,
        red!80!black
    }
]

\draw[level_set] (0,0) circle (1.2cm);
\draw[level_set] (0,0) circle (2.4cm);

\draw[
    level_set,
    draw=red!40,
    fill=red!5,
    opacity=0.4
] (0,0) circle (3.6cm);

\draw[
    level_set,
    draw=red!80!black,
    thick
] (0,0) circle (3.6cm);

\node[
    font=\footnotesize\bfseries,
    text=gray!60,
    fill=white,
    inner sep=1pt
] at (0.85, -0.85)
{\(\|g\|_2 = c_1\)};

\node[
    font=\footnotesize\bfseries,
    text=gray!60,
    fill=white,
    inner sep=1pt
] at (1.7, -1.7)
{\(\|g\|_2 = c_2\)};

\draw[manifold]
(0.8, 5.8)
.. controls (1.5, 3.8) and (2.1, 2.8) ..
(2.758, 2.314)
.. controls (3.8, 1.5) and (4.8, 1.1) ..
(6.3, 0.9);

\node[
    font=\small\bfseries,
    text=blue!80!black,
    align=left,
    fill=white,
    inner sep=2pt
] at (5.0, 4.0)
{Schematic feasible set \(\mathcal V_r\) \\[1mm]
\itshape Vectors \(g\) satisfying \\[1mm]
\itshape \(r \in \Spec(A+\Delta)\)};

\coordinate (S1) at (1.2, 4.75);

\draw[vec_sub] (0,0) -- (S1)
node[
    midway,
    left=4pt,
    font=\scriptsize\bfseries,
    text=gray!80!black,
    align=right
]
{Feasible vector,\\\(\|g\|_2>d_i\)};

\filldraw[gray!80!black] (S1) circle (2pt);

\coordinate (S2) at (5.2, 1.05);

\draw[vec_sub] (0,0) -- (S2)
node[
    midway,
    below right=-2pt,
    font=\scriptsize\bfseries,
    text=gray!80!black,
    align=left
]
{Feasible vector,\\\(\|g\|_2>d_i\)};

\filldraw[gray!80!black] (S2) circle (2pt);

\coordinate (Opt) at (2.758, 2.314);

\draw[vec_opt] (0,0) -- (Opt)
node[
    midway,
    sloped,
    above=2pt,
    font=\normalsize\bfseries
]
{\(\|g^\star\|_2=d_i\)};

\filldraw[red!80!black] (Opt) circle (2.5pt);

\filldraw[black] (0,0) circle (2.5pt);

\node[
    below left,
    font=\small\bfseries,
    align=right
] at (0,0)
{Unperturbed\\(\(g=0\))};

\node[
    draw=red!80!black,
    fill=white,
    thick,
    rounded corners=3pt,
    align=left
] at (11.0, 0.0)
{
    \textbf{\color{red!80!black} Fragility Distance \(d_i\)} \\[1mm]
    The radius of the smallest \\
    Euclidean ball centered \\
    at the origin that meets \\
    the feasible set.
};

\end{tikzpicture}%
}
\caption{Schematic illustration of the minimum-norm perturbation problem
for a fixed coordinate \(i\), target \(r\), and row or column perturbation
class. The symbol \(d_i\) denotes the corresponding fragility distance.
The smallest closed Euclidean ball centered at the origin that meets
the feasible set has radius \(d_i\).
The curved blue trace is schematic. For either fixed-target complex
problem, the actual feasible set is an affine hyperplane in
\(\C^d\), as follows from
\Cref{thm:row_column_fragility_formula}.}
\label{fig:fragility_infimum}
\end{figure}

\begin{theorem}[Rank-one row and column fragility formulas]
\label{thm:row_column_fragility_formula}
\uses{def:first_order_row_column_fragility}
Let \(A\in\C^{d\times d}\), let \(r\notin\Spec(A)\), and define
\[
M(r)=rI-A,
\qquad
h_i^{\mathrm{row}}(r)=M(r)^{-1}e_i,
\qquad
h_i^{\mathrm{col}}(r)=M(r)^{-*}e_i,
\]
where
\[
M(r)^{-*}=\big(M(r)^{-1}\big)^*.
\]
Then
\begin{equation}
d_i^{\mathrm{row}}(A;r)
=
\frac{1}{\|h_i^{\mathrm{row}}(r)\|_2},
\qquad
d_i^{\mathrm{col}}(A;r)
=
\frac{1}{\|h_i^{\mathrm{col}}(r)\|_2}.
\end{equation}

The unique minimum-norm row perturbation is
\begin{equation}
\Delta_{i,\mathrm{row}}^\star
=
e_i(g_{i,\mathrm{row}}^\star)^*,
\qquad
g_{i,\mathrm{row}}^\star
=
\frac{h_i^{\mathrm{row}}(r)}
{\|h_i^{\mathrm{row}}(r)\|_2^2}.
\end{equation}
The unique minimum-norm column perturbation is
\begin{equation}
\Delta_{i,\mathrm{col}}^\star
=
g_{i,\mathrm{col}}^\star e_i^*,
\qquad
g_{i,\mathrm{col}}^\star
=
\frac{h_i^{\mathrm{col}}(r)}
{\|h_i^{\mathrm{col}}(r)\|_2^2}.
\end{equation}
These formulas use the convention \(A+\Delta\).
\end{theorem}

\begin{proof}
Since \(r\notin\Spec(A)\), the matrix \(M(r)\) is invertible.
Consequently, both
\(h_i^{\mathrm{row}}(r)\) and
\(h_i^{\mathrm{col}}(r)\) are nonzero.

For a row perturbation, the matrix determinant lemma gives
\[
\det\big(M(r)-e_i g^*\big)
=
\det(M(r))
\left(
1-g^*M(r)^{-1}e_i
\right).
\]
Thus
\[
r\in\Spec(A+e_i g^*)
\quad\Longleftrightarrow\quad
g^*h_i^{\mathrm{row}}(r)=1.
\]
By the Cauchy--Schwarz inequality,
\[
1
=
\left|g^*h_i^{\mathrm{row}}(r)\right|
\le
\|g\|_2\|h_i^{\mathrm{row}}(r)\|_2.
\]
Every feasible vector therefore satisfies
\[
\|g\|_2
\ge
\frac{1}{\|h_i^{\mathrm{row}}(r)\|_2}.
\]
The vector
\[
g_{i,\mathrm{row}}^\star
=
\frac{h_i^{\mathrm{row}}(r)}
{\|h_i^{\mathrm{row}}(r)\|_2^2},
\]
is feasible and attains this bound. Equality in Cauchy--Schwarz
requires \(g\) to be a scalar multiple of
\(h_i^{\mathrm{row}}(r)\), and the constraint fixes that scalar
uniquely. Since \(\|e_i g^*\|_2=\|g\|_2\), this proves the row
formula and uniqueness.

For a column perturbation, the determinant lemma gives
\[
\det\big(M(r)-g e_i^*\big)
=
\det(M(r))
\left(
1-e_i^*M(r)^{-1}g
\right).
\]
Using
\[
e_i^*M(r)^{-1}
=
\big(h_i^{\mathrm{col}}(r)\big)^*,
\]
we obtain
\[
r\in\Spec(A+g e_i^*)
\quad\Longleftrightarrow\quad
\big(h_i^{\mathrm{col}}(r)\big)^*g=1.
\]
The same Cauchy--Schwarz argument yields
\[
\|g\|_2
\ge
\frac{1}{\|h_i^{\mathrm{col}}(r)\|_2},
\]
with equality uniquely attained at
\[
g_{i,\mathrm{col}}^\star
=
\frac{h_i^{\mathrm{col}}(r)}
{\|h_i^{\mathrm{col}}(r)\|_2^2}.
\]
The identity \(\|g e_i^*\|_2=\|g\|_2\) completes the column case.

In either case, the feasible vectors satisfy an equation
\(h^*g=1\) with \(h\neq0\). For the row case, this follows by
conjugating \(g^*h=1\). The feasible set is therefore a closed
affine hyperplane, and its minimum-norm vector is the orthogonal
projection of the origin onto that hyperplane.
\uses{def:first_order_row_column_fragility}
\end{proof}

The row and column distances are the inverse norms of the corresponding
directional resolvents,
\[
d_i^{\mathrm{row}}(A;r)
=
\frac{1}{\|(rI-A)^{-1}e_i\|_2},
\qquad
d_i^{\mathrm{col}}(A;r)
=
\frac{1}{\|((rI-A)^{-1})^*e_i\|_2}.
\]
These formulas relate fragility to the response of the resolvent in a
specified coordinate direction. A large response requires only a small
change of the corresponding coefficients to place an eigenvalue at \(r\).
The two distances involve the resolvent and its adjoint, respectively,
and hence need not single out the same channels.

For a Schur-stable baseline \(A\), the corresponding complex
structured distances to loss of Schur stability are
\[
\min_{|r|=1}d_i^{\mathrm{row}}(A;r),
\qquad
\min_{|r|=1}d_i^{\mathrm{col}}(A;r).
\]
These minima exist because the directional resolvent norms are
continuous and nonzero on the compact unit circle.

To justify the instability interpretation, consider any admissible
structured perturbation \(\Delta\) with
\(\rho(A+\Delta)\ge1\). Along the continuous path
\(A+s\Delta\), \(0\le s\le1\), the spectral radius starts below one
and reaches a value at least one. Hence there is some
\(s_\star\in(0,1]\) for which
\[
\rho(A+s_\star\Delta)=1.
\]
The perturbation \(s_\star\Delta\) retains the same row or column
structure and has norm no larger than \(\|\Delta\|_2\).
Conversely, any perturbation that places an eigenvalue on the unit
circle destroys Schur stability. Minimization over the unit circle
therefore gives the minimum norm required for that loss of stability.

If the fitted baseline is already outside the Schur-stable class,
the fixed-target formulas remain valid as eigenvalue-placement
distances. Their values then describe the prescribed spectral
modification, rather than the distance to a first loss of stability.

\begin{remark}[Real fitted matrices and admissible perturbations]
If \(A\) and \(r\) are real, the minimizers in
\Cref{thm:row_column_fragility_formula} are real and also solve
the corresponding real perturbation problems.

For a real matrix \(A\) and a nonreal target \(r\), requiring the
perturbation to be real imposes both the real and imaginary parts
of the eigenvalue-placement constraint. The complex problem is
a relaxation of this real problem, so its minimum provides a lower
bound on the corresponding real perturbation distance. The real
formulation is developed separately below.
\end{remark}

\subsection{Resolvent stability under model perturbation}

The use of a fitted operator raises a natural question concerning the
reliability of the resulting fragility distances. How much can they change
when the estimated coefficients change? We address this question for a fixed
spectral target \(r\) and fixed state coordinates.

\begin{lemma}[Neumann resolvent bound]
\label{lem:sarma_neumann}
\uses{}
Let \(A\in\C^{d\times d}\). If \(z\in\C\) satisfies
\(|z|>\|A\|_2\), then \(z\notin\Spec(A)\) and
\begin{equation}
\|(zI-A)^{-1}\|_2
\le
\frac{1}{|z|-\|A\|_2}.
\end{equation}
\end{lemma}

\begin{proof}
Write
\[
zI-A=z(I-A/z).
\]
Since \(\|A/z\|_2<1\), the Neumann series converges in operator norm
and gives
\[
(I-A/z)^{-1}
=
\sum_{m=0}^{\infty}(A/z)^m.
\]
Thus \(zI-A\) is invertible and
\[
(zI-A)^{-1}
=
z^{-1}\sum_{m=0}^{\infty}(A/z)^m.
\]
Taking norms yields
\[
\|(zI-A)^{-1}\|_2
\le
\frac{1}{|z|}
\sum_{m=0}^{\infty}
\left(\frac{\|A\|_2}{|z|}\right)^m
=
\frac{1}{|z|-\|A\|_2}.
\]
\uses{}
\end{proof}

The estimate holds for \(|z|>\|A\|_2\), while the same Neumann-series
argument yields perturbation bounds at any fixed resolvent point under a
sufficiently small coefficient perturbation.

\begin{theorem}[Resolvent and fragility bounds under model perturbation]
\label{thm:sarma_estimation_stability}
\uses{def:first_order_row_column_fragility}
Let \(A,E\in\C^{d\times d}\), set
\(\widehat A=A+E\), and suppose \(r\notin\Spec(A)\). Define
\[
R=(rI-A)^{-1},
\qquad
q=\|R\|_2\|E\|_2.
\]
If \(q<1\), then \(r\notin\Spec(\widehat A)\). Writing
\[
\widehat R=(rI-\widehat A)^{-1},
\]
we have
\begin{equation}
\|\widehat R-R\|_2
\le
\frac{\|R\|_2^2\|E\|_2}{1-q}.
\end{equation}

Moreover, for every coordinate \(i\) and
\(\nu\in\{\mathrm{row},\mathrm{col}\}\), the complex fragility
distances of
\Cref{def:first_order_row_column_fragility} satisfy
\begin{equation}
\frac{
\left|
d_i^\nu(\widehat A;r)-d_i^\nu(A;r)
\right|
}{
d_i^\nu(A;r)
}
\le q.
\end{equation}
Equivalently,
\begin{equation}
(1-q)d_i^\nu(A;r)
\le
d_i^\nu(\widehat A;r)
\le
(1+q)d_i^\nu(A;r).
\end{equation}
In particular, both distances vary continuously as \(E\to0\).
\end{theorem}

\begin{proof}
The factorization
\[
rI-\widehat A
=
(rI-A)-E
=
(rI-A)(I-RE),
\]
and the bound
\[
\|RE\|_2\le q<1,
\]
show that \(I-RE\) is invertible by the Neumann series. Hence
\(rI-\widehat A\) is invertible and
\[
\widehat R=(I-RE)^{-1}R.
\]
Furthermore,
\[
\|(I-RE)^{-1}\|_2
\le
\frac{1}{1-\|RE\|_2}
\le
\frac{1}{1-q}.
\]
Subtracting \(R\) gives
\[
\widehat R-R
=
\big((I-RE)^{-1}-I\big)R
=
(I-RE)^{-1}RER.
\]
Consequently,
\[
\|\widehat R-R\|_2
\le
\frac{\|R\|_2^2\|E\|_2}{1-q}.
\]

For the fragility bounds, define
\[
\begin{aligned}
h_i^{\mathrm{row}}&=Re_i,
&
\widehat h_i^{\mathrm{row}}&=\widehat R e_i,
\\
h_i^{\mathrm{col}}&=R^*e_i,
&
\widehat h_i^{\mathrm{col}}&=\widehat R^*e_i.
\end{aligned}
\]
All four vectors are nonzero because \(R\) and \(\widehat R\)
are invertible.

The row vectors satisfy
\[
h_i^{\mathrm{row}}
=
(I-RE)\widehat h_i^{\mathrm{row}}.
\]
Applying the same inverse relation to the adjoint matrices gives
\[
h_i^{\mathrm{col}}
=
(I-R^*E^*)\widehat h_i^{\mathrm{col}}.
\]
Since
\[
\|RE\|_2\le q,
\qquad
\|R^*E^*\|_2\le q,
\]
both cases satisfy
\[
\|h_i^\nu-\widehat h_i^\nu\|_2
\le
q\|\widehat h_i^\nu\|_2.
\]

By \Cref{thm:row_column_fragility_formula},
\[
d_i^\nu(A;r)=\frac{1}{\|h_i^\nu\|_2},
\qquad
d_i^\nu(\widehat A;r)
=
\frac{1}{\|\widehat h_i^\nu\|_2}.
\]
The reverse triangle inequality therefore yields
\[
\begin{aligned}
\left|
d_i^\nu(\widehat A;r)-d_i^\nu(A;r)
\right|
&=
\frac{
\left|
\|h_i^\nu\|_2-\|\widehat h_i^\nu\|_2
\right|
}{
\|h_i^\nu\|_2\|\widehat h_i^\nu\|_2
},
\\
&\le
\frac{
\|h_i^\nu-\widehat h_i^\nu\|_2
}{
\|h_i^\nu\|_2\|\widehat h_i^\nu\|_2
},
\\
&\le
\frac{q}{\|h_i^\nu\|_2}
=
q\,d_i^\nu(A;r).
\end{aligned}
\]
This proves the relative bound and its equivalent two-sided form.
For fixed \(A\) and \(r\), we have \(q\to0\) as \(E\to0\), which
establishes continuity.
\uses{thm:row_column_fragility_formula}
\end{proof}

The perturbation hypothesis has a direct interpretation in terms of
the smallest singular value. Since
\[
\|(rI-A)^{-1}\|_2
=
\frac{1}{\sigma_{\min}(rI-A)},
\]
the condition \(q<1\) is equivalent to
\[
\|E\|_2<\sigma_{\min}(rI-A).
\]
Thus the perturbation norm is required to remain below the
unrestricted distance to placing \(r\) in the spectrum.

For a normal matrix \(A\),
\[
\sigma_{\min}(rI-A)
=
\operatorname{dist}\big(r,\Spec(A)\big).
\]
For a nonnormal matrix, the smallest singular value can be much
smaller than this spectral distance. Consequently, the location of
\(r\) relative to the eigenvalues alone does not determine the
sensitivity of the resolvent
\cite{trefethen2005}.

This distinction is also relevant to the companion representation.
In the standard Euclidean delay coordinates, a companion operator
with \(p\ge2\) satisfies
\[
\|\mathbf A^{(k)}\|_2\ge1,
\]
because of its deterministic identity shifts. The hypothesis of
\Cref{lem:sarma_neumann} therefore cannot hold at unit-circle
targets for such an operator. The resolvent perturbation bound in
\Cref{thm:sarma_estimation_stability} remains applicable,
since it depends on the resolvent at the chosen target and the size
of the operator perturbation.

In applications, the theorem provides a way of relating differences in
fragility maps to differences in the underlying coefficients. If \(A\)
is a reference operator, \(E=\widehat A-A\) is the identification error.
If both operators are fitted in the same coordinates, their difference
may instead arise from a change of window or estimation procedure. In
either case, the relative bound above identifies the scale of coefficient
variation over which the fixed-target complex distances remain close.

\subsection{Real perturbations and complex target eigenvalues}

The complex perturbation problem admits particularly simple formulas. For
EEG operators, whose coefficients are real, it is also natural to require
the perturbation to be real. Let \(A\in\R^{d\times d}\) and
\(r\in\C\setminus\Spec(A)\). A real perturbation placing a nonreal
\(r\) in the spectrum necessarily places its conjugate \(\overline r\)
there as well. This symmetry leads to an additional linear constraint.

The spectral constraint can be expressed as a real linear system.
Define
\[
M(r)=rI-A,
\qquad
h_i^{\mathrm{row}}(r)=M(r)^{-1}e_i,
\qquad
h_i^{\mathrm{col}}(r)=M(r)^{-*}e_i.
\]
The column vector retains the adjoint convention used in
\Cref{thm:row_column_fragility_formula}.

For \(g\in\R^d\), the matrix determinant lemma gives
\[
\begin{aligned}
r\in\Spec(A+e_i g^\top)
&\quad\Longleftrightarrow\quad
g^\top h_i^{\mathrm{row}}(r)=1,
\\
r\in\Spec(A+g e_i^\top)
&\quad\Longleftrightarrow\quad
\big(h_i^{\mathrm{col}}(r)\big)^*g=1.
\end{aligned}
\]
Because \(g\) is real and the right-hand side is real, either condition
is equivalent to imposing its real and imaginary parts.

For a vector \(h\in\C^m\), define
\[
\mathcal B(h)
=
\begin{pmatrix}
(\operatorname{Re}h)^\top\\
(\operatorname{Im}h)^\top
\end{pmatrix}
\in\R^{2\times m},
\qquad
b=
\begin{pmatrix}
1\\0
\end{pmatrix}.
\]
Thus the row and column constraints are
\[
B_i^{\mathrm{row}}(r)g=b,
\qquad
B_i^{\mathrm{col}}(r)g=b,
\]
where
\[
B_i^{\mathrm{row}}(r)
=
\mathcal B\big(h_i^{\mathrm{row}}(r)\big),
\qquad
B_i^{\mathrm{col}}(r)
=
\mathcal B\big(h_i^{\mathrm{col}}(r)\big).
\]
Using \(M(r)^{-\top}e_i\) instead of \(M(r)^{-*}e_i\) in the column
construction would negate the second constraint row and yield the
same real feasible set.

The real spectral-placement problem is thus a constrained minimum-norm
problem whose feasibility is determined by the corresponding real linear
system \cite{liHuynh2022}.

\begin{proposition}[Real minimum-norm row and column perturbations]
\label{prop:real_row_column_fragility_perturbation}
\uses{def:first_order_row_column_fragility}
Let \(A\in\R^{d\times d}\), let \(r\notin\Spec(A)\), and fix
\(i\in\{1,\ldots,d\}\).
For \(\nu\in\{\mathrm{row},\mathrm{col}\}\), let
\(d_{i,\R}^{\nu}(A;r)\) denote the corresponding fragility
distance when the perturbation vector is restricted to \(\R^d\).

The real perturbation problem is feasible if and only if
\[
b\in\operatorname{range}\big(B_i^\nu(r)\big).
\]
When it is feasible, the unique minimum-norm vector is
\[
g_{i,\nu,\R}^\star
=
\big(B_i^\nu(r)\big)^\dagger b,
\]
where \({}^\dagger\) denotes the Moore--Penrose pseudoinverse, and
\[
d_{i,\R}^{\nu}(A;r)
=
\left\|
\big(B_i^\nu(r)\big)^\dagger b
\right\|_2.
\]
If the constraint is infeasible, then
\[
d_{i,\R}^{\nu}(A;r)=+\infty.
\]

In particular, if \(B_i^\nu(r)\) has full row rank, then
\[
g_{i,\nu,\R}^\star
=
\big(B_i^\nu(r)\big)^\top
\left(
B_i^\nu(r)\big(B_i^\nu(r)\big)^\top
\right)^{-1}b.
\]
The minimizing perturbation matrices are
\[
\Delta_{i,\mathrm{row},\R}^\star
=
e_i\big(g_{i,\mathrm{row},\R}^\star\big)^\top,
\qquad
\Delta_{i,\mathrm{col},\R}^\star
=
g_{i,\mathrm{col},\R}^\star e_i^\top.
\]
\end{proposition}

\begin{proof}
Both spectral-placement problems reduce to
\[
Bg=b,
\qquad g\in\R^d,
\]
with \(B=B_i^\nu(r)\), and the perturbation norm equals \(\|g\|_2\).
The system is consistent precisely when
\(b\in\operatorname{range}(B)\).

Suppose it is consistent. Then \(g^\star=B^\dagger b\) is feasible
and belongs to
\[
\operatorname{range}(B^\top)
=
(\ker B)^\perp.
\]
Every other feasible vector has the form
\(g=g^\star+v\), with \(v\in\ker B\). Therefore
\[
\|g\|_2^2
=
\|g^\star\|_2^2+\|v\|_2^2.
\]
This proves that \(g^\star\) is the unique minimum-norm solution.

If \(B\) has full row rank, then \(BB^\top\) is invertible and
\[
B^\dagger=B^\top(BB^\top)^{-1},
\]
which gives the stated formula. If the system is inconsistent, the
admissible perturbation set is empty, and its infimum is \(+\infty\).
\uses{thm:row_column_fragility_formula}
\end{proof}

For the unprojected first-order resolvent vectors, full row rank is also
necessary for feasibility at a nonreal target. Indeed, write
\(h=u+iv\) and \(r=a+ib\), with \(b\ne0\). In the row case the
imaginary part of \((rI-A)h=e_i\) gives \((aI-A)v+bu=0\).
In the column case the corresponding equation is
\((\overline r I-A^\top)h=e_i\), which gives
\((aI-A^\top)v-bu=0\). In either case, \(v=0\) would imply
\(u=0\), a contradiction. If the two rows of \(B_i^\nu(r)\)
are dependent, then \(u\) is a real multiple of \(v\). The constraint
\(v^\top g=0\) would force \(u^\top g=0\), in contradiction with
\(u^\top g=1\).

For a real target \(r\), the resolvent vectors are real and nonzero.
The second constraint row vanishes, but the system remains consistent.
The minimum-norm vector then reduces to
\[
g_{i,\nu,\R}^\star
=
\frac{h_i^\nu(r)}{\|h_i^\nu(r)\|_2^2},
\]
in agreement with the complex formula.

More generally, projected resolvent vectors can produce consistent
rank-deficient constraints even at nonreal targets. The range
condition in
\Cref{prop:real_row_column_fragility_perturbation}
will therefore be retained in the companion constructions below.

\subsection{Windowed fragility scores and the VAR\((p)\) lift}
\label{ssec:windowed_varp_fragility}

For each window \(W_k\), the fitted VAR\((p)\) lag operators
\[
A_1^{(k)},\ldots,A_p^{(k)},
\]
determine the real companion operator
\[
\mathbf A^{(k)}\in\R^{pn\times pn}.
\]
We allow either real or complex coefficient perturbations and denote
the chosen field by
\[
\mathbb F\in\{\R,\C\}.
\]
The perturbation field is fixed in the analysis specification, with an
omitted field subscript indicating complex perturbations.

Let \(\Gamma\subset\C\) be a nonempty compact target set.
Typical choices include the unit circle
\[
\partial\mathbb D=\{z\in\C:|z|=1\},
\qquad
\overline{\mathbb D}=\{z\in\C:|z|\le1\},
\]
closed arcs, finite spectral grids, and circles of radius greater
than one. A distance to loss of Schur stability is obtained from
the full unit circle when the baseline operator is Schur stable.
Other target sets define the corresponding spectral-placement
problems.

The passage to finite memory calls for some care in choosing the admissible
perturbations. Only the first block row of \(\mathbf A^{(k)}\) describes
fitted interactions. We therefore confine coefficient changes to this row,
preserving the lower rows which implement the history shifts.

Let \(e_{i,\ell}\in\R^{pn}\) denote the standard basis vector
for channel \(i\) in delay block \(\ell\). Define the injection into
the current-state block by
\[
\mathcal J_1
=
\begin{pmatrix}
I_n\\
0\\
\vdots\\
0
\end{pmatrix}
\in\R^{pn\times n}.
\]
Then
\[
e_{i,1}=\mathcal J_1 e_i,
\qquad
\|\mathcal J_1u\|_2=\|u\|_2.
\]

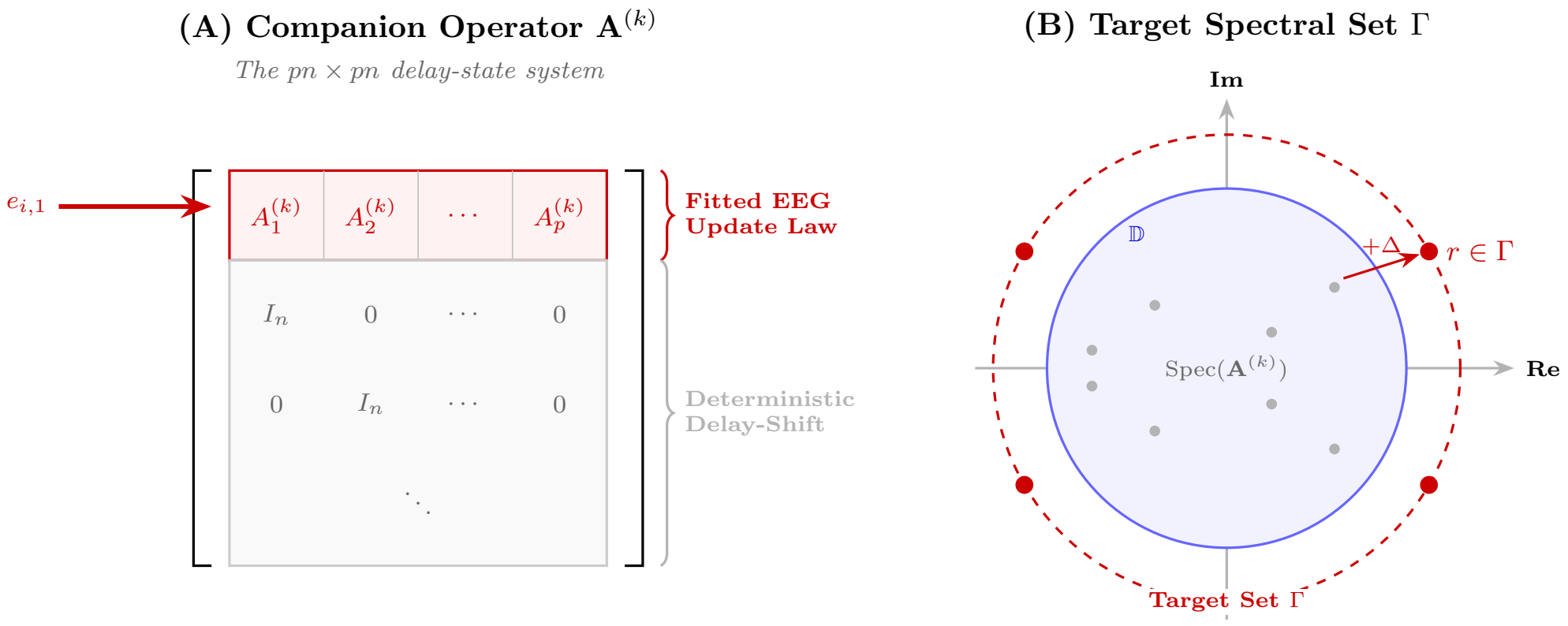
\begin{figure}
\centering
\resizebox{0.8\textwidth}{!}{%
\begin{tikzpicture}[
    >=Stealth,
    font=\small,
    physio_block/.style={
        fill=red!5,
        draw=red!80!black,
        thick
    },
    delay_block/.style={
        fill=gray!5,
        draw=gray!40,
        thick
    },
    matrix_border/.style={draw=black, thick},
    axis/.style={->, thick, gray!60},
    eval_safe/.style={
        circle,
        fill=gray!60,
        inner sep=1.2pt
    },
    eval_target/.style={
        circle,
        fill=red!80!black,
        inner sep=2.0pt
    }
]

\begin{scope}[shift={(0,0)}]
    \node[
        font=\normalsize\bfseries,
        align=center
    ] at (1.5, 2.8)
    {(A) Companion Operator \(\mathbf A^{(k)}\)};

    \node[
        font=\footnotesize\itshape,
        text=gray!80!black,
        align=center
    ] at (1.5, 2.3)
    {The \(pn\times pn\) delay-state system};

    \draw[matrix_border]
    (-0.8, 1.2) -- (-1.0, 1.2) --
    (-1.0, -3.2) -- (-0.8, -3.2);

    \filldraw[physio_block]
    (-0.6, 0.2) rectangle (3.6, 1.2);

    \draw[gray!50, thin] (0.45, 0.2) -- (0.45, 1.2);
    \draw[gray!50, thin] (1.5, 0.2) -- (1.5, 1.2);
    \draw[gray!50, thin] (2.55, 0.2) -- (2.55, 1.2);

    \node[
        font=\footnotesize\bfseries,
        text=red!80!black
    ] at (-0.075, 0.7) {\(A_1^{(k)}\)};

    \node[
        font=\footnotesize\bfseries,
        text=red!80!black
    ] at (0.975, 0.7) {\(A_2^{(k)}\)};

    \node[
        font=\footnotesize\bfseries,
        text=red!80!black
    ] at (2.025, 0.7) {\(\cdots\,\)};

    \node[
        font=\footnotesize\bfseries,
        text=red!80!black
    ] at (3.075, 0.7) {\(A_p^{(k)}\)};

    \filldraw[delay_block]
    (-0.6, -3.2) rectangle (3.6, 0.2);

    \node[font=\footnotesize, text=gray!80!black]
    at (-0.075, -0.4) {\(I_n\)};
    \node[font=\footnotesize, text=gray!80!black]
    at (0.975, -0.4) {\(0\)};
    \node[font=\footnotesize, text=gray!80!black]
    at (2.025, -0.4) {\(\cdots\,\)};
    \node[font=\footnotesize, text=gray!80!black]
    at (3.075, -0.4) {\(0\)};

    \node[font=\footnotesize, text=gray!80!black]
    at (-0.075, -1.4) {\(0\)};
    \node[font=\footnotesize, text=gray!80!black]
    at (0.975, -1.4) {\(I_n\)};
    \node[font=\footnotesize, text=gray!80!black]
    at (2.025, -1.4) {\(\cdots\,\)};
    \node[font=\footnotesize, text=gray!80!black]
    at (3.075, -1.4) {\(0\)};

    \node[font=\footnotesize, text=gray!80!black]
    at (1.5, -2.4) {\(\ddots\)};

    \draw[matrix_border]
    (3.8, 1.2) -- (4.0, 1.2) --
    (4.0, -3.2) -- (3.8, -3.2);

    \draw[->, line width=1.5pt, red!80!black]
    (-2.5, 0.8) -- (-0.8, 0.8);

    \node[
        font=\footnotesize\bfseries,
        text=red!80!black,
        left
    ] at (-2.5, 0.8) {\(e_{i,1}\)};

    \draw[
        decorate,
        decoration={brace, amplitude=4pt},
        thick,
        red!80!black
    ]
    (4.2, 1.2) -- (4.2, 0.2)
    node[
        midway,
        right=4pt,
        font=\scriptsize\bfseries,
        align=left
    ]
    {Fitted EEG\\Update Law};

    \draw[
        decorate,
        decoration={brace, amplitude=4pt},
        thick,
        gray!60
    ]
    (4.2, 0.2) -- (4.2, -3.2)
    node[
        midway,
        right=4pt,
        font=\scriptsize\bfseries,
        align=left
    ]
    {Deterministic\\Delay-Shift};
\end{scope}

\begin{scope}[shift={(10.5, -1.0)}]
    \node[
        font=\normalsize\bfseries,
        align=center
    ] at (0, 3.8)
    {(B) Target Spectral Set \(\Gamma\)};

    \draw[axis] (-2.8, 0) -- (3.2, 0)
    node[right, text=black, font=\scriptsize\bfseries] {Re};

    \draw[axis] (0, -2.8) -- (0, 3.0)
    node[above, text=black, font=\scriptsize\bfseries] {Im};

    \draw[thick, blue!60, fill=blue!5]
    (0,0) circle (2.0cm);

    \node[
        font=\scriptsize\bfseries,
        text=blue!80!black
    ] at (-1.0, 1.5) {\(\mathbb D\)};

    \node[eval_safe] at (0.5, 0.4) {};
    \node[eval_safe] at (0.5, -0.4) {};
    \node[eval_safe] at (-0.8, 0.7) {};
    \node[eval_safe] at (-0.8, -0.7) {};
    \node[eval_safe] at (1.2, 0.9) {};
    \node[eval_safe] at (1.2, -0.9) {};
    \node[eval_safe] at (-1.5, 0.2) {};
    \node[eval_safe] at (-1.5, -0.2) {};

    \node[
        font=\scriptsize\bfseries,
        text=gray!80!black
    ] at (0.0, 0.0)
    {\(\Spec(\mathbf A^{(k)})\)};

    \draw[thick, dashed, red!80!black]
    (0,0) circle (2.6cm);

    \node[eval_target] (r1) at (30:2.6cm) {};
    \node[eval_target] (r4) at (-30:2.6cm) {};
    \node[eval_target] (r2) at (150:2.6cm) {};
    \node[eval_target] (r3) at (-150:2.6cm) {};

    \node[
        font=\small\bfseries,
        text=red!80!black,
        right=2pt
    ] at (r1) {\(r\in\Gamma\)};

    \node[
        font=\scriptsize\bfseries,
        text=red!80!black,
        align=center,
        fill=white,
        inner sep=1pt
    ] at (0, -2.6)
    {Target Set \(\Gamma\)};

    \draw[->, thick, red!80!black]
    (1.3, 1.0) -- (r1)
    node[
        midway,
        above,
        font=\scriptsize\bfseries
    ] {\(+\Delta\)};
\end{scope}

\end{tikzpicture}%
}
\caption{Companion structure and spectral targeting.
Panel \textbf{A} distinguishes the fitted lag operators in the first
block row from the deterministic delay shifts. Admissible coefficient
perturbations modify the fitted block while preserving those shifts.
Panel \textbf{B} illustrates a Schur-stable baseline and a target set
outside the unit disk. The arrow represents spectral placement
schematically. For real perturbations, a nonreal target is accompanied
by its complex conjugate.}
\label{fig:varp_companion_gamma}
\end{figure}

All perturbation distances below are defined in the extended
nonnegative reals, with the infimum of an empty feasible set equal
to \(+\infty\). If the target already belongs to the fitted spectrum,
the distance is zero because the zero perturbation is admissible.
Resolvent formulas are used only when the target lies outside
that spectrum.

\begin{definition}[VAR\((p)\) row fragility distance]
\label{def:varp_row_fragility}
\uses{def:companion, def:first_order_row_column_fragility}
For a window \(W_k\), channel \(i\), target \(r\in\C\), and
perturbation field \(\mathbb F\), define
\[
D_{i,\mathrm{row},\mathbb F}^{(k)}(r)
=
\inf\left\{
\|e_{i,1}g^*\|_2
\;\middle|\;
g\in\mathbb F^{pn},
\quad
r\in\Spec\big(\mathbf A^{(k)}+e_{i,1}g^*\big)
\right\}.
\]
The perturbation changes the coefficients used to predict
\(x_{t+1,i}\) from the complete delay state. It can modify the
incoming coefficients of channel \(i\) across all retained lags.
The other channel-update equations and all deterministic delay
shifts remain fixed.
\end{definition}

\begin{theorem}[Closed form for complex VAR\((p)\) row fragility]
\label{thm:varp_row_fragility}
\uses{def:varp_row_fragility, def:companion}
For \(r\notin\Spec(\mathbf A^{(k)})\), define
\[
H_{i,\mathrm{row}}^{(k)}(r)
=
\big(rI_{pn}-\mathbf A^{(k)}\big)^{-1}e_{i,1}.
\]
Then
\[
D_{i,\mathrm{row}}^{(k)}(r)
=
\frac{1}{\|H_{i,\mathrm{row}}^{(k)}(r)\|_2}.
\]
The unique minimum-norm complex perturbation is
\[
\Delta_{i,\mathrm{row}}^\star(r)
=
e_{i,1}
\left(
\frac{H_{i,\mathrm{row}}^{(k)}(r)}
{\|H_{i,\mathrm{row}}^{(k)}(r)\|_2^2}
\right)^*.
\]
\end{theorem}

\begin{proof}
The matrix determinant lemma gives
\[
r\in\Spec\big(\mathbf A^{(k)}+e_{i,1}g^*\big)
\quad\Longleftrightarrow\quad
g^*H_{i,\mathrm{row}}^{(k)}(r)=1.
\]
The vector \(H_{i,\mathrm{row}}^{(k)}(r)\) is nonzero because
the resolvent is invertible and \(e_{i,1}\neq0\).
Moreover,
\[
\|e_{i,1}g^*\|_2=\|g\|_2.
\]
The result follows from the minimum-norm argument of
\Cref{thm:row_column_fragility_formula}.
The left factor \(e_{i,1}\) confines the perturbation to the fitted
update row for channel \(i\).
\uses{thm:row_column_fragility_formula}
\end{proof}

The column construction is subtler than the row construction. Except at
the oldest delay, a column of the companion matrix contains a deterministic
shift entry in addition to the fitted coefficients. To examine the outgoing
interactions of a channel at a prescribed lag, we must therefore restrict
the range of the perturbation and use matrices of the form
\[
\mathcal J_1u\,e_{i,\ell}^*.
\]
Such a perturbation changes column \(i\) of \(A_\ell^{(k)}\) through
\[
A_\ell^{(k)}
\longmapsto
A_\ell^{(k)}+u e_i^*,
\]
while preserving the other lag matrices and all delay shifts.

\begin{definition}[Extended lag-resolved VAR\((p)\) column fragility]
\label{def:varp_column_fragility}
\uses{def:companion, def:first_order_row_column_fragility}
For a window \(W_k\), channel \(i\), lag \(\ell\), target \(r\),
and perturbation field \(\mathbb F\), define
\[
D_{i,\ell,\mathrm{col},\mathbb F}^{(k)}(r)
=
\inf\left\{
\|\mathcal J_1u\,e_{i,\ell}^*\|_2
\;\middle|\;
u\in\mathbb F^n,
\quad
r\in\Spec\big(
\mathbf A^{(k)}+\mathcal J_1u\,e_{i,\ell}^*
\big)
\right\}.
\]
This is the minimum norm required to place \(r\) in the spectrum
by modifying the outgoing coefficients of channel \(i\) at the
single selected lag \(\ell\).
\end{definition}

\begin{theorem}[Complex column fragility and feasibility]
\label{thm:varp_col_fragility}
\uses{def:varp_column_fragility}
Let \(r\notin\Spec(\mathbf A^{(k)})\), and define
\[
H_{i,\ell,\mathrm{col}}^{(k)}(r)
=
\mathcal J_1^*
\big(rI_{pn}-\mathbf A^{(k)}\big)^{-*}
e_{i,\ell}.
\]
If \(H_{i,\ell,\mathrm{col}}^{(k)}(r)\neq0\), then
\[
D_{i,\ell,\mathrm{col}}^{(k)}(r)
=
\frac{1}{\|H_{i,\ell,\mathrm{col}}^{(k)}(r)\|_2}.
\]
The unique minimum-norm complex perturbation is
\[
\Delta_{i,\ell,\mathrm{col}}^\star(r)
=
\mathcal J_1
\frac{H_{i,\ell,\mathrm{col}}^{(k)}(r)}
{\|H_{i,\ell,\mathrm{col}}^{(k)}(r)\|_2^2}
e_{i,\ell}^*.
\]
If \(H_{i,\ell,\mathrm{col}}^{(k)}(r)=0\), the prescribed
perturbation class cannot reach \(r\), and
\[
D_{i,\ell,\mathrm{col}}^{(k)}(r)=+\infty.
\]
\end{theorem}

\begin{proof}
Write
\[
M=rI_{pn}-\mathbf A^{(k)},
\qquad
H=\mathcal J_1^*M^{-*}e_{i,\ell}.
\]
The determinant lemma gives
\[
\det\big(M-\mathcal J_1u\,e_{i,\ell}^*\big)
=
\det(M)
\left(
1-e_{i,\ell}^*M^{-1}\mathcal J_1u
\right).
\]
Since \(M\) is invertible, the spectral constraint is equivalent to
\[
H^*u=1.
\]
If \(H=0\), this constraint is inconsistent.

Suppose \(H\neq0\). The injection \(\mathcal J_1\) is isometric,
so
\[
\|\mathcal J_1u\,e_{i,\ell}^*\|_2=\|u\|_2.
\]
Cauchy--Schwarz gives
\[
1=|H^*u|\le\|H\|_2\|u\|_2.
\]
The lower bound \(1/\|H\|_2\) is attained uniquely at
\[
u^\star=\frac{H}{\|H\|_2^2}.
\]
Substitution gives the stated perturbation, whose support lies
entirely in column \(i\) of the fitted lag block \(A_\ell^{(k)}\).
\uses{def:varp_column_fragility}
\end{proof}

An unexpected feature of the complex column construction is that choosing
a different lag need not change the fragility distance. The following
proposition makes explicit the extent to which the deterministic shifts
govern this dependence on the lag index.

\begin{proposition}[Lag dependence of complex column fragility]
\label{prop:complex_column_lag_dependence}
\uses{def:varp, def:varp_column_fragility, thm:varp_col_fragility}
Define the matrix polynomial
\[
P^{(k)}(r)
=
r^p I_n
-
\sum_{j=1}^{p}r^{p-j}A_j^{(k)}.
\]
For \(r\notin\Spec(\mathbf A^{(k)})\),
\(P^{(k)}(r)\) is invertible and
\[
H_{i,\ell,\mathrm{col}}^{(k)}(r)
=
\overline r^{\,p-\ell}
\big(P^{(k)}(r)\big)^{-*}e_i.
\]
In particular, for \(r\neq0\),
\[
D_{i,\ell,\mathrm{col}}^{(k)}(r)
=
\frac{|r|^{\ell-p}}
{\|\big(P^{(k)}(r)\big)^{-*}e_i\|_2}
=
|r|^{\ell-1}D_{i,1,\mathrm{col}}^{(k)}(r).
\]
Thus all lag-resolved complex column distances coincide at targets
on the unit circle.
\end{proposition}

\begin{proof}
Partition
\[
Y=
\big(rI_{pn}-\mathbf A^{(k)}\big)^{-1}\mathcal J_1
=
\begin{pmatrix}
Y_1\\ \vdots\\ Y_p
\end{pmatrix},
\qquad
Y_j\in\C^{n\times n}.
\]
The lower block equations give
\[
Y_{j-1}=rY_j,
\qquad j=2,\ldots,p.
\]
Hence
\[
Y_j=r^{p-j}Y_p.
\]
The first block equation becomes
\[
P^{(k)}(r)Y_p=I_n.
\]
Since \(P^{(k)}(r)Y_p=I_n\) and \(P^{(k)}(r)\) is square, it is invertible, and
\[
Y_j=r^{p-j}\big(P^{(k)}(r)\big)^{-1}.
\]
Taking the adjoint of \(e_i^*Y_\ell\) gives the stated formula for
\(H_{i,\ell,\mathrm{col}}^{(k)}(r)\).

For \(r\neq0\), this vector is nonzero because
\(\big(P^{(k)}(r)\big)^{-*}\) is invertible.
The norm formula follows from
\Cref{thm:varp_col_fragility}.
\uses{thm:varp_col_fragility, def:companion}
\end{proof}

At unit-circle targets, perturbing the outgoing coefficients at one lag
or another therefore entails the same minimum complex norm. The common
value still depends on the entire matrix polynomial, and hence on all
fitted lags. To distinguish the costs of perturbations at individual
lags, we turn to the real formulation below.

The same block calculation shows that complex column infeasibility
in the present construction can occur only at \(r=0\). If zero lies
outside the fitted spectrum, the projected vector vanishes for
\(\ell<p\) and is nonzero for \(\ell=p\).

\begin{example}[An infeasible scalar VAR\((2)\) column perturbation]
\label{ex:varp_column_infeasible}
Let
\[
\mathbf A
=
\begin{pmatrix}
a_1&a_2\\
1&0
\end{pmatrix},
\qquad
a_1,a_2\in\R,
\qquad
a_2\neq0.
\]
Choose \(r=0\) and permit changes only in the first-lag column.
Every allowed perturbation produces a matrix
\[
\mathbf A(u)
=
\begin{pmatrix}
a_1+u&a_2\\
1&0
\end{pmatrix}.
\]
Since
\[
\det\big(\mathbf A(u)\big)=-a_2\neq0
\]
for every \(u\), zero cannot be placed in the spectrum. Thus
\[
H_{1,1,\mathrm{col}}(0)=0,
\qquad
D_{1,1,\mathrm{col}}(0)=+\infty.
\]
\end{example}

\begin{remark}[Meaning of infeasibility]
An infinite distance means that the declared perturbation class
cannot reach the chosen target. It does not quantify sensitivity
to other perturbation classes or other targets.

For complex column perturbations, feasibility is equivalent to
a nonzero projected adjoint-resolvent vector. For real perturbations,
a nonzero vector alone is insufficient, and the real constraint
system must also be consistent.
\end{remark}

\begin{proposition}[Real companion fragility distances]
\label{prop:real_companion_fragility}
\uses{def:varp_row_fragility,
  def:varp_column_fragility,
  thm:varp_row_fragility,
  thm:varp_col_fragility}
Let \(\mathbf A^{(k)}\) be real and
\(r\notin\Spec(\mathbf A^{(k)})\). Define
\[
C_{i,\mathrm{row}}^{(k)}(r)
=
\mathcal B\big(H_{i,\mathrm{row}}^{(k)}(r)\big),
\]
and
\[
C_{i,\ell,\mathrm{col}}^{(k)}(r)
=
\mathcal B\big(H_{i,\ell,\mathrm{col}}^{(k)}(r)\big).
\]
Then
\[
D_{i,\mathrm{row},\R}^{(k)}(r)
=
\begin{cases}
\left\|
\big(C_{i,\mathrm{row}}^{(k)}(r)\big)^\dagger b
\right\|_2,
&
b\in\operatorname{range}
\big(C_{i,\mathrm{row}}^{(k)}(r)\big),
\\[1ex]
+\infty,
&
\text{otherwise},
\end{cases}
\]
and
\[
D_{i,\ell,\mathrm{col},\R}^{(k)}(r)
=
\begin{cases}
\left\|
\big(C_{i,\ell,\mathrm{col}}^{(k)}(r)\big)^\dagger b
\right\|_2,
&
b\in\operatorname{range}
\big(C_{i,\ell,\mathrm{col}}^{(k)}(r)\big),
\\[1ex]
+\infty,
&
\text{otherwise}.
\end{cases}
\]
Whenever feasible, the unique minimizing coefficient vectors are
the corresponding pseudoinverse solutions. Their perturbation
matrices are \(e_{i,1}g^\top\) and
\(\mathcal J_1u\,e_{i,\ell}^\top\), respectively.
\end{proposition}

\begin{proof}
For real coefficient vectors, the determinant-lemma constraints
become the real systems
\[
C_{i,\mathrm{row}}^{(k)}(r)g=b,
\qquad
C_{i,\ell,\mathrm{col}}^{(k)}(r)u=b.
\]
Their perturbation norms are \(\|g\|_2\) and \(\|u\|_2\).
The consistency criterion and unique minimum-norm solution follow
from the argument in
\Cref{prop:real_row_column_fragility_perturbation}.
\uses{prop:real_row_column_fragility_perturbation}
\end{proof}

The real problem retains information discarded by the complex norm. In
particular, the phase factors in the projected resolvent enter the two
real constraints, so that real column distances on the unit circle may
differ from one lag to another.

\begin{example}[Real perturbations can distinguish lag costs]
\label{ex:real_companion_lag_costs}
Consider the Schur-stable scalar VAR\((2)\) operator
\[
\mathbf A
=
\begin{pmatrix}
0&-a^2\\
1&0
\end{pmatrix},
\qquad 0<a<1,
\]
and choose \(r=\mathrm i\).

A real perturbation of the first-lag coefficient gives the
characteristic polynomial
\[
z^2-u z+a^2,
\qquad u\in\R.
\]
At \(z=\mathrm i\), this polynomial equals
\[
a^2-1-\mathrm i u,
\]
which cannot vanish. Hence
\[
D_{1,1,\mathrm{col},\R}(\mathrm i)=+\infty.
\]

A real perturbation of the second-lag coefficient gives
\[
z^2+a^2-u.
\]
The choice \(u=a^2-1\) places both \(\mathrm i\) and
\(-\mathrm i\) in the spectrum, and
\[
D_{1,2,\mathrm{col},\R}(\mathrm i)=1-a^2.
\]
In this second case, the real constraint matrix has rank one
and is consistent.

By contrast, the complex distances satisfy
\[
D_{1,1,\mathrm{col}}(\mathrm i)
=
D_{1,2,\mathrm{col}}(\mathrm i)
=
1-a^2.
\]
\end{example}

\begin{definition}[Windowed VAR\((p)\) row fragility over a target set]
\label{def:windowed_varp_row_fragility_target_set}
\uses{def:varp_row_fragility}
Fix the perturbation field \(\mathbb F\) and the nonempty compact
target set \(\Gamma\). Define
\[
D_{i,\mathrm{row},\mathbb F}^{(k)}
=
\inf_{r\in\Gamma}
D_{i,\mathrm{row},\mathbb F}^{(k)}(r).
\]
This quantity permits perturbations of the fitted update row for
channel \(i\) and minimizes over all target points in \(\Gamma\).
\end{definition}

\begin{definition}[Windowed lag-resolved VAR\((p)\) column fragility]
\label{def:windowed_varp_lag_resolved_column_fragility}
\uses{def:varp_column_fragility}
For the same field and target set, define
\[
D_{i,\ell,\mathrm{col},\mathbb F}^{(k)}
=
\inf_{r\in\Gamma}
D_{i,\ell,\mathrm{col},\mathbb F}^{(k)}(r).
\]
The permitted coefficient changes remain confined to column \(i\)
of the single lag matrix \(A_\ell^{(k)}\).
\end{definition}

When one of these target-set distances is finite, compactness of
\(\Gamma\) ensures that its infimum is attained. Indeed, a minimizing
sequence has bounded coefficient vectors, and the corresponding
target points lie in a compact set. Passing to a convergent
subsequence preserves the perturbation structure and the
determinant-zero constraint.

If \(\Gamma\) intersects the fitted spectrum, the zero perturbation is
admissible for every channel. The resulting distances are all zero, so
such windows contain no channel discrimination through these distances.

For a Schur-stable baseline and
\(\Gamma=\partial\mathbb D\), the target-set quantities are structured
distances to loss of Schur stability. Restricting \(\Gamma\) to a
finite subset of the unit circle gives an upper approximation to
the corresponding full-circle distance.

\begin{definition}[Channel-level summaries of column fragility]
\label{def:varp_column_fragility_lag_aggregation}
\uses{def:windowed_varp_lag_resolved_column_fragility}
For a fixed perturbation field, the minimum-over-lags convention is
\[
D_{i,\mathrm{col},\mathbb F}^{(k)}
=
\min_{1\le\ell\le p}
D_{i,\ell,\mathrm{col},\mathbb F}^{(k)}.
\]
This is the distance obtained when the perturbation may select
one lag column to modify. It does not allow simultaneous changes
in several lag columns.

For weights \(w_\ell\ge0\) satisfying
\[
\sum_{\ell=1}^{p}w_\ell=1,
\]
define the weighted lag summary
\[
D_{i,\mathrm{col},w,\mathbb F}^{(k)}
=
\sum_{\substack{1\le\ell\le p\\w_\ell>0}}
w_\ell D_{i,\ell,\mathrm{col},\mathbb F}^{(k)}.
\]
The restriction to positive weights avoids the undefined product
\(0\cdot(+\infty)\).
\end{definition}

The weighted quantity summarizes separate perturbation problems.
Different lags may attain their minima at different points of
\(\Gamma\). A distance for simultaneous changes across several
lags requires a separately specified perturbation class and norm.

For complex perturbations and
\(\Gamma\subseteq\partial\mathbb D\),
\Cref{prop:complex_column_lag_dependence} gives
\[
D_{i,1,\mathrm{col}}^{(k)}
=
\cdots
=
D_{i,p,\mathrm{col}}^{(k)}.
\]
Both the minimum and every weighted mean with weights summing
to one therefore return the same channel value.

More generally, if \(\Gamma\) lies on a circle of radius \(R>0\),
then
\[
D_{i,\ell,\mathrm{col}}^{(k)}
=
R^{\ell-1}D_{i,1,\mathrm{col}}^{(k)}.
\]
If \(\Gamma\subseteq\{r:|r|\ge1\}\), the minimum-over-lags complex
distance is always attained at the first lag, possibly with ties.
These relations are consequences of the declared complex
perturbation geometry.

To normalize the resulting quantities, fix a finite nonempty
comparison index set \(\mathcal I\) and denote the quantity associated
with \(a\in\mathcal I\) in window \(k\) by \(q_a^{(k)}\).
For channel-level row distances, take
\[
\mathcal I=\{1,\ldots,n\},
\qquad
q_i^{(k)}=D_{i,\mathrm{row},\mathbb F}^{(k)}.
\]
For lag-resolved column distances, take
\[
\mathcal I=\{1,\ldots,n\}\times\{1,\ldots,p\},
\qquad
q_{(i,\ell)}^{(k)}
=
D_{i,\ell,\mathrm{col},\mathbb F}^{(k)}.
\]
For channel-level column summaries, take
\(\mathcal I=\{1,\ldots,n\}\) and use either the declared
minimum-over-lags quantity or the declared weighted summary.

Smaller values correspond to greater fragility under the specified
convention. Define
\[
\mathcal I_{\mathrm{fin}}^{(k)}
=
\left\{
a\in\mathcal I
\;\middle|\;
q_a^{(k)}<+\infty
\right\},
\]
and
\[
m_k
=
\begin{cases}
\displaystyle
\max_{a\in\mathcal I_{\mathrm{fin}}^{(k)}}q_a^{(k)},
&
\mathcal I_{\mathrm{fin}}^{(k)}\neq\varnothing,
\\[1ex]
0,
&
\mathcal I_{\mathrm{fin}}^{(k)}=\varnothing.
\end{cases}
\]
For a fixed \(\eta>0\), define
\begin{equation}
\phi_a^{(k)}
=
\begin{cases}
\displaystyle
1-\frac{q_a^{(k)}}{m_k+\eta},
&
a\in\mathcal I_{\mathrm{fin}}^{(k)},
\\[2ex]
0,
&
a\notin\mathcal I_{\mathrm{fin}}^{(k)}.
\end{cases}
\label{eq:extended_fragility_normalization}
\end{equation}
These scores lie in \([0,1]\). If no finite quantity is
available, all scores are zero. If \(m_k=0\) and finite
quantities exist, their corresponding scores are one,
while the remaining scores are zero, providing no
discrimination among channels with finite distances.
Assigning zero to infinite quantities is a normalization
convention, with feasibility retained separately.
For weighted lag summaries, an infinite value may arise
from a single infeasible lag problem with positive weight,
even when other lag problems are feasible.

\begin{proposition}[Rescaling preserves within-window fragility ranking]
\label{prop:fragility_ranking}
\uses{def:windowed_varp_row_fragility_target_set,
  def:windowed_varp_lag_resolved_column_fragility,
  def:varp_column_fragility_lag_aggregation}
Suppose
\(\mathcal I_{\mathrm{fin}}^{(k)}\neq\varnothing\).
For any
\(a,b\in\mathcal I_{\mathrm{fin}}^{(k)}\),
\[
q_a^{(k)}<q_b^{(k)}
\quad\Longleftrightarrow\quad
\phi_a^{(k)}>\phi_b^{(k)}.
\]
\end{proposition}

\begin{proof}
For fixed \(k\), the denominator \(m_k+\eta\) is positive and
independent of the comparison index. Therefore
\[
\phi_a^{(k)}-\phi_b^{(k)}
=
\frac{q_b^{(k)}-q_a^{(k)}}{m_k+\eta},
\]
which proves the equivalence.
\uses{}
\end{proof}

The normalization is intended to compare channels in a given window.
To follow the evolution of the stability margin itself during a seizure,
it is useful to retain the unnormalized distances as well, since the
normalizing maximum \(m_k\) may change from one window to another. The
field, comparison set, offset \(\eta\), and aggregation convention are
held fixed throughout such comparisons.

\begin{definition}[Time-aggregated fragility score]
\label{def:time_aggregated_fragility}
\uses{def:windowed_varp_row_fragility_target_set,
  def:windowed_varp_lag_resolved_column_fragility,
  def:varp_column_fragility_lag_aggregation}
For \(K\ge1\) analyzed windows, a fixed comparison index set
\(\mathcal I\), and a threshold \(\gamma\in[0,1]\), define
\[
\Phi_a
=
\frac{1}{K}
\sum_{k=1}^{K}
\mathbf 1\{\phi_a^{(k)}>\gamma\},
\qquad a\in\mathcal I.
\]
This is the fraction of analyzed windows in which the normalized
score exceeds the declared threshold.
\end{definition}

The threshold acts on the normalized score within each window.
It therefore does not impose a common absolute perturbation-distance
threshold across windows. If windows have unequal durations,
\(\Phi_a\) remains a fraction of windows rather than a
duration-weighted fraction of recording time.

When \(p=1\), the injection \(\mathcal J_1\) is the identity,
\(e_{i,1}=e_i\), and the companion operator is \(A_1^{(k)}\).
Consequently, the complex distances reduce to
\[
D_{i,\mathrm{row}}^{(k)}(r)
=
d_i^{\mathrm{row}}(A_1^{(k)};r),
\qquad
D_{i,1,\mathrm{col}}^{(k)}(r)
=
d_i^{\mathrm{col}}(A_1^{(k)};r).
\]
The corresponding real identities hold when the coefficient
perturbations are restricted to \(\R\).
Target optimization, normalization, and time aggregation likewise
recover their first-order counterparts when the defining
conventions agree.

For \(p>1\), row fragility examines a channel's incoming coefficients
jointly across the retained history, whereas the column construction
examines its outgoing coefficients at a chosen delay. The two constructions
thus allow changes in susceptibility to instability to be studied from
different perspectives. Their dependence on the perturbation field and
lag aggregation is an essential part of their definition.

First-order neural fragility has been investigated in retrospective
iEEG data, including the 91-patient study of Li et al., and in simulated
EEG data \cite{neuralFragilityMarker,networkFragilitySimulated}. The
finite-memory constructions suggest examining how the spatial distribution
and temporal evolution of fragility change when earlier observations
are included in the predictor, with the first-order scores providing a
natural basis for comparison.

\subsection{Lag-resolved row fragility profile}

Having allowed a perturbation to act on all incoming lag coefficients of
a channel, we may ask how the optimal change is apportioned among those
lags. The answer reveals a particular rigidity of the complex Euclidean
formulation. As we will see, the distribution of squared perturbation
norm is governed entirely by the modulus of the target and the companion
shift structure.

Let
\[
  P_\ell:\C^{pn}\to\C^n,
  \qquad
  \ell=1,\ldots,p,
\]
denote the coordinate projection onto lag block \(\ell\). Thus
\[
  P_\ell X_t=x_{t+1-\ell},
\]
so \(P_1\) selects the current state and \(P_p\) selects the oldest
retained state. These blocks enter the prediction of \(x_{t+1}\) at
delays \(\Delta t,\ldots,p\Delta t\).

For \(r\notin\Spec(\mathbf A^{(k)})\), recall that
\[
  H_{i,\mathrm{row}}^{(k)}(r)
  =
  \big(rI_{pn}-\mathbf A^{(k)}\big)^{-1}e_{i,1}.
\]
The unique minimum-norm complex row perturbation is
\[
  \Delta_{i,\mathrm{row}}^{(k),\star}(r)
  =
  e_{i,1}
  \big(g_{i,\mathrm{row}}^{(k),\star}(r)\big)^*,
  \qquad
  g_{i,\mathrm{row}}^{(k),\star}(r)
  =
  \frac{
    H_{i,\mathrm{row}}^{(k)}(r)
  }{
    \|H_{i,\mathrm{row}}^{(k)}(r)\|_2^2
  }.
\]
Its block \(P_\ell g_{i,\mathrm{row}}^{(k),\star}(r)\) determines
the change to row \(i\) of \(A_\ell^{(k)}\).

\begin{definition}[Lag-resolved VAR\((p)\) row fragility profile]
\label{def:lag_resolved_row_fragility_profile}
\uses{def:varp_row_fragility, thm:varp_row_fragility}
For \(r\notin\Spec(\mathbf A^{(k)})\), define the complex row
fragility profile by
\begin{equation}
  \Lambda_{i,\ell,\mathrm{row}}^{(k)}(r)
  =
  \frac{
    \|P_\ell g_{i,\mathrm{row}}^{(k),\star}(r)\|_2^2
  }{
    \sum_{m=1}^p
    \|P_m g_{i,\mathrm{row}}^{(k),\star}(r)\|_2^2
  }
  =
  \frac{
    \|P_\ell H_{i,\mathrm{row}}^{(k)}(r)\|_2^2
  }{
    \|H_{i,\mathrm{row}}^{(k)}(r)\|_2^2
  }.
\end{equation}
\end{definition}

The quantity \(\Lambda_{i,\ell,\mathrm{row}}^{(k)}(r)\) is the
fraction of the squared perturbation norm assigned to lag \(\ell\).
Here perturbation energy refers to the squared norm of the coefficient
changes.

\begin{proposition}[Normalization and explicit lag dependence]
\label{prop:lag_profile_normalization}
\uses{def:lag_resolved_row_fragility_profile}
For every \(r\notin\Spec(\mathbf A^{(k)})\),
\[
  \Lambda_{i,\ell,\mathrm{row}}^{(k)}(r)\ge0,
  \qquad
  \sum_{\ell=1}^p
  \Lambda_{i,\ell,\mathrm{row}}^{(k)}(r)=1.
\]
If \(r\neq0\), then
\begin{equation}
  \Lambda_{i,\ell,\mathrm{row}}^{(k)}(r)
  =
  \frac{
    |r|^{2(p-\ell)}
  }{
    \sum_{m=1}^p |r|^{2(p-m)}
  }.
\end{equation}
If \(r=0\) lies outside the spectrum, then
\[
  \Lambda_{i,\ell,\mathrm{row}}^{(k)}(0)
  =
  \begin{cases}
    0, & \ell<p,\\
    1, & \ell=p.
  \end{cases}
\]
Consequently, for a fixed lag order and target modulus, the complex
profile is independent of the channel, the fitted window, and the
lag matrices.
\end{proposition}

\begin{proof}
Since \(rI_{pn}-\mathbf A^{(k)}\) is invertible and
\(e_{i,1}\neq0\), the vector
\(H_{i,\mathrm{row}}^{(k)}(r)\) is nonzero. The coordinate blocks
are orthogonal in the Euclidean norm, so
\[
  \sum_{\ell=1}^p
  \|P_\ell H_{i,\mathrm{row}}^{(k)}(r)\|_2^2
  =
  \|H_{i,\mathrm{row}}^{(k)}(r)\|_2^2
  >
  0.
\]
Nonnegativity and normalization follow immediately.

For the explicit formula, write
\[
  H_\ell=P_\ell H_{i,\mathrm{row}}^{(k)}(r).
\]
The defining resolvent equation is
\[
  \big(rI_{pn}-\mathbf A^{(k)}\big)
  H_{i,\mathrm{row}}^{(k)}(r)
  =
  e_{i,1}.
\]
Its lower block rows give
\[
  H_{\ell-1}=rH_\ell,
  \qquad
  \ell=2,\ldots,p.
\]
If \(r\neq0\), repeated substitution yields
\[
  H_\ell=r^{p-\ell}H_p.
\]
Moreover, \(H_p\neq0\), since otherwise every block would vanish.
Hence
\[
  \|H_\ell\|_2^2
  =
  |r|^{2(p-\ell)}\|H_p\|_2^2.
\]
Substitution into the profile definition cancels the common factor
\(\|H_p\|_2^2\) and gives the stated formula.

If \(r=0\), the same lower block equations give
\(H_1=\cdots=H_{p-1}=0\). Since the full vector is nonzero,
\(H_p\neq0\), which gives the remaining case.
\uses{def:lag_resolved_row_fragility_profile,
  thm:varp_row_fragility,
  def:companion}
\end{proof}

For targets on the unit circle, the profile is therefore uniform,
\[
  \Lambda_{i,\ell,\mathrm{row}}^{(k)}(r)
  =
  \frac1p,
  \qquad
  |r|=1.
\]
For \(p>1\), targets with \(|r|>1\) produce profiles that decrease
with the lag index, while targets with \(0<|r|<1\) produce profiles
that increase with the lag index. These patterns follow from the
target modulus and the deterministic companion shifts.

It follows that the complex profile is universal at a fixed spectral
target and lag order. In particular, its uniformity on the unit circle
is a consequence of the companion structure. The model-specific
information resides instead in the total perturbation norm and the
directions of its lag blocks. This observation motivates the study of
real or otherwise restricted perturbations when the aim is to distinguish
the relative importance of individual delays.

\begin{remark}[Profiles for real row perturbations]
For a real fitted companion operator, an analogous profile can be
defined from the minimum-norm real row perturbation whenever the
prescribed target is feasible. Let
\[
  g_{i,\mathrm{row},\R}^{(k),\star}(r),
\]
denote the real optimizer of
\Cref{prop:real_companion_fragility}. Define
\[
  \Lambda_{i,\ell,\mathrm{row},\R}^{(k)}(r)
  =
  \frac{
    \|P_\ell
    g_{i,\mathrm{row},\R}^{(k),\star}(r)\|_2^2
  }{
    \|g_{i,\mathrm{row},\R}^{(k),\star}(r)\|_2^2
  }.
\]
Because \(r\) lies outside the fitted spectrum, a feasible optimizer
is nonzero, so this profile is well defined and sums to one.
For an infeasible target, the profile is left undefined.

At a nonreal target, the real optimizer need not be proportional
to \(H_{i,\mathrm{row}}^{(k)}(r)\). The real profile can therefore
depend on the fitted lag matrices, including when \(|r|=1\).
For a real target, the resolvent vector is real and the real and
complex optimizers coincide, so the explicit profile above applies
to both.
\end{remark}

When \(p=1\), every feasible row profile consists of the single
value \(1\). For \(p>1\), interpreting a profile requires specifying
the perturbation field, target, norm, and permitted coefficient
changes. A model-dependent real profile describes the allocation
of an optimal coefficient perturbation under these choices.

Lag-resolved column fragility uses a separate perturbation problem
for each lag. The quantity
\(D_{i,\ell,\mathrm{col}}^{(k)}(r)\) permits changes only to column
\(i\) of \(A_\ell^{(k)}\), whereas the row profile decomposes one
optimal perturbation across all lag blocks. Nevertheless, the
complex column distances also obey a structural identity,
\[
  D_{i,\ell,\mathrm{col}}^{(k)}(r)
  =
  |r|^{\ell-1}
  D_{i,1,\mathrm{col}}^{(k)}(r),
  \qquad
  r\neq0,
\]
as established in
\Cref{prop:complex_column_lag_dependence}.
They therefore coincide across lags on the unit circle. Real
column distances are obtained from the corresponding constrained
problems and need not satisfy this equality.

\subsection{Source-sink connectivity in finite-memory dynamical networks}
\label{ssec:source_sink_finite_memory}

We turn from susceptibility to instability to the organization of the
interactions themselves. A region may receive strong predictive influences
from the surrounding network while exerting relatively little influence
on it. Of interest in epilepsy is also the nature of the regions from
which those influences originate. We recall the construction of
Gunnarsdottir et al.~\cite{sourceSinkConnectivity}, and then examine how
its components can be refined according to the temporal delays and signs
of the fitted interactions. A second construction will make use of the
relative magnitudes of incoming and outgoing coefficients directly.

\subsubsection{The first-order source-sink construction of Gunnarsdottir et al.}
\label{sssec:sarma_first_order_source_sink}

For a first-order model fitted within window \(W_k\),
\[
  x_{t+1}
  =
  A^{(k)}x_t+\varepsilon_{t+1},
\]
define the unsigned coefficient matrix
\[
  \mathsf B^{(k)}
  =
  \abs{A^{(k)}},
  \qquad
  \mathsf B_{ij}^{(k)}
  =
  \abs{A_{ij}^{(k)}}.
\]
The absolute value is taken entrywise, so that the weight of a predictive
interaction is its magnitude irrespective of sign.

The incoming and outgoing coefficient totals are
\[
  R_i^{(k)}
  =
  \sum_{j=1}^n \mathsf B_{ij}^{(k)},
  \qquad
  C_i^{(k)}
  =
  \sum_{j=1}^n \mathsf B_{ji}^{(k)}.
\]
The row total \(R_i^{(k)}\) summarizes the magnitudes of the
coefficients entering the prediction of channel \(i\), while the column
total \(C_i^{(k)}\) summarizes the magnitudes of the coefficients through
which channel \(i\) enters the predictions of all channels.

These definitions retain the diagonal term
\(\mathsf B_{ii}^{(k)}\), so both totals include self-coupling.
An analysis restricted to interactions between distinct channels would
instead set the diagonal of the unsigned matrix to zero before computing
all subsequent quantities. That alternative convention must be reported
explicitly.

Let \(rr_i^{(k)}\) and \(cr_i^{(k)}\) denote the ascending ranks of
\(R_i^{(k)}\) and \(C_i^{(k)}\), respectively, divided by \(n\).
We assign tied values their average rank. When there are no ties,
the smallest value has normalized rank \(1/n\) and the largest has
normalized rank \(1\). With ties, every normalized rank still lies
in \([1/n,1]\), although the endpoints need not be attained.

Channel \(i\) is represented in the source-sink plane by
\[
  \big(rr_i^{(k)},cr_i^{(k)}\big).
\]
The reference point
\[
  \left(1,\frac1n\right),
\]
represents the ideal sink, with maximal incoming rank and minimal
outgoing rank. The reference point
\[
  \left(\frac1n,1\right),
\]
represents the ideal source, with minimal incoming rank and maximal
outgoing rank.

\begin{definition}[Rank-plane sink and source indices]
\label{def:rank_plane_sink_source_indices}
\uses{}
The sink index of channel \(i\) in window \(k\) is
\[
  \operatorname{sink}_i^{(k)}
  =
  \sqrt{2}
  -
  \left\|
    \big(rr_i^{(k)},cr_i^{(k)}\big)
    -
    \left(1,\frac1n\right)
  \right\|_2,
\]
and its source index is
\[
  \operatorname{source}_i^{(k)}
  =
  \sqrt{2}
  -
  \left\|
    \big(rr_i^{(k)},cr_i^{(k)}\big)
    -
    \left(\frac1n,1\right)
  \right\|_2.
\]
Larger values indicate greater proximity to the corresponding
reference point.
\end{definition}

Since both normalized ranks lie in \([1/n,1]\), the distance to
either reference point is at most \(\sqrt{2}(1-1/n)\). Consequently,
\[
  \frac{\sqrt{2}}{n}
  \le
  \operatorname{sink}_i^{(k)},
  \operatorname{source}_i^{(k)}
  \le
  \sqrt{2}.
\]
These indices are geometric scores and are strictly positive even
for channels far from the corresponding reference point.

\begin{lemma}[Rank-plane source-sink asymmetry]
\label{lem:rank_plane_source_sink_asymmetry}
\uses{def:rank_plane_sink_source_indices}
For every integer \(n\ge1\) and every channel \(i\),
\[
\begin{aligned}
&
  \left\|
    \big(rr_i^{(k)},cr_i^{(k)}\big)
    -
    \left(\frac1n,1\right)
  \right\|_2^2
\\
&\qquad -
  \left\|
    \big(rr_i^{(k)},cr_i^{(k)}\big)
    -
    \left(1,\frac1n\right)
  \right\|_2^2
\\
&=
  2\left(1-\frac1n\right)
  \big(rr_i^{(k)}-cr_i^{(k)}\big).
\end{aligned}
\]
For \(n\ge2\), channel \(i\) is closer to the ideal sink than to
the ideal source if and only if
\[
  rr_i^{(k)}>cr_i^{(k)}.
\]
Equivalently,
\[
  \operatorname{sink}_i^{(k)}
  >
  \operatorname{source}_i^{(k)}
  \quad\Longleftrightarrow\quad
  rr_i^{(k)}>cr_i^{(k)}.
\]
For \(n=1\), both reference points equal \((1,1)\), so the two
indices coincide.
\end{lemma}

\begin{proof}
Write \(u=rr_i^{(k)}\), \(v=cr_i^{(k)}\), and \(a=1/n\).
The difference of squared distances is
\[
\begin{aligned}
  &(u-a)^2+(v-1)^2-(u-1)^2-(v-a)^2,
\\
  &\qquad =
  2(1-a)(u-v).
\end{aligned}
\]
For \(n\ge2\), the factor \(1-a\) is positive, so this difference
is positive exactly when \(u>v\). Comparing squared distances is
equivalent to comparing distances, and subtracting each distance
from \(\sqrt{2}\) gives the stated comparison of the indices.
For \(n=1\), the reference points coincide.
\uses{}
\end{proof}

The distinction is between relative position in two distributions and
relative magnitude of the two totals for a given channel. The latter
will lead to the ratio-based construction below.

The construction also weights incoming connections by the source
and sink indices of their originating channels.

\begin{definition}[Source influence and sink connectivity factors]
\label{def:source_influence_sink_connectivity_factors}
\uses{def:rank_plane_sink_source_indices}
The source influence factor of channel \(i\) in window \(k\) is
\[
  \operatorname{infl}_i^{(k)}
  =
  \sum_{j=1}^n
  \mathsf B_{ij}^{(k)}
  \operatorname{source}_j^{(k)},
\]
and its sink connectivity factor is
\[
  \operatorname{conn}_i^{(k)}
  =
  \sum_{j=1}^n
  \mathsf B_{ij}^{(k)}
  \operatorname{sink}_j^{(k)}.
\]
\end{definition}

Both factors describe incoming connections from channel \(j\) to
channel \(i\). Source influence weights each connection by the
source index of its originating channel, while sink connectivity
uses the corresponding sink index. The sums include all channels
with continuous weights, including the self-coupling term under
the convention adopted above. They depend on both the incoming
coefficient magnitudes and the indices of the originating channels.
In particular, sink connectivity does not require a reciprocal
connection from channel \(i\) to channel \(j\).

Each component is normalized across channels within the same window.
For any nonnegative channel quantity \(q_i^{(k)}\), define
\[
  \overline q_i^{(k)}
  =
  \begin{cases}
    \displaystyle
    \frac{q_i^{(k)}}{\max_{1\le j\le n}q_j^{(k)}},
    &
    \displaystyle
    \max_{1\le j\le n}q_j^{(k)}>0,
    \\[1.2ex]
    0,
    &
    \displaystyle
    \max_{1\le j\le n}q_j^{(k)}=0.
  \end{cases}
\]
Applying this rule to the sink index, source influence, and sink
connectivity gives
\[
  \overline{\operatorname{sink}}_i^{(k)},
  \qquad
  \overline{\operatorname{infl}}_i^{(k)},
  \qquad
  \overline{\operatorname{conn}}_i^{(k)}.
\]
The sink normalization always has a positive denominator.
The zero-denominator convention also defines the remaining normalized
quantities when the unsigned coefficient matrix vanishes.

\begin{definition}[Source-sink index]
\label{def:source_sink_index}
\uses{def:rank_plane_sink_source_indices,
  def:source_influence_sink_connectivity_factors}
Following the multiplicative source-sink construction of
Gunnarsdottir et al.~\cite{sourceSinkConnectivity}, define
\[
  \operatorname{SSI}_i^{(k)}
  =
  \overline{\operatorname{sink}}_i^{(k)}
  \,
  \overline{\operatorname{infl}}_i^{(k)}
  \,
  \overline{\operatorname{conn}}_i^{(k)}.
\]
\end{definition}

Because each normalized factor belongs to \([0,1]\),
\[
  0
  \le
  \operatorname{SSI}_i^{(k)}
  \le
  \min\left\{
    \overline{\operatorname{sink}}_i^{(k)},
    \overline{\operatorname{infl}}_i^{(k)},
    \overline{\operatorname{conn}}_i^{(k)}
  \right\}
  \le
  1.
\]
Thus an SSI close to one requires all three components to be close
to their respective within-window maxima. A large sink index alone
does not ensure a large SSI.

The normalization makes these comparisons relative to the recorded
channel set in each window. In particular, multiplying
\(\mathsf B^{(k)}\) by a positive scalar leaves the ranks and the
normalized SSI unchanged. The index therefore does not retain the
absolute scale of the fitted coefficient magnitudes.

\begin{remark}[Equal scores and relative interpretation]
Suppose \(n\ge2\) or \(\delta_{\mathrm{self}}=1\). If
\[
  \mathsf B^{(k)}
  =
  b\,\mathbf 1\mathbf 1^\top,
  \qquad b>0,
\]
where \(\mathbf 1\in\R^n\) is the vector of ones, all
incoming and outgoing totals are equal. Under the average-rank
convention, every channel has
\[
  rr_i^{(k)}
  =
  cr_i^{(k)}
  =
  \frac{n+1}{2n}.
\]
The three component quantities are then positive and constant
across channels, so
\[
  \operatorname{SSI}_i^{(k)}=1
  \qquad
  \text{for every }i.
\]
The index provides no channel discrimination in this case.
A normalized SSI of one consequently need not identify a channel
at the ideal sink point.
\end{remark}

\subsubsection{Finite-memory influence weights}
\label{sssec:finite_memory_influence_weights_source_sink}

Within a fitted window \(W_k\), the finite-memory recurrence is
\[
  x_{t+1}
  =
  \sum_{\ell=1}^p
  A_\ell^{(k)}x_{t+1-\ell}
  +
  \varepsilon_{t+1}.
\]
We construct channel-level source-sink quantities from the fitted lag
coefficients. The deterministic memory shifts in the companion operator
are excluded from these influence weights.

Let
\[
  w_1,\ldots,w_p\ge0,
  \qquad
  \sum_{\ell=1}^p w_\ell=1,
\]
be declared lag weights, held fixed across the windows being compared.
A zero weight excludes the corresponding lag from the aggregated
summary.

We also fix a diagonal convention. Let
\[
  \delta_{\mathrm{self}}\in\{0,1\},
  \qquad
  m_{ij}
  =
  \begin{cases}
    1, & i\neq j,\\
    \delta_{\mathrm{self}}, & i=j.
  \end{cases}
\]
The choice \(\delta_{\mathrm{self}}=1\) retains self-coupling, as in
the preceding first-order construction. The choice
\(\delta_{\mathrm{self}}=0\) restricts the weights to interactions
between distinct channels. The same convention is used for all lag
matrices and all score calculations.

For a real coefficient \(a\), define
\[
  f_0(a)=|a|,
  \qquad
  f_+(a)=[a]_+,
  \qquad
  f_-(a)=[-a]_+,
  \qquad
  [a]_+=\max\{a,0\}.
\]
The three choices retain unsigned magnitudes, positive coefficients, and
the magnitudes of negative coefficients, respectively. The nonnegative
weights so obtained allow the organization of positive and negative
predictive contributions to be examined separately.

\begin{definition}[Finite-memory influence weights]
\label{def:finite_memory_influence_weights}
\uses{def:varp}
For \(s\in\{0,+,-\}\), define the lag-specific influence weights by
\[
  W_{ij,\ell}^{s,(k)}
  =
  m_{ij}
  f_s\!\left((A_\ell^{(k)})_{ij}\right).
\]
The aggregated influence weight from channel \(j\) to channel \(i\) is
\[
  W_{ij}^{s,(k)}
  =
  \sum_{\ell=1}^p
  w_\ell W_{ij,\ell}^{s,(k)}.
\]
We write
\[
  W^{s,(k)}
  =
  \big(W_{ij}^{s,(k)}\big)_{i,j=1}^n.
\]
\end{definition}

The coefficient transformation is applied separately at each lag before
aggregation. In particular,
\[
  W^{0,(k)}
  =
  W^{+,(k)}+W^{-,(k)},
\]
and
\[
  W_{ij}^{0,(k)}
  \ge
  m_{ij}
  \left|
    \sum_{\ell=1}^p
    w_\ell (A_\ell^{(k)})_{ij}
  \right|.
\]
Thus coefficients with opposite signs at different lags do not cancel
in the unsigned summary. Both \(W_{ij}^{+,(k)}\) and
\(W_{ij}^{-,(k)}\) may be positive when the fitted coefficient changes
sign across the retained lags.

The matrix \(W^{s,(k)}\) is a channel-level summary of the chosen
coefficient magnitudes. The companion operator remains the operator of
propagation, while the separate weights at each lag describe the temporal
distribution underlying this summary.

Define the incoming and outgoing totals by
\[
  R_i^{s,(k)}
  =
  \sum_{j=1}^n W_{ij}^{s,(k)},
  \qquad
  C_i^{s,(k)}
  =
  \sum_{j=1}^n W_{ji}^{s,(k)}.
\]
The corresponding totals over distinct channels are
\[
  \In_i^{s,(k)}
  =
  \sum_{j\neq i}W_{ij}^{s,(k)},
  \qquad
  \Out_i^{s,(k)}
  =
  \sum_{j\neq i}W_{ji}^{s,(k)}.
\]
Consequently,
\[
  R_i^{s,(k)}
  =
  \In_i^{s,(k)}+W_{ii}^{s,(k)},
  \qquad
  C_i^{s,(k)}
  =
  \Out_i^{s,(k)}+W_{ii}^{s,(k)}.
\]
When self-coupling is excluded, the diagonal weights vanish and the
two conventions agree.

These score definitions use the fitted lag coefficients without graph
thresholding. The edge threshold introduced below is used for candidate
selection and does not alter the numerical weights used to compute
the scores.

\subsubsection{Finite-memory source-sink index}
\label{sssec:finite_memory_source_sink_index}

We apply the rank-plane and multiplicative construction of
Gunnarsdottir et al.~\cite{sourceSinkConnectivity} to each nonnegative
matrix \(W^{s,(k)}\). This gives a specified finite-memory extension
whose values depend on the lag weights and diagonal convention.

For each \(s\in\{0,+,-\}\), let \(rr_i^{s,(k)}\) and
\(cr_i^{s,(k)}\) be the ascending ranks of \(R_i^{s,(k)}\) and
\(C_i^{s,(k)}\), respectively, divided by \(n\). As above, tied
values receive their average rank. Ranking is performed separately
within each window and each sign branch.

\begin{definition}[Finite-memory rank-plane sink and source indices]
\label{def:finite_memory_rank_plane_sink_source_indices}
\uses{def:finite_memory_influence_weights, def:rank_plane_sink_source_indices}
For \(s\in\{0,+,-\}\), define
\[
  \operatorname{sink}_i^{s,(k)}
  =
  \sqrt{2}
  -
  \left\|
    \big(rr_i^{s,(k)},cr_i^{s,(k)}\big)
    -
    \left(1,\frac1n\right)
  \right\|_2,
\]
and
\[
  \operatorname{source}_i^{s,(k)}
  =
  \sqrt{2}
  -
  \left\|
    \big(rr_i^{s,(k)},cr_i^{s,(k)}\big)
    -
    \left(\frac1n,1\right)
  \right\|_2.
\]
The case \(s=0\) gives the unsigned indices. The cases \(s=+\) and
\(s=-\) use positive-coefficient and negative-coefficient magnitudes,
respectively.
\end{definition}

\begin{definition}[Finite-memory source influence, sink connectivity,
and source-sink index]
\label{def:finite_memory_source_sink_index}
\uses{def:finite_memory_influence_weights,
  def:finite_memory_rank_plane_sink_source_indices}
Define
\[
  \operatorname{infl}_i^{s,(k)}
  =
  \sum_{j=1}^n
  W_{ij}^{s,(k)}
  \operatorname{source}_j^{s,(k)},
\]
and
\[
  \operatorname{conn}_i^{s,(k)}
  =
  \sum_{j=1}^n
  W_{ij}^{s,(k)}
  \operatorname{sink}_j^{s,(k)}.
\]
After maximum-normalizing the sink index, source influence, and sink
connectivity across channels within the same window and sign branch,
define
\[
  \operatorname{SSI}_i^{s,(k)}
  =
  \overline{\operatorname{sink}}_i^{s,(k)}
  \,
  \overline{\operatorname{infl}}_i^{s,(k)}
  \,
  \overline{\operatorname{conn}}_i^{s,(k)}.
\]
The normalization convention is the one specified above, including
the assignment of zero when a component maximum is zero.
\end{definition}

Both weighted connectivity factors concern incoming connections.
The diagonal mask is used consistently in the totals, ranks, and
weighted sums. In particular, excluding self-coupling only from the
totals while retaining it in the weighted sums would define a
different construction.

The index satisfies
\[
  0\le \operatorname{SSI}_i^{s,(k)}\le1.
\]
If \(W^{s,(k)}=0\), the source influence and sink connectivity
factors vanish, so every SSI in that branch equals zero. The
rank-plane indices remain defined by the tie convention, but they
provide no source-sink discrimination in this case.

Although the influence matrices satisfy
\(W^{0,(k)}=W^{+,(k)}+W^{-,(k)}\), the resulting indices are not
additive. Ranking, maximum-normalization, and multiplication are
nonlinear operations.

\begin{proposition}[Recovery of the first-order source-sink construction]
\label{prop:exact_gunnarsdottir_ssi_recovery}
\uses{def:finite_memory_influence_weights,
  def:finite_memory_source_sink_index,
  def:source_sink_index}
Suppose
\[
  p=1,
  \qquad
  w_1=1,
  \qquad
  s=0,
\]
and identify \(A_1^{(k)}=A^{(k)}\). Then
\[
  W_{ij}^{0,(k)}
  =
  m_{ij}|A_{ij}^{(k)}|.
\]
With self-coupling retained, this is the unsigned first-order matrix
\(\mathsf B^{(k)}=|A^{(k)}|\).

If the fitted matrices, diagonal convention, ranking rule, and
maximum-normalization convention agree with those of the first-order
construction, all component scores and the source-sink index agree
in every window. For the convention of
\Cref{def:source_sink_index},
\[
  \operatorname{SSI}_i^{0,(k)}
  =
  \operatorname{SSI}_i^{(k)}.
\]
\end{proposition}

\begin{proof}
Under the stated assumptions, the finite-memory and first-order
constructions use the same unsigned coefficient matrix, with the
same diagonal convention. They therefore have identical incoming
and outgoing totals and identical normalized ranks. The sink and
source indices consequently agree.

The source influence and sink connectivity factors are weighted
sums formed from these same matrices and indices, so they also
agree. Applying the same maximum-normalization and taking the
same product gives the stated equality.
\uses{def:rank_plane_sink_source_indices,
  def:source_influence_sink_connectivity_factors,
  def:source_sink_index,
  def:finite_memory_rank_plane_sink_source_indices,
  def:finite_memory_source_sink_index}
\end{proof}

The proposition identifies the first-order specialization with the
construction recalled above, provided the conventions for weighting,
ranking and normalization are the same. It gives a common reference
against which the additional information supplied by the lag-resolved
quantities can be examined.

\subsubsection{Source-sink EZ contrasts}
\label{sssec:source_sink_ez_contrasts}

For clinical comparisons it is natural to ask whether the organization
revealed by these scores differs between a selected region and the rest
of the recorded network. Let the selected channels represent, for example,
a clinically annotated EZ hypothesis or a proposed treatment region.
The following contrasts compare this set with the remaining recorded
channels, using the same conventions for both groups.

Let
\[
  V=\{1,\ldots,n\},
  \qquad
  \varnothing\neq\mathcal E\subsetneq V,
  \qquad
  \mathcal E^c=V\setminus\mathcal E.
\]
Thus the group comparison requires \(n\ge2\). Let \(K\ge1\) be
the number of windows included in the analysis, with the same
channel set and score conventions throughout.

For a finite windowwise quantity \(q_i^{s,(k)}\), define
\[
  \langle q_i^s\rangle_K
  =
  \frac1K\sum_{k=1}^K q_i^{s,(k)}.
\]
This average gives equal weight to each window. If windows have
different durations, it is an average over windows rather than
over elapsed recording time. A duration-weighted analysis requires
declared temporal weights used consistently in the summaries.

For any channel quantity \(Q_i^s\), define
\[
  M_{\mathcal E}(Q^s)
  =
  \frac1{|\mathcal E|}
  \sum_{i\in\mathcal E}Q_i^s,
  \qquad
  M_{\mathcal E^c}(Q^s)
  =
  \frac1{|\mathcal E^c|}
  \sum_{i\in\mathcal E^c}Q_i^s.
\]
Its EZ contrast is
\[
  \Delta_{\mathcal E}(Q^s)
  =
  M_{\mathcal E}(Q^s)
  -
  M_{\mathcal E^c}(Q^s).
\]
A positive value indicates a larger group mean on \(\mathcal E\).
The contrast is a descriptive difference of means and does not
by itself provide a statistical significance assessment.

Because both group averaging and temporal averaging are linear,
\[
  \Delta_{\mathcal E}
  \big(\langle q^s\rangle_K\big)
  =
  \frac1K
  \sum_{k=1}^K
  \Delta_{\mathcal E}\big(q^{s,(k)}\big).
\]

\begin{definition}[Finite-memory source-sink EZ component contrasts]
\label{def:finite_memory_source_sink_ez_component_contrasts}
\uses{def:finite_memory_rank_plane_sink_source_indices,
  def:finite_memory_source_sink_index}
Define the temporally averaged component quantities by
\[
\begin{aligned}
  \operatorname{SINK}_i^s
  &=
  \frac1K\sum_{k=1}^K
  \operatorname{sink}_i^{s,(k)},\\
  \operatorname{SOURCE}_i^s
  &=
  \frac1K\sum_{k=1}^K
  \operatorname{source}_i^{s,(k)},\\
  \operatorname{INFL}_i^s
  &=
  \frac1K\sum_{k=1}^K
  \operatorname{infl}_i^{s,(k)},\\
  \operatorname{CONN}_i^s
  &=
  \frac1K\sum_{k=1}^K
  \operatorname{conn}_i^{s,(k)}.
\end{aligned}
\]
Their EZ contrasts are
\[
\begin{aligned}
  \Delta_{\mathcal E}^{\operatorname{sink},s}
  &=
  \Delta_{\mathcal E}(\operatorname{SINK}^s),\\
  \Delta_{\mathcal E}^{\operatorname{source},s}
  &=
  \Delta_{\mathcal E}(\operatorname{SOURCE}^s),\\
  \Delta_{\mathcal E}^{\operatorname{infl},s}
  &=
  \Delta_{\mathcal E}(\operatorname{INFL}^s),\\
  \Delta_{\mathcal E}^{\operatorname{conn},s}
  &=
  \Delta_{\mathcal E}(\operatorname{CONN}^s).
\end{aligned}
\]
\end{definition}

These definitions average the unnormalized component quantities.
In particular, source influence and sink connectivity retain their
coefficient-magnitude scale. Contrasts of maximum-normalized
components can also be defined, but require normalization within
each window before temporal averaging.

A positive sink contrast indicates greater average proximity to the
ideal sink on \(\mathcal E\). Positive source influence and sink
connectivity contrasts indicate larger incoming weighted sums from
channels with high source and sink indices, respectively.

\begin{definition}[Finite-memory source-sink index EZ contrast]
\label{def:finite_memory_ssi_ez_contrast}
\uses{def:finite_memory_source_sink_index}
Define
\[
  \operatorname{SSI}_i^s
  =
  \frac1K
  \sum_{k=1}^K
  \operatorname{SSI}_i^{s,(k)},
\]
and
\[
  \Delta_{\mathcal E}^{\operatorname{SSI},s}
  =
  \Delta_{\mathcal E}(\operatorname{SSI}^s).
\]
Equivalently,
\[
  \Delta_{\mathcal E}^{\operatorname{SSI},s}
  =
  \frac1{|\mathcal E|}
  \sum_{i\in\mathcal E}\operatorname{SSI}_i^s
  -
  \frac1{|\mathcal E^c|}
  \sum_{i\in\mathcal E^c}\operatorname{SSI}_i^s.
\]
\end{definition}

This contrast compares the average windowwise product score between
the selected set and its complement. Since every SSI belongs to
\([0,1]\),
\[
  -1
  \le
  \Delta_{\mathcal E}^{\operatorname{SSI},s}
  \le
  1.
\]

\begin{definition}[Source-sink EZ contrast vector]
\label{def:source_sink_ez_contrast_vector}
\uses{def:finite_memory_source_sink_ez_component_contrasts,
  def:finite_memory_ssi_ez_contrast}
Define
\[
  \mathbf\Delta_{\mathcal E}^{\operatorname{SS},s}
  =
  \left(
    \Delta_{\mathcal E}^{\operatorname{sink},s},
    \Delta_{\mathcal E}^{\operatorname{infl},s},
    \Delta_{\mathcal E}^{\operatorname{conn},s},
    \Delta_{\mathcal E}^{\operatorname{SSI},s}
  \right).
\]
\end{definition}

The vector records complementary group differences in sink
proximity, source influence, sink connectivity, and the product
score. Its components have different scales, so their magnitudes
are interpreted with the corresponding definitions.

The component contrasts do not provide an additive decomposition
of the SSI contrast. Even for the maximum-normalized components,
\[
\begin{aligned}
  &\frac1K\sum_{k=1}^K
  \overline{\operatorname{sink}}_i^{s,(k)}
  \overline{\operatorname{infl}}_i^{s,(k)}
  \overline{\operatorname{conn}}_i^{s,(k)}
\\
  &\qquad\neq
  \left(
    \frac1K\sum_{k=1}^K
    \overline{\operatorname{sink}}_i^{s,(k)}
  \right)
  \left(
    \frac1K\sum_{k=1}^K
    \overline{\operatorname{infl}}_i^{s,(k)}
  \right)
  \left(
    \frac1K\sum_{k=1}^K
    \overline{\operatorname{conn}}_i^{s,(k)}
  \right)
\end{aligned}
\]
in general. Group averaging likewise does not commute with
multiplication. The product contrast therefore depends on how the
three components occur jointly across channels and windows, as
well as on their separate averages.

\begin{definition}[Normalized source-sink EZ contrasts]
\label{def:normalized_source_sink_ez_contrasts}
\uses{def:finite_memory_source_sink_ez_component_contrasts,
  def:finite_memory_ssi_ez_contrast}
Let \(Q_i^s\ge0\) be a finite temporally averaged source-sink
quantity, and write
\[
  a_{\mathcal E}(Q^s)=M_{\mathcal E}(Q^s),
  \qquad
  b_{\mathcal E}(Q^s)=M_{\mathcal E^c}(Q^s).
\]
Define
\[
  \mathcal R_{\mathcal E}(Q^s)
  =
  \begin{cases}
    \displaystyle
    \frac{
      a_{\mathcal E}(Q^s)-b_{\mathcal E}(Q^s)
    }{
      a_{\mathcal E}(Q^s)+b_{\mathcal E}(Q^s)
    },
    &
    a_{\mathcal E}(Q^s)+b_{\mathcal E}(Q^s)>0,
    \\[2ex]
    0,
    &
    a_{\mathcal E}(Q^s)=b_{\mathcal E}(Q^s)=0.
  \end{cases}
\]
This definition applies to the component averages and to the
temporally averaged SSI.
\end{definition}

For nonnegative group means,
\[
  |a_{\mathcal E}(Q^s)-b_{\mathcal E}(Q^s)|
  \le
  a_{\mathcal E}(Q^s)+b_{\mathcal E}(Q^s),
\]
so
\[
  -1\le\mathcal R_{\mathcal E}(Q^s)\le1.
\]
Its sign agrees with the unnormalized contrast whenever the
denominator is positive. The value zero covers both equal positive
group means and the degenerate case in which both means vanish,
so these cases should remain distinguishable in reported results.

This normalization is applied after temporal averaging. Averaging
windowwise normalized contrasts generally gives a different
quantity.

\begin{proposition}[First-order recovery of the source-sink EZ contrast]
\label{prop:first_order_recovery_source_sink_ez_contrast}
\uses{def:source_sink_index,
  def:finite_memory_source_sink_ez_component_contrasts,
  def:finite_memory_ssi_ez_contrast,
  def:source_sink_ez_contrast_vector,
  def:normalized_source_sink_ez_contrasts}
Assume
\[
  p=1,
  \qquad
  w_1=1,
  \qquad
  s=0.
\]
Use the same fitted matrices, diagonal convention, ranking rule,
component normalization, temporal averaging, and declared set
\(\mathcal E\) in both constructions. Then the component contrasts,
SSI contrast, contrast vector, and normalized contrasts agree
exactly with those obtained by applying the same summary operations
to the corresponding first-order scores.
\end{proposition}

\begin{proof}
\Cref{prop:exact_gunnarsdottir_ssi_recovery} gives equality
of the windowwise scores. The same temporal averages therefore
produce identical channel quantities. Applying the same group
means, differences, and normalized contrast formulas preserves
these equalities.
\uses{prop:exact_gunnarsdottir_ssi_recovery}
\end{proof}
Thus the contrasts have the same first-order reference as the scores
from which they are formed. The dependence on additional lags can be
examined without changing the group comparison itself.

\begin{definition}[Lag-specific source-sink EZ contrasts]
\label{def:lag_specific_source_sink_ez_contrasts}
\uses{def:finite_memory_influence_weights,
  def:finite_memory_rank_plane_sink_source_indices,
  def:finite_memory_source_sink_index,
  def:finite_memory_source_sink_ez_component_contrasts,
  def:finite_memory_ssi_ez_contrast}
For a fixed lag \(\ell\), define
\[
  W_{ij}^{s,\ell,(k)}
  =
  W_{ij,\ell}^{s,(k)}.
\]
Apply the same rank-plane, weighted-sum, and product construction
to this matrix, using the same diagonal and tie conventions.
This gives
\[
  \operatorname{sink}_i^{s,\ell,(k)},
  \quad
  \operatorname{source}_i^{s,\ell,(k)},
  \quad
  \operatorname{infl}_i^{s,\ell,(k)},
  \quad
  \operatorname{conn}_i^{s,\ell,(k)},
  \quad
  \operatorname{SSI}_i^{s,\ell,(k)}.
\]
Ranks and maximum-normalizations are computed across channels
separately for each lag, sign branch, and window.

Define their temporal averages in the same way as above, giving
\[
  \operatorname{SINK}_i^{s,\ell},
  \quad
  \operatorname{SOURCE}_i^{s,\ell},
  \quad
  \operatorname{INFL}_i^{s,\ell},
  \quad
  \operatorname{CONN}_i^{s,\ell},
  \quad
  \operatorname{SSI}_i^{s,\ell}.
\]
The corresponding contrasts include
\[
\begin{aligned}
  \Delta_{\mathcal E}^{\operatorname{sink},s,\ell}
  &=
  \Delta_{\mathcal E}(\operatorname{SINK}^{s,\ell}),\\
  \Delta_{\mathcal E}^{\operatorname{source},s,\ell}
  &=
  \Delta_{\mathcal E}(\operatorname{SOURCE}^{s,\ell}),\\
  \Delta_{\mathcal E}^{\operatorname{infl},s,\ell}
  &=
  \Delta_{\mathcal E}(\operatorname{INFL}^{s,\ell}),\\
  \Delta_{\mathcal E}^{\operatorname{conn},s,\ell}
  &=
  \Delta_{\mathcal E}(\operatorname{CONN}^{s,\ell}),\\
  \Delta_{\mathcal E}^{\operatorname{SSI},s,\ell}
  &=
  \Delta_{\mathcal E}(\operatorname{SSI}^{s,\ell}).
\end{aligned}
\]
\end{definition}

These quantities describe group separation in the coefficient
structure associated with predictive delay \(\ell\Delta t\).
They use the lag matrices from the same fitted VAR\((p)\) model,
without refitting a separate first-order model at each lag.

Lag-specific contrasts differ from the contrast obtained after
aggregating the influence matrices. In general,
\[
  \Delta_{\mathcal E}^{\operatorname{SSI},s}
  \neq
  \sum_{\ell=1}^p
  w_\ell
  \Delta_{\mathcal E}^{\operatorname{SSI},s,\ell},
\]
because ranking, normalization, and multiplication occur after
lag aggregation in the left-hand construction. The two analyses
answer different questions about the same fitted coefficients.

\subsubsection{Set-valued source-sink EZ sets and temporal modulation}
\label{sssec:set_valued_ssez_temporal_modulation}

So far the channel set entering the contrasts has been specified in
advance. We now turn the question around and use the source-sink
organization to select a candidate region. The guiding idea is to look
for sink-like channels receiving substantial connections from both
source-like and other sink-like channels.

Fix \(s\in\{0,+,-\}\) and choose
\[
  q_{\mathrm{src}},q_{\mathrm{sink}}\in(0,1).
\]
Define the target selection counts by
\[
  m_{\mathrm{src}}
  =
  \left\lceil nq_{\mathrm{src}}\right\rceil,
  \qquad
  m_{\mathrm{sink}}
  =
  \left\lceil nq_{\mathrm{sink}}\right\rceil.
\]
For example, setting both fractions to \(0.10\) gives a nominal
top-ten-percent rule.

For each window, let \(c_{\mathrm{src}}^{s,(k)}\) be the
\(m_{\mathrm{src}}\)-th largest source index, counted with
multiplicity, and let \(c_{\mathrm{sink}}^{s,(k)}\) be the
\(m_{\mathrm{sink}}\)-th largest sink index. Define
\[
  \mathcal S_{\mathrm{top}}^{s,(k)}
  =
  \left\{
    i\in V\ \middle|\
    \operatorname{source}_i^{s,(k)}
    \ge c_{\mathrm{src}}^{s,(k)}
  \right\},
\]
and
\[
  \mathcal K_{\mathrm{top}}^{s,(k)}
  =
  \left\{
    i\in V\ \middle|\
    \operatorname{sink}_i^{s,(k)}
    \ge c_{\mathrm{sink}}^{s,(k)}
  \right\}.
\]
This convention includes every channel tied at the selection
boundary. Consequently, the selected sets can contain more than
the nominal numbers of channels. The top-source and top-sink
sets may overlap.

Choose an edge threshold
\[
  \theta_{\mathrm{edge}}\ge0.
\]
For candidate selection, define
\[
  j\to_{s,k} i
  \quad\Longleftrightarrow\quad
  j\neq i
  \ \text{and}\
  W_{ij}^{s,(k)}>\theta_{\mathrm{edge}}.
\]
These edges represent above-threshold coefficient magnitude
between distinct channels. Self-coupling may contribute to the
numerical scores when \(\delta_{\mathrm{self}}=1\), but cannot
satisfy a requirement for input from another channel.

This thresholded channel graph is constructed from the
lag-aggregated influence matrix. It is distinct from the companion
graph on channel-delay coordinates.

\begin{definition}[Windowwise source-sink EZ set]
\label{def:windowwise_ssez_set}
\uses{def:finite_memory_influence_weights,
  def:finite_memory_rank_plane_sink_source_indices}
Define the windowwise candidate set by
\[
\begin{aligned}
  \mathcal E_{\mathrm{SS}}^{s,(k)}
  =
  \big\{
    i\in\mathcal K_{\mathrm{top}}^{s,(k)}
    \ \big|\
    &\exists j\in\mathcal S_{\mathrm{top}}^{s,(k)}
      \text{ with } j\to_{s,k}i,
    \\
    &\exists q\in\mathcal K_{\mathrm{top}}^{s,(k)}
      \text{ with } q\to_{s,k}i
  \big\}.
\end{aligned}
\]
\end{definition}

A selected channel is therefore a top sink that receives an
above-threshold connection from a top source and from another
top sink. If the top-source and top-sink sets overlap, the same
originating channel may satisfy both requirements. Requiring
two distinct originating channels would define an additional
selection constraint.

The candidate set may be empty. In particular, a singleton
top-sink set cannot supply a connection from another top sink.

This rule uses the same qualitative ingredients as the product
score, but it is a separate selection procedure. Membership in
\(\mathcal E_{\mathrm{SS}}^{s,(k)}\) is not generally equivalent
to exceeding a threshold on
\(\operatorname{SSI}_i^{s,(k)}\).

Let
\[
  \varnothing\neq
  \mathcal K_{\mathrm{sel}}
  \subseteq\{1,\ldots,K\},
\]
be the declared reference windows used for set selection. Define
\[
  \operatorname{FreqSS}_i^s
  =
  \frac1{|\mathcal K_{\mathrm{sel}}|}
  \sum_{k\in\mathcal K_{\mathrm{sel}}}
  \mathbf 1
  \left\{
    i\in\mathcal E_{\mathrm{SS}}^{s,(k)}
  \right\}.
\]
Using all windows gives the original recording-wide frequency.
Restricting \(\mathcal K_{\mathrm{sel}}\) to an interictal epoch
gives an interictal selection frequency.

For
\[
  \tau_{\mathrm{SS}}\in(0,1],
\]
define the persistent candidate set by
\[
  \mathcal E_{\mathrm{SS}}^s(\tau_{\mathrm{SS}})
  =
  \left\{
    i\in V\ \middle|\
    \operatorname{FreqSS}_i^s\ge\tau_{\mathrm{SS}}
  \right\}.
\]
The strict positivity of \(\tau_{\mathrm{SS}}\) ensures that a
channel never selected in the reference windows is excluded.
The frequency is a fraction of windows, rather than a fraction
of elapsed time when window durations differ.

\begin{proposition}[First-order recovery of the set-valued SS-EZ rule]
\label{prop:first_order_recovery_ssez_set}
\uses{def:finite_memory_influence_weights, def:windowwise_ssez_set}
Suppose
\[
  p=1,
  \qquad
  w_1=1,
  \qquad
  s=0.
\]
Use the same fitted matrices, diagonal convention, rank convention,
selection counts, boundary-tie rule, and edge threshold in the
first-order and finite-memory constructions. Apply the same
exclusion of self-edges in the candidate-selection graph.

Then the top-source, top-sink, and windowwise candidate sets agree
with those obtained by applying this rule to the corresponding
first-order influence matrices. If the reference windows and
persistence threshold also agree, the selection frequencies and
persistent candidate sets agree.
\end{proposition}

\begin{proof}
The influence matrices and channel scores agree by
\Cref{prop:exact_gunnarsdottir_ssi_recovery}. The same
order-statistic cutoffs and boundary-tie rule therefore produce
identical top-source and top-sink sets.

The edge rule uses identical weights, thresholds, and self-edge
conventions, so the candidate sets agree in every window.
Averaging their identical membership indicators over the same
reference windows gives identical frequencies. Applying the same
persistence threshold completes the proof.
\uses{prop:exact_gunnarsdottir_ssi_recovery, def:windowwise_ssez_set}
\end{proof}

To compare temporal behavior, let
\(\mathcal E_{\mathrm{CA}}\subset V\) be a clinically annotated
set and let \(\mathcal E_{\mathrm{SS}}\subset V\) be a selected
candidate set, such as
\[
  \mathcal E_{\mathrm{SS}}
  =
  \mathcal E_{\mathrm{SS}}^s(\tau_{\mathrm{SS}}).
\]
Both sets are held fixed over the windows used to plot or compare
their temporal curves. Recomputing group membership at every
window would combine changes in the scores with changes in group
composition.

The four groups are
\[
  \mathcal E_{\mathrm{CA}},
  \qquad
  \mathcal E_{\mathrm{CA}}^c,
  \qquad
  \mathcal E_{\mathrm{SS}},
  \qquad
  \mathcal E_{\mathrm{SS}}^c.
\]
The clinical and algorithmic partitions may overlap in any way.
All four group curves exist only when both selected sets are
nonempty proper subsets of \(V\). An empty group has no defined
group mean and is not assigned a mean of zero.

\begin{definition}[Four-group source-sink modulation curves]
\label{def:four_group_ss_modulation_curves}
\uses{def:finite_memory_rank_plane_sink_source_indices,
  def:finite_memory_source_sink_index}
For every nonempty group \(G\subseteq V\), define
\[
  M_G^{\operatorname{SSI},s}(k)
  =
  \frac1{|G|}
  \sum_{i\in G}
  \operatorname{SSI}_i^{s,(k)}.
\]
Applying this definition to the four groups above gives their
source-sink modulation curves whenever the groups are nonempty.

For
\[
  q\in
  \{
    \operatorname{sink},
    \operatorname{source},
    \operatorname{infl},
    \operatorname{conn}
  \},
\]
define the corresponding component curves by
\[
  M_G^{q,s}(k)
  =
  \frac1{|G|}
  \sum_{i\in G}q_i^{s,(k)}.
\]
\end{definition}

These curves describe similarities and differences between the
clinical and algorithmic groups and between each group and its
complement. For example,
\[
  M_{\mathcal E_{\mathrm{CA}}}^{\operatorname{SSI},s}(k)
  >
  M_{\mathcal E_{\mathrm{CA}}^c}^{\operatorname{SSI},s}(k),
\]
means that the clinically annotated set has a larger mean SSI
in window \(k\). 

For retrospective visualization, let \(c_k\) be the physical
midpoint of window \(W_k\), and let \(\mathcal J(k)\) contain the
window indices belonging to the same continuous recording segment
as \(W_k\). For a smoothing duration \(h>0\), define
\[
  \mathcal B_h(k)
  =
  \left\{
    m\in\mathcal J(k)
    \ \middle|\
    c_k-\frac h2\le c_m<c_k+\frac h2
  \right\},
\]
and
\[
  \widetilde M_G^{\operatorname{SSI},s}(k)
  =
  \frac1{|\mathcal B_h(k)|}
  \sum_{m\in\mathcal B_h(k)}
  M_G^{\operatorname{SSI},s}(m).
\]
The block contains \(k\), so its denominator is positive.
For equally spaced windows separated by \(500\) milliseconds,
a complete \(10\)-second smoothing block contains twenty window
centers under this half-open convention. Blocks near recording
boundaries may contain fewer windows.

Let
\[
  \mathcal K_{\mathrm{rest}},
  \qquad
  \mathcal K_{\mathrm{pre}},
  \qquad
  \mathcal K_{\mathrm{ictal}},
  \qquad
  \mathcal K_{\mathrm{post}},
\]
be declared, pairwise disjoint sets of window indices for the
clinical epochs being compared. For a nonempty group \(G\) and
a nonempty epoch \(\mathcal K_\alpha\), define
\[
  \overline M_G^{q,s}(\alpha)
  =
  \frac1{|\mathcal K_\alpha|}
  \sum_{k\in\mathcal K_\alpha}M_G^{q,s}(k),
\]
where
\[
  q\in
  \{
    \operatorname{SSI},
    \operatorname{sink},
    \operatorname{source},
    \operatorname{infl},
    \operatorname{conn}
  \}.
\]
An epoch with no eligible windows has no defined epoch mean.
Transition statistics are computed from the unsmoothed curves
unless a different convention is explicitly specified.

\begin{definition}[Interictal-to-ictal source-sink transition statistics]
\label{def:interictal_ictal_ss_transition_statistics}
\uses{def:four_group_ss_modulation_curves}
For a nonempty group \(G\) and nonempty rest and ictal epochs,
define
\[
  \operatorname{Drop}_G^{\operatorname{SSI},s}
  =
  \overline M_G^{\operatorname{SSI},s}(\mathrm{rest})
  -
  \overline M_G^{\operatorname{SSI},s}(\mathrm{ictal}),
\]
\[
  \operatorname{Shift}_G^{\operatorname{source},s}
  =
  \overline M_G^{\operatorname{source},s}(\mathrm{ictal})
  -
  \overline M_G^{\operatorname{source},s}(\mathrm{rest}),
\]
and
\[
  \operatorname{Shift}_G^{\operatorname{sink},s}
  =
  \overline M_G^{\operatorname{sink},s}(\mathrm{rest})
  -
  \overline M_G^{\operatorname{sink},s}(\mathrm{ictal}).
\]
We also define the composite transition score
\[
  \operatorname{Inv}_G^s
  =
  \operatorname{Drop}_G^{\operatorname{SSI},s}
  +
  \operatorname{Shift}_G^{\operatorname{source},s}
  +
  \operatorname{Shift}_G^{\operatorname{sink},s}.
\]
\end{definition}

Positive values of the three component statistics indicate,
respectively, a lower mean SSI, a higher mean source index, and
a lower mean sink index during the ictal epoch. These statements
concern relative source-sink quantities under the declared
normalizations.

The composite uses unit weights for quantities with different
normalizations. It is a descriptive summary, and a positive value
does not require all three component statistics to be positive.

To specify a sink-to-source reversal directly, define the
group-average source-sink balance by
\[
  \operatorname{Bal}_G^s(\alpha)
  =
  \overline M_G^{\operatorname{source},s}(\alpha)
  -
  \overline M_G^{\operatorname{sink},s}(\alpha).
\]
Then
\[
\begin{aligned}
  &\operatorname{Bal}_G^s(\mathrm{ictal})
  -
  \operatorname{Bal}_G^s(\mathrm{rest})
\\
  &\qquad =
  \operatorname{Shift}_G^{\operatorname{source},s}
  +
  \operatorname{Shift}_G^{\operatorname{sink},s}.
\end{aligned}
\]
A strict reversal of the group-average balance is expressed by
\[
  \operatorname{Bal}_G^s(\mathrm{rest})<0
  \quad\text{and}\quad
  \operatorname{Bal}_G^s(\mathrm{ictal})>0.
\]
This criterion is stronger than an increase in the balance and is
not implied by \(\operatorname{Inv}_G^s>0\). It describes a change
in the group-average indices and does not require every individual
channel to reverse its source-sink ordering.

For a nonempty proper clinical set, transition contrasts can be
defined by
\[
  \Delta_{\mathrm{trans}}^{\operatorname{SSI},s}
  =
  \operatorname{Drop}_{\mathcal E_{\mathrm{CA}}}^{\operatorname{SSI},s}
  -
  \operatorname{Drop}_{\mathcal E_{\mathrm{CA}}^c}^{\operatorname{SSI},s},
\]
and
\[
  \Delta_{\mathrm{trans}}^{\operatorname{source},s}
  =
  \operatorname{Shift}_{\mathcal E_{\mathrm{CA}}}^{\operatorname{source},s}
  -
  \operatorname{Shift}_{\mathcal E_{\mathrm{CA}}^c}^{\operatorname{source},s}.
\]
These compare changes between groups. For example, a positive SSI
transition contrast means that the rest-minus-ictal change is
larger in the clinical set than in its complement. It does not
alone imply an absolute decrease within the clinical set, so the
individual group changes are reported alongside the contrast.

\begin{remark}[Interpretation and empirical evaluation]
\label{rem:set_valued_ssez_transition_interpretation}
A comparison of the candidate set with the clinically annotated set
provides a means of examining their spatial agreement. It is also of
interest to follow the two sets separately through the recording, since
their temporal curves can reveal differences in the evolution of the
source-sink organization even when their spatial agreement is incomplete.

For temporal summaries, one may distinguish the windows used to select
the set from those used to examine its subsequent behavior. Interictal
selection followed by a comparison through the preictal and ictal epochs
is one example. Statistical comparisons take account of the dependence
among channels and successive windows.
\end{remark}

\subsubsection{Ratio-based finite-memory source and sink quantities}
\label{sssec:ratio_based_source_sink_quantities}

The rank-plane construction compares each channel with the others. A
complementary question is how its own incoming and outgoing strengths
compare, irrespective of their ranks. This leads to a family of ratios
in which the relative magnitudes of the two totals are retained.

Throughout this subsection, the totals
\(\In_i^{s,(k)}\) and \(\Out_i^{s,(k)}\) exclude self-coupling and use the
previously specified lag weights and sign convention.

\begin{definition}[Ratio-based finite-memory source and sink scores]
\label{def:finite_memory_source_sink_scores}
\uses{def:finite_memory_influence_weights}
Fix \(s\in\{0,+,-\}\), and define
\[
  T_i^{s,(k)}
  =
  \In_i^{s,(k)}+\Out_i^{s,(k)}.
\]
The ratio-based sink and source scores are
\[
  \operatorname{Sink}_i^{s,(k)}
  =
  \begin{cases}
  \displaystyle
  \frac{\In_i^{s,(k)}}{T_i^{s,(k)}},
  & T_i^{s,(k)}>0,\\[1em]
  0,
  & T_i^{s,(k)}=0,
  \end{cases}
\]
and
\[
  \operatorname{Source}_i^{s,(k)}
  =
  \begin{cases}
  \displaystyle
  \frac{\Out_i^{s,(k)}}{T_i^{s,(k)}},
  & T_i^{s,(k)}>0,\\[1em]
  0,
  & T_i^{s,(k)}=0.
  \end{cases}
\]
\end{definition}

Both scores lie in \([0,1]\). Whenever \(T_i^{s,(k)}>0\), they satisfy
\[
  \operatorname{Sink}_i^{s,(k)}
  +
  \operatorname{Source}_i^{s,(k)}
  =
  1.
\]
In particular,
\[
  \operatorname{Sink}_i^{s,(k)}>\frac12
  \quad\Longleftrightarrow\quad
  \In_i^{s,(k)}>\Out_i^{s,(k)}.
\]
The analogous statement holds for the source score with the inequality
reversed. These scores describe the balance of fitted influence rather than
its absolute strength. When \(T_i^{s,(k)}=0\), the channel has no
between-channel influence in the selected branch, and both scores are zero
by convention.

\begin{definition}[Ratio-based source-supported sink score]
\label{def:source_supported_sink_score}
\uses{def:finite_memory_influence_weights,
  def:finite_memory_source_sink_scores}
Fix \(s\in\{0,+,-\}\). If \(\In_i^{s,(k)}>0\), define
\[
  \operatorname{SS}_i^{s,(k)}
  =
  \operatorname{Sink}_i^{s,(k)}
  \frac{
    \sum_{j\ne i}
    W_{ij}^{s,(k)}
    \operatorname{Source}_j^{s,(k)}
  }{
    \In_i^{s,(k)}
  }.
\]
If \(\In_i^{s,(k)}=0\), set
\[
  \operatorname{SS}_i^{s,(k)}=0.
\]
\end{definition}

The second factor is the incoming-strength-weighted average of the source
scores of the neighboring channels. Consequently,
\[
  0
  \le
  \operatorname{SS}_i^{s,(k)}
  \le
  \operatorname{Sink}_i^{s,(k)}
  \le
  1.
\]
An equivalent expression is
\[
  \operatorname{SS}_i^{s,(k)}
  =
  \begin{cases}
  \displaystyle
  \frac{
    \sum_{j\ne i}
    W_{ij}^{s,(k)}
    \operatorname{Source}_j^{s,(k)}
  }{
    T_i^{s,(k)}
  },
  & T_i^{s,(k)}>0,\\[1em]
  0,
  & T_i^{s,(k)}=0.
  \end{cases}
\]

These ratios avoid discontinuities caused by changes in rank order. On
regions where their defining denominators remain positive, they depend
continuously on the fitted influence weights. They are not globally smooth,
because magnitude extraction and sign splitting can be nondifferentiable at
zero. Their zero conventions also need not give continuous extensions at
isolated channels.

The unsigned score \(\operatorname{SS}_i^{0,(k)}\) measures the proportion
of total between-channel influence attributable to incoming connections
weighted by the source character of their origins. The negative branch
performs the same comparison for the magnitudes of negative coefficients.
This suggests studying the sign-resolved organization together with the
counterfactual response introduced below, which measures the dynamical
consequences of removing selected interactions.

The notation distinguishes the two source-sink families. The quantities
\[
  \operatorname{sink}_i^{s,(k)},
  \quad
  \operatorname{source}_i^{s,(k)},
  \quad
  \operatorname{infl}_i^{s,(k)},
  \quad
  \operatorname{conn}_i^{s,(k)},
  \quad
  \operatorname{SSI}_i^{s,(k)},
\]
belong to the rank-plane and product construction associated with the
source-sink index of Gunnarsdottir et al.~\cite{sourceSinkConnectivity}.
The quantities
\[
  \operatorname{Sink}_i^{s,(k)},
  \quad
  \operatorname{Source}_i^{s,(k)},
  \quad
  \operatorname{SS}_i^{s,(k)},
\]
are the ratio-based functionals defined here. In particular,
\(\operatorname{SS}\) does not contain the separate sink-connectivity
factor used in \(\operatorname{SSI}\).

\subsubsection{Finite-memory sink profile}
\label{sssec:finite_memory_sink_profile}

The lag-resolved influence weights identify how the fitted inflow to a
channel is distributed across the retained predictive delays. This
distribution can be examined for any channel with positive inflow,
including channels classified as sink-like by either construction.

\begin{definition}[Finite-memory sink profile]
\label{def:finite_memory_sink_profile}
\uses{def:finite_memory_influence_weights,
  def:finite_memory_source_sink_scores}
Fix \(s\in\{0,+,-\}\). If \(\In_i^{s,(k)}>0\), define
\[
  \Xi_{i,\ell}^{s,(k)}
  =
  \frac{
    w_\ell
    \sum_{j\ne i}W_{ij,\ell}^{s,(k)}
  }{
    \In_i^{s,(k)}
  },
  \qquad
  \ell=1,\ldots,p.
\]
If \(\In_i^{s,(k)}=0\), the profile is undefined.
\end{definition}

The quantity \(\Xi_{i,\ell}^{s,(k)}\) is the fraction of the weighted
\(s\)-type fitted inflow assigned to lag \(\ell\). Its interpretation
depends on the declared weights \(w_\ell\).

\begin{proposition}[Sink-memory normalization]
\label{prop:sink_memory_normalization}
\uses{def:finite_memory_sink_profile}
If \(\In_i^{s,(k)}>0\), then
\[
  \Xi_{i,\ell}^{s,(k)}\ge0
  \quad\text{for every }\ell,
  \qquad
  \sum_{\ell=1}^p\Xi_{i,\ell}^{s,(k)}=1.
\]
\end{proposition}

\begin{proof}
Each numerator is nonnegative. Moreover,
\[
\begin{aligned}
  \sum_{\ell=1}^p
  w_\ell\sum_{j\ne i}W_{ij,\ell}^{s,(k)}
  &=
  \sum_{j\ne i}
  \sum_{\ell=1}^p
  w_\ell W_{ij,\ell}^{s,(k)}\\
  &=
  \sum_{j\ne i}W_{ij}^{s,(k)}
  =
  \In_i^{s,(k)}.
\end{aligned}
\]
Division by the positive denominator proves the result.
\uses{def:finite_memory_influence_weights}
\end{proof}

A profile concentrated at small lags describes inflow dominated by short
predictive delays, whereas a broad profile describes inflow distributed
through the retained history. Two channels with comparable aggregate sink
scores may therefore have quite different lag profiles. The first lag
corresponds to a delay of \(\Delta t\). The profile concerns the weighted
coefficient inflow, complementing the finite-horizon response quantities
that describe the subsequent propagation of activity.

\begin{proposition}[Loss under lag aggregation]
\label{prop:lag_aggregation_source_sink_loss}
\uses{def:varp, def:finite_memory_influence_weights}
Let \(w_\ell\ge0\) with \(\sum_{\ell=1}^p w_\ell=1\), and define
\[
  A_{\mathrm{avg}}^{(k)}
  =
  \sum_{\ell=1}^p w_\ell A_\ell^{(k)}.
\]
For \(s\in\{0,+,-\}\), let
\[
  f_0(a)=|a|,
  \qquad
  f_+(a)=[a]_+,
  \qquad
  f_-(a)=[-a]_+.
\]
Using the same self-coupling mask \(m_{ij}\) as in the influence
construction, write
\[
  W_{ij}^{s,(k)}
  =
  m_{ij}
  \sum_{\ell=1}^p
  w_\ell f_s\big((A_\ell^{(k)})_{ij}\big),
\]
and define
\[
  \widetilde W_{ij}^{s,(k)}
  =
  m_{ij}
  f_s\big((A_{\mathrm{avg}}^{(k)})_{ij}\big).
\]
Then
\[
  \widetilde W_{ij}^{s,(k)}
  \le
  W_{ij}^{s,(k)},
\]
for every \(i,j\) and every \(s\in\{0,+,-\}\). Consequently,
\[
  \sum_{j\ne i}\widetilde W_{ij}^{s,(k)}
  \le
  \sum_{j\ne i}W_{ij}^{s,(k)},
  \qquad
  \sum_{j\ne i}\widetilde W_{ji}^{s,(k)}
  \le
  \sum_{j\ne i}W_{ji}^{s,(k)}.
\]
\end{proposition}

\begin{proof}
Each function \(f_s\) is convex. Jensen's inequality gives
\[
  f_s\left(
    \sum_{\ell=1}^p
    w_\ell(A_\ell^{(k)})_{ij}
  \right)
  \le
  \sum_{\ell=1}^p
  w_\ell f_s\big((A_\ell^{(k)})_{ij}\big).
\]
Multiplication by \(m_{ij}\ge0\) proves the entrywise inequality.
Summing over the appropriate off-diagonal entries proves the two
inequalities for the influence totals.
\uses{}
\end{proof}

Oppositely signed coefficients at different lags can cancel when the lag
operators are averaged before magnitude extraction or sign splitting.
Extracting the selected influence type at each lag avoids this
cancellation. The subsequent aggregation still removes the lag labels,
which remain available only in the lag-resolved weights and profiles.

The inequalities concern influence weights and their totals. They do not
imply an ordering of the normalized source, sink, or source-sink scores.
Moreover, \(A_{\mathrm{avg}}^{(k)}\) is a coefficient summary and generally
does not define a first-order recurrence equivalent to the original
VAR\((p)\) model.

\subsection{Counterfactual suppressor removal and restoration}
\label{ssec:counterfactual_suppressor_removal_restoration}

The source-sink constructions describe the orientation and magnitude of
interactions, but a region exerting a strong influence on the network
may also contribute to limiting its activity. To examine this possibility,
we compare the evolution of the fitted model with that of a model in which
selected direct lagged coefficients from \(\mathcal S\subseteq V\) to a
nonempty target set \(V_e\subseteq V\) are removed. For a fixed statistic,
initial state and horizon, we term these coefficients \emph{suppressive}
when their removal increases the statistic.

\begin{definition}[Counterfactual lag operators]
\label{def:counterfactual_lag_operators}
\uses{def:varp, def:companion}
For each \(\ell=1,\ldots,p\), define
\[
  \big(\widetilde A_{\ell,\mathcal S\to V_e}^{(k)}\big)_{ij}
  =
  \begin{cases}
  0,
  & i\in V_e \text{ and } j\in\mathcal S,\\
  (A_\ell^{(k)})_{ij},
  & \text{otherwise}.
  \end{cases}
\]
The counterfactual companion operator
\[
  \widetilde{\mathbf A}_{\mathcal S\to V_e}^{(k)},
\]
is obtained by replacing each fitted lag operator
\(A_\ell^{(k)}\) with
\(\widetilde A_{\ell,\mathcal S\to V_e}^{(k)}\) and retaining the
deterministic memory-shift blocks.
\end{definition}

Equivalently,
\[
  \widetilde{\mathbf A}_{\mathcal S\to V_e}^{(k)}
  =
  \mathbf A^{(k)}
  -
  \mathbf R_{\mathcal S\to V_e}^{(k)},
\]
where \(\mathbf R_{\mathcal S\to V_e}^{(k)}\) is supported in the first
block row and contains the removed coefficients.

The comparison isolates the effect of deleting the specified direct
interactions. The channels in \(\mathcal S\) and their stored histories
remain in the model, and indirect routes to \(V_e\) may persist. All other
coefficients are held fixed, without refitting. If
\(\mathcal S\cap V_e\ne\varnothing\), the mask also removes the
corresponding self-couplings.

\begin{remark}[Choice of counterfactual]
\label{rem:counterfactual_choice}
Other experiments can be defined by changing the removal mask. A
sign-restricted experiment removes only positive or only negative
coefficients. A lag-restricted experiment modifies only selected lag
operators. An outgoing-coupling experiment removes every fitted outgoing
coefficient from \(\mathcal S\). A threshold-supported experiment modifies
only coefficients whose edges satisfy a declared threshold rule.

These choices define different counterfactuals and must be reported
explicitly. In every case, the comparison is a specified modification of
the fitted predictive model.
\end{remark}

\begin{definition}[Finite-horizon counterfactual effect]
\label{def:finite_horizon_counterfactual_effect}
\uses{def:companion, def:counterfactual_lag_operators}
Let \(z:\R^{pn}\to\R\) be a declared response statistic, let
\(\tau\ge1\) be an integer, and let \(X_t\) be an initial delay state.
Define the homogeneous trajectories
\[
  X_{t+\tau}^{\mathrm{with}}
  =
  \big(\mathbf A^{(k)}\big)^\tau X_t,
  \qquad
  X_{t+\tau}^{\mathrm{without}}
  =
  \big(
    \widetilde{\mathbf A}_{\mathcal S\to V_e}^{(k)}
  \big)^\tau X_t.
\]
The finite-horizon counterfactual effect is
\[
  \Delta_{\tau,z}^{\mathrm{sup},(k)}
  (\mathcal S\to V_e;X_t)
  =
  z\big(X_{t+\tau}^{\mathrm{with}}\big)
  -
  z\big(X_{t+\tau}^{\mathrm{without}}\big).
\]
\end{definition}

Both trajectories start from the same delay state and receive no residual
input. For a within-window propagation interpretation, all \(\tau\)
sample-to-sample transitions must be governed by \(W_k\). Applying these
powers beyond the window instead defines a frozen-window continuation,
which must be declared separately.

When larger values of \(z\) indicate greater target activity,
\[
  \Delta_{\tau,z}^{\mathrm{sup},(k)}
  (\mathcal S\to V_e;X_t)<0,
\]
means that removal increases the statistic. The selected coefficients are
then suppressive for this state, statistic, and horizon. A positive value
means that removal decreases the statistic. A zero value means that this
particular comparison produces no difference in \(z\).

For a nonempty set of delay coordinates
\(Q\subseteq\{1,\ldots,p\}\), let
\[
  P_{e,Q}:\C^{pn}\to\C^{|V_e||Q|},
\]
extract the coordinates in \(V_e\times Q\). Define the target projection
energy by
\[
  \mathcal E_{e,Q}(Y)
  =
  \|P_{e,Q}Y\|_2^2.
\]
This is a sum of squared signal coordinates under the declared channel
scaling. With \(Q=\{1\}\), it measures the current target block. Larger
sets \(Q\) also include stored target history.

The corresponding counterfactual effect is
\[
\begin{aligned}
  \Delta_{\tau,e,Q}^{\mathrm{sup},(k)}
  (\mathcal S\to V_e;X_t)
  &=
  \mathcal E_{e,Q}
  \left(
    \big(\mathbf A^{(k)}\big)^\tau X_t
  \right)\\
  &\quad-
  \mathcal E_{e,Q}
  \left(
    \big(
      \widetilde{\mathbf A}_{\mathcal S\to V_e}^{(k)}
    \big)^\tau X_t
  \right).
\end{aligned}
\]

\begin{proposition}[Quadratic form of the target-energy counterfactual]
\label{prop:quadratic_counterfactual_effect}
\uses{def:counterfactual_lag_operators,
  def:finite_horizon_counterfactual_effect}
Set
\[
  Q_{e,Q}=P_{e,Q}^*P_{e,Q},
  \qquad
  F_\tau=\big(\mathbf A^{(k)}\big)^\tau,
  \qquad
  \widetilde F_\tau
  =
  \big(
    \widetilde{\mathbf A}_{\mathcal S\to V_e}^{(k)}
  \big)^\tau.
\]
Then
\[
  \Delta_{\tau,e,Q}^{\mathrm{sup},(k)}
  (\mathcal S\to V_e;X_t)
  =
  X_t^*H_{\tau,e,Q}^{(k)}X_t,
\]
where
\[
  H_{\tau,e,Q}^{(k)}
  =
  F_\tau^*Q_{e,Q}F_\tau
  -
  \widetilde F_\tau^*Q_{e,Q}\widetilde F_\tau,
\]
is Hermitian.
\end{proposition}

\begin{proof}
For every \(Y\),
\[
  \mathcal E_{e,Q}(Y)
  =
  Y^*P_{e,Q}^*P_{e,Q}Y
  =
  Y^*Q_{e,Q}Y.
\]
Substituting \(Y=F_\tau X_t\) and
\(Y=\widetilde F_\tau X_t\), then subtracting, gives the formula.
Each matrix in the difference defining \(H_{\tau,e,Q}^{(k)}\) is
Hermitian.
\uses{def:finite_horizon_counterfactual_effect}
\end{proof}

The sign of the effect can therefore depend on the initial delay state.
For this quadratic statistic, the effect is nonpositive for every initial
state precisely when
\[
  H_{\tau,e,Q}^{(k)}\preceq0.
\]
A negative effect for one state does not establish this stronger property.

\begin{definition}[Window-averaged counterfactual effect]
\label{def:window_averaged_counterfactual_effect}
\uses{def:finite_horizon_counterfactual_effect}
Let \(\mathcal T_k\) be a finite nonempty set of eligible initial sample
indices. Each selected index must have an available delay state and a
horizon compatible with the declared propagation convention. Define
\[
  \overline\Delta_{\tau,z}^{\mathrm{sup},(k)}
  (\mathcal S\to V_e)
  =
  \frac{1}{|\mathcal T_k|}
  \sum_{t\in\mathcal T_k}
  \Delta_{\tau,z}^{\mathrm{sup},(k)}
  (\mathcal S\to V_e;X_t).
\]
\end{definition}

A negative average means that removal increases the statistic on average
over the selected states. It does not imply a negative effect at every
selected state. Consistency across states must be assessed from the
individual effects.

\subsubsection{Lag-resolved suppressor profiles}
\label{sssec:lag_resolved_suppressor_profiles}

If the preceding experiment reveals a suppressive effect, it is natural
to ask at which delays the relevant coefficients occur. We therefore
repeat the experiment for each lag separately, leaving the other fitted
lag operators unchanged.

\begin{definition}[Lag-specific counterfactual operator]
\label{def:lag_specific_counterfactual_operator}
\uses{def:companion, def:counterfactual_lag_operators}
Fix \(\ell_0\in\{1,\ldots,p\}\), and define
\[
  \widetilde A_{\ell,\mathcal S\to V_e;\ell_0}^{(k)}
  =
  \begin{cases}
  \widetilde A_{\ell_0,\mathcal S\to V_e}^{(k)},
  & \ell=\ell_0,\\
  A_\ell^{(k)},
  & \ell\ne\ell_0.
  \end{cases}
\]
Let
\[
  \widetilde{\mathbf A}_{\mathcal S\to V_e;\ell_0}^{(k)},
\]
be the companion operator constructed from these lag operators.
\end{definition}

\begin{definition}[Lag-specific suppressive effect]
\label{def:lag_specific_suppressive_effect}
\uses{def:finite_horizon_counterfactual_effect,
  def:lag_specific_counterfactual_operator}
Under the same state, statistic, and horizon conventions as in
\Cref{def:finite_horizon_counterfactual_effect}, define
\[
\begin{aligned}
  \Delta_{\tau,z}^{\mathrm{sup},(k)}
  (\mathcal S\to V_e;\ell_0;X_t)
  &=
  z\left(
    \big(\mathbf A^{(k)}\big)^\tau X_t
  \right)\\
  &\quad-
  z\left(
    \big(
      \widetilde{\mathbf A}_{\mathcal S\to V_e;\ell_0}^{(k)}
    \big)^\tau X_t
  \right).
\end{aligned}
\]
\end{definition}

The lag-resolved suppressor profile is
\[
  \mathfrak L_{\tau,z}^{(k)}
  (\mathcal S\to V_e;X_t)
  =
  \left(
  \Delta_{\tau,z}^{\mathrm{sup},(k)}
  (\mathcal S\to V_e;1;X_t),
  \ldots,
  \Delta_{\tau,z}^{\mathrm{sup},(k)}
  (\mathcal S\to V_e;p;X_t)
  \right).
\]
Negative entries identify lag-specific removals that increase \(z\).
Positive entries identify removals that decrease it.

These are separate deletion effects relative to the complete fitted
model. They do not generally form an additive decomposition of the
all-lag effect,
\[
  \Delta_{\tau,z}^{\mathrm{sup},(k)}
  (\mathcal S\to V_e;X_t)
  \ne
  \sum_{\ell=1}^p
  \Delta_{\tau,z}^{\mathrm{sup},(k)}
  (\mathcal S\to V_e;\ell;X_t).
\]
Repeated propagation mixes lag contributions, and a nonlinear statistic
such as squared target amplitude introduces further interaction terms.

\subsubsection{Suppressor restoration and stability}
\label{sssec:suppressor_restoration_stability}

Suppression at a finite horizon and stabilization of the homogeneous
network raise different questions. To address the latter, we start from
the modified model and gradually restore the removed coefficients,
examining the spectrum along the resulting path of companion operators.

\begin{definition}[Spectral-radius stability margin]
\label{def:stability_margin_counterfactual}
\uses{def:spectral_radius}
For a square matrix \(M\), define
\[
  \mu(M)=1-\rho(M).
\]
The matrix is Schur stable when \(\mu(M)>0\), lies on the spectral
boundary when \(\mu(M)=0\), and has an eigenvalue outside the unit disk
when \(\mu(M)<0\).
\end{definition}

At \(\mu(M)=0\), boundedness additionally depends on the Jordan structure.
The quantity \(\mu(M)\) measures the spectral-radius gap to one. It is not
a matrix-norm distance to instability.

\begin{definition}[Suppressor restoration path]
\label{def:suppressor_restoration_path}
\uses{def:companion, def:counterfactual_lag_operators}
Define
\[
  \mathbf A_{\mathcal S\to V_e}^{(k)}(\alpha)
  =
  \widetilde{\mathbf A}_{\mathcal S\to V_e}^{(k)}
  +
  \alpha
  \left(
    \mathbf A^{(k)}
    -
    \widetilde{\mathbf A}_{\mathcal S\to V_e}^{(k)}
  \right),
  \qquad
  0\le\alpha\le1.
\]
\end{definition}

The parameter \(\alpha=0\) gives the coefficient-removed model, while
\(\alpha=1\) gives the original fitted model. Every operator on the path
retains the companion memory-shift structure.

\begin{definition}[Stable restoration set and its infimum]
\label{def:critical_suppressor_restoration_amplitude}
\uses{def:spectral_radius, def:suppressor_restoration_path}
Let
\[
  f_{\mathcal S\to V_e}^{(k)}(\alpha)
  =
  \rho\left(
    \mathbf A_{\mathcal S\to V_e}^{(k)}(\alpha)
  \right),
\]
and define
\[
  \mathscr S_{\mathrm{stab}}^{(k)}(\mathcal S\to V_e)
  =
  \left\{
    \alpha\in[0,1]
    \,\middle|\,
    f_{\mathcal S\to V_e}^{(k)}(\alpha)<1
  \right\}.
\]
If this set is nonempty, define
\[
  \alpha_{\mathrm{stab}}^{*,(k)}(\mathcal S\to V_e)
  =
  \inf
  \mathscr S_{\mathrm{stab}}^{(k)}(\mathcal S\to V_e).
\]
If the stable restoration set is empty, this quantity is undefined.
\end{definition}

The stable restoration set is relatively open in \([0,1]\), so its
infimum need not itself be stable. If the counterfactual model is already
Schur stable, the infimum is zero and does not represent a boundary
crossing. The boundary interpretation follows under the endpoint
hypotheses below.

\begin{proposition}[Boundary at the infimum of stable restoration amplitudes]
\label{prop:restoration_boundary_crossing}
\uses{def:spectral_radius,
  def:counterfactual_lag_operators,
  def:critical_suppressor_restoration_amplitude}
Suppose
\[
  \rho\left(
    \widetilde{\mathbf A}_{\mathcal S\to V_e}^{(k)}
  \right)>1,
  \qquad
  \rho(\mathbf A^{(k)})<1.
\]
Then the stable restoration set is nonempty,
\[
  0<
  \alpha_{\mathrm{stab}}^{*,(k)}(\mathcal S\to V_e)
  <1,
\]
and
\[
  \rho\left(
    \mathbf A_{\mathcal S\to V_e}^{(k)}
    \big(
      \alpha_{\mathrm{stab}}^{*,(k)}(\mathcal S\to V_e)
    \big)
  \right)
  =
  1.
\]
\end{proposition}

\begin{proof}
Write
\[
  f(\alpha)=f_{\mathcal S\to V_e}^{(k)}(\alpha),
  \qquad
  \mathscr S=\mathscr S_{\mathrm{stab}}^{(k)}(\mathcal S\to V_e),
  \qquad
  \alpha_*=\inf\mathscr S.
\]
The matrix path is continuous, and the spectral radius is continuous on
finite-dimensional matrix space. Hence \(f\) is continuous on \([0,1]\).

Since \(f(0)>1\), some interval \([0,\delta_0]\), with
\(\delta_0>0\), contains no stable parameters. Thus
\(\alpha_*\ge\delta_0>0\). Since \(f(1)<1\), a sufficiently small
relative neighborhood of \(1\) consists of stable parameters. Therefore
\(\mathscr S\ne\varnothing\) and \(\alpha_*<1\).

Choose \(\alpha_j\in\mathscr S\) with \(\alpha_j\to\alpha_*\).
Continuity gives \(f(\alpha_*)\le1\). If \(f(\alpha_*)<1\),
continuity and \(\alpha_*>0\) would give stable parameters strictly
smaller than \(\alpha_*\), contradicting its definition. Hence
\(f(\alpha_*)=1\).
\uses{def:suppressor_restoration_path,
  def:critical_suppressor_restoration_amplitude}
\end{proof}

\begin{remark}[Critical counterfactual endpoint]
\label{rem:critical_counterfactual_endpoint}
If the counterfactual operator has spectral radius one and the stable
restoration set is nonempty, its infimum may be zero or positive. Stable
parameters may accumulate at zero, or stability may first occur farther
along the path. The strict inequality at the counterfactual endpoint is
therefore needed for the positive lower bound in
\Cref{prop:restoration_boundary_crossing}.
\end{remark}

\begin{remark}[No monotonicity along the restoration path]
\label{rem:restoration_nonmonotone}
The spectral radius of an affine matrix path need not be monotone.
Consequently, the stable restoration set may have several connected
components. Its infimum does not imply that every larger restoration
amplitude is stable. Earlier contacts with the unit circle that do not
lead to strict stability are also not excluded.
\end{remark}

\begin{remark}[Relation to finite-horizon analysis]
\label{rem:restoration_finite_horizon_compatibility}
The restoration proposition is conditional on a stable fitted operator
and an unstable counterfactual operator. It does not require every fitted
EEG window to be Schur stable.

Stability restoration and finite-horizon suppression are different
properties. Restoring coefficients can improve asymptotic stability
without decreasing every target response at every horizon. Conversely,
a negative finite-horizon counterfactual effect does not imply that
removal destabilizes the fitted model.
\end{remark}

\subsubsection{Across-window counterfactual effect}
\label{sssec:across_window_counterfactual_effect}

Across-window comparisons use the same sample-level window assignment
for the fitted and counterfactual systems. The channel ordering, lag
order, state coordinates, removal mask, and initial delay state are held
fixed.

For each eligible sample index \(t\), define
\[
  \widetilde{\mathbf A}_{\mathcal S\to V_e,t}
  =
  \widetilde{\mathbf A}_{\mathcal S\to V_e}^{(\kappa(t))}.
\]

\begin{definition}[Exact sample-level counterfactual transition]
\label{def:exact_counterfactual_transition}
\uses{def:exact_transition_operator, def:counterfactual_lag_operators}
For an initial sample index \(t_0\) and an integer horizon \(h\ge1\)
whose transitions are all defined, let
\[
  \widetilde{\Phi}_{\mathcal S\to V_e}(t_0,h)
  =
  \widetilde{\mathbf A}_{\mathcal S\to V_e,t_0+h-1}
  \cdots
  \widetilde{\mathbf A}_{\mathcal S\to V_e,t_0}.
\]
This is the homogeneous transition operator obtained by removing the
declared coefficients from each fitted window encountered by the horizon.
\end{definition}

Let
\[
  k=\kappa(t_0),
  \qquad
  k+m-1=\kappa(t_0+h-1),
\]
and let \(r_j(t_0,h)\) count the transitions assigned to \(W_j\).
The exact window-compressed representation is
\[
\begin{aligned}
  \widetilde{\Phi}_{\mathcal S\to V_e}(t_0,h)
  &=
  \big(
    \widetilde{\mathbf A}_{\mathcal S\to V_e}^{(k+m-1)}
  \big)^{r_{k+m-1}(t_0,h)}
  \cdots
  \big(
    \widetilde{\mathbf A}_{\mathcal S\to V_e}^{(k)}
  \big)^{r_k(t_0,h)},\\
  &=
  \widetilde{\Phi}_{\mathcal S\to V_e}^{\mathrm{win}}
  (k,m;t_0,h).
\end{aligned}
\]
A window contributing no transitions has exponent zero. The two
expressions represent the same exact transition.

\begin{definition}[Coarse window-indexed counterfactual comparison]
\label{def:coarse_counterfactual_transition}
\uses{def:coarse_transition_operator, def:counterfactual_lag_operators}
For \(m\ge1\), define
\[
  \widetilde{\Psi}_{\mathcal S\to V_e}(k,m)
  =
  \widetilde{\mathbf A}_{\mathcal S\to V_e}^{(k+m-1)}
  \cdots
  \widetilde{\mathbf A}_{\mathcal S\to V_e}^{(k)}.
\]
This comparison contains one factor for each of the \(m\) consecutive
windows.
\end{definition}

The coarse comparison agrees with the exact transition whenever
\[
  r_j(t_0,h)=1
  \qquad
  \text{for every }j=k,\ldots,k+m-1.
\]
This condition is sufficient but not necessary for equality of particular
matrix products, because algebraic relations may also produce equality.
In general, the coarse product does not describe sample-level propagation
through the windows.

\begin{definition}[Exact across-window suppressor effect]
\label{def:exact_across_window_suppressor_effect}
\uses{def:exact_transition_operator,
  prop:window_compressed_transition,
  def:exact_counterfactual_transition}
For a declared statistic \(z:\R^{pn}\to\R\) and an initial
delay state \(X_{t_0}\), define
\[
\begin{aligned}
  \Delta_{\mathrm{exact},t_0,h,z}^{\mathrm{sup}}
  (\mathcal S\to V_e;X_{t_0})
  &=
  z\left(
    \Phi_{\mathbf A}(t_0,h)X_{t_0}
  \right)\\
  &\quad-
  z\left(
    \widetilde{\Phi}_{\mathcal S\to V_e}(t_0,h)X_{t_0}
  \right).
\end{aligned}
\]
Either transition may equivalently be written in its exact
window-compressed form.
\end{definition}

\begin{definition}[Coarse across-window suppressor comparison]
\label{def:coarse_across_window_suppressor_effect}
\uses{def:coarse_transition_operator, def:coarse_counterfactual_transition}
For an initial delay state \(X\), define
\[
\begin{aligned}
  \Delta_{\mathrm{coarse},k,m,z}^{\mathrm{sup}}
  (\mathcal S\to V_e;X)
  &=
  z\left(
    \Psi_{\mathbf A}(k,m)X
  \right)\\
  &\quad-
  z\left(
    \widetilde{\Psi}_{\mathcal S\to V_e}(k,m)X
  \right).
\end{aligned}
\]
\end{definition}

The component \(\mathfrak P\) of the admissible analysis specification
records the propagation convention. Under exact propagation, both systems
undergo the same \(h\) sample-to-sample updates. Under the coarse
convention, each window contributes one operator factor. These conventions
generally produce different quantities.

The sign interpretation remains the same. A negative effect means that
removal increases the declared statistic, while a positive effect means
that removal decreases it. This interpretation is conditional on the
initial state, statistic, horizon, removal rule, and propagation convention.

The earliest operator acts first and therefore appears on the right of
each product. Exact propagation retains the number of transitions assigned
to each window, while the coarse comparison retains only their window
order.

\subsection{Right-state, left-receptivity, and spectral-projector biomarkers}
\label{ssec:eigenvector_sink_companion}

The source-sink indices are constructed from coefficient magnitudes. A
spectral approach instead asks where a dynamical mode is expressed and
which initial perturbations contribute most strongly to its excitation.
The distinction leads naturally from the first-order leading-eigenvector
construction \cite{eigenvectorBiomarker} to the study of left and right
spectral subspaces. For a simple nonzero strictly dominant eigenvalue, the
normalized homogeneous evolution selects the right eigendirection,
provided the initial state has a nonzero component in that mode. To treat
conjugate pairs and several dominant eigenvalues together, we use Riesz
projectors, with norms taken in the declared Euclidean channel-delay
coordinates.

\begin{definition}[Isolated spectral cluster and Riesz projector]
\label{def:riesz_spectral_projector}
\uses{}
Let \(B\in\C^{N\times N}\). A nonempty subset
\(\Sigma\subseteq\Spec(B)\) is an \emph{isolated spectral cluster} if
there is a finite union \(\Gamma_\Sigma\) of positively oriented,
piecewise smooth Jordan curves in the resolvent set of \(B\) whose
total winding number is one around every eigenvalue in \(\Sigma\)
and zero around every other eigenvalue.

The associated \emph{Riesz projector} is
\[
  P_\Sigma(B)
  =
  \frac{1}{2\pi\mathrm i}
  \int_{\Gamma_\Sigma}
  (zI_N-B)^{-1}\,dz.
\]
For a real fitted operator, we select conjugation-invariant clusters
when representing complete real dynamical modes.
\end{definition}

\begin{proposition}[Algebraic properties of the Riesz projector]
\label{prop:riesz_projector_properties}
\uses{def:riesz_spectral_projector}
The projector \(P_\Sigma(B)\) is independent of the admissible contour
and satisfies
\[
  P_\Sigma(B)^2=P_\Sigma(B),
  \qquad
  BP_\Sigma(B)=P_\Sigma(B)B.
\]
Its range is the direct sum of the generalized eigenspaces associated
with \(\Sigma\). If \(B\) is real and \(\Sigma\) is invariant under
complex conjugation, then \(P_\Sigma(B)\) is real.
\end{proposition}

\begin{proof}
Choose a Jordan decomposition
\[
  B=SJS^{-1},
  \qquad
  J=
  \begin{pmatrix}
    J_\Sigma&0\\
    0&J_{\Sigma^c}
  \end{pmatrix},
\]
with the selected Jordan blocks listed first. Then
\[
  P_\Sigma(B)
  =
  S\left(
    \frac{1}{2\pi\mathrm i}
    \int_{\Gamma_\Sigma}(zI-J)^{-1}\,dz
  \right)S^{-1}.
\]

For a Jordan block \(J_\lambda=\lambda I_r+N\), with \(N^r=0\),
\[
  (zI_r-J_\lambda)^{-1}
  =
  \sum_{q=0}^{r-1}
  \frac{N^q}{(z-\lambda)^{q+1}}.
\]
The contour integral of the term with \(q=0\) is \(I_r\) when
\(\lambda\in\Sigma\) and zero otherwise. Every term with \(q\ge1\)
has zero contour integral. Consequently,
\[
  P_\Sigma(B)
  =
  S
  \begin{pmatrix}
    I&0\\
    0&0
  \end{pmatrix}
  S^{-1}.
\]
This expression proves idempotence, commutation with \(B\), and the
range statement. It depends only on the selected eigenvalues, proving
contour independence.

For real \(B\), conjugation of the contour integral gives
\[
  \overline{P_\Sigma(B)}
  =
  P_{\overline\Sigma}(B).
\]
The orientation reversal of the conjugated contour is canceled by the
conjugation of \(1/\mathrm i\). Thus
\(\Sigma=\overline\Sigma\) implies
\(\overline{P_\Sigma(B)}=P_\Sigma(B)\).
\uses{def:riesz_spectral_projector}
\end{proof}

A Riesz projector need not be orthogonal. Its coordinate geometry
therefore reflects the selected invariant subspace together with its
spectral complement.

\begin{definition}[Simple dominant eigenvalue]
\label{def:simple_dominant_eigenvalue}
\uses{}
An eigenvalue \(\lambda_1\) of \(B\in\C^{N\times N}\) is
\emph{simple dominant} if it has algebraic multiplicity one and
\[
  |\lambda_1|>|\lambda|
  \qquad
  \text{for every }
  \lambda\in\Spec(B)\setminus\{\lambda_1\}.
\]
\end{definition}

\begin{remark}[Real oscillatory modes require a spectral cluster]
\label{rem:real_conjugate_dominant_pair}
If \(B\) is real and \(Bv=\lambda v\), then
\[
  B\overline v=\overline\lambda\,\overline v.
\]
A nonreal eigenvalue therefore has a conjugate eigenvalue of the same
modulus and cannot be simple dominant in the sense of
\Cref{def:simple_dominant_eigenvalue}.

Write
\[
  \lambda=re^{\mathrm i\theta},
  \qquad
  v=a+\mathrm ib,
  \qquad
  a,b\in\R^N.
\]
The real trajectory generated by this eigenvector pair satisfies
\[
  \lambda^h v
  +
  \overline\lambda^{\,h}\overline v
  =
  2r^h
  \big(
    \cos(h\theta)a-\sin(h\theta)b
  \big).
\]
It evolves in the invariant plane
\[
  \mathcal U_\lambda
  =
  \operatorname{span}_{\R}\{a,b\}.
\]
The modulus controls growth or decay, while the argument controls
oscillation.

The conjugation-invariant cluster
\[
  \Sigma=\{\lambda,\overline\lambda\},
\]
has the real projector
\[
  P_\Sigma(B)
  =
  P_{\{\lambda\}}(B)
  +
  P_{\{\overline\lambda\}}(B).
\]
When both eigenvalues are simple, the range of this projector acting on
\(\R^N\) is \(\mathcal U_\lambda\). For defective eigenvalues,
the corresponding generalized eigenspaces must also be included.
\end{remark}

\begin{proposition}[Right companion eigenvectors are separable across lag]
\label{prop:right_companion_eigenvector_separability}
\uses{def:companion}
Let \(\mathbf A\) be the companion operator constructed from
\(A_1,\ldots,A_p\), and suppose
\[
  \mathbf A v=\lambda v,
  \qquad
  v\ne0,
  \qquad
  \lambda\ne0.
\]
Write
\[
  v=
  \begin{pmatrix}
    v^{[1]}\\
    \vdots\\
    v^{[p]}
  \end{pmatrix},
  \qquad
  v^{[\ell]}\in\C^n.
\]
Then, with \(u=v^{[1]}\),
\[
  v^{[\ell]}
  =
  \lambda^{-(\ell-1)}u,
  \qquad
  \ell=1,\ldots,p,
\]
where \(u\ne0\) satisfies
\[
  \left(
    \lambda^p I_n
    -
    \sum_{\ell=1}^p
    \lambda^{p-\ell}A_\ell
  \right)u=0.
\]
\end{proposition}

\begin{proof}
The lower block rows give
\[
  v^{[\ell-1]}=\lambda v^{[\ell]},
  \qquad
  \ell=2,\ldots,p.
\]
Since \(\lambda\ne0\), iteration yields the stated block formula.
If \(u=0\), every block would vanish, contradicting \(v\ne0\).

Substituting the block formula into
\[
  \sum_{\ell=1}^p A_\ell v^{[\ell]}
  =
  \lambda v^{[1]},
\]
and multiplying by \(\lambda^{p-1}\) gives the polynomial equation.
\uses{def:companion}
\end{proof}

\begin{corollary}[No channel-specific lag profile from one right mode]
\label{cor:no_channel_specific_right_lag_profile}
\uses{prop:right_companion_eigenvector_separability}
Let \(a_1,\ldots,a_p\ge0\) be fixed and not all zero. For every channel
with \(u_i\ne0\), define
\[
  \Upsilon_{i,\ell}^{\mathrm{right}}
  =
  \frac{
    a_\ell|v_i^{[\ell]}|
  }{
    \sum_{m=1}^p a_m|v_i^{[m]}|
  }.
\]
Then
\[
  \Upsilon_{i,\ell}^{\mathrm{right}}
  =
  \frac{
    a_\ell|\lambda|^{-(\ell-1)}
  }{
    \sum_{m=1}^p a_m|\lambda|^{-(m-1)}
  },
\]
which is independent of the channel. Every contrast of these profiles
between channels, or between nonempty channel sets on which the profiles
are defined, is therefore zero. For the weight choice
\(a_\ell=|\lambda|^{-(\ell-1)}\), this profile coincides with the
conditional state profile \(\Lambda_{i,\ell}^{\mathrm{state}}\) of
\Cref{prop:rank_one_projector_mass_reduction}.
\end{corollary}

\begin{proof}
The identity
\[
  |v_i^{[\ell]}|
  =
  |\lambda|^{-(\ell-1)}|u_i|,
\]
shows that the nonzero factor \(|u_i|\) cancels.
\uses{prop:right_companion_eigenvector_separability}
\end{proof}

\begin{remark}
\label{rem:right_profile_not_biomarker}
One nonzero right companion mode supplies a channel pattern \(u\) and a
lag dependence determined by its eigenvalue. Its normalized lag blocks
cannot provide an additional channel-specific memory profile. The
right-mode channel pattern remains informative, but the normalized lag
profile has this structural restriction.
\end{remark}

\begin{proposition}[Left companion eigenvector recurrence]
\label{prop:left_companion_eigenvector_recurrence}
\uses{def:companion}
Let \(w\ne0\) satisfy
\[
  \mathbf A^*w=\overline\lambda\,w,
  \qquad
  \lambda\ne0,
  \qquad
  w=
  \begin{pmatrix}
    w^{[1]}\\
    \vdots\\
    w^{[p]}
  \end{pmatrix}.
\]
Then
\[
  (w^{[\ell]})^*
  =
  \sum_{r=\ell}^p
  \lambda^{-(r-\ell+1)}
  (w^{[1]})^*A_r,
  \qquad
  \ell=1,\ldots,p.
\]
Equivalently,
\[
  A_\ell^*w^{[1]}+w^{[\ell+1]}
  =
  \overline\lambda\,w^{[\ell]},
  \qquad
  1\le\ell<p,
\]
and
\[
  A_p^*w^{[1]}
  =
  \overline\lambda\,w^{[p]}.
\]
\end{proposition}

\begin{proof}
The block-column equations in
\(w^*\mathbf A=\lambda w^*\) are
\[
  (w^{[1]})^*A_\ell+(w^{[\ell+1]})^*
  =
  \lambda(w^{[\ell]})^*,
  \qquad
  1\le\ell<p,
\]
together with
\[
  (w^{[1]})^*A_p
  =
  \lambda(w^{[p]})^*.
\]
Solving the last equation and substituting backward proves the sum
formula. Taking conjugate transposes gives the equivalent column
recurrences.
\uses{def:companion}
\end{proof}

\begin{remark}[Why the left profile is not forced to be separable]
\label{rem:left_profile_nondegenerate}
The left recurrence involves the fitted operators
\(A_\ell,\ldots,A_p\). Its lag blocks need not be scalar multiples of
one common channel vector.

For a simple eigenvalue, normalize the corresponding right and left
eigenvectors so that \(w^*v=1\). Then
\[
  P_{\{\lambda\}}y=v(w^*y).
\]
The functional \(w^*y\) is the coefficient with which the initial state
excites the selected right mode.
\end{remark}

\begin{definition}[Coordinate state and receptivity masses]
\label{def:spectral_state_receptivity_masses}
\uses{def:window, def:companion, def:riesz_spectral_projector}
Fix a window \(W_k\) and a nonempty isolated spectral cluster
\(\Sigma^{(k)}\subseteq\Spec(\mathbf A^{(k)})\). Write
\[
  P_\Sigma^{(k)}
  =
  P_{\Sigma^{(k)}}(\mathbf A^{(k)}).
\]
For channel \(i\) and lag block \(\ell\), define
\[
  E_{i,\ell}=e_{i,\ell}e_{i,\ell}^*.
\]
The normalized spectral state and receptivity masses are
\[
  s_{i,\ell}^{(k)}(\Sigma)
  =
  \frac{
    \|E_{i,\ell}P_\Sigma^{(k)}\|_F^2
  }{
    \|P_\Sigma^{(k)}\|_F^2
  },
  \qquad
  r_{i,\ell}^{(k)}(\Sigma)
  =
  \frac{
    \|P_\Sigma^{(k)}E_{i,\ell}\|_F^2
  }{
    \|P_\Sigma^{(k)}\|_F^2
  }.
\]
Define the channel scores
\[
  \operatorname{StateEVC}_i^{(k)}(\Sigma)
  =
  \left(
    \sum_{\ell=1}^p s_{i,\ell}^{(k)}(\Sigma)
  \right)^{1/2},
\]
and
\[
  \operatorname{RecEVC}_i^{(k)}(\Sigma)
  =
  \left(
    \sum_{\ell=1}^p r_{i,\ell}^{(k)}(\Sigma)
  \right)^{1/2}.
\]
Whenever the corresponding channel mass is positive, define
\[
  \Lambda_{i,\ell}^{\mathrm{state},(k)}(\Sigma)
  =
  \frac{
    s_{i,\ell}^{(k)}(\Sigma)
  }{
    \sum_{m=1}^p s_{i,m}^{(k)}(\Sigma)
  },
\]
and
\[
  \Lambda_{i,\ell}^{\mathrm{rec},(k)}(\Sigma)
  =
  \frac{
    r_{i,\ell}^{(k)}(\Sigma)
  }{
    \sum_{m=1}^p r_{i,m}^{(k)}(\Sigma)
  }.
\]
A conditional profile is undefined when its channel mass is zero.
\end{definition}

The state masses are normalized squared row norms of the projector,
while the receptivity masses are normalized squared column norms.
In particular,
\[
  \|P_\Sigma^{(k)}E_{i,\ell}\|_F^2
  =
  \|P_\Sigma^{(k)}e_{i,\ell}\|_2^2.
\]
Thus coordinate receptivity measures the projected response to a unit
perturbation of that coordinate. Channel aggregation sums these squared
responses over the memory fiber. It does not generally equal the largest
response to a unit perturbation supported on that fiber.

These are normalized spectral projection quantities. Finite-horizon
amplification additionally depends on the evolution within the selected
subspace.

\begin{proposition}[Normalization and basis invariance]
\label{prop:spectral_mass_normalization}
\uses{def:spectral_state_receptivity_masses}
The masses are nonnegative, independent of the eigenvector basis used
within the selected cluster, and satisfy
\[
  \sum_{i=1}^n\sum_{\ell=1}^p
  s_{i,\ell}^{(k)}(\Sigma)
  =
  \sum_{i=1}^n\sum_{\ell=1}^p
  r_{i,\ell}^{(k)}(\Sigma)
  =
  1.
\]
Consequently,
\[
  \sum_{i=1}^n
  \big(
    \operatorname{StateEVC}_i^{(k)}(\Sigma)
  \big)^2
  =
  \sum_{i=1}^n
  \big(
    \operatorname{RecEVC}_i^{(k)}(\Sigma)
  \big)^2
  =
  1.
\]
Every defined conditional lag profile also sums to one.
\end{proposition}

\begin{proof}
The nonempty cluster has a nonzero Riesz projector, so its squared
Frobenius norm is positive. The coordinate projectors select individual
rows or columns, giving
\[
  \sum_{i,\ell}
  \|E_{i,\ell}P_\Sigma^{(k)}\|_F^2
  =
  \|P_\Sigma^{(k)}\|_F^2,
\]
and
\[
  \sum_{i,\ell}
  \|P_\Sigma^{(k)}E_{i,\ell}\|_F^2
  =
  \|P_\Sigma^{(k)}\|_F^2.
\]
Division proves the mass normalizations. The channel and conditional
profile identities follow directly from their definitions.

The Riesz projector is independent of any eigenvector basis, so the
same is true of all quantities constructed from it.
\uses{prop:riesz_projector_properties, def:spectral_state_receptivity_masses}
\end{proof}

Basis invariance here concerns the representation of the selected
spectral subspace. The coordinate scores still depend on the declared
channel coordinates, scaling, and inner product.

\begin{proposition}[Reduction to biorthogonal eigenvectors]
\label{prop:rank_one_projector_mass_reduction}
\uses{def:riesz_spectral_projector,
  prop:right_companion_eigenvector_separability,
  def:spectral_state_receptivity_masses}
Suppose \(\Sigma=\{\lambda\}\) consists of a simple eigenvalue. Let
\(v\) and \(w\) be corresponding right and left eigenvectors. Then
\(w^*v\ne0\),
\[
  P_\Sigma=\frac{vw^*}{w^*v},
\]
and
\[
  s_{i,\ell}(\Sigma)
  =
  \frac{|v(i,\ell)|^2}{\|v\|_2^2},
  \qquad
  r_{i,\ell}(\Sigma)
  =
  \frac{|w(i,\ell)|^2}{\|w\|_2^2}.
\]
For a nonzero companion eigenvalue, with \(u=v^{[1]}\),
\[
  \operatorname{StateEVC}_i(\Sigma)
  =
  \frac{|u_i|}{\|u\|_2}.
\]
For every channel with positive state mass,
\[
  \Lambda_{i,\ell}^{\mathrm{state}}(\Sigma)
  =
  \frac{
    |\lambda|^{-2(\ell-1)}
  }{
    \sum_{m=1}^p|\lambda|^{-2(m-1)}
  }.
\]
For every channel with positive receptivity mass,
\[
  \Lambda_{i,\ell}^{\mathrm{rec}}(\Sigma)
  =
  \frac{
    |w(i,\ell)|^2
  }{
    \sum_{m=1}^p|w(i,m)|^2
  }.
\]
\end{proposition}

\begin{proof}
For a simple eigenvalue, the rank-one spectral projector has the stated
biorthogonal representation. Direct calculation gives
\[
  \|E_{i,\ell}P_\Sigma\|_F^2
  =
  \frac{
    |v(i,\ell)|^2\|w\|_2^2
  }{
    |w^*v|^2
  },
\]
\[
  \|P_\Sigma E_{i,\ell}\|_F^2
  =
  \frac{
    \|v\|_2^2|w(i,\ell)|^2
  }{
    |w^*v|^2
  },
\]
and
\[
  \|P_\Sigma\|_F^2
  =
  \frac{
    \|v\|_2^2\|w\|_2^2
  }{
    |w^*v|^2
  }.
\]
Their ratios prove the coordinate formulas.

The companion identity gives
\[
  |v(i,\ell)|^2
  =
  |\lambda|^{-2(\ell-1)}|u_i|^2.
\]
Summing over lag and canceling the common lag factor proves the
channel score. Normalizing within each channel gives the stated state
profile. The receptivity profile follows from the corresponding
coordinate formula.
\uses{prop:riesz_projector_properties,
  prop:right_companion_eigenvector_separability}
\end{proof}

\begin{proposition}[Dominant spectral filtering]
\label{prop:dominant_spectral_filtering}
\uses{def:companion, def:simple_dominant_eigenvalue}
Suppose \(\mathbf A^{(k)}\) has a nonzero simple dominant eigenvalue
\(\lambda_1^{(k)}\). Let \(v_1^{(k)}\) and \(w_1^{(k)}\) be its right
and left eigenvectors, normalized by
\[
  (w_1^{(k)})^*v_1^{(k)}=1.
\]
Then, for every initial state \(y\),
\[
  \frac{
    (\mathbf A^{(k)})^q y
  }{
    (\lambda_1^{(k)})^q
  }
  \longrightarrow
  v_1^{(k)}\big((w_1^{(k)})^*y\big).
\]
The limit is nonzero precisely when
\((w_1^{(k)})^*y\ne0\).
\end{proposition}

\begin{proof}
Let \(P_1\) be the Riesz projector for \(\lambda_1^{(k)}\).
The Jordan decomposition and strict separation in modulus give
\[
  (\mathbf A^{(k)})^q
  =
  (\lambda_1^{(k)})^qP_1+R_q,
  \qquad
  \frac{\|R_q\|_2}{|\lambda_1^{(k)}|^q}\longrightarrow0.
\]
Indeed, every complementary Jordan block contributes a polynomial
factor multiplied by an eigenvalue power of strictly smaller modulus.
Dividing by \((\lambda_1^{(k)})^q\) and applying the result to \(y\)
therefore gives the limit \(P_1y\). The rank-one projector formula
yields
\[
  P_1y
  =
  v_1^{(k)}\big((w_1^{(k)})^*y\big).
\]
\uses{def:riesz_spectral_projector, prop:rank_one_projector_mass_reduction}
\end{proof}

\begin{proposition}[Dominant spectral-cluster filtering]
\label{prop:dominant_cluster_filtering}
\uses{def:spectral_radius, def:riesz_spectral_projector}
Let \(B\in\C^{N\times N}\), with \(\rho=\rho(B)>0\), and define
\[
  \Sigma_{\mathrm{dom}}
  =
  \{\lambda\in\Spec(B)\mid|\lambda|=\rho\}.
\]
Write
\[
  P=P_{\Sigma_{\mathrm{dom}}}(B),
\]
and let
\[
  \rho_{\mathrm{out}}
  =
  \max\{
    |\lambda|
    \mid
    \lambda\in\Spec(B)\setminus\Sigma_{\mathrm{dom}}
  \},
\]
with \(\rho_{\mathrm{out}}=0\) when the complementary spectrum is
empty. Then
\[
  B^q=B^qP+B^q(I-P),
\]
and
\[
  \rho^{-q}\|B^q(I-P)\|_2\longrightarrow0.
\]
More precisely, for every
\(\eta\in(\rho_{\mathrm{out}},\rho)\), there is a finite constant
\(C_\eta\) such that
\[
  \|B^q(I-P)\|_2
  \le
  C_\eta\eta^q,
  \qquad
  q\ge0.
\]
\end{proposition}

\begin{proof}
The decomposition follows from \(P+(I-P)=I\). In an adapted Jordan
basis, the complementary part consists of blocks
\(J_\lambda=\lambda I+N\) with
\(|\lambda|\le\rho_{\mathrm{out}}\).

For a block of size \(m\),
\[
  J_\lambda^q
  =
  \sum_{j=0}^{\min(q,m-1)}
  \binom qj\lambda^{q-j}N^j.
\]
When \(\lambda\ne0\) and \(\eta>|\lambda|\), the polynomial factors
are dominated by the geometric decay of
\((|\lambda|/\eta)^q\). Thus the block norm is bounded by a constant
times \(\eta^q\). When \(\lambda=0\), the block vanishes for
\(q\ge m\), and its finitely many remaining powers satisfy the same
type of bound.

Combining the finitely many blocks and conjugating back gives the
claimed estimate. Division by \(\rho^q\) proves the limit.
\uses{prop:riesz_projector_properties}
\end{proof}

\begin{remark}[What survives for oscillatory or multiple dominant modes]
\label{rem:dominant_cluster_interpretation}
The complementary component vanishes relative to the dominant spectral
scale. Within the selected subspace, oscillations and polynomial factors
from Jordan blocks may remain. The proposition therefore does not assert
convergence to a single vector.
\end{remark}

\begin{figure}
\centering
\begin{tikzpicture}[>=Stealth]

    \node[font=\footnotesize\bfseries, text=black] at (2.5, 5.2)
    {Dominant Spectral Filtering};
    \node[font=\scriptsize\itshape, text=gray!80!black] at (2.5, 4.8)
    {Convergence of the normalized state trajectory};

    \draw[thick, blue!30] (-1.5, -0.6) -- (7.5, 3.0);
    \node[font=\scriptsize\bfseries, text=blue!80!black] at (6.8, 3.5)
    {\(\operatorname{span}(v_1^{(k)})\)};

    \filldraw[black] (0,0) circle (1.5pt)
    node[below left, font=\scriptsize] {\(0\)};

    \coordinate (Y) at (1.5, 4.0);
    \draw[->, thick, black] (0,0) -- (Y)
    node[above, font=\scriptsize\bfseries] {Initial State \(y\)};

    \coordinate (P1y) at (5.0, 2.0);
    \draw[->, line width=1.5pt, blue!80!black] (0,0) -- (P1y);
    \node[
        font=\scriptsize\bfseries,
        text=blue!80!black,
        below right
    ] at (P1y)
    {\(P_1 y = v_1^{(k)}\big((w_1^{(k)})^*y\big)\)};

    \coordinate (y1) at (3.25, 3.0);
    \coordinate (y2) at (4.125, 2.5);
    \coordinate (y3) at (4.5625, 2.25);

    \draw[dashed, gray!60, thick] (Y) -- (P1y);

    \draw[->, thick, gray!40] (0,0) -- (y1);
    \draw[->, thick, gray!40] (0,0) -- (y2);

    \filldraw[black] (Y) circle (1.5pt);
    \filldraw[gray!80!black] (y1) circle (1.5pt);
    \filldraw[gray!80!black] (y2) circle (1.5pt);

    \node[
        font=\scriptsize,
        text=gray!80!black,
        above right=-1pt
    ] at (y1) {\(q=1\)};

    \node[
        font=\scriptsize,
        text=gray!80!black,
        above right=-1pt
    ] at (y2) {\(q=2\)};

    \node[
        draw=gray!40,
        fill=white,
        rounded corners=2pt,
        inner sep=3pt,
        font=\scriptsize,
        align=center
    ] (eqBox) at (1.2, 1.6)
    {
        \(\displaystyle
        \frac{(\mathbf{A}^{(k)})^q y}{(\lambda_1^{(k)})^q}\)
    };

\end{tikzpicture}
\caption{Schematic of filtering by a nonzero simple dominant eigenvalue
with \((w_1^{(k)})^*y\ne0\). After normalization by
\((\lambda_1^{(k)})^q\), the trajectory converges to
\(P_1y=v_1^{(k)}((w_1^{(k)})^*y)\), where \(P_1\) is the Riesz
projector for the dominant eigenvalue. For a nonnormal operator this
projection can be oblique. The straight convergence path is illustrative.
For an oscillatory or multiple dominant cluster, complementary components
decay relative to the dominant spectral scale without requiring
convergence to one vector.}
\label{fig:dominant_spectral_filtering}
\end{figure}
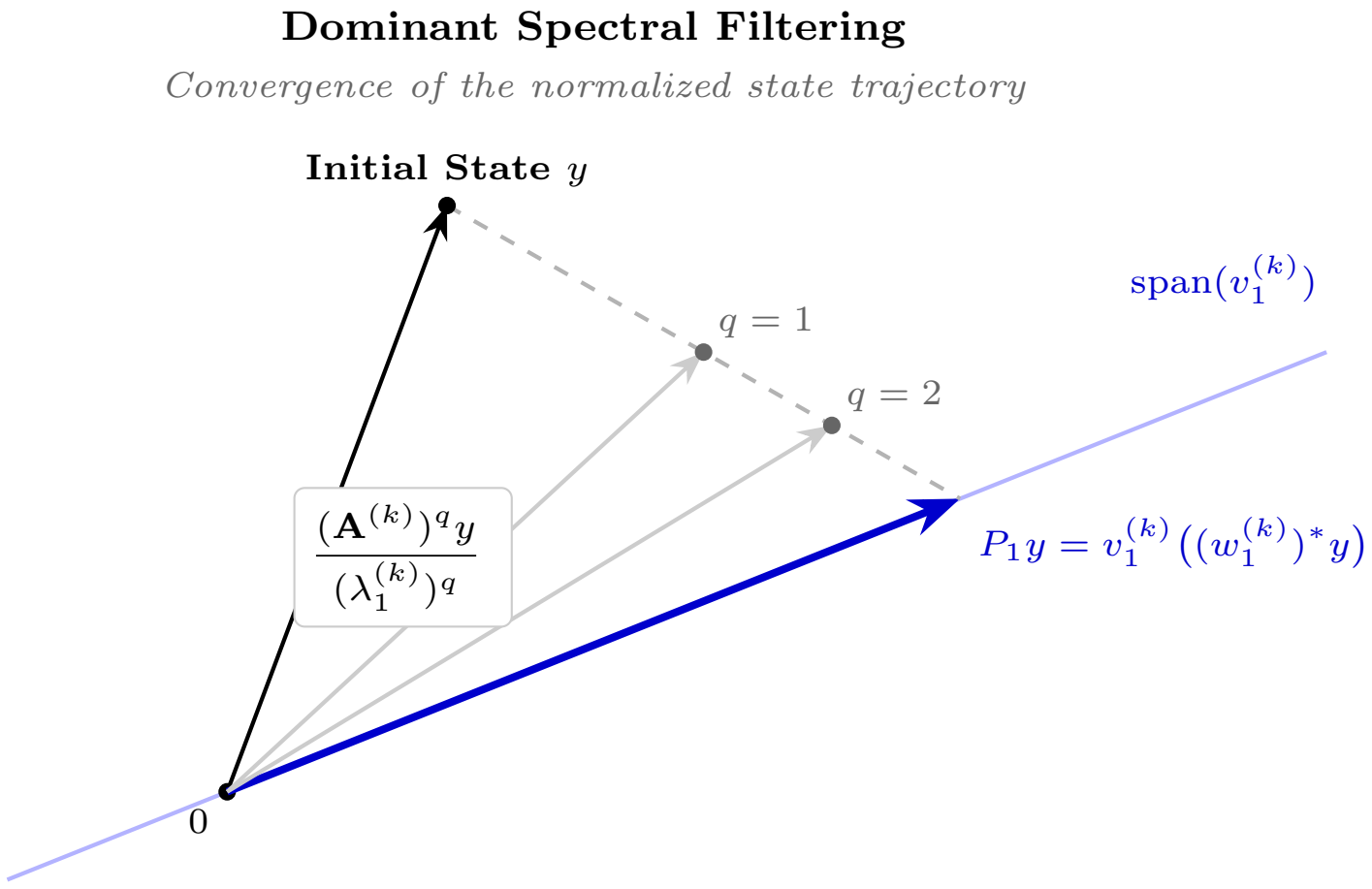

These results distinguish the right state pattern from the left
receptivity functional. In the simple dominant case,
\[
  (\mathbf A^{(k)})^q y
  =
  (\lambda_1^{(k)})^q
  v_1^{(k)}\big((w_1^{(k)})^*y\big)
  +
  o\big(|\lambda_1^{(k)}|^q\big).
\]
The right eigenvector specifies the asymptotic pattern, while the left
eigenvector determines its coefficient for the chosen initial state.
These two coordinate patterns need not coincide.

The limits describe the frozen operator and elucidate the respective roles
of the two eigenvectors. At the finite horizons relevant to a recording,
the complementary modes and transient amplification provide additional
contributions to the response.

The companion structure gives rise to a further distinction. The conditional
lag profile of a single nonzero right mode is the same for every channel
on which it is defined, whereas the left-receptivity profiles can depend
on the individual lag operators. Higher-rank projectors offer another way
of retaining joint information about channels and delays.

\begin{definition}[Windowwise and temporal spectral summaries]
\label{def:temporal_spectral_summaries}
\uses{def:admissible_analysis_specification,
  def:spectral_state_receptivity_masses}
Suppose the analysis specification selects a nonempty isolated cluster
\(\Sigma^{(k)}\) in each window of a nonempty set
\(\mathcal K_\Sigma\subseteq\{1,\ldots,K\}\). Define
\[
  \overline{\operatorname{StateEVC}}_i
  =
  \frac{1}{|\mathcal K_\Sigma|}
  \sum_{k\in\mathcal K_\Sigma}
  \operatorname{StateEVC}_i^{(k)}(\Sigma^{(k)}),
\]
and
\[
  \overline{\operatorname{RecEVC}}_i
  =
  \frac{1}{|\mathcal K_\Sigma|}
  \sum_{k\in\mathcal K_\Sigma}
  \operatorname{RecEVC}_i^{(k)}(\Sigma^{(k)}).
\]
The averaged coordinate masses are
\[
  \bar s_{i,\ell}
  =
  \frac{1}{|\mathcal K_\Sigma|}
  \sum_{k\in\mathcal K_\Sigma}
  s_{i,\ell}^{(k)}(\Sigma^{(k)}),
\]
and
\[
  \bar r_{i,\ell}
  =
  \frac{1}{|\mathcal K_\Sigma|}
  \sum_{k\in\mathcal K_\Sigma}
  r_{i,\ell}^{(k)}(\Sigma^{(k)}).
\]

For each channel, let
\[
  \mathcal K_{\Sigma,i}^{\mathrm{rec}}
  =
  \left\{
    k\in\mathcal K_\Sigma
    \,\middle|\,
    \sum_{\ell=1}^p
    r_{i,\ell}^{(k)}(\Sigma^{(k)})>0
  \right\}.
\]
If this set is nonempty, define
\[
  \overline\Lambda_{i,\ell}^{\mathrm{rec}}
  =
  \frac{1}{|\mathcal K_{\Sigma,i}^{\mathrm{rec}}|}
  \sum_{k\in\mathcal K_{\Sigma,i}^{\mathrm{rec}}}
  \Lambda_{i,\ell}^{\mathrm{rec},(k)}(\Sigma^{(k)}).
\]
Otherwise the temporal conditional profile is undefined.
\end{definition}

These are equal-window averages. The cluster-selection rule and the
windows included in each summary must be reported. If conditional
profiles use different window subsets for different channels, their
comparison also depends on that temporal selection. Comparisons over
matched states should use a common subset on which all required profiles
are defined.

For a declared threshold \(\gamma\ge0\), define
\[
  \operatorname{Freq}_i^B(\gamma)
  =
  \frac{1}{|\mathcal K_\Sigma|}
  \sum_{k\in\mathcal K_\Sigma}
  \mathbf 1
  \left\{
    B_i^{(k)}(\Sigma^{(k)})>\gamma
  \right\},
  \qquad
  B\in\{\operatorname{StateEVC},\operatorname{RecEVC}\}.
\]
This functional records the fraction of selected windows in which the
channel score exceeds the declared threshold.

\begin{definition}[State and receptivity set contrasts]
\label{def:spectral_state_receptivity_set_contrasts}
\uses{def:temporal_spectral_summaries}
Let \(\varnothing\ne\mathcal E\subsetneq V\), with
\(\mathcal E^c=V\setminus\mathcal E\). For
\(B\in\{\operatorname{StateEVC},\operatorname{RecEVC}\}\), define
\[
  \Theta_{\mathcal E}^B
  =
  \frac{1}{|\mathcal E|}
  \sum_{i\in\mathcal E}\overline B_i
  -
  \frac{1}{|\mathcal E^c|}
  \sum_{i\in\mathcal E^c}\overline B_i.
\]
Define the coordinate-mass contrasts
\[
  \Xi_{\mathcal E,\ell}^{\mathrm{state}}
  =
  \frac{1}{|\mathcal E|}
  \sum_{i\in\mathcal E}\bar s_{i,\ell}
  -
  \frac{1}{|\mathcal E^c|}
  \sum_{i\in\mathcal E^c}\bar s_{i,\ell},
\]
and
\[
  \Xi_{\mathcal E,\ell}^{\mathrm{rec}}
  =
  \frac{1}{|\mathcal E|}
  \sum_{i\in\mathcal E}\bar r_{i,\ell}
  -
  \frac{1}{|\mathcal E^c|}
  \sum_{i\in\mathcal E^c}\bar r_{i,\ell}.
\]
If every channel has a defined temporal receptivity profile, set
\[
  \Psi_{\mathcal E,\ell}^{\mathrm{rec}}
  =
  \frac{1}{|\mathcal E|}
  \sum_{i\in\mathcal E}
  \overline\Lambda_{i,\ell}^{\mathrm{rec}}
  -
  \frac{1}{|\mathcal E^c|}
  \sum_{i\in\mathcal E^c}
  \overline\Lambda_{i,\ell}^{\mathrm{rec}}.
\]
\end{definition}

The state contrast compares channel participation in the selected
spectral projection. The receptivity contrast compares the normalized
projected responses associated with their memory coordinates. The
coordinate-mass contrasts retain the globally normalized masses, while
the conditional-profile contrast compares their distribution across lag
after normalization within each channel.

\begin{proposition}[Exact lag decomposition of squared spectral mass]
\label{prop:spectral_mass_contrast_decomposition}
\uses{def:spectral_state_receptivity_masses,
  def:temporal_spectral_summaries,
  def:spectral_state_receptivity_set_contrasts}
Define
\[
\begin{aligned}
  \Xi_{\mathcal E}^{\mathrm{state}}
  &=
  \frac{1}{|\mathcal E|}
  \sum_{i\in\mathcal E}
  \frac{1}{|\mathcal K_\Sigma|}
  \sum_{k\in\mathcal K_\Sigma}
  \big(
    \operatorname{StateEVC}_i^{(k)}(\Sigma^{(k)})
  \big)^2\\
  &\quad-
  \frac{1}{|\mathcal E^c|}
  \sum_{i\in\mathcal E^c}
  \frac{1}{|\mathcal K_\Sigma|}
  \sum_{k\in\mathcal K_\Sigma}
  \big(
    \operatorname{StateEVC}_i^{(k)}(\Sigma^{(k)})
  \big)^2,
\end{aligned}
\]
and define \(\Xi_{\mathcal E}^{\mathrm{rec}}\) analogously. Then
\[
  \Xi_{\mathcal E}^{\mathrm{state}}
  =
  \sum_{\ell=1}^p
  \Xi_{\mathcal E,\ell}^{\mathrm{state}},
  \qquad
  \Xi_{\mathcal E}^{\mathrm{rec}}
  =
  \sum_{\ell=1}^p
  \Xi_{\mathcal E,\ell}^{\mathrm{rec}}.
\]
\end{proposition}

\begin{proof}
For each window,
\[
  \big(\operatorname{StateEVC}_i^{(k)}\big)^2
  =
  \sum_{\ell=1}^p s_{i,\ell}^{(k)},
  \qquad
  \big(\operatorname{RecEVC}_i^{(k)}\big)^2
  =
  \sum_{\ell=1}^p r_{i,\ell}^{(k)}.
\]
Averaging over windows and channels and interchanging the finite sums
proves the identities.
\uses{def:spectral_state_receptivity_masses}
\end{proof}

\begin{remark}[Why the square is essential]
\label{rem:spectral_mass_square}
The channel scores are square roots of sums of coordinate masses.
Their unsquared contrasts therefore do not generally decompose
additively across lags. The exact identities concern the averages of
the squared windowwise scores. They also do not generally hold after
replacing these averages by squares of the temporal mean scores.
\end{remark}

\begin{proposition}[Receptivity-profile contrasts are relative-memory contrasts]
\label{prop:receptivity_profile_contrast_zero_sum}
\uses{def:spectral_state_receptivity_set_contrasts}
Whenever the temporal profiles required in
\Cref{def:spectral_state_receptivity_set_contrasts} are defined,
\[
  \sum_{\ell=1}^p
  \Psi_{\mathcal E,\ell}^{\mathrm{rec}}
  =
  0.
\]
\end{proposition}

\begin{proof}
Every defined windowwise profile sums to one. Its average over any
nonempty declared window subset therefore also sums to one. The mean
profiles over \(\mathcal E\) and \(\mathcal E^c\) each sum to one,
so their difference sums to zero.
\uses{prop:spectral_mass_normalization, def:temporal_spectral_summaries}
\end{proof}

\begin{proposition}[Simple-mode restriction and higher-rank possibilities]
\label{prop:simple_mode_obstruction_cluster_resolution}
\uses{prop:left_companion_eigenvector_recurrence,
  def:spectral_state_receptivity_masses}
For a simple nonzero companion eigenvalue, the conditional right-state
lag profile is channel independent wherever it is defined. The
conditional left-receptivity profile is
\[
  \Lambda_{i,\ell}^{\mathrm{rec}}
  =
  \frac{
    \left|
      \left(
        \displaystyle
        \sum_{r=\ell}^p
        \overline\lambda^{-(r-\ell+1)}
        A_r^*w^{[1]}
      \right)_i
    \right|^2
  }{
    \displaystyle
    \sum_{m=1}^p
    \left|
      \left(
        \sum_{r=m}^p
        \overline\lambda^{-(r-m+1)}
        A_r^*w^{[1]}
      \right)_i
    \right|^2
  },
\]
whenever its denominator is positive.

For higher-rank clusters, the companion structure does not generally
force either conditional profile to be channel independent.
\end{proposition}

\begin{proof}
The right-state assertion follows from
\Cref{prop:rank_one_projector_mass_reduction}. Taking
conjugate transposes in
\Cref{prop:left_companion_eigenvector_recurrence} gives
\[
  w^{[\ell]}
  =
  \sum_{r=\ell}^p
  \overline\lambda^{-(r-\ell+1)}
  A_r^*w^{[1]}.
\]
Substitution into the rank-one receptivity formula proves the displayed
expression.

For the higher-rank assertion, consider \(n=p=2\) with
\[
  A_1=
  \begin{pmatrix}
    3/4&0\\
    0&1/4
  \end{pmatrix},
  \qquad
  A_2=
  \begin{pmatrix}
    -1/8&0\\
    0&3/8
  \end{pmatrix}.
\]
After grouping the coordinates by channel, the companion operator is
the direct sum of the scalar companion matrices
\[
  C_i=
  \begin{pmatrix}
    a_i+b_i&-a_ib_i\\
    1&0
  \end{pmatrix},
\]
where
\[
  (a_1,b_1)=(1/2,1/4),
  \qquad
  (a_2,b_2)=(3/4,-1/2).
\]
For the cluster \(\Sigma=\{1/2,3/4\}\), the projector restricts to
\[
  P_i
  =
  \frac{C_i-b_iI_2}{a_i-b_i}
  =
  \frac{1}{a_i-b_i}
  \begin{pmatrix}
    a_i&-a_ib_i\\
    1&-b_i
  \end{pmatrix},
\]
on channel \(i\).

Its conditional state and receptivity profiles are therefore
\[
  \frac{(a_i^2,1)}{a_i^2+1},
  \qquad
  \frac{(1,b_i^2)}{1+b_i^2},
\]
respectively. Explicitly,
\[
  \Lambda_{1,\cdot}^{\mathrm{state}}
  =
  (1/5,4/5),
  \qquad
  \Lambda_{2,\cdot}^{\mathrm{state}}
  =
  (9/25,16/25),
\]
and
\[
  \Lambda_{1,\cdot}^{\mathrm{rec}}
  =
  (16/17,1/17),
  \qquad
  \Lambda_{2,\cdot}^{\mathrm{rec}}
  =
  (4/5,1/5).
\]
Both profiles differ between channels, establishing that channel
independence is not imposed in general.
\uses{def:riesz_spectral_projector,
  prop:left_companion_eigenvector_recurrence,
  prop:rank_one_projector_mass_reduction}
\end{proof}

Higher rank permits such differences but does not guarantee them.
For example, selecting the entire spectrum gives \(P_\Sigma=I_{pn}\),
so
\[
  s_{i,\ell}=r_{i,\ell}=\frac{1}{pn},
  \qquad
  \operatorname{StateEVC}_i
  =
  \operatorname{RecEVC}_i
  =
  \frac{1}{\sqrt n}.
\]
Both conditional lag profiles are then uniform. Spectral-cluster
selection is therefore an essential part of the analysis specification.

\begin{theorem}[Recovery and refinement of a first-order eigenvector score]
\label{thm:recovery_first_order_evc_biomarker}
\uses{def:companion, def:spectral_state_receptivity_masses}
When \(p=1\), the companion operator is \(A_1^{(k)}\). For a simple
eigenvalue with right and left eigenvectors \(v^{(k)}\) and
\(w^{(k)}\),
\[
  \operatorname{StateEVC}_i^{(k)}
  =
  \frac{|v_i^{(k)}|}{\|v^{(k)}\|_2},
  \qquad
  \operatorname{RecEVC}_i^{(k)}
  =
  \frac{|w_i^{(k)}|}{\|w^{(k)}\|_2}.
\]
Thus the state score recovers the absolute right-eigenvector score
under Euclidean normalization. Recovery of a specified first-order
procedure additionally requires the same fitted operator and
eigenvalue-selection rule.

If \(A_1^{(k)}\) is normal, then for every isolated cluster,
\[
  \operatorname{StateEVC}_i^{(k)}(\Sigma^{(k)})
  =
  \operatorname{RecEVC}_i^{(k)}(\Sigma^{(k)})
  \qquad
  \text{for every }i.
\]
\end{theorem}

\begin{proof}
The rank-one identities follow from
\Cref{prop:rank_one_projector_mass_reduction} with one lag
block. For a normal matrix, each Riesz projector is orthogonal.
Therefore,
\[
  \|E_iP_\Sigma\|_F
  =
  \|(E_iP_\Sigma)^*\|_F
  =
  \|P_\Sigma E_i\|_F,
\]
which proves equality of the coordinate masses and channel scores.
\uses{def:riesz_spectral_projector, prop:rank_one_projector_mass_reduction}
\end{proof}

For a real operator, a singleton cluster representing a complete real
mode must correspond to a real eigenvalue. Nonreal modes are treated
through conjugation-invariant clusters. The algebraic rank-one
identities remain valid over \(\C\).

Taken together, the spectral and source-sink constructions offer two
perspectives on the organization of the network. The latter describe
incoming and outgoing coefficient strengths, while StateEVC and RecEVC
respectively describe where the selected spectral response is expressed
and the coordinates through which it is excited. A channel prominent in
one of these descriptions may be less prominent in another, owing to
lag structure, signed cancellation, nonnormality or the choice of
spectral cluster.

Of particular interest for epilepsy is the joint study of these quantities
with fragility and the counterfactual effects developed above. One may
compare their spatial distributions in interictal recordings, follow their
changes near seizure onset, and examine the extent to which the different
maps emphasize the same candidate regions. The group contrasts provide a
common means of organizing these comparisons, with the first-order
constructions of \cite{sourceSinkConnectivity,eigenvectorBiomarker}
serving as natural reference points. In the next section we turn to the
ordered products of the lag operators and the geometry of the responses
they generate.

\clearpage

\section{Lag Algebra, Exterior Propagation, and Clifford Geometry}
\label{sec:lag_algebra_clifford}

The companion operator provides a common setting for the network quantities
studied in the preceding sections. We turn now to the algebraic structure of
the lag operators themselves. Our point of departure is that a response at a
given time can result from several ordered compositions of delayed
interactions. This observation leads to the study of the algebra generated by
the lag operators. Exterior powers allow us in turn to examine the
transmission of several independent directions, while Clifford multiplication
provides a means of comparing the relative orientation of subspaces
\cite{clifford1878,hestenesSobczyk1984,lounesto2001}.

Three distinctions will be of particular interest in what follows. Different
histories of propagation can cancel in the net response, activity of large
amplitude can be concentrated along a single direction, and the regions in
which a spectral mode is expressed can differ from those through which it is
most readily excited. The purpose of this section is to give mathematical
expression to these phenomena and to examine the relationships among them.

Unless stated otherwise, a fitted window is fixed and its superscript
\((k)\) is suppressed. We write \(d=pn\) and use the raw fitted companion
operator \(\mathbf A\). Horizons \(h,H\) are nonnegative integer sample
counts. Its support graph contains only nonzero lag
coefficients and the deterministic delay shifts. Exact response identities
refer to this graph. Applying them to a thresholded graph requires replacing
the operator by the corresponding thresholded operator as well.
All comparisons use a common channel ordering, lag order, sampling interval,
and declared coordinate scaling. A horizon extending beyond the fitted
window uses the exact transition \(\Phi_{\mathbf A}(t_0,h)\), unless a
frozen-window continuation is explicitly intended.

\subsection{The free lag algebra and its realized quotient}
\label{ssec:free_lag_algebra}

\begin{definition}[Lag words, length, and temporal weight]
\label{def:lag_words_weight}
\uses{def:varp}
Let \(\mathbb W_p\) be the free monoid on \(\{1,\ldots,p\}\), with empty
word \(\varnothing\). For \(w=(\ell_1,\ldots,\ell_q)\), define
\[
 |w|=q,
 \qquad
 \wt(w)=\sum_{a=1}^{q}\ell_a,
 \qquad
 A_w=A_{\ell_1}\cdots A_{\ell_q}.
\]
Set \(|\varnothing|=\wt(\varnothing)=0\) and
\(A_\varnothing=I_n\). In an evaluated product, the rightmost factor
acts first.
\end{definition}

Two notions of length enter this construction. The length of a word counts the
number of lag interactions in the composition, whereas its temporal weight
measures the elapsed time in units of the sampling interval. The latter is the
natural index when comparing different histories contributing to the same
response.

\begin{definition}[Free algebra, lag representation, and relation ideal]
\label{def:free_lag_representation}
\uses{def:varp}
Let \(\mathbb F_p=\R\langle z_1,\ldots,z_p\rangle\) be the free
unital associative algebra. The lag representation is the homomorphism
\[
 \rho_A:\mathbb F_p\longrightarrow M_n(\R),
 \qquad \rho_A(z_\ell)=A_\ell.
\]
Its image and kernel are respectively the realized lag algebra and the
relation ideal
\[
 \mathfrak A_A=\Alg\langle A_1,\ldots,A_p\rangle,
 \qquad
 \mathfrak J_A=\ker\rho_A.
\]
\end{definition}

\begin{theorem}[Universal quotient description]
\label{thm:lag_algebra_quotient}
\uses{def:free_lag_representation}
The relation ideal is two-sided, and evaluation induces an isomorphism
\[
 \mathbb F_p/\mathfrak J_A\cong\mathfrak A_A.
\]
\end{theorem}

\begin{proof}
For \(f\in\ker\rho_A\) and \(g\in\mathbb F_p\), both
\(\rho_A(gf)=\rho_A(g)\rho_A(f)\) and
\(\rho_A(fg)=\rho_A(f)\rho_A(g)\) vanish. The induced map from the
quotient is injective and has image \(\mathfrak A_A\).
\uses{def:free_lag_representation}
\end{proof}

\begin{remark}[Meaning of a relation]
\label{rem:relation_ideal_meaning}
A relation such as \(z_1z_2-z_2z_1\in\mathfrak J_A\) states that two
ordered products agree as operators. A relation such as
\(z_2-z_1^2\in\mathfrak J_A\) identifies a lag-two interaction with a
two-step lag-one product. In the latter example, a single lag-two operator and a composition of two
lag-one operators give the same contribution for every initial channel vector.
\end{remark}

\begin{definition}[Temporal truncation]
\label{def:temporally_truncated_lag_space}
\uses{def:lag_words_weight, def:free_lag_representation}
For \(H\ge0\), define
\[
 \mathbb F_{p,\le H}^{\mathrm{wt}}
 =\operatorname{span}\{z_w\mid\wt(w)\le H\},
 \qquad
 \mathfrak A_{A,\le H}^{\mathrm{wt}}
 =\rho_A(\mathbb F_{p,\le H}^{\mathrm{wt}}),
\]
\[
 \mathfrak J_{A,\le H}^{\mathrm{wt}}
 =\mathfrak J_A\cap\mathbb F_{p,\le H}^{\mathrm{wt}},
 \qquad
 d_A(H)=\dim\mathfrak A_{A,\le H}^{\mathrm{wt}}.
\]
\end{definition}

\begin{proposition}[Truncated dimension balance]
\label{prop:truncated_lag_dimension_balance}
\uses{def:temporally_truncated_lag_space}
The dimensions satisfy
\[
 1\le d_A(H)\le d_A(H+1)\le n^2,
\]
\[
 d_A(H)+\dim\mathfrak J_{A,\le H}^{\mathrm{wt}}
 =\dim\mathbb F_{p,\le H}^{\mathrm{wt}}.
\]
For all sufficiently large \(H\), \(d_A(H)=\dim\mathfrak A_A\).
\end{proposition}

\begin{proof}
The truncated image spaces are nested subspaces of \(M_n(\R)\)
and contain the identity. Rank-nullity gives the second assertion.
A finite basis of \(\mathfrak A_A\) is contained in a sufficiently large
truncation, which proves eventual saturation.
\uses{def:free_lag_representation, def:temporally_truncated_lag_space}
\end{proof}

The free algebra is graded by temporal weight, whereas its realized image is
in general only filtered, since a relation can identify words of different
weights. The function \(d_A(H)\) measures the number of linearly independent
operator directions generated up to horizon \(H\). A plateau at a single
horizon need not indicate saturation, since a generator of greater weight can
enter at a later horizon.

Let \(\nu_p(h)\) be the number of words of weight \(h\). Then
\[
 \nu_p(0)=1,
 \qquad
 \nu_p(h)=\sum_{\ell=1}^{\min(p,h)}\nu_p(h-\ell),
 \qquad h\ge1.
\]
Thus temporal truncation remains finite, although the number of words can
grow rapidly with the horizon.

\subsection{Finite-horizon responses, ordered histories, and companion walks}
\label{ssec:word_expansion_propagation}

Let \(\mathcal J_\ell:\R^n\to\R^{pn}\) inject a vector
into delay block \(\ell\), and let \(\Pi_\ell=\mathcal J_\ell^\top\)
extract that block. Define
\[
 F_h=\Pi_1\mathbf A^h\mathcal J_1,
 \qquad h\ge0,
\]
and set \(F_h=0\) for \(h<0\). The operator \(F_h\) describes the
current-channel response to a perturbation of the current block, with zero
perturbation in the older blocks. The contribution of the other delay blocks will be treated separately below.

\begin{theorem}[Noncommutative word expansion]
\label{thm:noncommutative_word_expansion}
\uses{def:companion, def:current_channel_projection, def:lag_words_weight}
For every \(h\ge0\),
\[
 F_h=\sum_{\substack{w\in\mathbb W_p\\\wt(w)=h}}A_w.
\]
Equivalently, \(F_0=I_n\) and, for \(h\ge1\),
\[
 F_h=\sum_{\ell=1}^{p}A_\ell F_{h-\ell}
     =\sum_{\ell=1}^{p}F_{h-\ell}A_\ell.
\]
\end{theorem}

\begin{proof}
The response from \(\mathcal J_1x\) obeys the VAR recurrence with initial
current value \(x\) and zero older history. This gives the first recurrence.
Induction expands it into all words of weight \(h\), each once, according
to its leftmost letter. Grouping the same words by their rightmost letter
gives the second recurrence.
\uses{def:varp, def:lag_words_weight}
\end{proof}

\begin{example}[The first VAR(2) response operators]
\label{ex:var2_word_expansion}
For \(p=2\),
\[
 F_1=A_1,
 \qquad F_2=A_1^2+A_2,
 \qquad F_3=A_1^3+A_1A_2+A_2A_1.
\]
The last two terms have equal temporal weight and different multiplication
orders.
\end{example}

\begin{theorem}[Words and supported companion walks]
\label{thm:words_companion_walks}
\uses{def:companion, thm:noncommutative_word_expansion}
For channels \(i,j\) and \(h\ge0\), \((F_h)_{ij}\) is the sum of
the weights of all length-\(h\) walks from \((j,1)\) to \((i,1)\)
in the raw companion support graph. For \(h>0\), its walks correspond
bijectively to the nonzero scalar summands obtained by expanding the entries
of all word products of weight \(h\).
\end{theorem}

\begin{proof}
An entry of \(\mathbf A^h\) sums products of matrix entries over successive
delay coordinates. A nonzero product specifies a supported walk, and every
such walk specifies one product. A walk starting and ending in the current
block decomposes uniquely into excursions that use \(\ell-1\) delay
shifts followed by a return through \(A_\ell\). Each excursion has
length \(\ell\). Reading these excursions in multiplication order gives
a word of weight \(h\), together with its intermediate channel indices.
For \(h=0\), the empty walk gives \((F_0)_{ij}=\delta_{ij}\).
\uses{def:companion, def:lag_words_weight}
\end{proof}

\begin{remark}[Support and cancellation]
\label{rem:paths_cancellation_words}
Zero coefficients are absent from the raw support graph. Nevertheless,
several supported walks can have nonzero weights whose signed sum is zero.
Consequently, the existence of a walk is necessary for a nonzero response
entry, but is not sufficient. Likewise, a word operator can vanish through
cancellation among its intermediate-channel contributions.
\end{remark}

\begin{proposition}[Response to the full initial history]
\label{prop:full_history_word_response}
\uses{def:companion,
  def:current_channel_projection,
  thm:noncommutative_word_expansion}
Put \(K_{h,r}=\Pi_1\mathbf A^h\mathcal J_r\). For \(h\ge1\) and
\(2\le r\le p\),
\[
 K_{h,r}=\sum_{\ell=r}^{p}F_{h-\ell+r-1}A_\ell.
\]
Hence, in the homogeneous model,
\[
 x_{t+h}=F_hx_t+\sum_{r=2}^{p}K_{h,r}x_{t-r+1}.
\]
\end{proposition}

\begin{proof}
A perturbation initially in block \(r\) can first return to the current
block through \(A_\ell\), with \(\ell\ge r\), after
\(\ell-r+1\) transitions. Its remaining response is
\(F_{h-\ell+r-1}\). Summing over these possible first returns gives
the formula. Linearity gives the full-history response.
\uses{def:companion, thm:noncommutative_word_expansion}
\end{proof}

The distinction is useful in comparing a response to an imposed perturbation
with the continuation of activity already present in an EEG recording. In the
latter case, the retained history contributes through the operators
\(K_{h,r}\), in addition to the current-state contribution described by
\(F_h\).

\subsection{Order dependence and commutator defects}
\label{ssec:commutator_order_defects}

\begin{definition}[Commutator ideal and abelianization]
\label{def:lag_abelianization}
\uses{def:free_lag_representation}
For \(B,C\in\mathfrak A_A\), let \([B,C]=BC-CB\). Let
\(\mathfrak C_A\) be the two-sided ideal generated by all such
commutators. The quotient \(\mathfrak A_A/\mathfrak C_A\) is the
abelianization of the realized algebra.
\end{definition}

This quotient imposes commutativity algebraically. It need not provide a
nontrivial reduced dynamical model. For example, if
\(\mathfrak A_A=M_n(\R)\) with \(n\ge2\), then
\(\mathfrak C_A=M_n(\R)\), so the quotient is zero. Indeed,
with matrix units \(E_{ab}\), the commutator
\([E_{11},E_{12}]=E_{12}\) belongs to the ideal, and
\(E_{i1}E_{12}E_{2j}=E_{ij}\) puts every matrix unit in it.

\begin{definition}[Sorted-word comparison]
\label{def:increasing_word_sort}
\uses{def:lag_words_weight}
\label{def:increasing_temporal_expansion}
Let \(w^\uparrow\) be the word obtained by sorting the letters of \(w\)
in increasing order. Define
\[
 F_h^\uparrow
 =\sum_{\wt(w)=h}A_{w^\uparrow}.
\]
Repeated sorted words retain their original multiplicities.
\end{definition}

\begin{proposition}[Commutator representation of an order defect]
\label{prop:order_defects_commutator_ideal}
\uses{thm:noncommutative_word_expansion,
  def:lag_abelianization,
  def:increasing_word_sort}
The difference \(F_h-F_h^\uparrow\) is a finite sum of terms
\(A_u[A_\ell,A_m]A_v\). In particular,
\[
 F_h-F_h^\uparrow\in\mathfrak C_A.
\]
If the lag operators commute pairwise, this difference vanishes at every
horizon.
\end{proposition}

\begin{proof}
Swapping one adjacent pair changes a word by
\[
 A_uA_\ell A_mA_v-A_uA_mA_\ell A_v
 =A_u[A_\ell,A_m]A_v.
\]
Sort each word by adjacent swaps and telescope these differences. Summation
over the words of weight \(h\) proves the result.
\uses{def:lag_words_weight, thm:noncommutative_word_expansion}
\end{proof}

\begin{example}[The first VAR(2) order defect]
\label{ex:var2_first_order_defect}
The first potentially nonzero defect occurs at horizon three
\[
 F_3^\uparrow=A_1^3+2A_1A_2,
 \qquad F_3-F_3^\uparrow=[A_2,A_1].
\]
\end{example}

\begin{proposition}[Finite-horizon commutator bound]
\label{prop:finite_horizon_commutator_bound}
\uses{thm:noncommutative_word_expansion, def:increasing_word_sort}
Let
\[
 M_+=\max\{1,\|A_1\|_2,\ldots,\|A_p\|_2\},
 \qquad \chi_A=\max_{\ell,m}\|[A_\ell,A_m]\|_2.
\]
For \(h\ge2\),
\[
 \|F_h-F_h^\uparrow\|_2
 \le\nu_p(h)\frac{h(h-1)}{2}M_+^{h-2}\chi_A.
\]
\end{proposition}

\begin{proof}
A word of length \(q\le h\) needs at most \(q(q-1)/2\) adjacent
swaps. For \(q\ge2\), each swap contributes at most
\(M_+^{q-2}\chi_A\). Words of length at most one contribute zero.
Sum the bound over the \(\nu_p(h)\) words.
\uses{def:lag_words_weight, prop:order_defects_commutator_ideal}
\end{proof}

The sorted response provides a reference in which all words are evaluated
in a prescribed order. To separate the magnitude of individual lag operators
from their pairwise order dependence, we introduce the normalized comparison
\[
 \chi_{\ell m}^{\mathrm{rel}}
 =\frac{\|[A_\ell,A_m]\|_2}
 {2\|A_\ell\|_2\|A_m\|_2}\in[0,1],
\]
with value zero when either factor is zero. The norms are taken in the chosen channel metric.

Noncommutativity is of particular interest when it affects transmission
between specified regions. For a channel input map \(B_S\) and target
extraction \(C_T\), the corresponding order defect is
\(C_T(F_h-F_h^\uparrow)B_S\), whose terms have the form
\(C_TA_u[A_\ell,A_m]A_vB_S\). The surrounding factors thus determine whether a
given commutator contributes to the response at the target. A nonzero global
commutator can be invisible to this particular comparison.

\subsection{The companion polynomial, generating function, and resolvent}

There are two algebras associated with the finite-memory recurrence. The
algebra \(\R[\mathbf A]\) generated by the companion operator is commutative
and is isomorphic to \(\R[t]/(m_{\mathbf A})\), where \(m_{\mathbf A}\) is its
minimal polynomial. The algebra generated by the individual lag operators acts
instead on channel space and is generally noncommutative. The matrix
polynomial and the generating function below relate these two descriptions of
the same dynamics.

\begin{definition}[VAR matrix polynomial]
\label{def:var_matrix_polynomial}
\uses{def:varp}
Define
\[
 \mathcal P_A(\lambda)
 =\lambda^pI_n-\sum_{\ell=1}^{p}\lambda^{p-\ell}A_\ell.
\]
\end{definition}

\begin{theorem}[Companion polynomial and projected resolvent]
\label{thm:companion_polynomial_resolvent}
\uses{def:companion,
  def:current_channel_projection,
  def:var_matrix_polynomial}
For every \(\lambda\in\C\),
\[
 \det(\lambda I_{pn}-\mathbf A)=\det\mathcal P_A(\lambda).
\]
For \(\lambda\ne0\) outside the companion spectrum,
\[
 \Pi_1(\lambda I_{pn}-\mathbf A)^{-1}\mathcal J_1
 =\lambda^{p-1}\mathcal P_A(\lambda)^{-1}.
\]
\end{theorem}

\begin{proof}
For \(\lambda\ne0\), the lower block of
\(\lambda I_{pn}-\mathbf A\) is triangular with determinant
\(\lambda^{n(p-1)}\). Eliminating it gives the Schur complement
\[
 S(\lambda)
 =\lambda I_n-\sum_{\ell=1}^{p}\lambda^{-(\ell-1)}A_\ell
 =\lambda^{1-p}\mathcal P_A(\lambda).
\]
The determinant identity follows for nonzero \(\lambda\), and therefore
for all \(\lambda\) by polynomial equality. The upper-left block of the
inverse is \(S(\lambda)^{-1}\), which proves the resolvent identity.
For \(p=1\), both statements follow directly.
\uses{def:companion, def:var_matrix_polynomial}
\end{proof}

\begin{proposition}[Response generating function]
\label{prop:var_response_generating_function}
\uses{def:companion, def:spectral_radius, thm:noncommutative_word_expansion}
As a formal matrix power series in a commuting scalar variable \(z\),
\[
 \sum_{h=0}^{\infty}F_hz^h
 =\left(I_n-\sum_{\ell=1}^{p}A_\ell z^\ell\right)^{-1}.
\]
The equality also holds analytically whenever \(|z|\rho(\mathbf A)<1\).
\end{proposition}

\begin{proof}
Multiplying the formal series by
\(I_n-\sum_\ell A_\ell z^\ell\) gives the identity by the recurrence
for \(F_h\). If \(|z|\rho(\mathbf A)<1\), the convergent series
\(\sum_{h\ge0}z^h\mathbf A^h\) is
\((I_{pn}-z\mathbf A)^{-1}\). Projecting onto the current block gives
the same expression.
\uses{def:spectral_radius, thm:noncommutative_word_expansion}
\end{proof}

The generating function accounts for the combined effect of the ordered
histories, including their reinforcement and cancellation. The strength of the
individual lag coefficients and that of the resulting response can therefore
differ considerably. This observation will be useful when we pass from
coefficient-based source-sink indices to frequency and finite-horizon response
quantities.

\subsection{Invariant channel subspaces, source modules, and quotient dynamics}
\label{ssec:lag_modules_quotients}

A natural question is whether a collection of channels can support dynamics
that remain within its own span, regardless of the order in which the lag
operators are applied. This leads to the study of invariant subspaces of the
realized algebra and of the quotient dynamics they induce.

\begin{definition}[Lag submodule and source-generated space]
\label{def:lag_submodule_source_space}
\uses{def:lag_words_weight, def:free_lag_representation}
A subspace \(M\subseteq\R^n\) is a lag submodule if
\(BM\subseteq M\) for every \(B\in\mathfrak A_A\). For a channel set
\(S\), let \(E_S=\operatorname{span}\{e_i\mid i\in S\}\). Define
\[
 \mathfrak A_AE_S
 =\operatorname{span}\{A_we_i\mid i\in S,\ w\in\mathbb W_p\},
\]
\[
 \mathcal R_{S,H}
 =\operatorname{span}\{A_we_i\mid i\in S,\ \wt(w)\le H\}.
\]
\end{definition}

\begin{proposition}[Generator criterion]
\label{prop:lag_submodule_generator_criterion}
\uses{def:lag_submodule_source_space}
A subspace \(M\) is a lag submodule if and only if
\(A_\ell M\subseteq M\) for every \(\ell\). The space
\(\mathfrak A_AE_S\) is the smallest such subspace containing \(E_S\).
\end{proposition}

\begin{proof}
Invariance under the generators implies invariance under their products
and linear combinations. Conversely, each generator belongs to the algebra.
Every invariant space containing \(E_S\) contains each \(A_wE_S\),
and their span is itself invariant.
\uses{def:free_lag_representation}
\end{proof}

\begin{corollary}[Coordinate invariance]
\label{cor:coordinate_lag_submodule}
\uses{def:lag_submodule_source_space}
Let \(P_S\) and \(P_{S^c}\) be the orthogonal endoprojectors on channel
space. Then \(E_S\) is a lag submodule if and only if
\[
 P_{S^c}A_\ell P_S=0
 \qquad\text{for every }\ell.
\]
In that case \(P_{S^c}A_wP_S=0\) for every word.
\end{corollary}

\begin{proof}
The cross-block condition is exactly \(A_\ell E_S\subseteq E_S\).
Apply \Cref{prop:lag_submodule_generator_criterion}.
\uses{prop:lag_submodule_generator_criterion}
\end{proof}

\begin{definition}[Annihilator]
\label{def:lag_annihilator}
\uses{def:free_lag_representation}
For a channel subspace \(M\), define
\[
 \Ann_{\mathfrak A_A}(M)
 =\{B\in\mathfrak A_A\mid Bx=0\text{ for every }x\in M\}.
\]
\end{definition}

\begin{proposition}[Annihilator ideals]
\label{prop:lag_annihilator_ideals}
\uses{def:lag_submodule_source_space, def:lag_annihilator}
The annihilator is a left ideal. If \(M\) is a lag submodule, it is a
two-sided ideal.
\end{proposition}

\begin{proof}
If \(B\) annihilates \(M\), then \(CBx=0\) for all \(x\in M\)
and \(C\in\mathfrak A_A\). If \(M\) is invariant, then
\(Cx\in M\), so \(BCx=0\) as well.
\uses{def:lag_annihilator}
\end{proof}

\begin{definition}[Finite-horizon quotient defect]
\label{def:finite_horizon_quotient_defect}
\uses{def:lag_words_weight}
For \(H\ge0\), put
\[
 \delta_{S,H}(A)^2
 =\sum_{\wt(w)\le H}\|P_{S^c}A_wP_S\|_F^2.
\]
\end{definition}

\begin{theorem}[Exact quotient dynamics]
\label{thm:quotient_defect_removability}
\uses{def:varp,
  def:companion,
  def:lag_submodule_source_space,
  def:finite_horizon_quotient_defect}
The equality \(\delta_{S,H}(A)=0\) holds exactly when every word of
weight at most \(H\) preserves \(E_S\). If \(H\ge p\), it is
equivalent to invariance under all lag operators. In that case the quotient
action
\[
 B(x+E_S)=Bx+E_S,
\]
is well defined, and the coordinates in \(S^c\) obey an autonomous
VAR\((p)\) recurrence with lag matrices \(A_\ell[S^c,S^c]\).
Moreover, \(E_S^p\subseteq\R^{pn}\) is invariant under the
companion operator.
\end{theorem}

\begin{proof}
A sum of squared norms vanishes exactly when each term vanishes. If
\(H\ge p\), every one-letter word is included, so
\Cref{cor:coordinate_lag_submodule} applies. Invariance makes the
quotient action independent of the representative. The equation for the
\(S^c\) coordinates contains no contribution from \(S\). The lag
blocks and the delay shifts all preserve \(E_S^p\).
\uses{def:companion, cor:coordinate_lag_submodule}
\end{proof}

In graph terms, invariance of \(E_S\) means that the union of its full memory
fibers has no outgoing edge to the complement. This is a condition on every
lag operator and is stronger than vanishing of the net response at a
particular horizon. It is also distinct from strong connectivity, since a
strongly connected component of the companion graph may contain only some of
the delay coordinates of a channel.

For \(1\le h\le H\), the word expansion and Cauchy--Schwarz give
\[
 \|P_{S^c}F_hP_S\|_F
 \le\sqrt{\nu_p(h)}\,\delta_{S,H}(A).
\]
Thus the defect bounds leakage of a current-block perturbation over the
declared horizon. Its converse fails because leakage can cancel even when
individual word contributions are nonzero. The quotient construction thus identifies conditions under which the
remaining channel coordinates admit an autonomous description.

\subsection{Algebraic generation and physically specified reachability}
\label{ssec:algebraic_generation_reachability}

The preceding construction gives the space generated by a set of channels
under the individual lag histories. It is natural to ask how much of this
space can be realized by the dynamics themselves. The distinction arises
because the words of a given weight enter the response \(F_h\) as a sum, with
coefficients fixed by the recurrence.

\begin{proposition}[Response space is contained in word-generated space]
\label{prop:word_space_response_inclusion}
\uses{def:spectral_radius,
  thm:noncommutative_word_expansion,
  def:lag_submodule_source_space}
For every source set \(S\) and \(H\ge0\),
\[
 \operatorname{span}\{F_he_i\mid i\in S,\ 0\le h\le H\}
 \subseteq\mathcal R_{S,H}.
\]
The inclusion can be strict, even in a Schur-stable model.
\end{proposition}

\begin{proof}
The inclusion follows from the word expansion. For strictness, take
\[
 A_1=\begin{pmatrix}0&0&0\\1&0&0\\0&1&0\end{pmatrix},
 \qquad A_2=-A_1^2,
 \qquad S=\{1\}.
\]
Since \(A_1^3=0\),
\[
 F_0=I_3,
 \qquad F_1=A_1,
 \qquad F_h=0\quad(h\ge2).
\]
The response span is \(\operatorname{span}\{e_1,e_2\}\), whereas
\(\mathcal R_{S,2}=\R^3\) because \(A_1^2e_1=e_3\).
The matrix polynomial is lower triangular with diagonal \(\lambda^2\),
so all companion eigenvalues are zero.
\uses{thm:noncommutative_word_expansion,
  def:var_matrix_polynomial,
  thm:companion_polynomial_resolvent}
\end{proof}

In this example the third channel is accessible through individual lag
histories, but their contributions cancel in the net response. To study which
target states can be produced by a sequence of inputs, we specify an input map
\(B_{\mathrm{in}}:\R^m\to\R^{pn}\) and a target extraction \(C_T\). Inputs
introduced into the current EEG update correspond to
\(B_{\mathrm{in}}=\mathcal J_1B_S\). Other input maps describe perturbations
of different delay-state coordinates.

For a horizon \(H\ge1\) and zero initial state, define the endpoint
input-response matrix and its target Gramian by
\[
 \mathscr R_{T,H}
 =\begin{bmatrix}
 C_T\mathbf A^{H-1}B_{\mathrm{in}}&\cdots&C_TB_{\mathrm{in}}
 \end{bmatrix},
 \qquad
 W_{T,H}=\mathscr R_{T,H}\mathscr R_{T,H}^*.
\]
This operator maps an input sequence to the target at time \(H\).
It differs from an operator that stacks the entire target trajectory.

\begin{proposition}[Target reachability and minimum input energy]
\label{prop:target_reachability_gramian}
\uses{def:companion}
A target vector \(y\) can be attained at time \(H\) if and only if
\(y\in\ran W_{T,H}\). For an attainable target,
\[
 \min_{\mathscr R_{T,H}u=y}\|u\|_2^2
 =y^*W_{T,H}^{\dagger}y.
\]
Moreover, \(\rank W_{T,H}\) is the dimension of the attainable target
space, and \(\sqrt{\lambda_{\max}(W_{T,H})}\) is the largest endpoint
gain for unit input energy.
\end{proposition}

\begin{proof}
The matrices \(\mathscr R_{T,H}\) and
\(\mathscr R_{T,H}\mathscr R_{T,H}^*\) have the same range.
The minimum-norm solution is
\(u=\mathscr R_{T,H}^*W_{T,H}^{\dagger}y\), whose squared norm is the
stated quadratic form. The remaining claims follow from the singular
values of \(\mathscr R_{T,H}\).
\uses{}
\end{proof}

For the study of stimulation, the rank of the Gramian describes the dimension
of the target space accessible through the chosen inputs, and its inverse on
that space describes the input energy required to attain a given response. The
choice of input map thus enters explicitly into both quantities.

\subsection{Relations across windows and numerical reliability}
\label{ssec:lag_relations_across_windows}

The lag algebra has so far been associated with a single fitted window. For
the study of transitions between interictal and ictal activity, it is of
interest to compare the relations satisfied by the operators in different
windows, and to identify those persisting throughout an epoch.

\begin{definition}[Window and epoch representations]
\label{def:window_epoch_lag_representation}
\uses{def:window, def:free_lag_representation}
For window \(k\), let \(\rho_k(z_\ell)=A_\ell^{(k)}\) and
\(\mathfrak J_k=\ker\rho_k\). For a nonempty finite set of windows
\(\mathcal K\), define
\[
 \rho_{\mathcal K}(f)=(\rho_k(f))_{k\in\mathcal K}
 \quad\text{in}\quad\prod_{k\in\mathcal K}M_n(\R).
\]
\end{definition}

\begin{proposition}[Common relations]
\label{prop:epoch_common_relation_ideal}
\uses{def:window_epoch_lag_representation}
The epoch relation ideal and realized algebra satisfy
\[
 \mathfrak J_{\mathcal K}=\bigcap_{k\in\mathcal K}\mathfrak J_k,
 \qquad
 \operatorname{im}\rho_{\mathcal K}
 \cong\mathbb F_p/\mathfrak J_{\mathcal K}.
\]
\end{proposition}

\begin{proof}
An element is in the kernel exactly when its evaluation vanishes in every
window. Apply the algebra homomorphism theorem.
\uses{thm:lag_algebra_quotient, def:window_epoch_lag_representation}
\end{proof}

For two windows or phases \(\phi,\psi\), write
\(J_\phi^H=\mathfrak J_{\phi,\le H}^{\mathrm{wt}}\) and similarly
for \(\psi\). Exact relation loss and gain can be defined by
\[
 \operatorname{RelLoss}_{\phi\to\psi}(H)
 =\dim J_\phi^H-\dim(J_\phi^H\cap J_\psi^H),
\]
\[
 \operatorname{RelGain}_{\phi\to\psi}(H)
 =\dim J_\psi^H-\dim(J_\phi^H\cap J_\psi^H).
\]
The two quantities compare the relations satisfied before and after a
change of window or phase in a common formal word space. They complement
the study of actual across-window evolution through
\(\Phi_{\mathbf A}(t_0,h)\).

\begin{proposition}[Perturbation of truncated evaluation]
\label{prop:truncated_evaluation_perturbation}
\uses{def:lag_words_weight, def:temporally_truncated_lag_space}
Order the \(N_{p,H}=\sum_{h=0}^{H}\nu_p(h)\) words of weight at most
\(H\), and let \(\mathsf V_H(A)\) have columns
\(\operatorname{vec}(A_w)\) in this order. Suppose \(H\ge1\),
\[
 \max_\ell\{\|A_\ell\|_2,\|\widehat A_\ell\|_2\}\le M,
 \qquad
 \max_\ell\|\widehat A_\ell-A_\ell\|_2\le\varepsilon,
\]
and put \(M_+=\max\{1,M\}\). Then
\[
 \|\mathsf V_H(\widehat A)-\mathsf V_H(A)\|_2
 \le\sqrt{nN_{p,H}}\,H M_+^{H-1}\varepsilon.
\]
Every singular value changes by at most this bound.
\end{proposition}

\begin{proof}
Telescoping a product of \(q\le H\) factors gives
\(\|\widehat A_w-A_w\|_2\le qM_+^{q-1}\varepsilon\).
The corresponding Frobenius norm is at most \(\sqrt n\) times this
quantity. Sum the squared bounds over the columns, use
\(\|\cdot\|_2\le\|\cdot\|_F\), and apply the singular-value
perturbation inequality.
\uses{def:lag_words_weight}
\end{proof}

\begin{remark}[Exact relations and estimated relations]
\label{rem:approximate_algebraic_grammar}
The kernel of \(\mathsf V_H(A)\) is the truncated relation space in the
chosen word basis. Exact rank can change when a singular value reaches
zero. In addition, dimensions of intersections of relation spaces can
change discontinuously even when their individual dimensions stay fixed.
Thus exact relation loss is not a continuous empirical score.

A declared singular-value tolerance and word scaling define an approximate
relation space. Its dimension is unchanged by perturbations smaller than
the distance of every singular value from that tolerance. Stability of the
selected directions additionally requires separation of the selected and
unselected singular values. Principal angles between the resulting relation
spaces provide a continuous comparison when their dimensions and gaps remain
fixed. The tolerance, scaling, horizon, and uncertainty procedure belong to
the analysis specification.
\end{remark}

When only the realized span is of interest, one can generate products
recursively and retain a numerical basis rather than enumerate all words. This
computation uses the same rank tolerance. Once the realized algebra fills
\(M_n(\R)\), its dimension no longer distinguishes different fits, and more
detailed information can be sought in the truncated spaces, approximate
relations and response operators.

\subsection{Exterior and Clifford geometry of channel-delay space}
\label{ssec:clifford_delay_space}

The preceding constructions concern the propagation of individual vectors and
the spaces they generate. We now examine how the linear independence of
several perturbations is preserved under propagation. The exterior algebra is
naturally suited to this question, since the wedge product of a collection of
vectors vanishes precisely when they are linearly dependent.

Let \(E=\R^{pn}\). A positive definite matrix \(G\) defines
\(g(u,v)=u^\top Gv\). The induced inner product on exterior powers is
specified on decomposable elements by
\[
 \left\langle u_1\wedge\cdots\wedge u_q,
 v_1\wedge\cdots\wedge v_q\right\rangle_G
 =\det\big(g(u_a,v_b)\big)_{a,b=1}^{q}.
\]
A nonzero decomposable \(q\)-vector is called a blade. It represents
an oriented \(q\)-dimensional subspace together with a volume scale.
An arbitrary exterior vector need not be decomposable.

\begin{definition}[Clifford algebra]
\label{def:channel_delay_clifford_algebra}
\uses{}
Let \(T(E)=\bigoplus_{q\ge0}E^{\otimes q}\) be the tensor algebra.
The Clifford algebra is
\[
 \Cl(E,G)
 =T(E)/\left\langle
 u\otimes v+v\otimes u-2g(u,v)1
 \mid u,v\in E
 \right\rangle.
\]
For vectors, its geometric product satisfies
\[
 uv=g(u,v)+u\wedge v.
\]
Its underlying vector space identifies with
\(\bigoplus_{q=0}^{pn}\bigwedge^qE\), of dimension \(2^{pn}\).
\end{definition}

The exterior grading of the underlying vector space and the Clifford product
serve different purposes in our construction. The former organizes propagation
according to the dimension of the transmitted elements, while the latter,
which can mix grades, will be used to compare the right and left spectral
subspaces.

For the numerical formulas below, the declared scaled coordinates carry
the Euclidean metric \(G=I_{pn}\). A different metric is handled by
working in orthonormal coordinates for that metric. For example, the
singular values of an endomorphism \(L\) in metric \(G\) are those of
\(G^{1/2}LG^{-1/2}\). For a map between two metric spaces, the
corresponding matrix is \(G_{\mathrm{out}}^{1/2}LG_{\mathrm{in}}^{-1/2}\).
When a space is complexified, norms and adjoints use its Hermitian inner
product.

\begin{definition}[Memory-fiber blades]
\label{def:memory_fiber_blades}
\uses{def:channel_delay_clifford_algebra}
Let \(e_{i,\ell}\) denote the coordinate vector for channel \(i\) and
delay block \(\ell\). Define
\[
 \mathfrak f_i=e_{i,1}\wedge\cdots\wedge e_{i,p},
 \qquad
 \mathfrak f_S=\bigwedge_{i\in S}\mathfrak f_i,
\]
using a fixed increasing channel order.
\end{definition}

The memory-fiber blade represents the space of possible perturbations of the
retained history of a channel. Its propagation describes the joint response to
independent perturbations of those coordinates. A particular recorded history
\(X_t\), by contrast, is represented by a single vector in \(E\).

\begin{definition}[Exterior action]
\label{def:companion_outermorphism}
\uses{}
For a linear map \(L:E\to F\) between finite-dimensional
vector spaces, define
\[
  (\bigwedge^qL)(u_1\wedge\cdots\wedge u_q)
  =
  Lu_1\wedge\cdots\wedge Lu_q.
\]
This defines a linear map
\(\bigwedge^qL:\bigwedge^qE\to\bigwedge^qF\).
Its extension over all grades is the exterior outermorphism
induced by \(L\).
\end{definition}

\begin{proposition}[Functoriality and the Clifford restriction]
\label{prop:outermorphism_functoriality}
\uses{def:exact_transition_operator,
  def:channel_delay_clifford_algebra,
  def:companion_outermorphism}
For composable linear maps,
\[
 \bigwedge^q(L_2L_1)
 =(\bigwedge^qL_2)(\bigwedge^qL_1).
\]
Consequently,
\[
 \bigwedge^q\Phi_{\mathbf A}(t_0,h)
 =(\bigwedge^q\mathbf A_{t_0+h-1})\cdots
   (\bigwedge^q\mathbf A_{t_0}).
\]
An endomorphism \(L\) extends to a unital homomorphism of
\(\Cl(E,G)\) through its action on vectors if and only if
\(L^\top GL=G\).
\end{proposition}

\begin{proof}
The first identity follows by applying both sides to a decomposable vector,
and such vectors span exterior space. Iteration gives the transition
identity. A Clifford homomorphism must preserve
\(uv+vu=2g(u,v)1\), and therefore must satisfy
\(g(Lu,Lv)=g(u,v)\). Conversely, that equality preserves the defining
relations and induces a homomorphism of the quotient tensor algebra.
\uses{def:channel_delay_clifford_algebra, def:companion_outermorphism}
\end{proof}

The two assertions explain the respective roles of the exterior and Clifford
constructions. Since companion evolution generally changes lengths and angles,
it need not preserve the Clifford product, but its exterior action composes
exactly. The same exterior composition rule applies to the coarse comparison
\(\Psi_{\mathbf A}(k,m)\), with the window-indexed meaning specified in
\Cref{ssec:across_window_transition_operators}.

\begin{theorem}[Exterior spectral and singular-value laws]
\label{thm:exterior_spectral_singular_laws}
\uses{def:spectral_radius, def:companion_outermorphism}
Let \(L\) act on a \(d\)-dimensional space, and let \(1\le q\le d\).
The eigenvalues of \(\bigwedge^qL\), with algebraic multiplicities,
are
\[
 \lambda_{i_1}(L)\cdots\lambda_{i_q}(L),
 \qquad 1\le i_1<\cdots<i_q\le d.
\]
Its singular values are the corresponding products of singular values of
\(L\). In particular, if both lists are arranged in decreasing modulus
or magnitude,
\[
 \rho(\bigwedge^qL)=\prod_{a=1}^{q}|\lambda_a(L)|,
 \qquad
 \|\bigwedge^qL\|_2=\prod_{a=1}^{q}\sigma_a(L).
\]
\end{theorem}

\begin{proof}
Triangularize \(L\) over \(\C\). Its exterior matrix is
triangular with diagonal entries given by products of distinct diagonal
positions. For singular values, apply exterior powers to an SVD. The
exterior powers of the unitary factors remain unitary, and the diagonal
factor contains all products of \(q\) singular values.
\uses{def:companion_outermorphism, prop:outermorphism_functoriality}
\end{proof}

\begin{corollary}[Stability by exterior grade]
\label{cor:exterior_stability_hierarchy}
\uses{def:spectral_radius, def:companion_outermorphism}
Let \(1\le q\le pn\). If \(\mathbf A\) is Schur stable,
then \(\Lambda^q\mathbf A\) is Schur stable.
More generally, \(\Lambda^q\mathbf A\) is Schur stable
if and only if
\[
  \prod_{a=1}^{q}|\lambda_a(\mathbf A)|<1,
\]
where the eigenvalues are ordered by nonincreasing modulus.
\end{corollary}

\begin{proof}
Apply the spectral-radius criterion to
\Cref{thm:exterior_spectral_singular_laws}.
\uses{prop:schur_stability, thm:exterior_spectral_singular_laws}
\end{proof}

The eigenvalue products describe the asymptotic evolution of volumes under a
frozen operator. Over a finite interval, the largest possible volume gain is
instead given by the product of the leading singular values of the transition.
In particular, even in a Schur-stable network some initial subspaces can
undergo transient volume expansion.

\begin{definition}[Blade gain]
\label{def:finite_horizon_blade_gain}
\uses{def:exact_transition_operator, def:companion_outermorphism}
For a nonzero \(q\)-blade \(U\), define
\[
 \Gamma_q(h,U)
 =\frac{\|(\bigwedge^q\mathbf A^h)U\|_2}{\|U\|_2}.
\]
Across windows, replace \(\mathbf A^h\) by
\(\Phi_{\mathbf A}(t_0,h)\).
\end{definition}

\begin{proposition}[Volume and rank]
\label{prop:blade_gain_rank_collapse}
\uses{def:companion_outermorphism}
For \(U=u_1\wedge\cdots\wedge u_q\) and a linear map \(L\),
\[
 \|(\bigwedge^qL)U\|_2^2
 =\det\big((Lu_a)^*(Lu_b)\big)_{a,b=1}^{q}.
\]
The propagated blade vanishes exactly when the images
\(Lu_1,\ldots,Lu_q\) are linearly dependent.
\end{proposition}

\begin{proof}
The norm identity is the defining Gram determinant of the induced inner
product. A Gram determinant vanishes exactly when its vectors are linearly
dependent.
\uses{}
\end{proof}

If \(L\) is invertible, a nonzero blade cannot collapse exactly. For
the companion operator,
\[
 \det\mathbf A=(-1)^{n(p-1)}\det A_p.
\]
Thus invertible \(A_p\) excludes exact collapse under finite powers on
the full delay space. Collapse can still occur after target projection,
and near-collapse can be quantified by small singular values. The latter
requires a declared scale and numerical tolerance.

\begin{proposition}[Polar separation]
\label{prop:polar_exterior_separation}
\uses{def:companion_outermorphism}
For a real square map \(L\), choose a polar decomposition
\(L=US\), where \(U\) is orthogonal and
\(S=(L^\top L)^{1/2}\). Then
\[
 \|(\bigwedge^qL)Y\|_2=\|(\bigwedge^qS)Y\|_2.
\]
\end{proposition}

\begin{proof}
Functoriality gives \(\bigwedge^qL=(\bigwedge^qU)(\bigwedge^qS)\),
and \(\bigwedge^qU\) is an isometry.
\uses{prop:outermorphism_functoriality}
\end{proof}

The polar decomposition separates the change of orientation from the change of
lengths and volumes at a given horizon. For singular \(L\) the orthogonal
factor can be nonunique. In studying several successive transitions, it is the
polar decomposition of their product that yields the stretching factor, since
in general the stretching factor of \(L^h\) is not \(S^h\).

\subsection{Directed interactions as bivectors}
\label{ssec:directed_interaction_bivector}

We would like to represent the directed lag interactions by a bivector while
retaining the information in the update block. The expression
\(\sum_{i,j}A_{ij}e_i\wedge e_j\) retains only the antisymmetric part of a
matrix and loses its diagonal entries. The remedy is to distinguish the target
and source spaces, and to place the different delay coordinates in the latter.

\begin{definition}[Doubled interaction space]
\label{def:doubled_interaction_space}
\uses{def:companion_admissible_estimator}
Let
\[
 \mathcal D=E_{\mathrm{tar}}\oplus E_{\mathrm{src}},
 \qquad E_{\mathrm{tar}}\cong\R^n,
 \qquad E_{\mathrm{src}}\cong\R^{pn},
\]
with orthonormal bases \(\tau_i\) and \(\sigma_{j,\ell}\).
The two summands are orthogonal. For the update block
\(B=[A_1\ \cdots\ A_p]\), define
\[
 \mathcal B(B)
 =\sum_{\ell=1}^{p}\sum_{i,j=1}^{n}
 (A_\ell)_{ij}\,\tau_i\wedge\sigma_{j,\ell}.
\]
\end{definition}

\begin{theorem}[Faithful encoding and row-column contractions]
\label{thm:interaction_bivector_isometry}
\uses{def:doubled_interaction_space}
The map \(B\mapsto\mathcal B(B)\) is a linear isometry from update
blocks with the Frobenius norm onto the cross-bivector subspace. In
particular,
\[
 \|\mathcal B(B)\|_2^2
 =\|B\|_F^2=\sum_{\ell=1}^{p}\|A_\ell\|_F^2.
\]
Using the left contraction
\(u\mathbin{\lrcorner}(v\wedge w)
=\langle u,v\rangle w-\langle u,w\rangle v\),
\[
 \tau_i\mathbin{\lrcorner}\mathcal B(B)
 =\sum_{\ell,j}(A_\ell)_{ij}\sigma_{j,\ell},
\]
\[
 -\sigma_{j,\ell}\mathbin{\lrcorner}\mathcal B(B)
 =\sum_i(A_\ell)_{ij}\tau_i.
\]
\end{theorem}

\begin{proof}
The cross-bivectors \(\tau_i\wedge\sigma_{j,\ell}\) are
orthonormal and have independent coefficients. The contraction formulas
follow by contracting each basis term.
\uses{def:doubled_interaction_space}
\end{proof}

For amplitude weights \(\beta_\ell\ge0\), define
\(\mathcal B_\beta(B)\) by multiplying the lag-\(\ell\) coefficients
by \(\beta_\ell\). Write
\[
 \mathcal I_i^\beta
 =\tau_i\mathbin{\lrcorner}\mathcal B_\beta(B),
 \qquad
 \mathcal O_{j,\ell}^\beta
 =-\sigma_{j,\ell}\mathbin{\lrcorner}\mathcal B_\beta(B).
\]
Zero weights intentionally discard the corresponding lag information.

\begin{definition}[Euclidean source-sink balance]
\label{def:clifford_source_sink_balance}
\uses{def:doubled_interaction_space}
Define
\[
 \operatorname{CIn}_i^\beta=\|\mathcal I_i^\beta\|_2,
 \qquad
 \operatorname{COut}_i^\beta
 =\left(\sum_{\ell=1}^{p}\|\mathcal O_{i,\ell}^\beta\|_2^2\right)^{1/2}.
\]
For a declared \(\eta\ge0\), put
\[
 \operatorname{CSSI}_i^\beta
 =\frac{\operatorname{CIn}_i^\beta-\operatorname{COut}_i^\beta}
 {\operatorname{CIn}_i^\beta+\operatorname{COut}_i^\beta+\eta},
\]
with value zero when its denominator is zero.
\end{definition}

\begin{corollary}[Coefficient-energy interpretation]
\label{cor:clifford_recovers_energy_source_sink}
\uses{def:clifford_source_sink_balance}
The incoming and outgoing squared strengths are
\[
 (\operatorname{CIn}_i^\beta)^2
 =\sum_{\ell,j}\beta_\ell^2|(A_\ell)_{ij}|^2,
 \qquad
 (\operatorname{COut}_i^\beta)^2
 =\sum_{\ell,j}\beta_\ell^2|(A_\ell)_{ji}|^2.
\]
\end{corollary}

\begin{proof}
Apply orthonormality to the contraction formulas.
\uses{thm:interaction_bivector_isometry}
\end{proof}

The contraction formulas give a Euclidean counterpart to the source-sink
quantities of the preceding section. They use squared coefficient magnitudes
and consequently give more weight to large coefficients than the
absolute-value totals. To realize energy weights \(w_\ell\), one takes
amplitude weights \(\beta_\ell=\sqrt{w_\ell}\). Self-channel contributions can
be omitted by applying the declared diagonal mask before encoding. The
bivector retains the signs of the coefficients, whereas its norm-based
summaries measure their magnitudes.

\begin{proposition}[Separation of external inflow]
\label{prop:external_memory_inflow_blade}
\uses{def:doubled_interaction_space, def:clifford_source_sink_balance}
Let
\(\mathfrak f_i^{\mathrm{src}}
=\sigma_{i,1}\wedge\cdots\wedge\sigma_{i,p}\). Then
\[
 \|\mathcal I_i^\beta\wedge\mathfrak f_i^{\mathrm{src}}\|_2^2
 =\sum_{\ell=1}^{p}\sum_{j\ne i}
 \beta_\ell^2|(A_\ell)_{ij}|^2.
\]
\end{proposition}

\begin{proof}
Terms in the source fiber of channel \(i\) wedge to zero with its top
blade. The remaining basis blades are orthonormal up to sign.
\uses{thm:interaction_bivector_isometry}
\end{proof}

\begin{proposition}[Orthogonal covariance of the encoding]
\label{prop:interaction_bivector_gauge_covariance}
\uses{def:companion_outermorphism, def:doubled_interaction_space}
For orthogonal maps \(U\) and \(V\) on the target and source spaces,
respectively,
\[
 \mathcal B(UBV^\top)
 =\bigwedge^2(U\oplus V)\,\mathcal B(B).
\]
\end{proposition}

\begin{proof}
Expand each transformed target and source basis vector in the definition
of the bivector. Its coefficients are those of \(UBV^\top\).
\uses{def:doubled_interaction_space}
\end{proof}

This is covariance of a matrix encoding. Independent source and target
basis changes need not preserve the companion realization. A common
invertible channel change \(x'=Sx\) instead transforms every lag by
\(A_\ell'=SA_\ell S^{-1}\), with delay change
\(I_p\otimes S\). Spectra and algebraic relations are preserved under
this simultaneous similarity. Channel scores, Euclidean gains, and graph
supports generally change unless their coordinates and metrics are
transformed consistently. A rank-reducing reference change is not an
invertible similarity.

\subsection{Frequency response, resonance, and residual input}
\label{ssec:frequency_clifford_symbol}

For angular frequency \(\omega\) in radians per sample, define
\[
 L_A(\omega)=\sum_{\ell=1}^{p}e^{-\mathrm i\omega\ell}A_\ell.
\]
The associated physical frequency is \(\omega/(2\pi\Delta t)\).
Unlike the doubled lag-space encoding, this expression sums lag
contributions after assigning their frequency-dependent phases.

\begin{definition}[Frequency interaction bivector]
\label{def:frequency_interaction_bivector}
\uses{def:varp}
On orthogonal target and source copies of \(\R^n\), with bases
\(\tau_i\) and \(\varsigma_j\), define the complex bivector
\[
 \mathcal B_A(\omega)
 =\sum_{i,j}(L_A(\omega))_{ij}\tau_i\wedge\varsigma_j.
\]
\end{definition}

\begin{proposition}[Frequency energy identity]
\label{prop:frequency_bivector_parseval}
\uses{def:frequency_interaction_bivector}
With the Hermitian norm on the complex exterior space,
\[
 \|\mathcal B_A(\omega)\|_2^2=\|L_A(\omega)\|_F^2,
 \qquad
 \frac1{2\pi}\int_{-\pi}^{\pi}\|L_A(\omega)\|_F^2\,d\omega
 =\sum_{\ell=1}^{p}\|A_\ell\|_F^2.
\]
\end{proposition}

\begin{proof}
Orthonormality gives the first identity. In the integral, cross terms at
distinct lags vanish because the functions \(e^{-\mathrm i\omega\ell}\)
are orthogonal on \([-\pi,\pi]\).
\uses{}
\end{proof}

The symbol \(L_A\) combines the lag interactions at a given frequency. To pass
from these interactions to the response to an input, one must account for
their repeated action through the recurrence. This leads to the inverse
feedback operator in the following proposition.

\begin{proposition}[Impulse, frequency, and resolvent correspondence]
\label{prop:frequency_resolvent_bridge}
\uses{def:companion,
  def:spectral_radius,
  def:current_channel_projection,
  thm:noncommutative_word_expansion}
Suppose \(\rho(\mathbf A)<1\). Then
\[
 H_A(\omega)
 =\left(I_n-L_A(\omega)\right)^{-1}
 =\sum_{h=0}^{\infty}F_he^{-\mathrm i\omega h},
\]
and
\[
 H_A(\omega)
 =e^{\mathrm i\omega}\Pi_1
 (e^{\mathrm i\omega}I_{pn}-\mathbf A)^{-1}\mathcal J_1.
\]
In particular,
\[
 \|H_A(\omega)\|_2
 =\frac1{\sigma_{\min}(I_n-L_A(\omega))}
 \le\|(e^{\mathrm i\omega}I_{pn}-\mathbf A)^{-1}\|_2.
\]
\end{proposition}

\begin{proof}
Schur stability makes the impulse series absolutely convergent on the
unit circle. Substitute \(z=e^{-\mathrm i\omega}\) into
\Cref{prop:var_response_generating_function} and
\(\lambda=e^{\mathrm i\omega}\) into
\Cref{thm:companion_polynomial_resolvent}. The norm identity follows
from the smallest singular value of an invertible matrix. The injection
and projection have norm one, giving the inequality.
\uses{cor:intrinsic_forced_stability,
  thm:companion_polynomial_resolvent,
  prop:var_response_generating_function}
\end{proof}

Resonance arises when \(I_n-L_A(\omega)\) is close to singular, rather than
merely when the interaction symbol has large norm. The projected resolvent
identity also relates resonance to the fragility constructions of the
preceding section. The full resolvent describes amplification in delay space,
while the projected resolvent retains the gain seen through the
current-channel input and output coordinates.

We next relate the deterministic response to the spectrum of a stochastic
EEG model. Suppose the frozen stable model is driven by zero-mean temporally
white residual input with covariance
\(\Sigma_\varepsilon\). With the convention that lag-zero covariance is
the integral of the spectral density divided by \(2\pi\),
\[
 S_x(\omega)
 =H_A(\omega)\Sigma_\varepsilon H_A(\omega)^*,
 \qquad
 \operatorname{Cov}(x_t)
 =\sum_{h=0}^{\infty}F_h\Sigma_\varepsilon F_h^*.
\]
These identities follow by writing
\(x_t=\sum_{h\ge0}F_h\varepsilon_{t-h}\) and using the vanishing
cross-covariances of the residuals \cite{lutkepohl}. For stationary
colored input, its spectral density replaces
\(\Sigma_\varepsilon\). In applications the temporal dependence of the residuals informs the choice
between these two spectral descriptions.

An increase in EEG power is thus consistent with two different changes in the
fitted model, namely a greater amplification of input by the network and an
increase in the intensity of the residual input itself. The transfer operator
and residual spectrum furnish separate quantities with which to examine these
possibilities during the evolution of a seizure.

\begin{example}[Oscillatory memory with commuting lag operators]
\label{ex:scalar_oscillatory_memory}
For a scalar VAR(2), let
\[
 A_1=2a\cos\theta,
 \qquad A_2=-a^2,
 \qquad 0<a<1,
 \qquad 0<\theta<\pi.
\]
Its companion eigenvalues are \(ae^{\pm\mathrm i\theta}\), and
\[
 H_A(\omega)
 =\frac1{
 (1-ae^{-\mathrm i(\omega-\theta)})
 (1-ae^{-\mathrm i(\omega+\theta)})}.
\]
At fixed \(\theta\), the response near \(\omega=\theta\) becomes
large as \(a\) approaches one. Every commutator is nevertheless zero,
and the realized channel algebra has dimension one. Oscillatory memory and
strong frequency response do not require noncommutative lag interactions.
\end{example}

\subsection{Exterior responses and propagation minors}
\label{ssec:algebra_clifford_bridges}

We return to the word expansion of the response, now asking how different
histories contribute to the simultaneous propagation of several directions.
The distinction between the exterior power of a sum and the sum of its
exterior powers is essential here.

\begin{proposition}[Exterior representation of a word monoid]
\label{prop:word_semigroup_exterior_representation}
\uses{def:lag_words_weight, def:companion_outermorphism}
For \(1\le q\le n\), the map
\[
 \Theta_q(w)=\bigwedge^qA_w,
\]
is multiplicative under word concatenation. For \(q>1\), the operation
\(L\mapsto\bigwedge^qL\) is generally not additive, so this
construction does not by linear extension reproduce the exterior power of
a sum of word operators.
\end{proposition}

\begin{proof}
Functoriality gives multiplicativity. For \(q>1\), taking \(L_1=L_2=I_n\)
gives \(\bigwedge^q(L_1+L_2)=2^qI\), whereas
\(\bigwedge^qL_1+\bigwedge^qL_2=2I\).
\uses{prop:outermorphism_functoriality}
\end{proof}

\begin{theorem}[Mixed-history exterior expansion]
\label{thm:multiword_exterior_expansion}
\uses{def:current_channel_projection,
  thm:noncommutative_word_expansion,
  def:companion_outermorphism}
For \(U=u_1\wedge\cdots\wedge u_q\in\bigwedge^q\R^n\),
\[
 (\bigwedge^qF_h)U
 =(\bigwedge^q\Pi_1)(\bigwedge^q\mathbf A)^h
   (\bigwedge^q\mathcal J_1)U,
\]
and
\[
 (\bigwedge^qF_h)U
 =\sum_{\substack{\wt(w_1)=h,\ldots,\wt(w_q)=h}}
 A_{w_1}u_1\wedge\cdots\wedge A_{w_q}u_q.
\]
\end{theorem}

\begin{proof}
The first identity is functoriality applied to
\(F_h=\Pi_1\mathbf A^h\mathcal J_1\). Expand each \(F_hu_a\)
by the word theorem and use multilinearity of the wedge product.
\uses{thm:noncommutative_word_expansion, prop:outermorphism_functoriality}
\end{proof}

\begin{remark}[Why mixed histories matter]
\label{rem:mixed_history_exterior}
Different initial directions can propagate along different lag histories.
Their joint volume includes these mixed choices. Keeping only
\(\sum_w\bigwedge^qA_w\) would omit them and would generally give the
wrong response.
\end{remark}

\begin{theorem}[Propagation minors]
\label{thm:exterior_coordinates_propagation_minors}
\uses{def:companion_outermorphism}
For ordered coordinate sets \(I,J\subseteq\{1,\ldots,n\}\) of
size \(q\), the \((I,J)\) entry of \(\bigwedge^qF_h\) is
\[
 \det F_h[I,J].
\]
The same statement holds for any rectangular source-target response map,
with the corresponding input and output exterior bases.
\end{theorem}

\begin{proof}
Expand \(F_he_{j_1}\wedge\cdots\wedge F_he_{j_q}\) in the coordinate
wedge basis. Alternation gives the determinant as the coefficient of
\(e_{i_1}\wedge\cdots\wedge e_{i_q}\).
\uses{def:companion_outermorphism}
\end{proof}

\begin{theorem}[Exterior dimension of a source-generated space]
\label{thm:source_module_dimension_wedge}
\uses{def:lag_submodule_source_space}
For \(r=\dim\mathcal R_{S,H}\),
\[
 r=\max\{q\mid v_1\wedge\cdots\wedge v_q\ne0,
 \ v_a=A_{w_a}e_{i_a},\ i_a\in S,\ \wt(w_a)\le H\},
\]
with maximum zero when \(S\) is empty.
\end{theorem}

\begin{proof}
A wedge is nonzero exactly when its factors are independent. A spanning
set of a finite-dimensional space contains a basis.
\uses{}
\end{proof}

The wedge criterion recovers the dimension of the space generated by
individual lag histories. For an experiment with prescribed inputs, the
corresponding attainable dimension is instead given by the rank of the
reachability Gramian of \Cref{prop:target_reachability_gramian}.

\subsection{Independent response directions and paths through time}
\label{ssec:time_expanded_exterior_paths}

Propagation minors admit a stronger graph interpretation than an arbitrary
sum of walk products. Fix a horizon \(h\ge1\). Form a time-expanded
graph with vertices \((a,t)\), where \(a\) is a companion coordinate
and \(t=0,\ldots,h\). Insert the edge
\[
 (a,t)\longrightarrow(b,t+1),
\]
with weight \(\mathbf A_{ba}\) whenever that entry is nonzero.
The time-expanded graph is acyclic even when the companion graph has cycles.

\begin{theorem}[Disjoint-path expansion of a propagation minor]
\label{thm:time_expanded_disjoint_paths}
\uses{def:exact_transition_operator, thm:noncommutative_word_expansion}
\emergencystretch=1.5em
Let \(J=\{j_1,\ldots,j_q\}\) and
\(I=\{i_1,\ldots,i_q\}\) be ordered current-channel sets. Then
\[
 \det F_h[I,J]
 =\sum_{\mathcal F}\sgn(\pi_{\mathcal F})
   \prod_{a=1}^{q}\wt(\gamma_a),
\]
where \(\mathcal F=(\gamma_1,\ldots,\gamma_q)\) ranges over
vertex-disjoint path families joining \(((j_a,1),0)\) to
\(((i_{\pi_{\mathcal F}(a)},1),h)\). The same identity holds for
exact time-varying transitions when the edges at time \(t\) carry the
entries of \(\mathbf A_{t_0+t}\).
\end{theorem}

\begin{proof}
Expand the determinant and then each response entry into path weights.
For an intersecting family, choose its earliest intersection, resolving
ties by fixed vertex and source orders. Exchange the tails of the selected
two paths. This preserves their total weight and reverses the endpoint
permutation sign. The choice remains unchanged after the exchange, so
the operation is an involution. Intersecting families cancel in pairs,
leaving exactly the stated sum. This is the
Lindstr\"om--Gessel--Viennot argument applied to the time-expanded graph
\cite{gesselViennot1985}.
\uses{thm:words_companion_walks}
\end{proof}

The disjointness in this theorem refers to channel-delay coordinates at
specified times, so two paths may visit the same recorded channel at different
times. A nonzero \(q\)-minor requires a family of \(q\) such disjoint paths.
Even when such families exist, their signed contributions can cancel.

\begin{corollary}[A graph bound on response rank]
\label{cor:temporal_bottleneck_rank}
\uses{def:companion, def:current_channel_projection}
Let \(R=C_T\mathbf A^h\mathcal J_1B_S\), where \(B_S\) injects
distinct source-channel coordinates and \(C_T\) extracts target
coordinates. If a set of \(b\) vertices in the time-expanded graph meets
every source-target path, then
\[
 \rank R\le b.
\]
\end{corollary}

\begin{proof}
A family of \(b+1\) vertex-disjoint source-target paths would require
\(b+1\) distinct vertices of the separating set. No such family exists,
so every \((b+1)\)-minor vanishes by the preceding theorem.
\uses{thm:exterior_coordinates_propagation_minors,
  thm:time_expanded_disjoint_paths}
\end{proof}

The rank bound gives a precise meaning to a temporal bottleneck in
propagation. Numerous paths can connect source and target regions, and their
combined gain can be large, while only a few independent source directions
reach the target. The bottleneck depends on the horizon and on the retained
delays, features that a static channel graph can obscure. For a thresholded
model the same result concerns its own time-expanded graph and response
operator.

\subsection{Spectral blades, localization, and obliqueness}
\label{ssec:spectral_blades_plucker}

Let \(\Sigma\) be a nonempty isolated spectral cluster of
\(\mathbf A\), and let
\[
 P=P_\Sigma(\mathbf A),
 \qquad r=\rank P,
 \qquad
 \mathcal U_R=\ran P,
 \qquad \mathcal U_L=\ran P^*.
\]
These are the right and left spectral subspaces used earlier. Complex
exterior spaces accommodate arbitrary clusters. For real geometric
interpretations, the cluster is closed under complex conjugation.

\begin{definition}[Right and left spectral blades]
\label{def:right_left_spectral_blades}
\uses{def:riesz_spectral_projector, def:channel_delay_clifford_algebra}
For bases \(u_1,\ldots,u_r\) and \(v_1,\ldots,v_r\) of
\(\mathcal U_R\) and \(\mathcal U_L\), define
\[
 \mathfrak b_R=u_1\wedge\cdots\wedge u_r,
 \qquad
 \mathfrak b_L=v_1\wedge\cdots\wedge v_r.
\]
Their projective classes represent the subspaces independently of the
chosen bases. Over the reals, quotienting only by positive scalars retains
orientation. Quotienting by all nonzero scalars forgets it.
\end{definition}

\begin{theorem}[Spectral-cluster determinant mode]
\label{thm:spectral_cluster_blade_mode}
\uses{def:riesz_spectral_projector,
  def:companion_outermorphism,
  def:right_left_spectral_blades}
The spectral blades satisfy
\[
 (\bigwedge^r\mathbf A)\mathfrak b_R
 =\left(\prod_{\lambda\in\Sigma}\lambda^{m_\lambda}\right)
   \mathfrak b_R,
\]
\[
 (\bigwedge^r\mathbf A^*)\mathfrak b_L
 =\left(\prod_{\lambda\in\Sigma}\overline\lambda^{\,m_\lambda}\right)
   \mathfrak b_L,
\]
where \(m_\lambda\) denotes algebraic multiplicity in the cluster.
\end{theorem}

\begin{proof}
The Riesz projector commutes with \(\mathbf A\), so its range is
invariant. The top exterior action on that \(r\)-dimensional range is
multiplication by the determinant of the restriction. That determinant
is the product of its eigenvalues with algebraic multiplicity. Apply the
same argument to \(\mathbf A^*\).
\uses{prop:riesz_projector_properties, def:companion_outermorphism}
\end{proof}

For a simple nonreal conjugate pair, the corresponding real invariant plane
has exterior multiplier \(|\lambda|^2\), which describes its area scaling. The
argument of the eigenvalue supplies the complementary information concerning
oscillation frequency. When a cluster has determinant zero, its blade is sent
to zero, rather than to another point of the projective exterior space.

Choose orthonormal basis matrices \(Z_R,Z_L\in\C^{d\times r}\)
and let
\[
 Q_R=Z_RZ_R^*,\qquad Q_L=Z_LZ_L^*.
\]
For an ordered coordinate subset \(I\) of size \(r\), define
\(p_I^R=\det Z_R[I,:]\) and \(p_I^L=\det Z_L[I,:]\).

\begin{theorem}[Pl\"ucker marginal identity]
\label{thm:plucker_marginal_identity}
\uses{def:right_left_spectral_blades}
Let \(Z_R\) and \(Z_L\) have orthonormal columns spanning
the right and left spectral subspaces, respectively.
The associated unit spectral blades satisfy
\[
  \sum_{|I|=r}|p_I^R|^2
  =
  \sum_{|I|=r}|p_I^L|^2
  =
  1.
\]
For each coordinate \(a\),
\[
  \sum_{\substack{|I|=r\\a\in I}}|p_I^R|^2
  =
  (Q_R)_{aa},
  \qquad
  \sum_{\substack{|I|=r\\a\in I}}|p_I^L|^2
  =
  (Q_L)_{aa}.
\]
\end{theorem}

\begin{proof}
Cauchy--Binet gives the first identities from
\(Z_R^*Z_R=I_r\) and \(Z_L^*Z_L=I_r\).
For a fixed coordinate \(a\), let \(D_a(t)\)
be diagonal with entry \(t\) at \(a\) and one elsewhere.
Cauchy--Binet expresses
\(\det(Z_R^*D_a(t)Z_R)\) as
\(1+(t-1)\sum_{I\ni a}|p_I^R|^2\).
The determinant lemma instead gives
\(1+(t-1)(Q_R)_{aa}\).
Compare coefficients, and repeat for \(Z_L\).
\uses{}
\end{proof}

The marginals \((Q_R)_{aa}\) sum to \(r\), not to one. Their
probability-normalized versions are therefore
\[
 q_a^R=(Q_R)_{aa}/r,
 \qquad q_a^L=(Q_L)_{aa}/r.
\]
These describe coordinate participation in the two subspaces. They must
be distinguished from the normalized row and column masses of the Riesz
projector, which also depend on its obliqueness.

\begin{proposition}[Obliqueness decomposition]
\label{prop:riesz_projector_obliqueness}
\uses{}
Relative to \(\ran P\oplus(\ran P)^\perp\), every rank-\(r\)
idempotent has the form
\[
 P=\begin{pmatrix}I_r&K\\0&0\end{pmatrix}.
\]
Consequently,
\[
 \|P\|_F^2=r+\|K\|_F^2,
 \qquad
 \operatorname{Obl}(P)=\frac{\|P\|_F^2}{r}-1\ge0.
\]
Equality holds exactly when \(P\) is orthogonal.
\end{proposition}

\begin{proof}
An idempotent is the identity on its range, and every output belongs to
that range. This gives the block form. Taking its Frobenius norm proves
the result.
\uses{}
\end{proof}

The departure of the Riesz projector from an orthogonal projector can be
expressed in terms of the angular separation between its localization and
receptivity subspaces. Recall that the principal angles are determined by the
singular values of the overlap of orthonormal bases \cite{zhuKnyazev2013}.

\begin{theorem}[Spectral angles and projector amplification]
\label{thm:spectral_principal_angle_conditioning}
\uses{def:riesz_spectral_projector,
  def:right_left_spectral_blades,
  prop:riesz_projector_obliqueness}
Let \(Z_R\) and \(Z_L\) have orthonormal columns spanning
\(\mathcal U_R\) and \(\mathcal U_L\), respectively.
Let \(\theta_1,\ldots,\theta_r\) be the principal angles
between these subspaces. Then every angle is strictly
less than \(\pi/2\), and
\[
  P=Z_R(Z_L^*Z_R)^{-1}Z_L^*.
\]
The nonzero singular values of \(P\) are the numbers
\(\sec\theta_a\). Hence
\[
  \|P\|_2=\sec\theta_{\max},
  \qquad
  \operatorname{Obl}(P)
  =
  \frac1r\sum_{a=1}^{r}\tan^2\theta_a.
\]
For the associated unit spectral blades,
\[
  |\langle\mathfrak b_L,\mathfrak b_R\rangle|
  =
  \prod_{a=1}^{r}\cos\theta_a,
  \qquad
  \|\bigwedge^rP\|_2
  =
  \frac1{|\langle\mathfrak b_L,\mathfrak b_R\rangle|}.
\]
\end{theorem}

\begin{proof}
The orthogonal complement of \(\mathcal U_L\) is
\(\ker P\), which intersects \(\ran P\) only at zero.
Thus \(Z_L^*Z_R\) is invertible.
The displayed expression for \(P\) is the identity on
\(\mathcal U_R\) and vanishes on \(\ker P\), so it equals \(P\).
Its nonzero singular values are those of
\((Z_L^*Z_R)^{-1}\), because the outer factors are
isometries on their coordinate spaces.
These are the reciprocals of the principal-angle cosines.
The remaining equalities follow from the Frobenius norm,
the exterior singular-value law, and
\(\langle\mathfrak b_L,\mathfrak b_R\rangle
=\det(Z_L^*Z_R)\).
\uses{prop:riesz_projector_properties,
  thm:exterior_spectral_singular_laws,
  prop:riesz_projector_obliqueness}
\end{proof}

For a simple eigenvalue \(\lambda\), the local resolvent expansion is
\[
 (zI-\mathbf A)^{-1}=\frac{P_\lambda}{z-\lambda}+R_0(z),
\]
where \(R_0\) is analytic near \(\lambda\). Therefore
\[
 \lim_{z\to\lambda}|z-\lambda|
 \|(zI-\mathbf A)^{-1}\|_2=\|P_\lambda\|_2.
\]
This gives an exact connection between right-left angular separation and
resolvent amplification near a simple mode. Directionally constrained
fragility and target responses also depend on how their allowed input
and output directions intersect that mode. The allowed directions thus enter alongside the projector norm in the
structured quantities.

\begin{corollary}[A Clifford expression for obliqueness]
\label{cor:clifford_spectral_obliqueness}
\uses{def:channel_delay_clifford_algebra,
  def:right_left_spectral_blades,
  prop:riesz_projector_obliqueness}
Suppose \(P\) is real, and let \(\mathfrak b_R,\mathfrak b_L\)
be real unit blades of its right and left subspaces. Let a tilde denote
Clifford reversal and \(\langle\cdot\rangle_q\) grade projection.
Then
\[
 \operatorname{Obl}(P)
 =\frac{
 \|\langle\mathfrak b_R\widetilde{\mathfrak b_L}\rangle_2\|_2^2}
 {r\,|\langle\mathfrak b_R\widetilde{\mathfrak b_L}\rangle_0|^2}.
\]
\end{corollary}

\begin{proof}
Choose paired principal vectors and compatible blade orientations.
Their geometric product factors as
\[
 \mathfrak b_R\widetilde{\mathfrak b_L}
 =\prod_a(\cos\theta_a+I_a\sin\theta_a),
\]
where the \(I_a\) for nonzero angles are orthonormal bivectors of
mutually orthogonal principal planes \cite{hitzer2013}.
The scalar part is \(c=\prod_a\cos\theta_a\), and the grade-two
part is \(c\sum_a I_a\tan\theta_a\). Their squared norm ratio is
\(\sum_a\tan^2\theta_a=r\operatorname{Obl}(P)\). Changing either
blade orientation leaves the ratio unchanged.
\uses{thm:spectral_principal_angle_conditioning}
\end{proof}

The geometric product therefore gives a direct expression for a dynamical
quantity. Its scalar and bivector parts measure the angular separation
responsible for amplification by the spectral projector. In this way the
Clifford description connects the geometry of the two spectral subspaces to
the fragility and receptivity constructions of the preceding section.

\begin{proposition}[Normalized spectral mass decomposition]
\label{prop:riesz_mass_plucker_decomposition}
\uses{def:spectral_state_receptivity_masses,
  thm:plucker_marginal_identity,
  prop:riesz_projector_obliqueness}
Let
\[
 D_R=PP^*-Q_R,
 \qquad D_L=P^*P-Q_L.
\]
Both are positive semidefinite, with trace
\(r\operatorname{Obl}(P)\). The earlier state and receptivity masses,
written for a single delay coordinate \(a\), satisfy
\[
 s_a=\frac{(Q_R)_{aa}+(D_R)_{aa}}
 {r(1+\operatorname{Obl}(P))},
 \qquad
 r_a=\frac{(Q_L)_{aa}+(D_L)_{aa}}
 {r(1+\operatorname{Obl}(P))}.
\]
If \(\operatorname{Obl}(P)>0\), each is a convex combination of its
normalized Pl\"ucker marginal and a normalized nonnegative excess mass.
For example,
\[
 s_a=\frac{q_a^R}{1+\operatorname{Obl}(P)}
 +\frac{\operatorname{Obl}(P)}{1+\operatorname{Obl}(P)}
   \frac{(D_R)_{aa}}{r\operatorname{Obl}(P)}.
\]
\end{proposition}

\begin{proof}
In the block form of \Cref{prop:riesz_projector_obliqueness},
\(PP^*-Q_R\) is \(KK^*\) on the range and zero on its orthogonal
complement. Apply the same argument to \(P^*\) for \(D_L\).
The trace and normalized identities follow directly.
\uses{thm:plucker_marginal_identity, prop:riesz_projector_obliqueness}
\end{proof}

For an orthogonal projector, \(s_a=q_a^R\) and \(r_a=q_a^L\). Remarkably,
these identities also hold for rank one even when the projector is oblique.
The normalized spatial profiles can therefore coincide with the corresponding
subspace marginals while the projector norm is large. This gives a reason to
examine the localization and receptivity profiles together with a measure of
spectral amplification such as \(\|P\|_2\).

\subsection{Target volumes, amplitude, and effective response dimension}
\label{ssec:clifford_target_continuity}

The propagation of several independent directions can be examined on a
selected target, for instance a group of channels involved in seizure onset or
subsequent spread. We first measure their joint volume and then introduce
quantities separating directional concentration from overall amplitude.

\begin{definition}[Exterior target energy]
\label{def:exterior_target_energy}
\uses{def:companion_outermorphism}
Let \(P_{e,Q}\) be the target coordinate projection defined earlier.
For \(Y\in\bigwedge^q\R^{pn}\), define
\[
 \mathcal E_{e,Q}^{(q)}(Y)
 =\|(\bigwedge^qP_{e,Q})Y\|_2^2.
\]
For a unit initial blade \(U\), its horizon-\(h\) target energy is
\[
 \mathcal E_{e,Q}^{(q)}((\bigwedge^q\mathbf A^h)U).
\]
\end{definition}

For a decomposable \(Y\), the target energy is the squared volume of its
projected blade. Grade one measures squared response amplitude and grade two
measures squared area. Grades above the dimension of the target vanish.
Throughout, energy in this construction refers to the squared geometric norm
in the declared signal coordinates.

To distinguish a change in amplitude from a change in the relative directions
of the responses, it is useful to remove their dependence on scale. Indeed,
multiplying an operator by \(c\) multiplies its grade-\(q\) energy by
\(|c|^{2q}\). This motivates the following normalization.

\begin{proposition}[Amplitude-independent alignment of selected responses]
\label{prop:normalized_blade_alignment}
\uses{}
For nonzero response vectors \(y_1,\ldots,y_q\), put
\[
 \mathcal A(y_1,\ldots,y_q)
 =\frac{\|y_1\wedge\cdots\wedge y_q\|_2}
 {\prod_{a=1}^{q}\|y_a\|_2}.
\]
Then \(0\le\mathcal A\le1\). It is unchanged by rescaling individual
vectors by nonzero scalars and vanishes exactly when they are dependent.
For \(q=2\) in a real space, it is the absolute sine of their angle.
\end{proposition}

\begin{proof}
The squared ratio is the determinant of the Gram matrix of the normalized
vectors. Hadamard's inequality bounds it by one. Dependence and the
two-vector formula follow from the Gram determinant.
\uses{prop:blade_gain_rank_collapse}
\end{proof}

The alignment statistic measures the geometry of the selected responses
independently of their individual amplitudes. If one of them vanishes, its
zero amplitude is recorded separately and the angular statistic is left
undefined. The resulting description of response alignment can be examined
alongside measures of synchrony of the recorded signals.

For a basis-independent summary of a declared input-output experiment,
let \(R\ne0\) be its response matrix. It may represent a single initial
perturbation at a chosen horizon or the endpoint response to an input
sequence. The choice must be stated. Let \(\sigma_1,\ldots,\sigma_s\)
be its nonzero singular values, and put
\[
 T_R=\|R\|_F^2,
 \qquad
 r_{\mathrm{eff}}(R)
 =\frac{T_R^2}{\tr((R^*R)^2)}.
\]

\begin{theorem}[Exterior energy and effective response dimension]
\label{thm:exterior_effective_dimension}
\uses{def:companion_outermorphism}
For every admissible \(q\),
\[
 \|\bigwedge^qR\|_F^2
 =\sum_{i_1<\cdots<i_q}
   \sigma_{i_1}^2\cdots\sigma_{i_q}^2.
\]
In particular,
\[
 \eta_2(R)
 =\frac{2\|\bigwedge^2R\|_F^2}{\|R\|_F^4}
 =1-\frac1{r_{\mathrm{eff}}(R)}.
\]
Here \(1\le r_{\mathrm{eff}}(R)\le\rank R\). It equals one exactly
for a rank-one response, and equals the rank when all nonzero singular
values are equal. Both \(\eta_2\) and \(r_{\mathrm{eff}}\) are
invariant under a common nonzero scalar rescaling of \(R\).
\end{theorem}

\begin{proof}
The exterior singular-value law gives the first equality. The identity
\[
 \left(\sum_a\sigma_a^2\right)^2
 =\sum_a\sigma_a^4+2\sum_{a<b}\sigma_a^2\sigma_b^2,
\]
gives the second. The bounds and equality cases follow from
Cauchy--Schwarz applied to the nonzero squared singular values.
\uses{thm:exterior_spectral_singular_laws}
\end{proof}

If the input or output dimension is one, the second exterior power is
understood as the zero map. The normalized quantities remain undefined
at \(R=0\), and can be sensitive to estimation error when the response
norm is very small. A minimum response scale should therefore accompany
their empirical use.

The pair \((T_R,r_{\mathrm{eff}}(R))\) provides a useful description of
propagation. The first quantity measures total squared gain, while the second
measures the extent to which that gain is distributed over independent
directions. A large gain with effective dimension near one describes a
dominant response pattern that may extend over many channels. A larger
effective dimension at comparable gain describes several comparably
transmitted patterns. This distinction motivates the comparison of amplitude
and effective response dimension during the spatial recruitment accompanying a
seizure.

\begin{example}[Transient amplification with shrinking area]
\label{ex:transient_amplification_shrinking_area}
For a VAR(1), take
\[
 \mathbf A=\begin{pmatrix}a&K\\0&a\end{pmatrix},
 \qquad 0<a<1.
\]
For \(h\ge1\),
\[
 \mathbf A^h
 =\begin{pmatrix}a^h&hKa^{h-1}\\0&a^h\end{pmatrix},
 \qquad
 \|\bigwedge^2\mathbf A^h\|_2=a^{2h}.
\]
Thus sufficiently large \(|K|\) gives substantial finite-horizon
amplification while every area contracts and all trajectories eventually
decay. Large amplitude, asymptotic instability, and expansion in multiple
directions are distinct properties.
\end{example}

\subsection{Counterfactual effects as changes in transmitted histories}
\label{ssec:algebra_geometry_counterfactual}

Let \(\widetilde{\mathbf A}\) be an admissible companion modification
with the same deterministic shifts, and put
\(D=\mathbf A-\widetilde{\mathbf A}\). Noncommutativity gives the
exact difference identity
\[
 \mathbf A^h-\widetilde{\mathbf A}^{h}
 =\sum_{j=0}^{h-1}
   \mathbf A^{h-1-j}D\widetilde{\mathbf A}^{j}.
\]
It follows by telescoping. If the modification deletes selected fitted
edges, the corresponding entrywise difference also equals the signed sum
of original walks that use at least one deleted edge. Walks avoiding all
deleted edges appear identically in both models and cancel in the difference.

The identity helps explain why a large coefficient may have little effect on a
distant target, and why a smaller coefficient can have a substantial effect.
The contribution of a modified edge depends on the histories reaching it, the
subsequent transmission to the target, and the interference with other
histories.

\begin{proposition}[Structured response and volume sensitivity]
\label{prop:structured_volume_sensitivity}
\uses{def:suppressor_restoration_path}
Let \(B_{\mathrm{in}}\in\R^{pn\times m}\) be the
declared input map, and define
\[
  M(\alpha)=\widetilde{\mathbf A}+\alpha D,
  \qquad
  R_h(\alpha)=C_T M(\alpha)^h B_{\mathrm{in}},
  \qquad 0\le\alpha\le1.
\]
For \(h\ge1\),
\[
  R_h'(\alpha)
  =
  C_T\sum_{j=0}^{h-1}
  M(\alpha)^{h-1-j}D M(\alpha)^jB_{\mathrm{in}}.
\]
For any input vector \(u\in\R^m\),
\[
  \frac{d}{d\alpha}\|R_h(\alpha)u\|_2^2
  =
  2\operatorname{Re}\langle
  R_h(\alpha)u,R_h'(\alpha)u\rangle.
\]
For a fixed \(q\)-column input frame
\(U\in\R^{m\times q}\), put
\(Z(\alpha)=R_h(\alpha)U\).
Wherever \(Z(\alpha)\) has full column rank,
\[
  \frac{d}{d\alpha}\log\det(Z^*Z)
  =
  2\operatorname{Re}\tr
  \big((Z^*Z)^{-1}Z^*Z'\big).
\]
\end{proposition}

\begin{proof}
Differentiate the ordered product \(M(\alpha)^h\), changing one
factor at a time. Differentiate the squared norm for the second identity.
For the third, use
\(d\log\det G=\tr(G^{-1}dG)\) with
\(G=Z^*Z\), and combine the two conjugate trace terms.
\uses{}
\end{proof}

The first derivative measures whether restoring a specified interaction
increases or decreases the selected response energy locally. Its sign is
set by the alignment between the response and its change, rather than by
the sign of a coefficient alone. Integrating the derivative over
\([0,1]\) recovers the finite energy difference, which need not have
the sign of the derivative at either endpoint. The same modification can
affect amplitude and multidirectional volume differently.

A negative restoration effect characterizes a suppressor for the prescribed
input, target and horizon. It is particularly interesting to compare effects
at different horizons, since the same restored interaction may alter the
timing, magnitude and dimensional concentration of the response. The effects
of several modified lag blocks need not be additive.

\subsection{Finite-horizon continuity and propagation across windows}
\label{ssec:exterior_continuity_across_windows}

\begin{theorem}[Exterior finite-horizon perturbation bound]
\label{thm:exterior_finite_horizon_lipschitz}
\uses{def:companion_outermorphism}
Let \(L,\widehat L\) act on a common Euclidean space, let
\(h\ge1\), let \(1\le q\le d\), and assume
\(\max\{\|L\|_2,\|\widehat L\|_2\}\le M\) with \(M>0\).
Then
\[
 \|\bigwedge^qL^h-\bigwedge^q\widehat L^{h}\|_2
 \le qhM^{qh-1}\|L-\widehat L\|_2.
\]
\end{theorem}

\begin{proof}
Telescoping gives
\(\|L^h-\widehat L^{h}\|_2
\le hM^{h-1}\|L-\widehat L\|_2\).
For maps \(T,S\), the exterior actions are restrictions of their tensor
powers to the alternating tensor space. Telescoping those powers gives
\[
 \|\bigwedge^qT-\bigwedge^qS\|_2
 \le q\max\{\|T\|_2,\|S\|_2\}^{q-1}\|T-S\|_2.
\]
Take \(T=L^h\) and \(S=\widehat L^{h}\).
\uses{def:companion_outermorphism}
\end{proof}

\begin{corollary}[Continuity of exterior target energy]
\label{cor:exterior_target_energy_continuity}
\uses{def:companion_outermorphism}
Under the same hypotheses, for a unit exterior vector \(Y\) and an
orthogonal target extraction \(C_T\),
\[
 \left|
 \|(\bigwedge^q(C_TL^h))Y\|_2^2
 -\|(\bigwedge^q(C_T\widehat L^h))Y\|_2^2
 \right|
 \le2qhM^{2qh-1}\|L-\widehat L\|_2.
\]
\end{corollary}

\begin{proof}
Both exterior response norms are at most \(M^{qh}\). Use
\(|\|u\|^2-\|v\|^2|\le(\|u\|+\|v\|)\|u-v\|\) and the
preceding theorem.
\uses{thm:exterior_finite_horizon_lipschitz}
\end{proof}

These bounds control the unnormalized exterior responses at a fixed horizon.
The factors involving \(q\) and \(h\) are relevant when selecting a grade
and horizon for comparisons of fitted models. Exact rank and normalization
near a vanishing response require separate consideration. For two sample-level operator sequences with all factor norms
at most \(M>0\), product telescoping gives
\[
 \|\widehat\Phi(t_0,h)-\Phi(t_0,h)\|_2
 \le M^{h-1}\sum_{j=0}^{h-1}
 \|\widehat{\mathbf A}_{t_0+j}-\mathbf A_{t_0+j}\|_2.
\]
Applying the tensor-power bound yields
\[
 \|\bigwedge^q\widehat\Phi-\bigwedge^q\Phi\|_2
 \le qM^{qh-1}\sum_{j=0}^{h-1}
 \|\widehat{\mathbf A}_{t_0+j}-\mathbf A_{t_0+j}\|_2.
\]

For a nonzero exterior transition, define the finite-time volume growth
rate
\[
 \gamma_q(t_0,h)
 =\frac1{h\Delta t}
   \log\|\bigwedge^q\Phi_{\mathbf A}(t_0,h)\|_2
 =\frac1{h\Delta t}\sum_{a=1}^{q}
   \log\sigma_a(\Phi_{\mathbf A}(t_0,h)).
\]
If the exterior transition is zero, the rate is \(-\infty\).
The quantity measures maximal volume growth per unit of physical time
along the specified sequence of fitted operators.

\begin{example}[Growth across individually stable windows]
\label{ex:stable_windows_directional_growth}
Consider two VAR(1) operators
\[
 A=\begin{pmatrix}1/2&1\\0&1/2\end{pmatrix},
 \qquad B=\begin{pmatrix}1/2&0\\1&1/2\end{pmatrix}.
\]
Both are Schur stable. If successive sample transitions alternate between
them, the two-step transition is
\[
 BA=\begin{pmatrix}1/4&1/2\\1/2&5/4\end{pmatrix},
 \qquad
 \rho(BA)=\frac{3+2\sqrt2}{4}>1,
 \qquad \det(BA)=\frac1{16}.
\]
Repeated two-step transitions amplify one direction while contracting
area. For windows containing several transitions, the corresponding exact
blocks are \(B^{r_B}A^{r_A}\), with their actual sample counts.
The example illustrates why windowwise spectra do not determine
across-window propagation.
\end{example}

\subsection{Interpretation for EEG and epilepsy dynamics}
\label{ssec:algebra_geometry_epilepsy_interpretation}

The constructions of this section suggest a number of questions concerning the
evolution of epileptic networks. We discuss some of them below, emphasizing
the mathematical quantities through which they can be investigated.

\subsubsection{Memory and composition.}
The operators \(F_h\) give the combined response of all histories of a given
temporal weight. The lag algebra provides a finer description through their
individual products and relations. It is of interest to examine whether the
relations among lag histories change as the network approaches seizure onset,
and whether changes in the commutator defects accompany changes in
source-target propagation. The scalar oscillatory example shows that resonance
can also arise in a commutative lag algebra. Algebraic dimension, order
dependence and dynamic amplification thus describe complementary features of
finite memory.

\subsubsection{Coupling, input, and dynamic amplification.}
Coefficient magnitudes describe the strength of individual predictive terms.
Transfer functions and finite-horizon singular values describe their combined
action through the network, while the residual covariance describes the
intensity and directions of the input in the stochastic model. Studying these
quantities together offers a way of investigating whether a rise in EEG power
is accompanied primarily by increased network gain, increased input intensity,
or both. The distinction is of particular interest around seizure onset.

\subsubsection{Spatial spread and independent response directions.}
Activity distributed over many recorded channels may correspond to a response
that is nearly rank one, whereas a restricted group of channels may sustain
several independent response directions. The total response gain, spatial
support and effective dimension capture these different features. The path
expansion of propagation minors gives a further insight into their
relationship. A small temporal separating set bounds the number of independent
directions that can be transmitted, and cancellation among disjoint path
families can reduce this dimension further. The location of such bottlenecks
can be studied as a function of the source, target and propagation horizon.

\subsubsection{Localization, receptivity, and mode conditioning.}
The right spectral subspace describes where the selected dynamical modes are
expressed, while the left subspace describes the directions through which they
can be excited. Their principal angles determine the amplification of the
Riesz projector, and the Clifford identity expresses this amplification
through the scalar and bivector parts of the product of their blades. A
strongly localized mode can have quite different receptivity and conditioning
from another with a comparable spatial profile. These observations suggest
studying the spatial distribution and the amplification of selected spectral
modes jointly when examining seizure-related transitions.

\subsubsection{Recruitment and suppressor hypotheses.}
For fixed input and target maps, an increase in gain accompanied by a decrease
in effective dimension describes a response whose gain is becoming
concentrated along fewer patterns. An increase in both quantities instead
describes growing gain distributed more evenly among response directions.
These two possibilities can be examined in relation to the spatial recruitment
and synchrony of seizure activity. Human recordings have shown that large EEG
signals can occur outside territories exhibiting the intense neuronal firing
associated with recruited seizure activity \cite{schevon2012restraint}. It is
thus of interest to examine whether the geometry of propagation adds
information to signal amplitude in characterizing the recruitment of recorded
regions.

The counterfactual constructions provide a complementary perspective. Removing
or restoring selected interactions allows one to distinguish their
contribution to target amplitude from their contribution to the number of
transmitted directions. A pathway may reduce a target response through
interference, timing or redistribution of activity. Its role can be explored
by comparing the effects of the modification across lags, targets and
horizons, with particular attention to interactions that may help maintain the
interictal organization of the network.

\subsubsection{Empirical evaluation.}
For patient-level comparisons, horizons are specified in physical time
together with their sample counts, and input maps, targets, channel scaling,
lag weights, spectral clusters and numerical tolerances are fixed or selected
by declared procedures. Selection using outcome labels takes place within the
training folds. Recordings from the same patient are kept together in
evaluation across patients, with temporal dependence among nearby windows
accounted for.

A natural first comparison is to examine total response gain, effective
response dimension and spectral obliqueness alongside fragility and
source-sink indices during the interictal, preictal and ictal periods.
Relation spaces and commutator defects can then be studied in connection with
the changes in propagation revealed by these quantities. Refitting under
dependent-data resampling or a specified stochastic model provides a means of
assessing uncertainty. Comparisons across preprocessing and reference choices
further inform the selection of quantities for studies of seizure
localization, propagation and surgical outcomes.

The common origin of these constructions in the lag operators is central to
the approach. It allows changes in the composition of interactions, the
magnitude and dimension of their responses, and the orientation of spectral
subspaces to be studied within the same fitted network. The graph
decomposition in the next section complements this description by resolving
the recurrent organization of the companion dynamics and the transmission
between its components.

The computations can be carried out without constructing the full
\(2^{pn}\)-dimensional Clifford algebra or the full exterior matrices.
Responses are obtained by the VAR recurrence or companion products, volumes by
Gram determinants or QR factorizations, and principal angles by singular-value
decompositions of basis overlaps. The path expansions give a combinatorial
interpretation of these computations.

\clearpage

\section{Companion Graphs, Strongly Connected Components, and Operator Decomposition}
\label{sec:graphs}
\label{sec:scc}
\label{sec:block}

The word expansions of the preceding section express propagation in terms
of successive lag interactions. We turn now to the organization of these
interactions into groups of coordinates within which activity can circulate,
and between which it can be transmitted. Two graph representations arise
naturally in this setting. Each lag operator \(A_\ell^{(k)}\)
defines a directed weighted graph on
\[
  V=\{1,\ldots,n\},
\]
while the companion operator \(\mathbf A^{(k)}\) defines a directed
weighted graph on
\[
  \mathcal V=V\times\{1,\ldots,p\}.
\]
The former graphs describe the interactions at individual delays, while
the latter incorporates the displacement of the stored observations from
one delay coordinate to the next.

Our main object of study is the decomposition of the companion graph
into strongly connected components. This decomposition is of interest for
two reasons. It locates the recurrent parts of the network that determine
the spectrum and it gives an ordering of the components through which
perturbations are transmitted. In the study of epilepsy, these two aspects
are particularly worth distinguishing, since the regions in which activity
is sustained or amplified need not coincide with those from which it is
transmitted to other regions. We first recall the relevant graph-theoretic
facts and then develop their consequences for the companion dynamics.

The raw and thresholded constructions are paired with their respective
support graphs,
\[
  \big(
    \mathbf A^{(k)},
    \mathcal G^{(k)}=S_{\mathbf A^{(k)}}
  \big),
  \qquad
  \big(
    \overline{\mathbf A}^{(k)},
    \overline{\mathcal G}^{(k)}
    =S_{\overline{\mathbf A}^{(k)}}
  \big).
\]
It is useful to keep these two pairs in view throughout the section. An
obstruction to propagation obtained from the thresholded graph is an exact
vanishing statement for the thresholded operator. Its counterpart for the
raw operator is a quantitative estimate, which we derive in
\Cref{prop:module_gain_condensation_reachability}.

We work in the declared scaled coordinates, with operator norms induced
by the Euclidean norm. As in the preceding sections, powers of a companion
operator describe evolution with the coefficients of a fixed window held
constant.

\subsection{General finite directed graph theory}
\label{ssec:general_graph_theory}

We recall a few elementary facts about directed graphs in a form suited
to the matrix representation of propagation. The convention throughout
is that a column indexes the source of an interaction and a row its target.

Let
\[
  H=(\mathcal U,\mathcal F),
\]
be a finite directed graph, with vertex set \(\mathcal U\) and edge set
\(\mathcal F\subseteq\mathcal U\times\mathcal U\). We write \(u\to v\)
when \((u,v)\in\mathcal F\). Self-loops are allowed. For a graph associated
with window \(W_k\), we write
\[
  H^{(k)}=(\mathcal U,\mathcal F^{(k)}).
\]

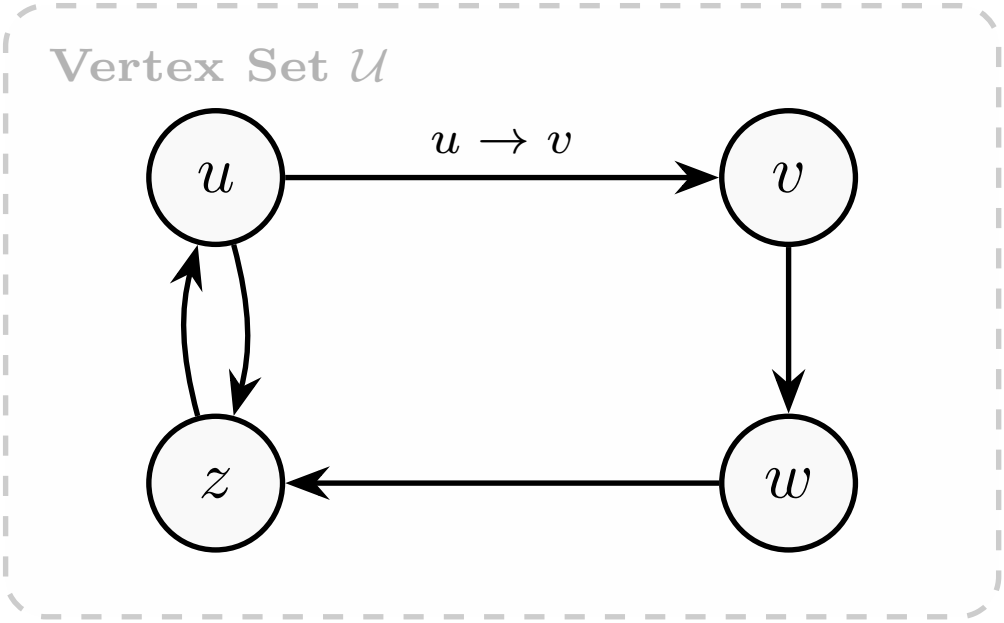
\begin{figure}
\centering
\resizebox{0.4\textwidth}{!}{%
\begin{tikzpicture}[
    >=Stealth,
    vertex/.style={
        circle, draw=black, thick,
        minimum size=7mm, fill=gray!5
    },
    edge/.style={->, thick, black},
    set_boundary/.style={
        draw=gray!40, dashed, thick,
        rounded corners=6pt,
        fill=gray!2, fill opacity=0.3
    }
]
    \filldraw[set_boundary]
    (-0.6, -1.1) rectangle (4.6, 2.1);

    \node[
        anchor=north west,
        font=\scriptsize\bfseries,
        text=gray!60
    ] at (-0.5, 2.0) {Vertex Set \(\mathcal U\)};

    \node[vertex] (u) at (0.5, 1.2) {\(u\)};
    \node[vertex] (v) at (3.5, 1.2) {\(v\)};
    \node[vertex] (w) at (3.5, -0.4) {\(w\)};
    \node[vertex] (z) at (0.5, -0.4) {\(z\)};

    \draw[edge] (u) -- (v)
    node[midway, above, font=\scriptsize] {\(u\to v\)};

    \draw[edge] (v) -- (w);
    \draw[edge] (w) -- (z);
    \draw[edge] (z) to[bend left=15] (u);
    \draw[edge] (u) to[bend left=15] (z);
\end{tikzpicture}%
}
\caption{A finite directed graph \(H^{(k)}\) associated with a fitted
window. The dashed boundary encloses the vertex set \(\mathcal U\).
Each arrow \(u\to v\) represents an ordered pair
\((u,v)\in\mathcal F^{(k)}\).}
\label{fig:general_directed_graph}
\end{figure}

\begin{definition}[Directed walk and reachability]
\label{def:general_walk}
\uses{}
For an integer \(h\ge0\), a length-\(h\) directed walk from \(b\) to
\(a\) is a sequence
\[
  b=v_0\to v_1\to\cdots\to v_h=a.
\]
Vertices and edges may be repeated. A walk of length zero consists of
one vertex, so every vertex is reachable from itself.

The vertex \(a\) is \(h\)-step reachable from \(b\) if such a walk
exists. It is reachable from \(b\) if a walk of some finite length
exists.

A directed path is a walk with no repeated vertices. A directed cycle
is a positive-length closed walk with no repeated vertices except its
common initial and final vertex.
\end{definition}

Deleting closed subwalks from a walk yields a path with the same endpoints.
The distinction between walks and paths matters here because the length
of a walk in the companion graph records the number of sample transitions,
and a return to a coordinate can contribute to the response at a later time.

\begin{figure}
\centering
\begin{tikzpicture}[
    >=Stealth,
    font=\small,
    node_path/.style={
        circle, fill=blue!5, draw=blue!80!black,
        thick, minimum size=10mm, inner sep=0pt
    },
    node_bg/.style={
        circle, fill=gray!5, draw=gray!40,
        thick, minimum size=8mm, inner sep=0pt
    },
    edge_path/.style={
        ->, line width=1.8pt, blue!80!black
    },
    edge_bg/.style={->, thick, gray!40},
    step_label/.style={
        circle, fill=white, draw=blue!80!black,
        thin, inner sep=1.5pt,
        font=\scriptsize\bfseries,
        text=blue!80!black
    }
]
    \node[node_path] (v0) at (0, 0) {\(b=v_0\)};
    \node[node_path] (v1) at (2.5, 1.2) {\(v_1\)};
    \node[node_path] (v2) at (5.0, -0.5) {\(v_2\)};
    \node[node_path] (v3) at (7.5, 1.0) {\(v_3\)};
    \node[node_path] (vh) at (10.0, 0) {\(a=v_4\)};

    \node[node_bg] (u1) at (2.0, -1.8) {\(u\)};
    \node[node_bg] (w1) at (6.5, -2.2) {\(w\)};
    \node[node_bg] (x1) at (-0.5, 2.0) {\(x\)};

    \draw[edge_path] (v0) to[bend left=10]
    node[step_label] {1} (v1);
    \draw[edge_path] (v1) to[bend left=10]
    node[step_label] {2} (v2);
    \draw[edge_path] (v2) to[bend left=10]
    node[step_label] {3} (v3);
    \draw[edge_path] (v3) to[bend left=10]
    node[step_label] {4} (vh);

    \draw[edge_bg] (x1) to[bend left=10] (v0);
    \draw[edge_bg] (u1) to[bend right=10] (v2);
    \draw[edge_bg] (v2) to[bend right=10] (w1);
    \draw[edge_bg] (v1) to[bend left=15] (v3);

    \node[
        draw=gray!40, fill=white,
        rounded corners=4pt, thick,
        inner sep=6pt, align=left
    ] at (5.0, -4.0) {
        \textbf{Walk sequence}\quad
        \(b\to v_1\to v_2\to v_3\to a\)\\[1mm]
        \textbf{Length}\quad
        \(h=4\) directed edges.\\[1mm]
        \textbf{Reachability}\quad
        The displayed sequence makes \(a\) four-step reachable\\
        from \(b\). A shorter route also exists.
    };
\end{tikzpicture}
\caption{The blue edges form a directed walk of length four from
\(b\) to \(a\). The additional edge \(v_1\to v_3\) gives a shorter
route. The vertex \(w\) is reachable from \(b\), while \(u\) is not.
Walk existence at a specified length differs from unrestricted
reachability.}
\label{fig:directed_walk_reachability}
\end{figure}

\begin{definition}[Binary adjacency matrix of a directed graph]
\label{def:general_adjacency_matrix}
\uses{}
After fixing an ordering of \(\mathcal U\), define
\[
  \mathcal A_H\in
  \{0,1\}^{|\mathcal U|\times|\mathcal U|},
\]
by
\[
  (\mathcal A_H)_{ab}
  =
  \mathbf 1\{b\to a\}.
\]
Thus the source indexes the column and the target indexes the row.
\end{definition}

\begin{lemma}[Adjacency powers count directed walks]
\label{lem:supportpow}
\uses{def:general_walk, def:general_adjacency_matrix}
For every integer \(h\ge0\),
\[
  (\mathcal A_H^h)_{ab},
\]
equals the number of length-\(h\) directed walks from \(b\) to \(a\).
\end{lemma}

\begin{proof}
For \(h=0\), the identity matrix counts the unique zero-length walk
from each vertex to itself. For \(h=1\), the assertion is the adjacency
definition.

If the assertion holds for \(h\), then
\[
  (\mathcal A_H^{h+1})_{ab}
  =
  \sum_{c\in\mathcal U}
  (\mathcal A_H^h)_{ac}(\mathcal A_H)_{cb}.
\]
The first factor counts length-\(h\) walks from \(c\) to \(a\), and
the second records whether the first edge \(b\to c\) exists.
Summing over \(c\) counts every length-\(h+1\) walk exactly once.
\uses{def:general_walk, def:general_adjacency_matrix}
\end{proof}

\begin{figure}
\centering

\begin{minipage}{0.8\textwidth}
\centering

\begin{minipage}{0.48\linewidth}
\centering
\resizebox{\linewidth}{!}{%
\begin{tikzpicture}[
    >=Stealth,
    vnode/.style={
        circle, fill=gray!5, draw=gray!50,
        thick, inner sep=1pt, minimum size=6mm
    },
    vsrc/.style={
        circle, fill=blue!10, draw=blue!80!black,
        thick, inner sep=1pt, minimum size=6mm,
        font=\small\bfseries
    },
    vtgt/.style={
        circle, fill=red!10, draw=red!80!black,
        thick, inner sep=1pt, minimum size=6mm,
        font=\small\bfseries
    },
    edge_std/.style={->, thick, gray!40},
    edge_hl/.style={
        ->, line width=1.5pt, purple!80!black
    }
]
    \node[font=\footnotesize\bfseries, text=black]
    at (3.5, 4.7)
    {(A) Binary Adjacency Matrix \(\mathcal A_H\)};

    \node[font=\scriptsize\itshape, text=gray!80!black]
    at (3.5, 4.3)
    {Mapping edges to matrix coordinates};

    \node[vsrc] (n1) at (0, 1.5) {\(1\)};
    \node[vtgt] (n2) at (1.2, 2.7) {\(2\)};
    \node[vnode] (n3) at (1.2, 0.3) {\(3\)};
    \node[vnode] (n4) at (2.4, 1.5) {\(4\)};

    \draw[edge_hl] (n1) -- (n2);
    \draw[edge_std] (n1) -- (n3);
    \draw[edge_std] (n2) -- (n4);
    \draw[edge_std] (n3) -- (n4);
    \draw[edge_std] (n4) to[bend right=20] (n1);

    \begin{scope}[shift={(5.0, 0.5)}]
        \fill[purple!15]
        (0, 1.0) rectangle (0.5, 1.5);

        \draw[step=0.5, gray!30, thin]
        (0, 0) grid (2.0, 2.0);
        \draw[thick, black]
        (0, 0) rectangle (2.0, 2.0);

        \foreach \i in {1,2,3,4}
            \node[
                font=\scriptsize,
                text=gray!80!black
            ] at (\i*0.5 - 0.25, 2.2) {\i};

        \foreach \i in {1,2,3,4}
            \node[
                font=\scriptsize,
                text=gray!80!black
            ] at (-0.2, 2.25 - \i*0.5) {\i};

        \foreach \r/\c/\val in {
            1/1/0, 1/2/0, 1/3/0, 1/4/1,
            2/1/1, 2/2/0, 2/3/0, 2/4/0,
            3/1/1, 3/2/0, 3/3/0, 3/4/0,
            4/1/0, 4/2/1, 4/3/1, 4/4/0
        } {
            \ifnum\val=1
                \node[font=\scriptsize\bfseries]
                at (\c*0.5 - 0.25, 2.25 - \r*0.5)
                {\val};
            \else
                \node[
                    font=\scriptsize,
                    text=gray!40
                ] at (\c*0.5 - 0.25, 2.25 - \r*0.5)
                {\val};
            \fi
        }
    \end{scope}

    \draw[<-, thick, blue!80!black]
    (5.25, 2.9) -- (5.25, 3.4)
    node[
        above,
        font=\scriptsize\bfseries,
        text=blue!80!black
    ] {Start};

    \draw[<-, thick, red!80!black]
    (4.65, 1.75) -- (4.2, 1.75)
    node[
        left,
        font=\scriptsize\bfseries,
        text=red!80!black,
        align=right
    ] {End};

    \node[
        font=\scriptsize\bfseries,
        text=purple!80!black
    ] at (6.0, 0.0)
    {\((\mathcal A_H)_{21}=1\)};
\end{tikzpicture}%
}
\end{minipage}%
\hfill
\begin{minipage}{0.48\linewidth}
\centering
\resizebox{\linewidth}{!}{%
\begin{tikzpicture}[
    >=Stealth,
    vnode/.style={
        circle, fill=gray!5, draw=gray!50,
        thick, inner sep=1pt, minimum size=6mm
    },
    vsrc/.style={
        circle, fill=blue!10, draw=blue!80!black,
        thick, inner sep=1pt, minimum size=6mm,
        font=\small\bfseries
    },
    vtgt/.style={
        circle, fill=red!10, draw=red!80!black,
        thick, inner sep=1pt, minimum size=6mm,
        font=\small\bfseries
    },
    edge_std/.style={->, thick, gray!30},
    walk1/.style={
        ->, line width=1.5pt, blue!80!black
    },
    walk2/.style={
        ->, line width=1.5pt, red!80!black,
        densely dashed
    }
]
    \node[font=\footnotesize\bfseries, text=black]
    at (3.5, 4.7)
    {(B) Adjacency Power \(\mathcal A_H^2\)};

    \node[font=\scriptsize\itshape, text=gray!80!black]
    at (3.5, 4.3)
    {Counting walks of length \(h=2\)};

    \node[vsrc] (n1) at (0, 1.5) {\(1\)};
    \node[vnode] (n2) at (1.2, 2.7) {\(2\)};
    \node[vnode] (n3) at (1.2, 0.3) {\(3\)};
    \node[vtgt] (n4) at (2.4, 1.5) {\(4\)};

    \draw[edge_std] (n4) to[bend right=20] (n1);
    \draw[walk1] (n1) -- (n2);
    \draw[walk1] (n2) -- (n4);
    \draw[walk2] (n1) -- (n3);
    \draw[walk2] (n3) -- (n4);

    \begin{scope}[shift={(5.0, 0.5)}]
        \fill[purple!20]
        (0, 0) rectangle (0.5, 0.5);

        \draw[step=0.5, gray!30, thin]
        (0, 0) grid (2.0, 2.0);
        \draw[thick, black]
        (0, 0) rectangle (2.0, 2.0);

        \foreach \i in {1,2,3,4}
            \node[
                font=\scriptsize,
                text=gray!80!black
            ] at (\i*0.5 - 0.25, 2.2) {\i};

        \foreach \i in {1,2,3,4}
            \node[
                font=\scriptsize,
                text=gray!80!black
            ] at (-0.2, 2.25 - \i*0.5) {\i};

        \foreach \r/\c/\val in {
            1/1/0, 1/2/1, 1/3/1, 1/4/0,
            2/1/0, 2/2/0, 2/3/0, 2/4/1,
            3/1/0, 3/2/0, 3/3/0, 3/4/1,
            4/1/2, 4/2/0, 4/3/0, 4/4/0
        } {
            \ifnum\val=2
                \node[
                    font=\small\bfseries,
                    text=purple!80!black
                ] at (\c*0.5 - 0.25, 2.25 - \r*0.5)
                {\val};
            \else\ifnum\val=1
                \node[font=\scriptsize\bfseries]
                at (\c*0.5 - 0.25, 2.25 - \r*0.5)
                {\val};
            \else
                \node[
                    font=\scriptsize,
                    text=gray!40
                ] at (\c*0.5 - 0.25, 2.25 - \r*0.5)
                {\val};
            \fi\fi
        }
    \end{scope}

    \draw[<-, thick, blue!80!black]
    (5.25, 2.9) -- (5.25, 3.4)
    node[
        above,
        font=\scriptsize\bfseries,
        text=blue!80!black
    ] {Start};

    \draw[<-, thick, red!80!black]
    (4.6, 0.75) -- (3.9, 0.75)
    node[
        left,
        font=\scriptsize\bfseries,
        text=red!80!black,
        align=right
    ] {End};

    \node[
        font=\scriptsize\bfseries,
        text=purple!80!black,
        align=center
    ] at (6.0, 0.0)
    {\((\mathcal A_H^2)_{41}=2\)};
\end{tikzpicture}%
}
\end{minipage}

\end{minipage}

\caption{Panel \textbf{A} places the edge \(1\to2\) in row \(2\)
and column \(1\) of \(\mathcal A_H\). Panel \textbf{B} shows the
two length-two walks from \(1\) to \(4\), giving
\((\mathcal A_H^2)_{41}=2\).}
\label{fig:adjacency_matrix_powers}
\end{figure}
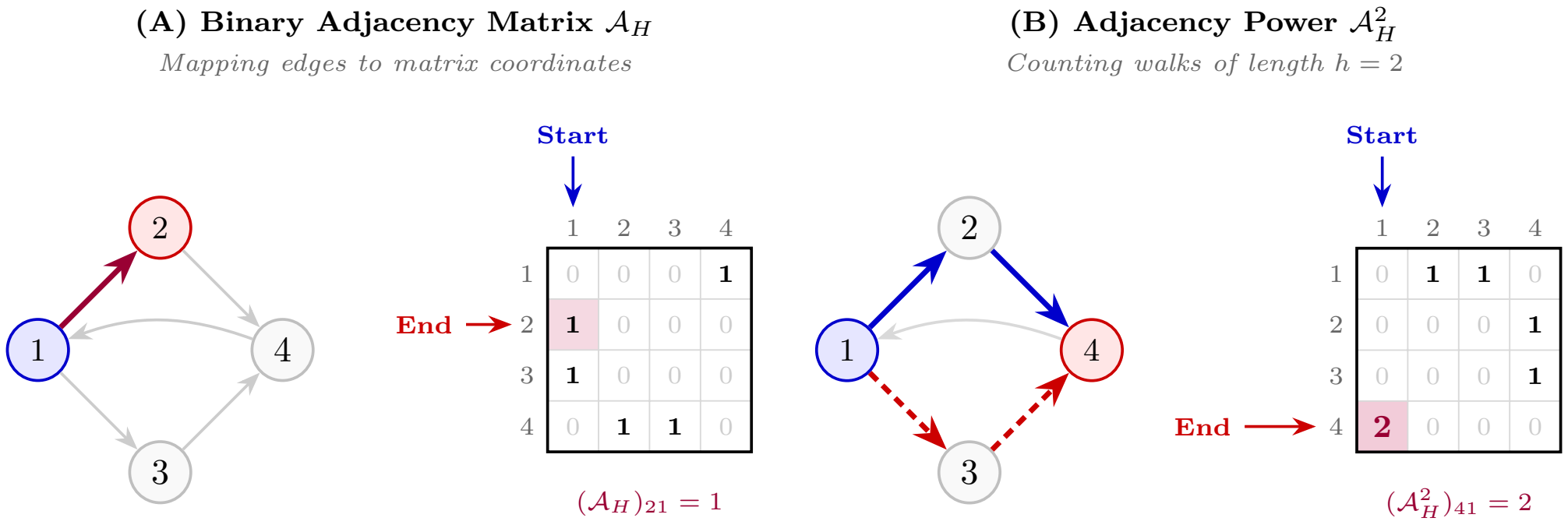

\begin{definition}[Support graph of a matrix]
\label{def:matrix_support_graph}
\uses{}
For \(M\in\R^{d\times d}\), with \(d\ge1\), define
\[
  S_M=(\{1,\ldots,d\},\mathcal F_M),
  \qquad
  b\to a
  \quad\Longleftrightarrow\quad
  M_{ab}\ne0.
\]
When weights are required, the edge \(b\to a\) is assigned weight
\(M_{ab}\).
\end{definition}

\begin{proposition}[Weighted walks and obstruction to propagation]
\label{prop:general_obstruction}
\uses{def:general_walk, def:matrix_support_graph}
For \(h\ge1\),
\[
  (M^h)_{ab}
  =
  \sum_{\substack{
    v_0=b,\ v_h=a\\
    v_0\to v_1\to\cdots\to v_h
  }}
  \prod_{q=1}^h M_{v_q,v_{q-1}},
\]
where the sum is over length-\(h\) directed walks in \(S_M\).
In particular, if no such walk exists, then
\[
  (M^h)_{ab}=0.
\]
\end{proposition}

\begin{proof}
Matrix multiplication gives
\[
  (M^h)_{ab}
  =
  \sum_{v_1,\ldots,v_{h-1}}
  M_{a,v_{h-1}}
  M_{v_{h-1},v_{h-2}}
  \cdots
  M_{v_1,b}.
\]
A product is nonzero precisely when all its factors correspond to
edges of \(S_M\). The nonzero products are therefore the weights
of the indicated walks.
\uses{def:matrix_support_graph}
\end{proof}

The proposition is the graph-theoretic counterpart of the word expansion
of \Cref{thm:noncommutative_word_expansion}. While the absence of a walk
forces the corresponding response to vanish, several walks of the same
length may contribute with opposite signs and yield a zero net response.
For an entrywise nonnegative matrix, all supported walk contributions
are positive and the converse holds.

\begin{definition}[Node-to-node gain]
\label{def:general_gain}
\uses{}
For \(h\ge0\), define
\[
  g_h^M(b\to a)
  =
  |e_a^*M^h e_b|.
\]
This is the magnitude of the response at coordinate \(a\) to a unit
initial perturbation at coordinate \(b\).
\end{definition}

\begin{proposition}[Gain bound by operator norm]
\label{prop:general_gain_bound}
\uses{def:general_gain}
For \(h\ge1\),
\[
  g_h^M(b\to a)
  \le
  \|M^h\|_{\op}
  \le
  \|M\|_{\op}^h.
\]
At \(h=0\),
\[
  g_0^M(b\to a)=\mathbf 1\{a=b\}.
\]
\end{proposition}

\begin{proof}
The coordinate vectors have Euclidean norm one. Hence
\[
  |e_a^*M^h e_b|
  \le
  \|M^h\|_{\op},
\]
and submultiplicativity gives the second inequality. The statement
at \(h=0\) follows from \(M^0=I_d\).
\uses{}
\end{proof}

Reachability thus describes the possible routes of transmission, while
the gain measures their combined dynamical effect. Two networks with the
same support can have quite different gains, a distinction that motivates
the study of weighted responses between components below.

\subsection{Strongly connected components and condensation}
\label{ssec:scc_condensation}

The possibility of returning to a vertex along a directed walk leads to
a natural decomposition of the graph. Within a strongly connected
component, every vertex can be reached from every other, while the
passage from one component to another is irreversible in the sense of
directed reachability.

\begin{definition}[Strongly connected component]
\label{def:scc}
\uses{def:general_walk}
A strongly connected component of \(H\) is a nonempty maximal subset
\(C\subseteq\mathcal U\) whose vertices are mutually reachable by
directed walks in the subgraph induced by \(C\).
\end{definition}

Mutual reachability partitions \(\mathcal U\) into strongly connected components, including singleton components without self-loops under the zero-length walk convention.

\begin{figure}
\centering
\begin{tikzpicture}[
    >=Stealth,
    scc_node/.style={
        circle, fill=blue!10, draw=blue!80!black,
        thick, minimum size=8mm
    },
    ext_node/.style={
        circle, fill=gray!5, draw=gray!40,
        thick, minimum size=8mm
    },
    scc_bound/.style={
        draw=blue!80!black, dashed, thick,
        fill=blue!5, fill opacity=0.2,
        rounded corners=12pt
    },
    edge/.style={->, thick, black},
    edge_ext/.style={->, thick, gray!60}
]
    \begin{scope}[shift={(0,0)}]
        \filldraw[scc_bound]
        (-1.2, -1.2) rectangle (1.2, 1.2);

        \node[scc_node] (c1) at (0, 0.7) {\(c_1\)};
        \node[scc_node] (c2) at (0.8, -0.6) {\(c_2\)};
        \node[scc_node] (c3) at (-0.8, -0.6) {\(c_3\)};

        \draw[edge] (c1) to[bend left=20] (c2);
        \draw[edge] (c2) to[bend left=20] (c3);
        \draw[edge] (c3) to[bend left=20] (c1);

        \node[
            font=\footnotesize\bfseries,
            text=blue!80!black
        ] at (0, 1.5) {Component \(C\)};
    \end{scope}

    \node[ext_node] (vA) at (3.0, 0.7) {\(v_A\)};
    \node[ext_node] (vB) at (-2.5, 0) {\(v_B\)};

    \draw[edge_ext] (vB) -- (c3);
    \draw[edge_ext] (c1) -- (vA);

    \node[
        draw=gray!40, fill=white,
        rounded corners=4pt, thick,
        inner sep=6pt, align=left
    ] at (0, -2.5) {
        \textbf{Mutual reachability}\quad
        Every vertex of \(C\) can reach every other.\\
        \textbf{Maximality}\quad
        \(C\) cannot reach \(v_B\), and \(v_A\) cannot reach \(C\).
    };
\end{tikzpicture}
\caption{The vertices inside \(C\) are mutually reachable. Neither
external vertex can be included while preserving mutual reachability.
The vertices \(v_A\) and \(v_B\) each form a separate singleton SCC.}
\label{fig:scc_illustration}
\end{figure}

We call an SCC recurrent when it contains a directed cycle. This
holds for every SCC with at least two vertices and for a singleton
with a self-loop. A singleton without a self-loop is an SCC but is
not recurrent in this sense.

The existence of a feedback route and the persistence of activity along
it are different properties. Consider, for instance, the matrix
\[
  M=
  \begin{pmatrix}
    1&1\\
    -1&-1
  \end{pmatrix},
\]
whose support graph is strongly connected, but for which \(M^2=0\).
The cancellation of the walk contributions makes every homogeneous
response vanish after two updates. The example explains why recurrent
components will be studied through their internal operators as well as
through their graphs.

\begin{definition}[Condensation graph]
\label{def:condensation}
\uses{def:scc}
Let \(C_1,\ldots,C_m\) be the SCCs of \(H\). The condensation graph
\(\Cond(H)\) has these components as vertices. For
\(\alpha\ne\beta\), it contains the edge
\[
  C_\alpha\to C_\beta,
\]
precisely when some edge of \(H\) goes from a vertex in \(C_\alpha\)
to a vertex in \(C_\beta\).
\end{definition}

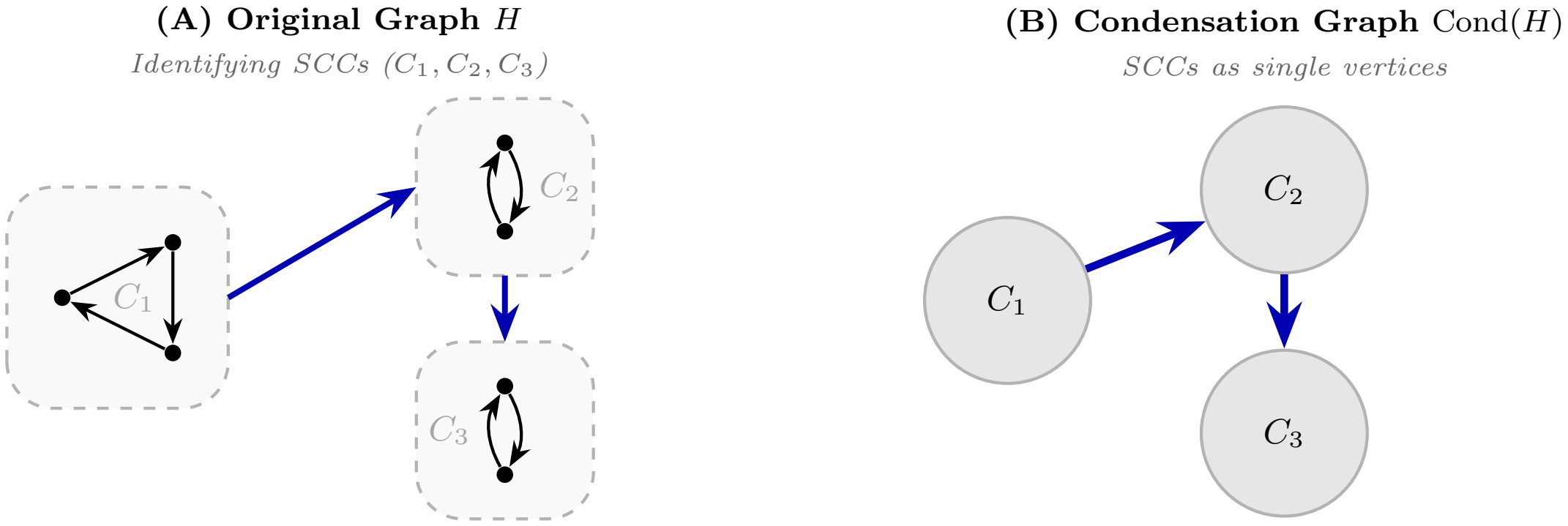
\begin{figure}
\centering

\begin{minipage}{0.48\textwidth}
\centering
\begin{tikzpicture}[
    >=Stealth,
    node_in/.style={
        circle, fill=black, inner sep=1.5pt
    },
    scc_bound/.style={
        draw=gray!60, dashed, thick,
        rounded corners=12pt, fill=gray!5
    },
    edge_int/.style={->, thick, black},
    edge_ext/.style={
        ->, thick, blue!70!black, line width=1.5pt
    }
]
    \node[font=\footnotesize\bfseries, text=black]
    at (2.5, 4.5) {(A) Original Graph \(H\)};

    \node[font=\scriptsize\itshape, text=gray!80!black]
    at (2.5, 4.1)
    {Identifying SCCs (\(C_1,C_2,C_3\))};

    \begin{scope}[shift={(0.5, 2)}]
        \filldraw[scc_bound]
        (-1, -1) rectangle (1, 1);

        \node[node_in] (u1) at (0.5, 0.5) {};
        \node[node_in] (u2) at (-0.5, 0) {};
        \node[node_in] (u3) at (0.5, -0.5) {};

        \draw[edge_int] (u2) -- (u1);
        \draw[edge_int] (u1) -- (u3);
        \draw[edge_int] (u3) -- (u2);

        \node[
            font=\small\bfseries,
            text=gray!70
        ] at (0.15,0) {\(C_1\)};

        \coordinate (exit1) at (1, 0);
    \end{scope}

    \begin{scope}[shift={(4, 3.0)}]
        \filldraw[scc_bound]
        (-0.8, -0.8) rectangle (0.8, 0.8);

        \node[node_in] (v1) at (0, 0.4) {};
        \node[node_in] (v2) at (0, -0.4) {};

        \draw[edge_int] (v1) to[bend left=30] (v2);
        \draw[edge_int] (v2) to[bend left=30] (v1);

        \node[
            font=\small\bfseries,
            text=gray!70
        ] at (0.5,0) {\(C_2\)};

        \coordinate (entry2) at (-0.8, 0);
        \coordinate (exit2) at (0, -0.8);
    \end{scope}

    \begin{scope}[shift={(4, 0.8)}]
        \filldraw[scc_bound]
        (-0.8, -0.8) rectangle (0.8, 0.8);

        \node[node_in] (w1) at (0, 0.4) {};
        \node[node_in] (w2) at (0, -0.4) {};

        \draw[edge_int] (w1) to[bend left=30] (w2);
        \draw[edge_int] (w2) to[bend left=30] (w1);

        \node[
            font=\small\bfseries,
            text=gray!70
        ] at (-0.5,0) {\(C_3\)};

        \coordinate (entry3) at (0, 0.8);
    \end{scope}

    \draw[edge_ext] (exit1) -- (entry2);
    \draw[edge_ext] (exit2) -- (entry3);
\end{tikzpicture}
\end{minipage}\hfill
\begin{minipage}{0.48\textwidth}
\centering
\begin{tikzpicture}[
    >=Stealth,
    scc_node/.style={
        circle, fill=gray!20, draw=gray!60,
        thick, minimum size=15mm,
        font=\small\bfseries
    },
    cond_edge/.style={
        ->, line width=2pt, blue!70!black
    }
]
    \node[font=\footnotesize\bfseries, text=black]
    at (2.5, 4.5)
    {(B) Condensation Graph \(\Cond(H)\)};

    \node[font=\scriptsize\itshape, text=gray!80!black]
    at (2.5, 4.1) {SCCs as single vertices};

    \node[scc_node] (C1) at (0, 2) {\(C_1\)};
    \node[scc_node] (C2) at (2.5, 3.0) {\(C_2\)};
    \node[scc_node] (C3) at (2.5, 0.8) {\(C_3\)};

    \draw[cond_edge] (C1) -- (C2);
    \draw[cond_edge] (C2) -- (C3);
\end{tikzpicture}
\end{minipage}

\caption{Panel \textbf{A} groups the vertices into their maximal
strongly connected components. Blue arrows summarize edges between
components. Panel \textbf{B} contracts each SCC to one vertex and
retains the corresponding intercomponent arrows.}
\label{fig:condensation_graph}
\end{figure}

The condensation graph describes the relations among components,
including the singleton components that do not contain a cycle. Its
fundamental property is that all cycles have been absorbed into the
components themselves.

\begin{proposition}[Acyclicity of the condensation graph]
\label{prop:acyclic}
\uses{def:condensation}
For every finite directed graph \(H\), the condensation graph
\(\Cond(H)\) is a directed acyclic graph.
\end{proposition}

\begin{proof}
Suppose distinct components lie on a directed cycle in
\(\Cond(H)\). The intercomponent edges and internal strong
connectivity then make all vertices in their union mutually
reachable. This contradicts maximality of the components.
\uses{def:general_walk, def:scc}
\end{proof}

\begin{definition}[Source and sink components]
\label{def:scc_source_sink_components}
\uses{def:condensation}
An SCC is a source component if it has no incoming edges in
\(\Cond(H)\). It is a sink component if it has no outgoing edges
in \(\Cond(H)\).
\end{definition}

An isolated component is both a source and a sink. Here the terms refer
to the presence or absence of intercomponent edges, whereas the
source-sink indices of the preceding sections describe the relative
strengths of incoming and outgoing interactions. In particular, a source
component may contain channels with strong internal inflow.

\begin{proposition}[Existence of source and sink components]
\label{prop:existsourcesink}
\uses{def:scc_source_sink_components}
If \(H\) has at least one vertex, then its condensation graph has
at least one source component and at least one sink component.
\end{proposition}

\begin{proof}
The condensation graph is finite, nonempty, and acyclic. If every
vertex had an incoming edge, repeatedly following incoming edges
would eventually repeat a vertex and produce a cycle. Thus a source
exists. Following outgoing edges gives the corresponding argument
for a sink.
\uses{prop:acyclic}
\end{proof}

\begin{definition}[Reverse topological ordering of components]
\label{def:scc_reverse_topological_ordering}
\uses{def:condensation}
A reverse topological ordering is an ordering
\[
  C_{\pi(1)},\ldots,C_{\pi(m)},
\]
such that
\[
  C_{\pi(a)}\to C_{\pi(b)}
  \quad\Longrightarrow\quad
  a>b.
\]
Thus every intercomponent edge points from a later component to an
earlier component in the ordering.
\end{definition}

Acyclicity ensures the existence of such an ordering, although there may
be several choices. The reverse ordering is convenient in our matrix
convention, since it places intercomponent couplings above the diagonal.

\subsection{Block decomposition of a support matrix}
\label{ssec:block_decomposition_support_matrix}

The interest of the condensation graph for the study of a linear system
is that its ordering gives rise to a block decomposition of the state
operator. This is the familiar triangular form associated with the
strongly connected components of its support.

\begin{definition}[Permutation induced by a component ordering]
\label{def:scc_permutation_matrix}
\uses{def:matrix_support_graph, def:scc}
Let \(C_{\pi(1)},\ldots,C_{\pi(m)}\) be an ordering of the SCCs of
\(S_M\). Fix an ordering within each component. The associated
permutation matrix \(P\) is defined by requiring \(Px\) to list the
coordinates of \(x\) first in \(C_{\pi(1)}\), then in
\(C_{\pi(2)}\), and so on. In particular,
\[
  P^{-1}=P^\top.
\]
\end{definition}

\begin{proposition}[Block upper triangular form]
\label{prop:blocktri}
\uses{def:matrix_support_graph,
  def:scc_reverse_topological_ordering,
  def:scc_permutation_matrix}
Let the SCCs of \(S_M\) be ordered in reverse topological order.
Then
\[
  \widehat M=PMP^\top
  =
  \begin{pmatrix}
    M_{11}&M_{12}&\cdots&M_{1m}\\
    0&M_{22}&\cdots&M_{2m}\\
    \vdots&\ddots&\ddots&\vdots\\
    0&\cdots&0&M_{mm}
  \end{pmatrix}.
\]
The block \(M_{\alpha\beta}\) has rows indexed by
\(C_{\pi(\alpha)}\) and columns indexed by \(C_{\pi(\beta)}\).
Each diagonal block is the corresponding principal submatrix of
\(M\).
\end{proposition}

\begin{proof}
A nonzero entry of an off-diagonal block \(M_{\alpha\beta}\)
gives an edge from \(C_{\pi(\beta)}\) to
\(C_{\pi(\alpha)}\). Reverse topological ordering implies
\(\beta>\alpha\). Every nonzero off-diagonal block therefore lies
above the diagonal.
\uses{def:matrix_support_graph, def:scc_reverse_topological_ordering}
\end{proof}

The diagonal blocks govern the internal updates, while the off-diagonal
blocks describe transmission between components. The coordinate space of
a component need not be invariant under \(M\), since its states can also
contribute to the evolution of downstream components.

\begin{proposition}[Block reachability criterion]
\label{prop:blockreach}
\uses{def:condensation, prop:blocktri}
Let \(\widehat M=PMP^\top\) be the SCC-ordered matrix above.
For distinct components \(\alpha\ne\beta\), if no directed path
goes from \(C_{\pi(\beta)}\) to \(C_{\pi(\alpha)}\) in
\(\Cond(S_M)\), then
\[
  (\widehat M^h)_{\alpha\beta}=0
  \qquad
  \text{for every }h\ge0.
\]
For every component,
\[
  (\widehat M^h)_{\alpha\alpha}
  =
  M_{\alpha\alpha}^h,
  \qquad
  h\ge0.
\]
\end{proposition}

\begin{proof}
A walk between vertices in distinct SCCs induces a directed path
between their components after consecutive repetitions of the same
component are removed. The condensation graph has no directed cycles,
so the walk cannot leave a component and later return to it.

If no component path exists, no supported vertex walk can contribute
to the indicated off-diagonal block of a matrix power. Proposition
\ref{prop:general_obstruction} gives its vanishing for \(h\ge1\).
At \(h=0\), distinct coordinate blocks of the identity vanish.

A walk beginning and ending in one SCC cannot leave that SCC.
Hence every contribution to the diagonal block of the power uses
only its internal entries, giving
\((\widehat M^h)_{\alpha\alpha}=M_{\alpha\alpha}^h\).
\uses{def:scc, prop:general_obstruction, prop:acyclic}
\end{proof}

\begin{proposition}[Spectrum of the block decomposition]
\label{prop:spectrum}
\uses{def:spectral_radius, prop:blocktri}
The characteristic polynomial satisfies
\[
  \det(\lambda I_d-M)
  =
  \prod_{\alpha=1}^m
  \det(\lambda I_{d_\alpha}-M_{\alpha\alpha}),
  \qquad
  d_\alpha=|C_{\pi(\alpha)}|.
\]
Consequently,
\[
  \Spec(M)
  =
  \bigcup_{\alpha=1}^m\Spec(M_{\alpha\alpha}),
\]
with algebraic multiplicities contributed by the diagonal blocks, and
\[
  \rho(M)
  =
  \max_{1\le\alpha\le m}\rho(M_{\alpha\alpha}).
\]
\end{proposition}

\begin{proof}
Permutation similarity preserves the characteristic polynomial.
The matrix \(\lambda I_d-\widehat M\) is block upper triangular,
so its determinant is the product of the determinants of its
diagonal blocks. The spectral statements follow.
\uses{prop:blocktri}
\end{proof}

\begin{figure}
\centering

\begin{minipage}{0.48\textwidth}
\centering
\begin{tikzpicture}[
    >=Stealth,
    block_b/.style={
        fill=blue!10, draw=blue!80!black, thick
    },
    block_r/.style={
        fill=red!10, draw=red!80!black, thick
    },
    block_g/.style={
        fill=green!10, draw=green!80!black, thick
    },
    upper_tri/.style={
        fill=gray!10, draw=gray!40, dashed, thick
    }
]
    \node[font=\footnotesize\bfseries, text=black]
    at (2.0, 5.0) {(A) Block Triangular Form};

    \node[font=\scriptsize\itshape, text=gray!80!black]
    at (2.0, 4.6) {Decoupling the spectrum};

    \draw[thick] (0, 0) rectangle (4.0, 4.0);

    \filldraw[upper_tri]
    (1.4, 4.0) -- (4.0, 4.0) -- (4.0, 1.4)
    -- (2.6, 1.4) -- (2.6, 2.6)
    -- (1.4, 2.6) -- cycle;

    \node[
        font=\scriptsize,
        text=gray!60,
        align=center
    ] at (2.7, 3.2)
    {Arbitrary\\Feed-Forward\\Couplings};

    \filldraw[block_b]
    (0, 2.6) rectangle (1.4, 4.0);
    \node[
        font=\normalsize\bfseries,
        text=blue!80!black
    ] at (0.7, 3.3) {\(M_{11}\)};

    \filldraw[block_r]
    (1.4, 1.4) rectangle (2.6, 2.6);
    \node[
        font=\normalsize\bfseries,
        text=red!80!black
    ] at (2.0, 2.0) {\(M_{22}\)};

    \filldraw[block_g]
    (2.6, 0) rectangle (4.0, 1.4);
    \node[
        font=\normalsize\bfseries,
        text=green!80!black
    ] at (3.3, 0.7) {\(M_{33}\)};

    \node[
        font=\Huge\bfseries,
        text=gray!30
    ] at (1.0, 1.0) {\(\mathbf 0\)};

    \node[
        font=\scriptsize\bfseries,
        align=center
    ] at (2.0, -0.6) {
        \(\Spec(M)=
        \Spec(M_{11})\cup
        \Spec(M_{22})\cup
        \Spec(M_{33})\)
    };
\end{tikzpicture}
\end{minipage}\hfill
\begin{minipage}{0.48\textwidth}
\centering
\begin{tikzpicture}[
    >=Stealth,
    axis/.style={->, thick, gray!60},
    eval_b/.style={
        circle, fill=blue!80!black, inner sep=1.5pt
    },
    eval_r/.style={
        circle, fill=red!80!black, inner sep=1.5pt
    },
    eval_g/.style={
        circle, fill=green!80!black, inner sep=1.5pt
    },
    rad_b/.style={
        draw=blue!50, densely dotted, thick
    },
    rad_r/.style={
        draw=red!50, dashed, thick
    },
    rad_g/.style={
        draw=green!50, densely dotted, thick
    }
]
    \node[font=\footnotesize\bfseries, text=black]
    at (0, 5.0)
    {(B) Complex Spectrum \(\Spec(M)\)};

    \node[font=\scriptsize\itshape, text=gray!80!black]
    at (0, 4.6)
    {The union of block eigenvalues};

    \begin{scope}[shift={(0, 2.0)}]
        \draw[rad_b] (0,0) circle (0.8);
        \draw[rad_g] (0,0) circle (1.4);
        \draw[
            rad_r, fill=red!5,
            fill opacity=0.3
        ] (0,0) circle (1.9);

        \node[eval_b] at (0.6, 0.529) {};
        \node[eval_b] at (0.6, -0.529) {};
        \node[eval_b] at (-0.7, 0) {};

        \node[eval_g] at (0.2, 1.385) {};
        \node[eval_g] at (0.2, -1.385) {};
        \node[eval_g] at (-1.1, 0.8) {};
        \node[eval_g] at (-1.1, -0.8) {};

        \node[eval_r] (dom1) at (1.5, 1.166) {};
        \node[eval_r] (dom2) at (1.5, -1.166) {};
        \node[eval_r] at (-1.8, 0.6) {};
        \node[eval_r] at (-1.8, -0.6) {};

        \draw[->, thick, red!80!black]
        (0,0) -- (45:1.9)
        node[
            midway, below right=2pt,
            font=\scriptsize\bfseries,
            fill=white, inner sep=1pt
        ] {\(\rho(M)=\rho(M_{22})\)};
    \end{scope}

    \node[
        font=\scriptsize\bfseries,
        align=center
    ] at (0, -0.6) {
        \(\rho(M)=
        \max\{\rho(M_{11}),\rho(M_{22}),\rho(M_{33})\}\)
    };
\end{tikzpicture}
\end{minipage}

\caption{Spectrum of a block upper triangular matrix. Panel
\textbf{A} places the internal SCC matrices on the diagonal.
Panel \textbf{B} illustrates the union of their spectra. The
off-diagonal blocks do not change this eigenvalue identity, although
they can affect eigenvectors, Jordan structure, and transient
responses.}
\label{fig:spectrum_block_decomposition}
\end{figure}
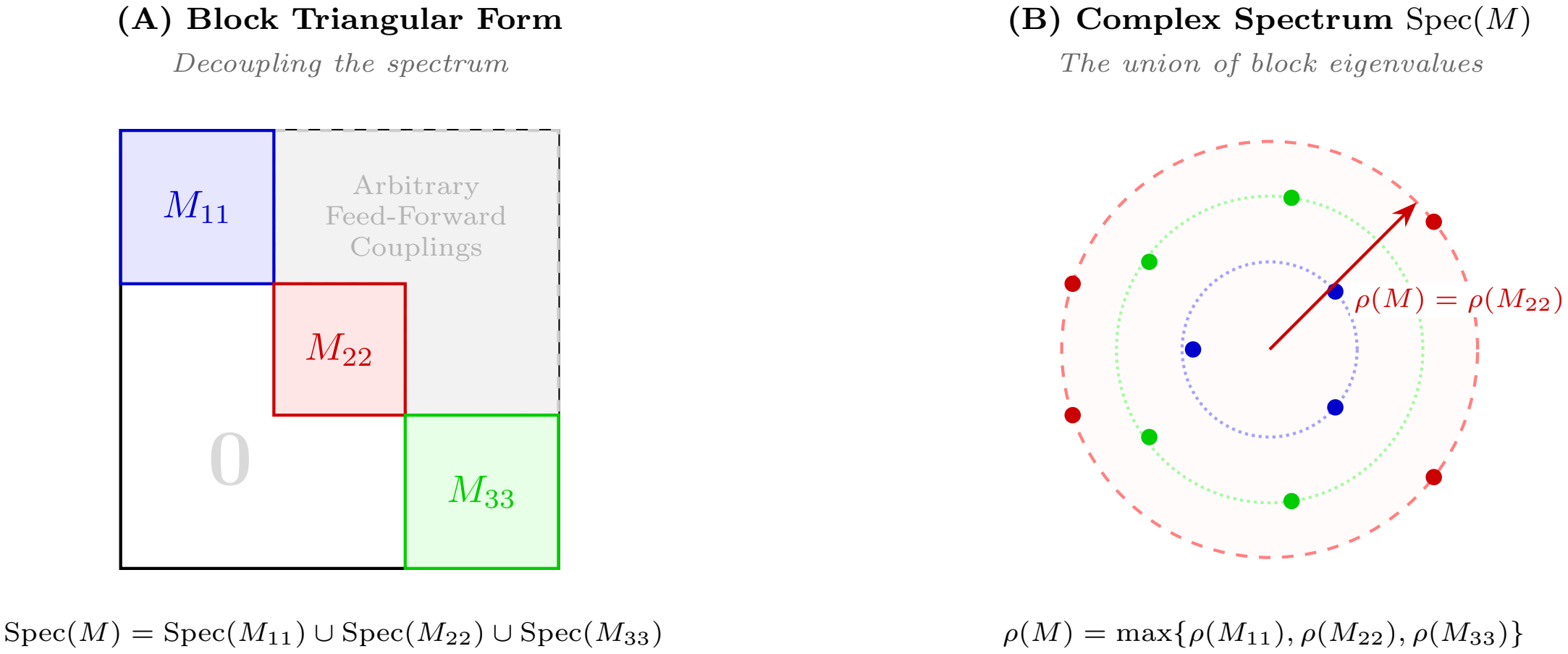

\subsection{Graph representations of the VAR\((p)\) model}
\label{ssec:varp_graph_representations}

We apply these facts to the lag operators and their companion
representation. For a fixed window \(W_k\), the fitted recurrence is
\[
  x_{t+1}
  =
  \sum_{\ell=1}^p
  A_\ell^{(k)}x_{t+1-\ell}
  +
  \varepsilon_{t+1}.
\]

\begin{definition}[Raw and thresholded lag-\(\ell\) channel graphs]
\label{def:laggraph}
\uses{def:varp, def:thresholding-rule, def:matrix_support_graph}
For each lag \(\ell\), define the raw channel graph
\[
  \mathcal G_\ell^{(k)}
  =
  (V,E_\ell^{(k)})
  =
  S_{A_\ell^{(k)}},
\]
where
\[
  E_\ell^{(k)}
  =
  \left\{
    (j,i)
    \,\middle|\,
    (A_\ell^{(k)})_{ij}\ne0
  \right\}.
\]
Assign the edge \(j\to i\) weight
\[
  a_\ell^{(k)}(j,i)
  =
  (A_\ell^{(k)})_{ij}.
\]
The corresponding thresholded graph is
\[
  \overline{\mathcal G}_\ell^{(k)}
  =
  S_{\overline A_\ell^{(k)}},
\]
with edge weights given by the entries of
\(\overline A_\ell^{(k)}\).
\end{definition}

A lag-\(\ell\) edge \(j\to i\) represents a nonzero fitted coefficient from channel \(j\), observed \(\ell\) sampling intervals earlier, to the prediction of channel \(i\). Matrix rows collect incoming coefficients and columns collect outgoing coefficients.

The support graphs coincide when thresholding preserves all nonzero
entries. Their weighted versions coincide when the retained numerical
values also remain unchanged. Under entry-deletion thresholding, the
thresholded graph is a subgraph of the raw graph.

\begin{definition}[Raw and thresholded companion graphs]
\label{def:full_and_lag_edge_companion_graphs}
\uses{def:companion, def:thresholding-rule, def:matrix_support_graph}
The raw companion graph is
\[
  \mathcal G^{(k)}
  =
  S_{\mathbf A^{(k)}},
\]
on the vertex set
\[
  \mathcal V=V\times\{1,\ldots,p\}.
\]
The coordinate \((i,r)\) stores \(x_{t+1-r}^{(i)}\) in the delay
state at time \(t\). Its edge set is
\[
  \mathcal E^{(k)}
  =
  \mathcal E_{\mathrm{lag}}^{(k)}
  \cup
  \mathcal E_{\mathrm{shift}},
\]
where
\[
  \mathcal E_{\mathrm{lag}}^{(k)}
  =
  \left\{
    ((j,\ell),(i,1))
    \,\middle|\,
    (A_\ell^{(k)})_{ij}\ne0
  \right\},
\]
and
\[
  \mathcal E_{\mathrm{shift}}
  =
  \left\{
    ((i,r),(i,r+1))
    \,\middle|\,
    i\in V,\ 1\le r<p
  \right\}.
\]
The lag edge
\[
  (j,\ell)\to(i,1),
\]
has weight \((A_\ell^{(k)})_{ij}\). Each shift edge
\[
  (i,r)\to(i,r+1),
\]
has weight one.

The lag-edge subgraph is
\[
  \mathcal G_{\mathrm{lag}}^{(k)}
  =
  (\mathcal V,\mathcal E_{\mathrm{lag}}^{(k)}).
\]
The thresholded companion graph is
\[
  \overline{\mathcal G}^{(k)}
  =
  S_{\overline{\mathbf A}^{(k)}}.
\]
It uses the thresholded lag coefficients and retains every
deterministic shift edge.
\end{definition}

Each edge of the companion graph represents one sample transition.
To see how the temporal weight of a lag interaction is recovered in this
representation, start at the current coordinate \((j,1)\). Following
\(\ell-1\) memory shifts and then the lag edge to \((i,1)\) gives a
walk of length \(\ell\). Its weight is the corresponding entry of
\(A_\ell^{(k)}\). This is precisely the correspondence between words
and walks established in \Cref{thm:words_companion_walks}.

The shift edges therefore play an essential role in the composition of
lag interactions. Omitting them gives a different state operator, in
which a perturbation of the current block no longer passes through the
older delay coordinates. For \(p=1\), the lag-edge and companion graphs
coincide.

Since the shift edges strictly increase the delay coordinate, a return
to a given coordinate requires at least one lag edge. In particular,
every recurrent component of the companion graph contains a fitted
interaction. The memory shifts furnish the temporal links through
which such interactions can participate in feedback cycles.

\subsection{Application to the full companion dynamics}
\label{ssec:application_general_results_to_companion_graph}

Fix a window and a reverse topological ordering
\[
  C_{\pi(1)},\ldots,C_{\pi(m)},
\]
of the SCCs of the raw companion graph \(\mathcal G^{(k)}\).
We refer to these coordinate sets as delay modules, reserving
recurrent delay module for those containing a directed cycle.

Let \(P_{\mathrm{scc}}\) be the associated coordinate permutation.
\Cref{prop:blocktri} gives
\[
  P_{\mathrm{scc}}\mathbf A^{(k)}P_{\mathrm{scc}}^\top
  =
  \begin{pmatrix}
    B_{11}^{(k)}&B_{12}^{(k)}&\cdots&B_{1m}^{(k)}\\
    0&B_{22}^{(k)}&\cdots&B_{2m}^{(k)}\\
    \vdots&\ddots&\ddots&\vdots\\
    0&\cdots&0&B_{mm}^{(k)}
  \end{pmatrix}.
\]
The block \(B_{\alpha\beta}^{(k)}\) maps coordinates in
\(C_{\pi(\beta)}\) into coordinates in \(C_{\pi(\alpha)}\).

Within this section, let
\[
  \Pi_\alpha:\R^{pn}\to\R^{d_\alpha},
  \qquad
  d_\alpha=|C_{\pi(\alpha)}|,
\]
extract the coordinates of module \(C_{\pi(\alpha)}\). Then
\[
  B_{\alpha\beta}^{(k)}
  =
  \Pi_\alpha\mathbf A^{(k)}\Pi_\beta^\top.
\]
Writing \(Y_{\alpha,t}=\Pi_\alpha X_t\), the component equations are
\[
  Y_{\alpha,t+1}
  =
  B_{\alpha\alpha}^{(k)}Y_{\alpha,t}
  +
  \sum_{\beta>\alpha}
  B_{\alpha\beta}^{(k)}Y_{\beta,t}
  +
  \Pi_\alpha E_{t+1}.
\]
The component equations exhibit the internal evolution of each module,
the contributions from its predecessors in the condensation graph, and
the residual input. In this way the permutation provides a decomposition
of the fitted dynamics without changing the operator up to similarity.

The spectral identities are
\[
  \Spec(\mathbf A^{(k)})
  =
  \bigcup_{\alpha=1}^m
  \Spec(B_{\alpha\alpha}^{(k)}),
\]
and
\[
  \rho(\mathbf A^{(k)})
  =
  \max_\alpha\rho(B_{\alpha\alpha}^{(k)}).
\]
Consequently, the frozen companion operator is Schur stable if and
only if every diagonal SCC block is Schur stable. If
\(\rho(\mathbf A^{(k)})>1\), at least one diagonal block has an
eigenvalue outside the unit disk. Such a block necessarily belongs
to a recurrent component, since a singleton without a self-loop
has diagonal block zero.

A useful consequence is that the eigenvalues responsible for instability
can be located in the recurrent modules of the fitted network. The
spatial expression of the corresponding modes is a separate matter,
since intercomponent couplings can extend a full-system eigenvector
into downstream modules. They also influence transient amplification
and the Jordan structure. This distinction links the block decomposition
to the spectral localization and receptivity quantities of
\Cref{sec:sarma_bridge}. It suggests studying the modules associated
with unstable modes separately from the regions in which these modes
are expressed.

At the unit-circle boundary, the latter distinction affects
boundedness. For example,
\[
  M=
  \begin{pmatrix}
    1&c\\
    0&1
  \end{pmatrix},
  \qquad
  c\ne0,
\]
has two scalar SCC blocks with bounded powers, but
\[
  M^h=
  \begin{pmatrix}
    1&hc\\
    0&1
  \end{pmatrix},
\]
is unbounded. Thus block spectral radii determine Schur stability,
while boundedness at spectral radius one also requires the Jordan
structure of the full operator.

Applying the same construction to \(\overline{\mathbf A}^{(k)}\)
yields the diagonal blocks associated with its own support graph.
Deleting edges can split a component but cannot merge distinct
components. Thresholding thus produces a refinement of the original
partition, and the spectral identities apply to the operator associated
with each partition. We next compare responses of the two operators
using a common choice of coordinate groups.

\subsection{Finite-horizon module gain}
\label{ssec:finite_horizon_module_gain}

The preceding decomposition describes the spectrum in terms of internal
module operators. We now turn to the transmission of perturbations
between modules, for which the off-diagonal couplings are of central
importance. For the remainder of the section, fix the SCCs
\[
  C_{\pi(1)},\ldots,C_{\pi(m)},
\]
of the thresholded companion graph
\(\overline{\mathcal G}^{(k)}\). The same coordinate sets are used
to compare raw and thresholded propagation. The components are
ordered in a reverse topological order of the condensation
\(\Cond(\overline{\mathcal G}^{(k)})\); the kernel statements below
are independent of this ordering. When thresholding is
the identity, the two constructions coincide.

Let \(\Pi_\alpha\) extract the coordinates in
\(C_{\pi(\alpha)}\), and let \(\Pi_\alpha^\top\) embed a module
vector into the full delay-state space by setting all other
coordinates to zero. These maps satisfy
\[
  \Pi_\alpha\Pi_\alpha^\top=I_{d_\alpha},
  \qquad
  \Pi_\alpha\Pi_\beta^\top=0
  \quad\text{when }\alpha\ne\beta.
\]

\begin{definition}[Raw and thresholded module propagation kernels]
\label{def:module_propagation_kernel}
\uses{def:companion,
  def:thresholding-rule,
  def:scc,
  def:full_and_lag_edge_companion_graphs}
For \(h\ge0\), define
\[
  K_{\alpha\leftarrow\beta}^{(k)}(h)
  =
  \Pi_\alpha
  \big(\mathbf A^{(k)}\big)^h
  \Pi_\beta^\top,
\]
and
\[
  \overline K_{\alpha\leftarrow\beta}^{(k)}(h)
  =
  \Pi_\alpha
  \big(\overline{\mathbf A}^{(k)}\big)^h
  \Pi_\beta^\top.
\]
Both maps act from \(\R^{d_\beta}\) to
\(\R^{d_\alpha}\).
\end{definition}

The kernels describe the response in module \(\alpha\) to an initial
perturbation in module \(\beta\), including its retained history
coordinates. Their matrix entries sum the weights of all walks of the
specified length between the two groups of coordinates. At \(h=0\),
the kernel is the identity for a single module and vanishes between
distinct modules.

\begin{definition}[Pointwise gains and cumulative norm envelope]
\label{def:finite_horizon_module_gain}
\uses{def:module_propagation_kernel}
Define the pointwise gains
\[
  \Gamma_{\alpha\leftarrow\beta}^{(k)}(h)
  =
  \|K_{\alpha\leftarrow\beta}^{(k)}(h)\|_{\op},
\]
and
\[
  \overline\Gamma_{\alpha\leftarrow\beta}^{(k)}(h)
  =
  \|\overline K_{\alpha\leftarrow\beta}^{(k)}(h)\|_{\op}.
\]
For an integer \(H\ge1\), define the cumulative norm envelope
\[
  \mathcal D_{\alpha\leftarrow\beta}^{(k)}(H)
  =
  \sum_{h=1}^H
  \Gamma_{\alpha\leftarrow\beta}^{(k)}(h).
\]
\end{definition}

The pointwise gain measures the largest response at a given horizon
among unit initial perturbations. Summing these gains provides an
envelope for the responses over several horizons. If the aim is to
study the entire response to one perturbation, the same initial vector
must be used at every horizon. This leads to the following construction.

\begin{definition}[Stacked initial-state gain]
\label{def:stacked_module_impulse_gain}
\uses{def:module_propagation_kernel}
Define the stacked propagation map
\[
  \mathscr K_{\alpha\leftarrow\beta,H}^{(k)}
  :
  \R^{d_\beta}
  \longrightarrow
  \bigoplus_{h=1}^H\R^{d_\alpha},
\]
by
\[
  \mathscr K_{\alpha\leftarrow\beta,H}^{(k)}x
  =
  \begin{pmatrix}
    K_{\alpha\leftarrow\beta}^{(k)}(1)x\\
    \vdots\\
    K_{\alpha\leftarrow\beta}^{(k)}(H)x
  \end{pmatrix}.
\]
With the Euclidean norm on the stacked output, its induced gain is
\[
\begin{aligned}
  \Gamma_{\alpha\leftarrow\beta,\mathrm{stack}}^{(k)}(H)
  &=
  \|\mathscr K_{\alpha\leftarrow\beta,H}^{(k)}\|_{\op}\\
  &=
  \sqrt{
    \lambda_{\max}\left(
      \sum_{h=1}^H
      K_{\alpha\leftarrow\beta}^{(k)}(h)^*
      K_{\alpha\leftarrow\beta}^{(k)}(h)
    \right)
  }.
\end{aligned}
\]
\end{definition}

The identity follows because the matrix inside the largest
eigenvalue is
\[
  \big(\mathscr K_{\alpha\leftarrow\beta,H}^{(k)}\big)^*
  \mathscr K_{\alpha\leftarrow\beta,H}^{(k)}.
\]

\begin{proposition}[Envelope bound for a single initial perturbation]
\label{prop:module_envelope_bound}
\uses{def:finite_horizon_module_gain, def:stacked_module_impulse_gain}
For every \(H\ge1\),
\[
\begin{aligned}
  \max_{1\le h\le H}
  \Gamma_{\alpha\leftarrow\beta}^{(k)}(h)
  &\le
  \Gamma_{\alpha\leftarrow\beta,\mathrm{stack}}^{(k)}(H),\\
  &\le
  \left(
    \sum_{h=1}^H
    \Gamma_{\alpha\leftarrow\beta}^{(k)}(h)^2
  \right)^{1/2},\\
  &\le
  \mathcal D_{\alpha\leftarrow\beta}^{(k)}(H).
\end{aligned}
\]
\end{proposition}

\begin{proof}
The stacked output norm is at least the norm of any one output
block, giving the first inequality. For every unit vector \(x\),
\[
  \sum_{h=1}^H\|K_hx\|_2^2
  \le
  \sum_{h=1}^H\|K_h\|_{\op}^2.
\]
Taking the supremum and then the square root gives the second
inequality. The last inequality follows from the comparison of
the \(\ell^2\) and \(\ell^1\) norms of a nonnegative vector.
\uses{def:stacked_module_impulse_gain, def:finite_horizon_module_gain}
\end{proof}

\begin{proposition}[Sustained-input module operator]
\label{def:sustained_input_module_operator}
\uses{def:companion, def:module_propagation_kernel}
Consider the forced delay-state system
\[
  X_{t+1}
  =
  \mathbf A^{(k)}X_t+\Pi_\beta^\top u_t,
  \qquad
  y_t=\Pi_\alpha X_t,
  \qquad
  X_0=0.
\]
For \(h=1,\ldots,H\),
\[
  y_h
  =
  \sum_{j=0}^{h-1}
  K_{\alpha\leftarrow\beta}^{(k)}(h-1-j)u_j.
\]
Thus the stacked input
\(u=(u_0^\top,\ldots,u_{H-1}^\top)^\top\) and output
\(y=(y_1^\top,\ldots,y_H^\top)^\top\) satisfy
\[
  y=\mathscr T_{\alpha\leftarrow\beta,H}^{(k)}u,
\]
where
\[
  \big(
    \mathscr T_{\alpha\leftarrow\beta,H}^{(k)}
  \big)_{h,j+1}
  =
  \begin{cases}
  K_{\alpha\leftarrow\beta}^{(k)}(h-1-j),
  & 0\le j<h,\\
  0,
  & h\le j\le H-1.
  \end{cases}
\]
The exact Euclidean induced gain is
\[
  \|\mathscr T_{\alpha\leftarrow\beta,H}^{(k)}\|_{\op}.
\]
\end{proposition}

\begin{proof}
Repeated substitution gives
\[
  X_h
  =
  \sum_{j=0}^{h-1}
  \big(\mathbf A^{(k)}\big)^{h-1-j}
  \Pi_\beta^\top u_j.
\]
Applying \(\Pi_\alpha\) yields the convolution formula. Stacking
these formulas gives the lower block-Toeplitz matrix and its
induced-gain interpretation.
\uses{prop:multistep, def:module_propagation_kernel}
\end{proof}

For the study of inputs entering the current EEG state, it is useful
to specialize the preceding construction. Whereas the embedding
\(\Pi_\beta^\top\) permits forcing of the full module history,
inputs entering the current update are represented by the injection
\[
  J_{\mathrm{cur}}u
  =
  \begin{pmatrix}
    u\\0\\\vdots\\0
  \end{pmatrix},
  \qquad
  J_{\mathrm{cur}}:\R^n\to\R^{pn}.
\]
For inputs supported on the current coordinates of module \(\beta\),
one may use
\[
  B_{\beta,\mathrm{cur}}
  =
  \Pi_\beta^\top\Pi_\beta J_{\mathrm{cur}}.
\]
The corresponding kernels are
\[
  \Pi_\alpha
  \big(\mathbf A^{(k)}\big)^h
  B_{\beta,\mathrm{cur}},
\]
and the same convolution construction applies. The choice of input map
thus distinguishes a perturbation of the retained history from a sequence
of inputs entering the current channel equations.

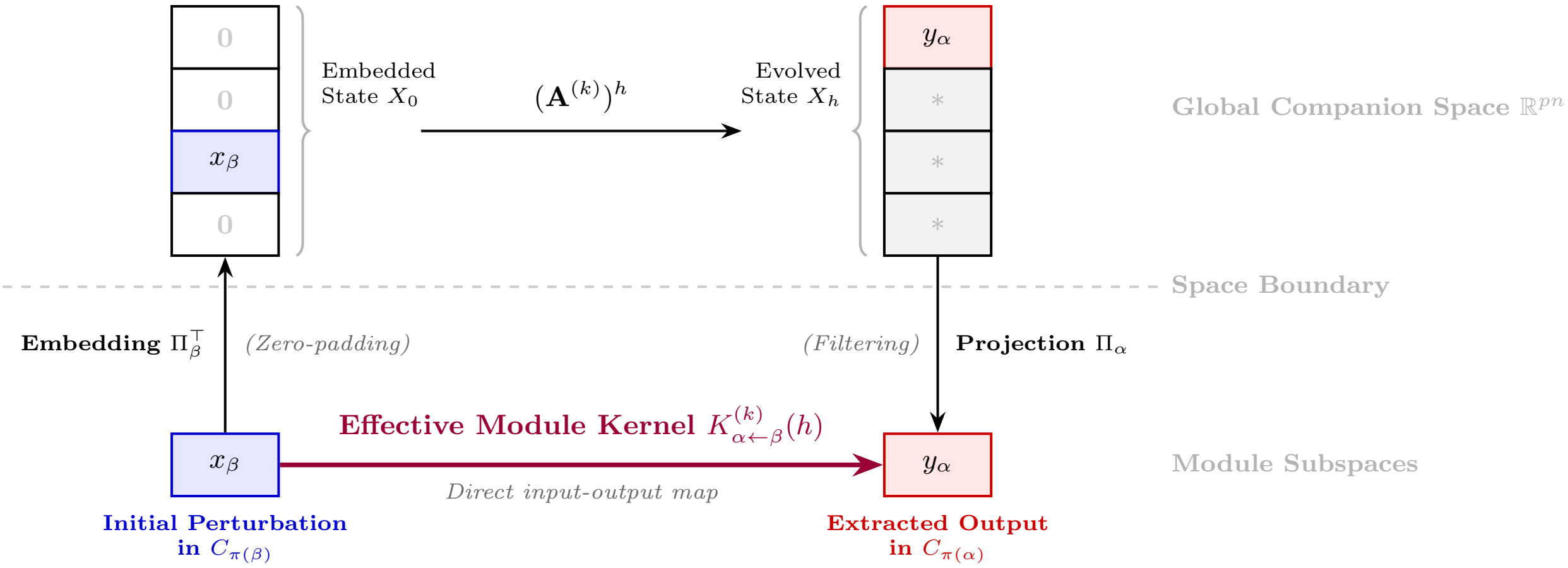
\begin{figure}
\centering
\resizebox{\textwidth}{!}{%
\begin{tikzpicture}[
    >=Stealth,
    font=\small,
    vec_block/.style={
        rectangle, draw=black, thick,
        minimum width=1.2cm,
        minimum height=0.7cm,
        align=center
    },
    vec_blue/.style={
        vec_block, fill=blue!10,
        draw=blue!80!black
    },
    vec_red/.style={
        vec_block, fill=red!10,
        draw=red!80!black
    },
    vec_zero/.style={
        vec_block, fill=white, text=gray!40
    },
    vec_mix/.style={
        vec_block, fill=gray!10, text=gray!60
    },
    arrow_std/.style={->, thick, black},
    arrow_main/.style={
        ->, line width=1.5pt, purple!80!black
    }
]
    \draw[gray!40, dashed, thick]
    (-2.5, 2.0) -- (10.5, 2.0);

    \node[
        font=\footnotesize\bfseries,
        text=gray!60, right
    ] at (10.5, 2.0) {Space Boundary};

    \node[
        font=\footnotesize\bfseries,
        text=gray!60, right
    ] at (10.5, 4.0)
    {Global Companion Space \(\R^{pn}\)};

    \node[
        font=\footnotesize\bfseries,
        text=gray!60, right
    ] at (10.5, 0) {Module Subspaces};

    \node[vec_blue] (L_beta) at (0, 0) {\(x_\beta\)};

    \node[
        below=2pt,
        font=\scriptsize\bfseries,
        text=blue!80!black,
        align=center
    ] at (L_beta.south)
    {Initial Perturbation\\in \(C_{\pi(\beta)}\)};

    \node[vec_zero] (G0_1) at (0, 4.8) {\(\mathbf 0\)};
    \node[vec_zero] (G0_2) at (0, 4.1) {\(\mathbf 0\)};
    \node[vec_blue] (G0_3) at (0, 3.4) {\(x_\beta\)};
    \node[vec_zero] (G0_4) at (0, 2.7) {\(\mathbf 0\)};

    \draw[
        decorate,
        decoration={brace, amplitude=4pt, mirror},
        thick, gray!60
    ] (0.8, 2.35) -- (0.8, 5.15)
    node[
        midway, above right=6pt,
        font=\scriptsize,
        align=left, text=black
    ] {Embedded\\State \(X_0\)};

    \draw[arrow_std]
    (L_beta.north) -- (G0_4.south)
    node[
        midway, left=2pt,
        font=\scriptsize\bfseries
    ] {Embedding \(\Pi_\beta^\top\)}
    node[
        midway, right=2pt,
        font=\scriptsize\itshape,
        text=gray!80!black
    ] {(Zero-padding)};

    \node[vec_red] (Gh_1) at (8, 4.8) {\(y_\alpha\)};
    \node[vec_mix] (Gh_2) at (8, 4.1) {\(\ast\)};
    \node[vec_mix] (Gh_3) at (8, 3.4) {\(\ast\)};
    \node[vec_mix] (Gh_4) at (8, 2.7) {\(\ast\)};

    \draw[
        decorate,
        decoration={brace, amplitude=4pt},
        thick, gray!60
    ] (7.2, 2.35) -- (7.2, 5.15)
    node[
        midway, above left=6pt,
        font=\scriptsize,
        align=right, text=black
    ] {Evolved\\State \(X_h\)};

    \draw[arrow_std]
    (2.2, 3.75) -- (5.8, 3.75)
    node[
        midway, above=2pt,
        font=\small\bfseries
    ] {\((\mathbf A^{(k)})^h\)};

    \node[vec_red] (L_alpha) at (8, 0) {\(y_\alpha\)};

    \node[
        below=2pt,
        font=\scriptsize\bfseries,
        text=red!80!black,
        align=center
    ] at (L_alpha.south)
    {Extracted Output\\in \(C_{\pi(\alpha)}\)};

    \draw[arrow_std]
    (Gh_4.south) -- (L_alpha.north)
    node[
        midway, right=2pt,
        font=\scriptsize\bfseries
    ] {Projection \(\Pi_\alpha\)}
    node[
        midway, left=2pt,
        font=\scriptsize\itshape,
        text=gray!80!black
    ] {(Filtering)};

    \draw[arrow_main]
    (L_beta.east) -- (L_alpha.west)
    node[
        midway, above=2pt,
        font=\small\bfseries,
        text=purple!80!black
    ] {Effective Module Kernel \(K_{\alpha\leftarrow\beta}^{(k)}(h)\)}
    node[
        midway, below=2pt,
        font=\scriptsize\itshape,
        text=gray!80!black
    ] {Direct input-output map};
\end{tikzpicture}%
}
\caption{The module kernel first embeds an initial perturbation,
then propagates it through the companion dynamics, and finally
extracts the target-module coordinates. The stacked vectors show
module membership schematically. The lower arrow represents the
composition
\(K_{\alpha\leftarrow\beta}^{(k)}(h)
=\Pi_\alpha(\mathbf A^{(k)})^h\Pi_\beta^\top\).}
\label{fig:module_propagation_kernel}
\end{figure}

These three gains distinguish the magnitude of a response at a given
time, the evolution following a single initial perturbation, and the
response to a succession of inputs. In studying the recruitment of a
target region during a seizure, the latter two quantities allow one to
examine the response over an interval rather than at a single instant.
We next relate these gains to the reachability information supplied by
the thresholded graph.

\begin{proposition}[Matched-support reachability and threshold leakage]
\label{prop:module_gain_condensation_reachability}
\uses{def:thresholding-rule,
  def:condensation,
  def:full_and_lag_edge_companion_graphs,
  def:module_propagation_kernel,
  def:finite_horizon_module_gain}
Define the thresholding error
\[
  E_{\mathrm{thr}}^{(k)}
  =
  \mathbf A^{(k)}-\overline{\mathbf A}^{(k)},
\]
and choose \(M_k>0\) such that
\[
  \|\mathbf A^{(k)}\|_{\op}\le M_k,
  \qquad
  \|\overline{\mathbf A}^{(k)}\|_{\op}\le M_k.
\]
For every pair of modules and every \(h\ge1\),
\[
  \left\|
    K_{\alpha\leftarrow\beta}^{(k)}(h)
    -
    \overline K_{\alpha\leftarrow\beta}^{(k)}(h)
  \right\|_{\op}
  \le
  hM_k^{h-1}\|E_{\mathrm{thr}}^{(k)}\|_{\op},
\]
and
\[
  \left|
    \Gamma_{\alpha\leftarrow\beta}^{(k)}(h)
    -
    \overline\Gamma_{\alpha\leftarrow\beta}^{(k)}(h)
  \right|
  \le
  hM_k^{h-1}\|E_{\mathrm{thr}}^{(k)}\|_{\op}.
\]

If \(\alpha\ne\beta\) and no directed path goes from
\(C_{\pi(\beta)}\) to \(C_{\pi(\alpha)}\) in
\(\Cond(\overline{\mathcal G}^{(k)})\), then
\[
  \overline K_{\alpha\leftarrow\beta}^{(k)}(h)=0,
  \qquad
  \overline\Gamma_{\alpha\leftarrow\beta}^{(k)}(h)=0
  \qquad
  \text{for every }h\ge0.
\]
In that case,
\[
  \Gamma_{\alpha\leftarrow\beta}^{(k)}(h)
  \le
  hM_k^{h-1}\|E_{\mathrm{thr}}^{(k)}\|_{\op},
  \qquad
  h\ge1,
\]
and
\[
  \mathcal D_{\alpha\leftarrow\beta}^{(k)}(H)
  \le
  \|E_{\mathrm{thr}}^{(k)}\|_{\op}
  \sum_{h=1}^H hM_k^{h-1}.
\]

Independently, if no length-\(h\) walk in the raw support graph
connects any source-module coordinate to any target-module
coordinate, then
\[
  K_{\alpha\leftarrow\beta}^{(k)}(h)=0.
\]
\end{proposition}

\begin{proof}
For any square matrices \(A,B\) of the same size,
\[
  A^h-B^h
  =
  \sum_{r=0}^{h-1}
  A^{h-1-r}(A-B)B^r.
\]
Expansion of the right-hand side gives a telescoping sum. Applying
this identity to the raw and thresholded companion operators yields
\[
\begin{aligned}
  \left\|
    (\mathbf A^{(k)})^h
    -
    (\overline{\mathbf A}^{(k)})^h
  \right\|_{\op}
  &\le
  \sum_{r=0}^{h-1}
  M_k^{h-1-r}
  \|E_{\mathrm{thr}}^{(k)}\|_{\op}
  M_k^r,\\
  &=
  hM_k^{h-1}\|E_{\mathrm{thr}}^{(k)}\|_{\op}.
\end{aligned}
\]
Coordinate projections and their embeddings have operator norm one.
Projecting this inequality proves the kernel bound. The reverse
triangle inequality for norms proves the gain-difference bound.

Absence of a path in the thresholded condensation graph gives
vanishing of the thresholded kernels by
\Cref{prop:blockreach}. Substituting this zero into the
difference bound and summing over \(h\) proves the remaining
estimates.

Finally, absence of a raw walk of the specified length makes every
entry of the raw kernel zero by
\Cref{prop:general_obstruction}.
\uses{prop:general_obstruction, prop:blockreach}
\end{proof}

The proposition turns a graph obstruction into a quantitative bound
for the original dynamics. When the thresholded graph contains no directed path from one module
to another, the norm of the discarded coefficients and the propagation
horizon bound the transmission that remains in the raw model. This supplies a way
of assessing the dynamical significance of the separation exhibited
by the thresholded graph.

\subsection{Target-directed disturbance loads}
\label{ssec:target_directed_disturbance_loads}

In many applications the target is a set of recorded channels rather
than a delay module. For instance, one may wish to compare the responses
in a putative epileptogenic region to perturbations originating in the
various recurrent modules of the network. The projections onto current
channel coordinates furnish the relevant response operators.

Let \(\varnothing\ne V_e\subseteq V\) be a target channel set.
Define
\[
  \Pi_e:\R^{pn}\to\R^{|V_e|},
\]
to extract its current-state coordinates,
\[
  \Pi_e X_t
  =
  \big(x_t^{(i)}\big)_{i\in V_e}.
\]
The gain from module \(C_{\pi(\alpha)}\) to the target is
\[
  \Gamma_{e\leftarrow\alpha}^{(k)}(h)
  =
  \left\|
    \Pi_e
    \big(\mathbf A^{(k)}\big)^h
    \Pi_\alpha^\top
  \right\|_{\op}.
\]
Its cumulative norm envelope is
\[
  \mathcal D_{e\leftarrow\alpha}^{(k)}(H)
  =
  \sum_{h=1}^H
  \Gamma_{e\leftarrow\alpha}^{(k)}(h).
\]

Define the outgoing and incoming disturbance loads by
\[
  L_{\alpha,\mathrm{out}}^{(k)}(H)
  =
  \sum_{\beta\ne\alpha}
  \sum_{h=1}^H
  \Gamma_{\beta\leftarrow\alpha}^{(k)}(h),
\]
and
\[
  L_{\alpha,\mathrm{in}}^{(k)}(H)
  =
  \sum_{\beta\ne\alpha}
  \sum_{h=1}^H
  \Gamma_{\alpha\leftarrow\beta}^{(k)}(h).
\]
An empty sum is zero, as occurs when the graph has only one module.

The outgoing load summarizes the maximal responses transmitted from a
module to the other modules, while the incoming load summarizes the
responses it can receive from them. Both are sums of pointwise norm
envelopes. Their interest lies in comparing the directions of
transmission over a prescribed horizon, in the spirit of the source-sink
constructions of \Cref{sec:sarma_bridge}, but using propagated responses
rather than individual coefficient magnitudes.

For an exact stacked target response, replace the output projection
\(\Pi_\alpha\) in
\Cref{def:stacked_module_impulse_gain} by \(\Pi_e\),
while retaining the chosen source embedding. The analogous
replacement in
\Cref{def:sustained_input_module_operator} gives the
sustained-input target operator. Inputs restricted to the current
EEG block use the corresponding current-block injection.

A directional balance summary is
\[
  \Sigma_\alpha^{(k)}(H)
  =
  L_{\alpha,\mathrm{out}}^{(k)}(H)
  -
  L_{\alpha,\mathrm{in}}^{(k)}(H).
\]
Positive values describe modules whose outgoing response envelopes
exceed their incoming ones, and negative values describe the opposite
balance. Since the envelopes are formed from operator norms, the
balance concerns the magnitudes of the transmitted responses.

The distinction between module loads and target-directed responses is
particularly useful in the finite-memory setting. A perturbation can
pass between delay modules through memory shifts alone, whereas the
projection onto the current EEG coordinates measures its contribution
to the selected channel amplitudes. The two constructions consequently
provide complementary descriptions of the transmission of activity.

To follow the evolution of these quantities over the course of a seizure,
one can use fixed groups of coordinates or match modules across successive
windows, keeping the coordinate scaling, input convention and physical
horizon comparable. When the response itself extends across windows,
the powers in the kernels are replaced by the sample-level transitions
of \Cref{ssec:across_window_transition_operators}.

The graph decomposition thus complements the preceding study of neural
fragility, source-sink organization and response geometry. The diagonal
blocks identify the recurrent structure relevant to asymptotic stability,
while the module kernels describe the transmission of perturbations through
the network. Their exterior powers, as in the preceding section, describe
the preservation of independent response directions. Of particular interest
in epilepsy is the joint evolution of these quantities, which provides a
means of distinguishing changes in the internal dynamics of recurrent
modules from changes in their interactions with the rest of the network.

\clearpage

\section{Conclusion}
\label{secconclusion}

The point of departure of this article was the observation that several
quantities used in the study of epilepsy networks arise from the same
dynamical model, although they describe rather different properties of
its evolution. The companion representation of a VAR\((p)\) recurrence
allows us to study these quantities through a first-order operator on
\(\R^{pn}\), while retaining the individual lag operators from which the
dynamics are constructed. When \(p=1\), it recovers the first-order
constructions under the corresponding conventions.

Two aspects of the temporal dependence of the model have been of
particular interest. The first concerns the delays at which channels
contribute to the prediction of subsequent activity. The second concerns
the evolution of these interactions over the course of a recording. The
former is encoded in the lag operators, the latter in the sequence of
companion operators fitted on successive windows. Propagation across
windows involves ordered products in which each operator occurs as many
times as there are sample transitions assigned to its window. The fact that
each of these operators is Schur stable does not ensure the stability of
the resulting evolution. Both the duration of the successive dynamical
regimes and the order in which they occur enter into the study of
seizure-related activity.

The estimation and stabilization procedures developed here act on the
lag operators while preserving the deterministic memory shifts.
Increasing the ridge penalty eventually ensures Schur stability while
attenuating the very interactions from which the network biomarkers are
constructed. The choice of estimator is thus informed by reconstruction
quality, regression conditioning and the structure of the resulting
lag operators, as well as by their companion spectrum.

The extensions of neural fragility and source-sink analysis to the
finite-memory setting reveal several distinctions worth emphasizing.
Fragility concerns the magnitude of a change in selected interactions
required to produce a prescribed spectral modification, whereas source-sink
organization concerns the distribution of incoming and outgoing predictive
influences. The individual lag operators allow the latter to be examined
at different temporal delays. In the case of complex fragility, however,
the companion structure itself imposes restrictions on the lag profiles.
The lag-resolved column distances coincide on the unit circle, and the
normalized complex row-perturbation energy is distributed uniformly among
the lag blocks. These identities illustrate the interest of studying the
algebraic structure of a biomarker before interpreting its variation
across channels and delays.

A further distinction arises between the regions in which a dynamical
mode is expressed and the regions through which it can be preferentially
excited. The study of right and left spectral subspaces gives precise
mathematical meaning to these two properties. Their joint examination,
together with fragility and source-sink organization, is of interest in
attempting to distinguish the regions associated with the generation,
maintenance and propagation of epileptic activity. The counterfactual
response constructions complement these quantities by allowing the effects
of removing or restoring selected interactions to be examined over a
prescribed horizon. In particular, they provide a means of investigating
the contribution of certain interactions to limiting the activity
transmitted to a target region.

The algebraic structure underlying these responses is made explicit by
the identity
\[
  F_h
  =
  \Pi_1\mathbf A^h\mathcal J_1
  =
  \sum_{\wt(w)=h} A_w.
\]
Each term corresponds to an ordered composition of lag interactions
whose total temporal weight is \(h\). Different compositions having the
same temporal weight can yield different operator actions, and their
contributions can reinforce or cancel one another in the resulting
response. Temporal weight grades the free lag algebra and induces a
filtration on the algebra generated by the fitted operators. The study
of its relations and commutators provides a means of examining the
dependencies among different histories of propagation and the extent to
which their order matters. Comparing these relations across windows
suggests a way of studying changes in the algebraic organization of
an epilepsy network.

The space generated by individual lag products can be strictly larger
than that generated by the net responses. This distinction motivates the
study of reachability with prescribed input maps, for which the associated
Gramians determine attainable target states and minimum input energies.
Invariant subspaces of the lag algebra give rise to quotient dynamics,
and in the coordinate case identify groups of channels whose complementary
dynamics are autonomous.

A central geometric distinction developed here is that
between the magnitude of a response and the number of independent
directions along which it is transmitted. For a response operator \(R\),
we have
\[
  \|\Lambda^q R\|_2
  =
  \sigma_1(R)\cdots\sigma_q(R),
\]
where the singular values are arranged in decreasing order and computed
in the chosen input and output metrics. A network can therefore amplify
a perturbation considerably while contracting areas or higher-dimensional
volumes. The effective response dimension complements the exterior gains
by describing how the squared gain is distributed among the singular
directions. Two fitted networks with comparable total response gain may
exhibit quite different response geometries, one favouring a single
dominant pattern and the other transmitting several comparably weighted
patterns. This distinction is of particular interest in studying the
spatial recruitment of activity during a seizure.

The exterior construction also has a combinatorial interpretation.
The entries of \(\Lambda^q F_h\) are minors of the response operator
and can be expressed as signed sums over families of vertex-disjoint
paths in the time-expanded companion graph. Separators in this graph
bound the dimension of the source-to-target response, while cancellation
among path families can reduce it further. Thus the number of available
routes and the number of independent directions transmitted through the
network are distinct quantities. The correspondence gives a precise
meaning to temporal bottlenecks in the propagation of perturbations.

Clifford algebra affords a complementary description of the geometry
of the fitted interactions. By distinguishing source coordinates from
target coordinates, the complete update block can be represented by a
bivector retaining the signs, magnitudes and delays of its coefficients.
Contractions of this bivector yield Euclidean measures of incoming and
outgoing strength. The geometric product also enters the study of
spectral projectors. If \(P\) is a Riesz projector of positive rank \(r\)
and \(\theta_1,\ldots,\theta_r\) are the principal angles between its
right and left spectral subspaces, then
\[
  \|P\|_2
  =
  \frac{1}{\cos\theta_{\max}},
  \qquad
  \operatorname{Obl}(P)
  =
  \frac{\|P\|_F^2}{r}-1
  =
  \frac{1}{r}\sum_{a=1}^{r}\tan^2\theta_a.
\]
For real spectral subspaces, the obliqueness can also be recovered from
the scalar and bivector parts of the Clifford product of their unit
blades. These identities relate spectral amplification to the relative
orientation of the subspaces. They suggest examining changes in spectral
geometry alongside changes in the spatial localization and receptivity
of the modes themselves.

The decomposition of the companion graph into strongly connected
components brings together several of these perspectives. In the
resulting block triangular representation, the diagonal blocks determine
the spectrum of the companion operator, whereas the intercomponent
couplings enter into the transmission of perturbations, the Jordan
structure and transient amplification. One can accordingly distinguish
modules whose internal dynamics give rise to unstable modes from
modules in which the activity associated with those modes is expressed.
The finite-horizon module responses quantify transmission between
components, and the perturbation bounds derived for thresholded
operators allow the transmission discarded by graph thresholding to
be assessed in the original fitted model.

These results suggest several directions for the study of seizure
dynamics. It would be of interest to determine whether the transition
from interictal to ictal activity is accompanied by changes in the
relative importance of particular lags, in the geometry of spectral
subspaces, or in the organization of recurrent modules. Similarly, an
increase in recorded EEG power motivates the separate study of the
amplification properties of the fitted network and the statistics of
its residual inputs. The joint evolution of response gain and effective
dimension may help distinguish seizures in which amplification becomes
concentrated in a few dominant patterns from those in which it becomes
more evenly distributed over independent response directions.

A natural next step is to examine these quantities across seizures and
patients undergoing presurgical evaluation. The perturbation estimates
developed here can inform the study of their reproducibility across
choices of lag order, window length, regularization and channel
representation. Of particular interest are their relationships with the
seizure onset zone and postoperative outcomes, and their use as features
in machine learning models for seizure prediction, localization and
surgical outcome prediction.

The companion operator thus provides a common setting for the study of
several properties of epileptic networks that need not vary together.
Their joint examination suggests a more detailed study of the role of
network interactions in the initiation, maintenance, propagation and
termination of seizures.

\clearpage

\bibliographystyle{amsplain}
\bibliography{references}

\end{document}